\documentclass[11pt,oneside,english]{amsart}
\usepackage{lmodern}
\usepackage[T1]{fontenc}
\usepackage[latin9]{inputenc}
\usepackage{parskip}
\usepackage{babel}
\usepackage{amstext}
\usepackage{amsthm}
\usepackage{amssymb}
\usepackage[a4paper]{geometry}
\usepackage{setspace}
\usepackage{esint}
\usepackage[pdfusetitle,
 bookmarks=true,bookmarksnumbered=false,bookmarksopen=false,
 breaklinks=false,pdfborder={0 0 1},backref=false,colorlinks=false]
 {hyperref}

\makeatletter
\numberwithin{equation}{section}
\numberwithin{figure}{section}
\newenvironment{acknowledgements}
  {\par\addvspace{\medskipamount}\noindent\textbf{Acknowledgements.}\enspace\ignorespaces}
  {\par}


\makeatletter
\let\AGKL@originalsetaddresses\@setaddresses
\long\def\AGKL@twocoladdresses#1\author#2\author#3\AGKL@end{%
  \noindent
  \begin{minipage}[t]{.48\textwidth}
    \vspace{0pt}%
    \raggedright
    \def\addresses{#1\author#2}%
    \AGKL@originalsetaddresses
  \end{minipage}\hfill
  \begin{minipage}[t]{.48\textwidth}
    \vspace{0pt}%
    \raggedright
    \def\addresses{\author#3}%
    \AGKL@originalsetaddresses
  \end{minipage}\par
}
\def\@setaddresses{%
  \par\nobreak\begingroup
  \expandafter\AGKL@twocoladdresses\addresses\AGKL@end
  \endgroup
}
\makeatother

\setdisplayskipstretch{0.75}
\allowdisplaybreaks[1]
\makeatletter
\g@addto@macro\th@plain{\thm@postskip=\smallskipamount}
\AddToHook{env/proof/begin}{%
  \AddToHookNext{cmd/trivlist/after}{\@topsep=\smallskipamount}}
\makeatother

\makeatother

\providecommand\theoremname{Theorem}
\theoremstyle{plain}
\newtheorem{thm}{\protect\theoremname}[section]
\providecommand\remarkname{Remark}
\theoremstyle{remark}
\newtheorem{rem}[thm]{\protect\remarkname}
\providecommand\definitionname{Definition}
\theoremstyle{definition}
\newtheorem{defn}[thm]{\protect\definitionname}
\providecommand\factname{Fact}
\theoremstyle{plain}
\newtheorem{fact}[thm]{\protect\factname}
\providecommand\lemmaname{Lemma}
\newtheorem{lem}[thm]{\protect\lemmaname}
\providecommand\propositionname{Proposition}
\newtheorem{prop}[thm]{\protect\propositionname}
\providecommand\corollaryname{Corollary}
\newtheorem{cor}[thm]{\protect\corollaryname}
\providecommand\claimname{Claim}
\theoremstyle{remark}
\newtheorem*{claim*}{\protect\claimname}
\begin{document}
\title{Character estimates in compact Lie groups and $L^{q}$-mixing of word
measures}
\author{Nir Avni}
\address{Nir Avni\newline{}Department of Mathematics\newline{}Northwestern
University\newline{}Evanston, IL 60208, USA}
\email{avni.nir@gmail.com}
\author{Itay Glazer}
\address{Itay Glazer\newline{}Department of Mathematics\newline{}Technion
\textendash{} Israel Institute of Technology\newline{}Haifa, Israel}
\email{glazer@technion.ac.il}
\author{Peter Keevash}
\address{Peter Keevash\newline{}Mathematical Institute\newline{}University
of Oxford\newline{}Oxford OX2 6GG, United Kingdom}
\email{peter.keevash@maths.ox.ac.uk}
\author{Noam Lifshitz}
\address{Noam Lifshitz\newline{}Einstein Institute of Mathematics\newline{}The
Hebrew University of Jerusalem\newline{}Jerusalem 9190401, Israel}
\email{noam.lifshitz@mail.huji.ac.il}
\begin{abstract}
We obtain character bounds in compact classical Lie groups of the
form $\left|\rho(g)\right|\leq\rho(1)^{1-\epsilon}$, where $\epsilon$
depends only on the trace $\left|\operatorname{tr}(g)\right|$, uniformly
over all irreducible characters $\rho$. When $\left|\operatorname{tr}(g)\right|$
is not too small, the exponent is asymptotically optimal as the rank
tends to infinity. As an application, we prove that, for every non-trivial
word $w$ of length $\ell(w)$, the associated word measure on a compact
connected simple Lie group has $L^{\infty}$-mixing time $O(\ell(w)^{2})$,
provided that the rank is sufficiently large in terms of $w$. Further
applications include the sharp upper bound of $2$ for the $L^{1}$-mixing
time of word measures and cutoff for conjugacy class random walks.
\end{abstract}

\maketitle
\global\long\def\N{\mathbb{N}}%
\global\long\def\R{\mathbb{\mathbb{R}}}%
\global\long\def\Z{\mathbb{Z}}%
\global\long\def\val{\mathbb{\mathrm{val}}}%
\global\long\def\Qp{\mathbb{Q}_{p}}%
\global\long\def\Zp{\mathbb{\mathbb{Z}}_{p}}%
\global\long\def\ac{\mathbb{\mathrm{ac}}}%
\global\long\def\C{\mathbb{\mathbb{C}}}%
\global\long\def\Q{\mathbb{\mathbb{Q}}}%
\global\long\def\supp{\mathbb{\mathrm{supp}}}%
\global\long\def\VF{\mathbb{\mathrm{VF}}}%
\global\long\def\RF{\mathbb{\mathrm{RF}}}%
\global\long\def\VG{\mathbb{\mathrm{VG}}}%
\global\long\def\spec{\operatorname{Spec}}%
\global\long\def\Ldp{\mathbb{\mathcal{L}_{\mathrm{DP}}}}%
\global\long\def\sgn{\mathrm{sgn}}%
\global\long\def\id{\mathrm{Id}}%
\global\long\def\Sym{\mathrm{Sym}}%
\global\long\def\Vol{\mathrm{Vol}}%
\global\long\def\cyc{\mathrm{cyc}}%
\global\long\def\U{\mathrm{U}}%
\global\long\def\SU{\mathrm{SU}}%
\global\long\def\Wg{\mathrm{Wg}}%
\global\long\def\E{\mathbb{E}}%
\global\long\def\Irr{\mathrm{Irr}}%
\global\long\def\P{\mathbb{P}}%
\global\long\def\bh{\mathbf{h}}%
\global\long\def\Span{\operatorname{Span}}%
\global\long\def\diag{\operatorname{diag}}%
\global\long\def\pr{\operatorname{pr}}%
\global\long\def\sgn{\operatorname{sgn}}%
\global\long\def\sG{\mathsf{G}}%
\global\long\def\sW{\mathsf{W}}%
\global\long\def\sX{\mathsf{X}}%
\global\long\def\sY{\mathsf{Y}}%
\global\long\def\sZ{\mathsf{Z}}%
\global\long\def\sH{\mathsf{H}}%
\global\long\def\sV{\mathsf{V}}%
\global\long\def\sT{\mathsf{T}}%
\global\long\def\v{\mathsf{v}}%
\global\long\def\d{\mathsf{d}}%
\global\long\def\tr{\operatorname{tr}}%
\global\long\def\lct{\operatorname{lct}}%
\global\long\def\fraku{\mathfrak{u}}%
\global\long\def\ggm{\mathfrak{g}}%

\begin{scriptsize}

\tableofcontents{}

\end{scriptsize}

\raggedbottom

\section{Introduction}

The probabilistic Waring problem for a group $G$ and a non-trivial
word $w$ in a free group asks about the mixing of the random walk
in $G$ where each step moves according to a random value of $w$
in $G$. We assume $G$ is compact, write $\mu_{G}$ for its Haar
probability measure, and $\tau_{w,G}$ for the word measure on $G$,
which for $w\in F_{r}$ is the push-forward of $\mu^{\otimes r}_{G}$
under the word map $G^{r}\longrightarrow G$ defined by evaluating
$w$. We consider the convergence of the iterated convolutions $\tau^{*t}_{w,G}$
to $\mu_{G}$. As discussed in the surveys \cite{Sha13,Lar23,BG26}
and below, there is a large literature on this and related questions
for word maps in groups, primarily tackled by representation theory
and character bounds, which have many other applications to group
theory and random walks on groups \cite{Sal04}. Our results in this
paper concern compact Lie groups, for which we obtain essentially
optimal character bounds, and so deduce sharp bounds on mixing and
cutoff.

\subsection{Results}

Larsen, Shalev and Tiep \cite{LST19} resolved the problem of $L^{1}$-mixing
of $\tau^{*t}_{w,G}$ in finite non-abelian simple groups $G$ with
$\left|G\right|\rightarrow\infty$. Writing $t_{p}(w)$ for the minimal
$t$ such that $\underset{\left|G\right|\rightarrow\infty}{\lim}\left\Vert \tau^{*t}_{w,G}-\mu_{G}\right\Vert _{p}=0$,\footnote{By the $L^{p}$-norm of an absolutely continuous measure, we mean
the $L^{p}$-norm of its density with respect to Haar probability
measure.} they showed $t_{1}(w)\le2$. This is sharp for power words $w_{\ell}=x^{\ell}$
with $\ell>1$, which also provide a lower bound $t_{\infty}(w_{\ell})\ge\ell-1$
for $L^{\infty}$-mixing. Writing $\ell(w)$ for the length of $w$,
they showed $t_{\infty}(w)=O(\ell(w)^{4})$ in general and $t_{\infty}(w)=O(\ell(w)^{2})$
when the limit is restricted to groups of sufficiently high rank.
In particular, the $L^{\infty}$-mixing time is bounded uniformly
over finite non-abelian simple groups of sufficiently large order,
depending on $w$. We obtain similar results in the compact Lie setting.
\begin{thm}
\label{thm:Main theorem word maps}For every sequence $\left(G_{n}\right)^{\infty}_{n=1}$
of compact, connected simple Lie groups $G_{n}$ of rank $n$, the
following hold: 
\begin{enumerate}
\item For every pair of non-trivial words $w_{1},w_{2}$, $\underset{n\rightarrow\infty}{\lim}\left\Vert \tau_{w_{1},G_{n}}*\tau_{w_{2},G_{n}}-\mu_{G_{n}}\right\Vert _{1}=0$. 
\item There exists an absolute $C\in\N$ such that for every non-trivial
word $w$,
\[
\underset{n\rightarrow\infty}{\lim}\left\Vert \tau^{*C\ell(w)^{2}}_{w,G_{n}}-\mu_{G_{n}}\right\Vert _{\infty}=0.
\]
\end{enumerate}
\end{thm}

\begin{rem}
~\label{rem:on words}
\begin{enumerate}
\item Theorem \ref{thm:Main theorem word maps}(1) is optimal. Indeed, if
$w_{\ell}:=x^{\ell}$ for $\ell>1$, then $\tau_{w_{\ell},G_{n}}$
is not asymptotically uniform in $L^{1}$ (see Lemma \ref{lem:optimality}).
The main point of Theorem \ref{thm:Main theorem word maps}(2) is
that the number of convolutions $t_{\infty}(w)$ required for $L^{\infty}$-mixing
can be bounded \textbf{independently of the rank}. Determining the
optimal dependence of $t_{\infty}(w)$ on $\ell(w)$ is an interesting
secondary question; our bound is quadratic in $\ell(w)$, while power
words show that $t_{\infty}(w)=\Omega(\ell(w))$ (see $\mathsection$\ref{subsec:Context}).
We do not know whether the quadratic dependence on $\ell(w)$ can
be replaced by a linear one, even though bounded density in high rank
is achieved after $O(\ell(w))$ convolutions (see \cite[Theorem 1.4(2)]{AGL}
and Remark \ref{rem:bounded density}). 
\item The same argument gives $L^{\infty}$-mixing for convolutions of $C\ell^{2}$
possibly different non-trivial words of length at most $\ell$, after
increasing the absolute constant $C$.
\item The bounded rank case is more delicate than in the finite simple case:
\begin{enumerate}
\item It follows from \cite[Theorem 5.2]{ET15} and \cite[Theorem 1.1]{Yeh}
that there is a sequence of words $\left\{ w_{k}\right\} ^{\infty}_{k=1}$
with $\ell(w_{k})\rightarrow\infty$, such that $w_{k}(\SU^{2}_{2})$
is contained in a ball of radius $e^{-\Omega(\ell(w_{k})^{0.879})}$
around $I_{2}$. In particular, the $L^{\infty}$-mixing time for
$\tau_{w_{k},\mathrm{SU}_{2}}$ is at least $e^{\Omega(\ell(w_{k})^{0.879})}$.
The worst case mixing time is expected to grow up to $e^{\ell(w)^{1-\epsilon}}$,
for every $\epsilon>0$.
\item On the other hand, there are polynomial bounds in $\ell(w)$ with
respect to a weaker notion of $L^{\infty}$-mixing. Using geometric
techniques, it was shown in \cite[Theorem 1.4]{AGL} that $\tau^{*t}_{w,\SU_{n}}$
has bounded density for every $t>5120\cdot\ell(w)^{3}$ and every
$n\geq2$. A similar analysis in \cite[Section 5]{AGL} should yield
similar polynomial bounds, uniformly over all compact connected semisimple
Lie groups. 
\end{enumerate}
\end{enumerate}
\end{rem}

Since a word measure is conjugation invariant, its Fourier transform
on an irreducible representation with character $\rho$ is a scalar
matrix with eigenvalue $\mathbb{E}_{\tau_{w,G}}\left[\rho(x)\right]/\rho(1)$.
Thus character bounds are a natural tool for proving these mixing
results. Intuitively, an irreducible character $\rho$ should have
strong pseudorandomness properties on $G$. Concretely, Schur orthogonality
and estimates on the representation growth of compact simple Lie groups
(\ref{eq:word representation growth}) imply that for every $\epsilon>0$,
a Haar-random element $g$ satisfies $\left|\rho(g)\right|\leq\rho(1)^{\epsilon}$
for all irreducible characters $\rho$, with probability tending to
one as the rank grows to infinity. However, for specific $g$ even
bounds of the form $\rho(1)^{1-c}$ are very challenging to prove
and have many applications. For finite simple groups of Lie type this
was recently achieved in roughly optimal form by Larsen and Tiep \cite{LT24},
who settled conjectures of Lubotzky and Shalev by showing that $\left|\rho(g)\right|\le\rho(1)^{1-C\log_{|G|}|g^{G}|}$
for some absolute $C>0$, where $g^{G}$ denotes the conjugacy class
of $g$. This can be rephrased as an estimate for the optimal exponent:
\[
\varepsilon(g):=\inf_{\rho\in\Irr(G):\rho(1)>1}\log_{\rho(1)}\frac{\rho(1)}{\left|\rho(g)\right|}=\Theta(\log_{|G|}|g^{G}|)=\Theta\left(\frac{\mathrm{supp}(g)}{\mathrm{rk}(G)}\right),
\]
where the support $\mathrm{supp}(g)$ is the codimension of the largest
eigenspace of $g$. Our main character bound gives an analogous result
for compact Lie groups, characterizing the optimal exponent in terms
of the trace. Henceforth $G_{n}\in\left\{ \SU_{n+1},\mathrm{Sp}_{2n},\mathrm{SO}_{2n+1},\mathrm{SO}_{2n}\right\} $
denotes a classical compact Lie group and $\widetilde{n}$ the dimension
of its standard representation.
\begin{thm}
\label{thm:trace determines mixing}There exists an absolute constant
$\alpha>0$, such that the following hold for every $n\gg1$. Let
$g\in G_{n}$ and set $t:=\max\left\{ 1,\left|\tr(g)\right|\right\} $.
Then:
\begin{enumerate}
\item As $n\to\infty$, uniformly over all $g\in G_{n}$ satisfying $t>n^{1-\alpha}$,
and all $\rho\in\Irr(G_{n})$, we have 
\[
\left|\rho(g)\right|\leq\rho(1)^{1-(1+o(1))\frac{\log\frac{\widetilde{n}}{t}}{\log\widetilde{n}}}.
\]
In particular, $\varepsilon(g)=(1+o(1))\log_{\widetilde{n}}\tfrac{\widetilde{n}}{t}$,
uniformly over $g$ in this range.
\item There exists an absolute constant $c>0$, such that $\left|\rho(g)\right|\leq\rho(1)^{1-c\frac{\log\frac{\widetilde{n}}{t}}{\log\widetilde{n}}}$,
for every $\rho\in\Irr(G_{n})$. In particular, $\varepsilon(g)=\Theta(\log_{\widetilde{n}}\tfrac{\widetilde{n}}{t})$. 
\end{enumerate}
\end{thm}

A sequence of random walks is said to exhibit \emph{cutoff} at times
$T_{n}\to\infty$, if the $L^{1}$-distance from the stationary measure
drops from near $2$ to near $0$ in a window of width $o(T_{n})$
around $T_{n}$. Diaconis and Shahshahani \cite{DS81} proved that
the random transposition shuffle on $S_{n}$ exhibits cutoff at $\tfrac{1}{2}n\log n$,
with a window of order $n$.

On compact classical groups, cutoff has been established for walks
generated by random rotations \cite{Ros94,HJ17} and by random reflections
\cite{Por96}. For conjugacy class walks on these groups, the asymptotically
sharp exponent in our character bound for $t>n^{1-\alpha}$ allows
us to deduce cutoff in $L^{1}$ and $L^{2}$.
\begin{thm}
\label{thm:cutoff for conjugacy classes}Let $g_{n}\in G_{n}$ be
non-central and $\mu_{g_{n}}$ be the invariant probability measure
on $g^{G_{n}}_{n}$. Set $t_{n}:=\max\left\{ 1,\left|\tr(g_{n})\right|\right\} $
and $T_{n}:=\frac{\log\widetilde{n}}{\log(\widetilde{n}/t_{n})}$. 
\begin{enumerate}
\item If $T_{n}\to\infty$, i.e.~$t_{n}=\widetilde{n}^{1-o(1)}$, then
for any fixed $c\in(0,1)$ we have\footnote{When $\nu$ is not absolutely continuous, we take $\left\Vert \nu-\mu_{G}\right\Vert _{1}=2\underset{B\,\text{measurable}}{\sup}\left|\nu(B)-\mu_{G}(B)\right|$
to be the total variation norm.}
\[
\left\Vert \mu^{*\left\lfloor (1-c)T_{n}\right\rfloor }_{g_{n}}-\mu_{G_{n}}\right\Vert _{1}\to2\,\,\,\,\text{and}\,\,\,\,\left\Vert \mu^{*\left\lceil (1+c)T_{n}\right\rceil }_{g_{n}}-\mu_{G_{n}}\right\Vert _{2}\to0.
\]
\item There exists an absolute $k_{0}\in\N$, such that if $T_{n}\to T\in(k,k+1)$
for some integer $k\geq k_{0}$, then
\[
\left\Vert \mu^{*k}_{g_{n}}-\mu_{G_{n}}\right\Vert _{1}\to2\text{\,\,\,\,and \,\,\,\,}\left\Vert \mu^{*(k+1)}_{g_{n}}-\mu_{G_{n}}\right\Vert _{2}\to0.
\]
\end{enumerate}
\end{thm}

The intuitive slogan behind this theorem can be stated simply as follows:
the random walk mixes precisely when the trace mixes. In terms of
character bounds, one can think of our results as giving an algebraic
comparison principle, namely that if $\left|\tr(g)\right|$ is not
too small then among all irreducible characters the trace exhibits
the worst possible bound on $\varepsilon(g)$. This is analogous to
recent results of Olesker-Taylor, Teyssier and Th\'evenin \cite{OTT25}
in symmetric groups $S_{n}$ showing $\varepsilon(g)\sim\log_{n}\tfrac{n}{\mathrm{fix}(g)}$
under the assumption $\mathrm{fix}(g)=\Omega(n)$, which is somewhat
analogous to our assumption $t>n^{1-\alpha}$. These assumptions cannot
be entirely removed. E.g., in $\mathrm{SU}_{4m}$ we can choose $g$
with eigenvalues $1$ and $-1$, each of multiplicity $2m$, so that
$\tr(g)=0$. This would suggest $\varepsilon(g)\sim1$, but in fact
$\varepsilon(g)\leq\frac{1}{2}+o(1)$, as shown by the representation
$\mathrm{Sym}^{2}\C^{4m}$, of dimension $2m(4m+1)$, whose character
value is $\frac{1}{2}\left(\tr(g)^{2}+\tr(g^{2})\right)=\frac{\tr(g^{2})}{2}=2m$. 

This raises the question: how can we obtain the sharp $L^{1}$-mixing
time of $2$ in the probabilistic Waring problem? It suffices to show
that a random word value $g$ satisfies $\varepsilon(g)>\frac{1}{2}+\delta$
for an absolute $\delta>0$ with probability tending to $1$. The
preceding example shows that controlling $\left|\tr(g)\right|$ alone
is insufficient, while the appearance of $\tr(g^{2})$ motivates the
next theorem, which gives stronger character bounds when the traces
of a fixed number of powers of $g$ are small. Moments of traces of
small powers of word values are natural objects of free probability,
and results from this literature \cite{Rud06,MSS07,MP19,MP22b} imply
that $g$ sampled from a word measure has high probability of satisfying
the bounds required for applying this theorem to $L^{1}$-mixing of
word measures.
\begin{thm}
\label{thm:Main theorem character estimates}There exists an absolute
constant $0<c<1$ such that the following holds. For every $\epsilon>0$
there exists $M(\epsilon)\in\N$, such that for every $n\gg_{\epsilon}1$,
every $g\in G_{n}$ with $\left|\tr(g^{k})\right|<\widetilde{n}^{c\epsilon}$
for every $1\le k\le M(\epsilon)$, and for every $\rho\in\Irr(G_{n})$,
one has 
\[
\left|\rho(g)\right|\leq\rho(1)^{\epsilon}.
\]
\end{thm}

\begin{rem}
The constant $c$ can be taken to be $10^{-6}$. 
\end{rem}

\subsection{\label{subsec:Context}Context}

The Waring problem in groups is motivated by a conjecture of Waring,
proved by Hilbert \cite{Hil909}, that for any power $k$ there is
some $t=t(k)\in\N$ such that every non-negative integer can be expressed
as a sum of $t$ many $k$-th powers of non-negative integers. Letting
$p_{k}$ denote the $k$-th power map $x\mapsto x^{k}$, this says
that $p^{*t}_{k}(x_{1},\dots,x_{t}):=x^{k}_{1}+\dots+x^{k}_{t}$ maps
$\mathbb{Z}^{t}_{\geq0}$ onto $\mathbb{Z}_{\geq0}$. Replacing $(\mathbb{Z}_{\geq0},+)$
by a (semi)group $G$ and $p_{k}$ by a map $\phi:X\to G$ leads to
more general Waring problems of finding the least $t$ for which $\phi^{*t}$
is surjective. The probabilistic version asks not only for surjectivity,
but for control on the fibers $(\phi^{*t})^{-1}(g)$ for $g\in G$. 

In the context of word maps, we fix a non-trivial word $w\in F_{r}$
and take $\phi=w_{G}:G^{r}\to G$, where $G$ ranges over a given
family $\mathcal{G}$ of groups. The Waring problem asks for the least
$t$ such that every element of $G$ is a product of $t$ values of
$w$, or the \emph{width} of $w$ in $G$. For $1\leq p\leq\infty$,
the probabilistic Waring problem asks for a uniform $L^{p}$-mixing
time, namely for the least $t$ such that $\left\Vert \tau^{*t}_{w,G}-\mu_{G}\right\Vert _{p}\to0$
along the family, with bounds on $t$ depending only on $w$ and $p$.
The most interesting cases are $p=1,\infty$. The Waring problem was
investigated in simple algebraic groups \cite{Bor83,Lar04}, finite
simple groups \cite{MZ96,SW97,LiS01,LaS08,Sha09,LaS09,LOST10,LST11},
compact simple Lie groups \cite{HLS15}, compact $p$-adic groups
\cite{AGKS13,Jai08}, and arithmetic groups \cite{AM19}, among others
(see Shalev's survey \cite{Sha13}). The probabilistic Waring problem
has been studied more recently. As mentioned above, Larsen, Shalev
and Tiep \cite{LST19} solved the problem for finite simple groups.
For compact $p$-adic groups, Glazer and Hendel \cite[Theorem L]{GHb}
proved $L^{1}$-mixing time $2$, and obtained a weaker form of $L^{\infty}$-mixing
in $O(\ell(w)^{4})$ convolutions \cite[Theorem J]{GHb}. Theorem
\ref{thm:Main theorem word maps} settles both the $L^{1}$ and $L^{\infty}$-mixing
problems in the compact Lie setting. 

Our results on word measures can be reformulated in terms of the Fourier
coefficients $a_{w,G,\rho}=\E\left[\rho(w(g_{1},\dots,g_{r}))\right]$.
Avni and Glazer \cite[Conjecture 1.7]{AG25} conjectured $\left|a_{w,G,\rho}\right|\le\rho(1)^{1-\varepsilon(w)}$
for some $\varepsilon(w)>0$, uniformly in $G$ and $\rho$. They
proved their conjecture in bounded rank, then Avni, Glazer and Larsen
\cite{AGL} obtained bounds in the low dimension and high dimension
regimes that allowed them to resolve the special unitary case of \cite[Question 1.9]{AG25}
on the existence of $k$ such that $\tau^{*k}_{w,G}$ has bounded
density with respect to Haar measure. Our results imply the existence
of $\varepsilon(w)$ and also answer \cite[Question 1.8]{AG25} by
showing that $\varepsilon(w)=\Omega(\ell(w)^{-2})$ in sufficiently
high rank. 

Fourier coefficients $a_{x^{\ell},G_{n},\rho}$ of power words $x^{\ell}$
are of particular interest due to their connection with random matrix
theory and branching in representation theory. Diaconis and Shahshahani
\cite{DS94} showed that, for fixed $\ell$, the traces $\tr(A),\ldots,\tr(A^{\ell})$
of a Haar-random matrix $A\in\U_{n}$ converge jointly in distribution
as $n\to\infty$ to independent complex Gaussian variables with variances
$1,\ldots,\ell$. They also obtained real Gaussian limits in the orthogonal
and symplectic cases. In all three cases, the rate of convergence
in total variation is super-exponential in $n$ \cite{Joh97,JL21,CJ24}.
These results give information about low-dimensional Fourier coefficients.
Rains \cite{Rai97,Rai03} studied the eigenvalue distributions of
powers of Haar-random elements in compact Lie groups. For example,
if $A\in\U_{n}$ is Haar-random, he showed that $A^{\ell}$ has the
same eigenvalue distribution as a Haar-random matrix in $H_{n,\ell}:=\mathrm{U}^{j}_{\left\lfloor n/\ell\right\rfloor +1}\times\mathrm{U}^{\ell-j}_{\left\lfloor n/\ell\right\rfloor }$,
where $j:=n\mod{\ell}$. It follows that $a_{x^{\ell},\U_{n},\rho}$
is the dimension of the fixed subspace $\dim V^{H_{n,\ell}}_{\rho}$,
and this interpretation was used in \cite[Section 7]{AGL} and \cite[Theorem G and Corollary 1.15]{GGH}
to obtain bounds of the form $\mathbb{E}_{\mathrm{U}_{n}}[\rho(x^{\ell})]\leq\rho(1)^{1-\varepsilon_{\ell}}$.
Saar Bader \cite{Bad} extended these bounds to all compact connected
simple Lie groups.

The study of character bounds is itself a large topic with many further
applications. Besides the recent highlights mentioned above, there
is a rich literature on bounds for symmetric groups \cite{Roi96,MSP07,LaS08,LM23,KLMS26}
and finite groups of Lie type \cite{BLST18,GLT20,GLT23,LT24}. These
bounds have seen many applications, including the solution \cite{LOST10}
of Ore's Conjecture that every element in a finite non-abelian simple
group is a commutator and the solution \cite{LT,LT24,LWZ26} of Thompson's
Conjecture that every finite non-abelian simple group $G$ contains
a conjugacy class $C$ with $C^{2}=G$. The previous results in the
compact Lie setting \cite{Rag72,HWY00} focus on regularity of orbital
measures, so most of the recent substantial developments in other
settings had no analogues here before our work.

\subsection{Methods}

We employ very different methods for character bounds according to
three separate regimes: low dimension $\rho(1)\le2^{cn^{2}}$, high
dimension $\rho(1)\ge2^{Cn^{2}}$, and intermediate dimension $\rho(1)=2^{\Theta(n^{2})}$,
where $C>c>0$ are absolute constants.

In the low-dimensional regime, we argue via exact identities, building
up from estimates for alternating and symmetric powers to bounds for
hook characters. Generalized Giambelli identities then express an
arbitrary irreducible character as a determinant of hook characters.
This method is ineffective in high dimensions because the resulting
determinantal sums are highly oscillatory.

In the high-dimensional regime, to estimate $\left|\rho(g)\right|$,
we partition the eigenvalues of $g$ into three sets $A_{+},A_{-},B\subseteq\U_{1}$,
such that the exceptional set $B$ has small size $m$, and the distance
between $A_{+}$ and $A_{-}$ is large. For $m=0$, a refinement of
the method of Avni, Glazer and Larsen \cite{AGL}, based on the Weyl
character formula, gives the desired estimates. We use branching estimates
for restrictions of representations from $\U_{n}$ to $\U_{n-m}$
to bound the error term arising from the exceptional eigenvalues when
$m>0$, and branching estimates from $G_{n}$ to $\U_{n}$ to reduce
to the unitary case. 

The combination of the methods above leaves the intermediate window
$2^{cn^{2}}<\rho(1)<2^{Cn^{2}}$. Here, we prove a flattening lemma
for conjugation invariant functions $f$ with $\left\Vert f\right\Vert _{1}=1$
and $\left\Vert f\right\Vert _{2}=2^{\Theta(n^{2})}$, namely that
$\left\Vert f*f\right\Vert _{2}\le2^{-\Omega(n^{2})}\left\Vert f\right\Vert _{2}$.
Letting $f$ be a convolution power of the conjugacy class invariant
measure $\mu_{g}$ and applying this inequality $O(1)$ times, we
reach a convolution power $\mu^{*k}_{g}$ whose $L^{2}$-norm is so
small that we can obtain a good bound on $\left|\rho(g)\right|$ from
the trivial bound $\rho(1)\left|\tfrac{\rho(g)}{\rho(1)}\right|^{k}\le\left\Vert \mu^{*k}_{g}\right\Vert _{2}$.
To prove flattening, we first use the non-abelian Balog-Szemer\'edi-Gowers
theorem to show that failure of flattening would imply that there
is an approximate subgroup $H$ containing a non-negligible proportion
of a sufficiently regular conjugacy class. Using character bounds
for sufficiently regular elements (Lemma \ref{lem:small_traces_imply_small_chars}),
we reach a contradiction. 

The methods above fail for elements in the near-central regime $|\tr(g)|=(1-\delta)\widetilde{n}$
for tiny $\delta$, where the required estimate on $\left|\rho(g)\right|$
is not far from $\rho(1)$ and so any crude argument would be fatal.
To deal with such elements, we use the Bakry\textendash \'Emery concentration
inequality to show that $\mu^{*t}_{g}$ is concentrated near elements
with the absolute expected trace $(1-\delta)^{t}\widetilde{n}$. If
the failure probability is smaller than $\rho(1)^{-c}$ then we can
approximate $(\left|\rho(g)\right|/\rho(1))^{t}$ by bounds for $\rho$
at the much smaller trace $(1-\delta)^{t}\widetilde{n}$. This approach
is inspired by Larsen and Tiep\textquoteright s treatment of elements
of small support in finite classical groups \cite[Section 5]{LT24}.

\subsection{Structure of the paper}

We start in $\mathsection$\ref{sec:Preliminaries} with a preliminary
discussion of representations of compact classical groups. In $\mathsection$\ref{sec:Some-estimates-of}
we compare the dimension of an irreducible representation with the
product of the dimensions of its diagonal hooks. In Sections \ref{sec:Character-estimates-for_symmetric}
and \ref{sec:Reduction-to-hook} we bound hook characters and use
Giambelli's identity to treat representations of dimension $<2^{cn^{2}}$,
for small $c>0$, and to prove Theorem \ref{thm:Main theorem character estimates}.
In $\mathsection$\ref{sec:Some-branching-results} we obtain branching
estimates for restrictions from $\U_{n}$ to $\U_{m}$ and from $G_{n}$
to $\U_{n}$, which are then utilized in $\mathsection$\ref{sec:Improved-character-estimates}
to bound characters of large degree at elements with well-separated
eigenvalues. $\mathsection$\ref{sec:Flattening-lemma} treats the
intermediate range by flattening. $\mathsection$\ref{sec:Concentration-inequalities-for}
proves concentration estimates for the trace of products of random
conjugates, building the required infrastructure for dealing with
elements of very large trace. In $\mathsection$\ref{sec:Proof-of-the}
we collect the preceding results to prove Theorem \ref{thm:trace determines mixing}
and deduce the cutoff theorem for conjugacy class random walks (Theorem
\ref{thm:cutoff for conjugacy classes}). Finally, in $\mathsection$\ref{sec:Applications-to-word}
we apply the character estimates to word measures and prove Theorem
\ref{thm:Main theorem word maps}.

\subsection{Chronology of ideas and statement on AI use}

We started working on this project in mid 2024. By early 2026 we had
pinned down most of the details of the arguments. The overall mathematical
approach and main ideas are entirely due to the authors. We used AI
assistance (various versions of Gemini and ChatGPT) for the subsidiary
tasks of literature searches and checking our proofs. In particular,
it provided some very useful (but not mission critical) corrections
to our drafts.
\begin{acknowledgements}
N.A.~was supported by NSF grant 2503233 and BSF grant 2022193. I.G.~was
supported by ISF grant 3422/24. P.K.~was supported by ERC Advanced
Grant 883810 (CARPE). N.L.~was supported by ERC Starting Grant 101163794
(GroupHype), ISF grant 1980/22, and BSF grant 2024120.
\end{acknowledgements}

\section{\label{sec:Preliminaries}Preliminaries}

A \emph{partition} $\lambda$ of $m\in\Z_{\geq0}$, denoted $\lambda\vdash m$,
is a sequence $\lambda=(\lambda_{1},\ldots,\lambda_{k})$ of non-negative
integers that sum to $m$, and $\lambda_{1}\geq\ldots\geq\lambda_{k}\geq0$.
Two partitions are equivalent if they differ only by a string of $0$'s
at the end. A partition $\lambda=(\lambda_{1},\ldots,\lambda_{k})$,
with $\lambda_{k}>0$, is graphically encoded by a \emph{Young diagram},
which is a finite collection of boxes (or cells) arranged in $k$
left-justified rows, where the $j$-th row has $\lambda_{j}$ boxes.
We write $\lambda=(1^{a_{1}}\cdots m^{a_{m}})$ for the partition
\[
(\underset{a_{m}\text{ times}}{\underbrace{m,\ldots,m}},\ldots,\underset{a_{1}\text{ times}}{\underbrace{1,\ldots,1}})\vdash m.
\]
The \emph{length} $\ell(\lambda)$ of a partition $\lambda\vdash m$
is the number of non-zero parts $\lambda_{i}$, or equivalently the
number of rows in the corresponding Young diagram. For each cell $(i,j)$
in the Young diagram of $\lambda$, the \emph{hook length} $\mathrm{hook}_{\lambda}(i,j)$
is the number of cells $(a,b)$ in the Young diagram of $\lambda$
such that either $a=i$ and $b\geq j$, or $a\geq i$ and $b=j$.
We further denote by $\lambda^{t}$ the conjugate partition to $\lambda$,
i.e., $(\lambda^{t})_{i}:=\#\left\{ j:\lambda_{j}\geq i\right\} $.

\subsection{\label{subsec:Irreducible-representations-of}Irreducible representations
of classical compact Lie groups}

For a compact group $G$, we write $\Irr(G)$ for its irreducible
characters. Given $\rho\in\Irr(G)$, we denote its contragredient
by $\rho^{\vee}$. The symbols $\otimes$ and $\boxtimes$ denote
tensor product and external tensor product, respectively. 

Let $G_{n}\in\{\U_{n},\mathrm{SO}_{2n},\mathrm{SO}_{2n+1},\mathrm{Sp}_{2n}\}$
be a compact classical group of rank $n$. Let $T_{n}$ be a maximal
torus in $G_{n}$. $T_{n}$ is unique up to conjugation, and can be
chosen to be: 
\begin{enumerate}
\item The subgroup of diagonal unitary matrices $\left\{ \diag(e^{i\theta_{1}},\ldots,e^{i\theta_{n}}):\theta_{j}\in[0,2\pi)\right\} $
for $\U_{n}$. 
\item The subgroup
\[
\left\{ \left(\begin{array}{ccc}
\begin{array}{cc}
\cos(\theta_{1}) & -\sin(\theta_{1})\\
\sin(\theta_{1}) & \cos(\theta_{1})
\end{array} & \cdots & 0\\
\vdots & \ddots & \vdots\\
0 & \cdots & \begin{array}{cc}
\cos(\theta_{n}) & -\sin(\theta_{n})\\
\sin(\theta_{n}) & \cos(\theta_{n})
\end{array}
\end{array}\right):\theta_{j}\in[0,2\pi)\right\} ,
\]
for $\mathrm{SO}_{2n}$, and
\[
\left\{ \left(\begin{array}{cccc}
\begin{array}{cc}
\cos(\theta_{1}) & -\sin(\theta_{1})\\
\sin(\theta_{1}) & \cos(\theta_{1})
\end{array} & \cdots & 0 & 0\\
\vdots & \ddots & \vdots & 0\\
0 & \cdots & \begin{array}{cc}
\cos(\theta_{n}) & -\sin(\theta_{n})\\
\sin(\theta_{n}) & \cos(\theta_{n})
\end{array} & 0\\
0 & 0 & 0 & 1
\end{array}\right):\theta_{j}\in[0,2\pi)\right\} 
\]
 for $\mathrm{SO}_{2n+1}$. 
\item The subgroup $\left\{ \left(\begin{array}{cc}
\diag(e^{i\theta_{1}},\ldots,e^{i\theta_{n}}) & 0\\
0 & \diag(e^{-i\theta_{1}},\ldots,e^{-i\theta_{n}})
\end{array}\right):\theta_{j}\in[0,2\pi)\right\} $ for $\mathrm{Sp}_{2n}$.
\end{enumerate}
Under the above identification $T_{n}\simeq\U^{n}_{1}$, we write
$t_{j}=e^{i\theta_{j}}$ for the torus coordinates. 

For $G_{n}\neq\U_{n}$, denote by $i_{n}:\U_{n}\hookrightarrow G_{n}$
the standard embedding. For $\mathrm{SO}_{2n}$, this is the realification
of the standard action on $\C^{n}$, using the ordered real basis
$(e_{1},ie_{1},\ldots,e_{n},ie_{n})$. For $\mathrm{SO}_{2n+1}$,
we add a fixed real line, and for $\mathrm{Sp}_{2n}$, we use $A\mapsto\diag(A,\overline{A})$.
In each case, $i_{n}$ sends the diagonal torus of $\U_{n}$ onto
the chosen torus $T_{n}$ above.

The continuous one-dimensional characters $\psi:T_{n}\rightarrow\C^{\times}$
are called \textbf{weights}. Each weight $\psi$ is of the form $\psi_{\lambda}(t_{1},\ldots,t_{n})=\prod^{n}_{i=1}t^{\lambda_{i}}_{i}$,
and thus is parameterized by $\lambda=(\lambda_{1},\ldots,\lambda_{n})\in\Z^{n}$.
We identify each weight $\psi_{\lambda}$ with its exponent vector
$\lambda$.
\begin{defn}
\label{def:dominant weights}The weights $\lambda\in\Z^{n}$ belonging
to the following subsets 
\begin{align*}
\Lambda_{\U_{n}} & :=\left\{ (\lambda_{1},\ldots,\lambda_{n})\in\Z^{n}:\lambda_{1}\geq\ldots\geq\lambda_{n}\right\} \\
\Lambda_{\mathrm{SO}_{2n+1}}=\Lambda_{\mathrm{Sp}_{2n}} & :=\left\{ (\lambda_{1},\ldots,\lambda_{n})\in\Z^{n}:\lambda_{1}\geq\ldots\geq\lambda_{n}\geq0\right\} \\
\Lambda_{\mathrm{SO}_{2n}} & :=\left\{ (\lambda_{1},\ldots,\lambda_{n})\in\Z^{n}:\lambda_{1}\geq\ldots\geq\lambda_{n-1}\geq\left|\lambda_{n}\right|\right\} ,
\end{align*}
are called \textbf{dominant weights}. For $n=1$, the last line is
interpreted as $\Lambda_{\mathrm{SO}_{2}}=\Z$.
\end{defn}

Given $\rho\in\Irr(G_{n})$, its restriction $\rho|_{T_{n}}$ to $T_{n}$
is a finite sum $\rho|_{T_{n}}=\sum_{\mu\in\Z^{n}}m_{\mu,\rho}\psi_{\mu}$
of weights. There is a unique weight $\psi_{\lambda}$, appearing
with multiplicity one, such that $\lambda-\mu$ is a non-negative
integral combination of simple roots of $G_{n}$, for every $\lambda\neq\mu\in\Z^{n}$
with $m_{\mu,\rho}\neq0$. The weight $\lambda$ is dominant, and
it is called the\textbf{ highest weight} of $\rho$. 
\begin{fact}
\label{fact:classification of irreps}For every $n\in\N$, the map
taking $\rho\in\Irr(G_{n})$ to its highest weight $\lambda$ is a
bijection $\Irr(G_{n})\simeq\Lambda_{G_{n}}$. We write $\rho_{\lambda,G_{n}}\in\Irr(G_{n})$
for the corresponding irreducible character of $G_{n}$.
\end{fact}

\begin{defn}
A character $\rho_{\lambda,G_{n}}\in\Irr(G_{n})$ is called \textbf{polynomial},
if $\lambda$ is a partition with $\ell(\lambda)\leq n$.
\end{defn}

\begin{rem}
~\label{rem:almost everything is polynomial}For estimates on $\left|\rho(g)\right|$
as in Theorems \ref{thm:trace determines mixing} and \ref{thm:Main theorem character estimates},
one can reduce to polynomial characters as follows.
\begin{enumerate}
\item For $\mathrm{Sp}_{2n}$ and $\mathrm{SO}_{2n+1}$, every dominant
weight is already a partition.
\item For $\mathrm{SO}_{2n}$, set $J=\diag(1,\ldots,1,-1)$ and let $\tau(g):=JgJ^{-1}$
be an outer automorphism of $\mathrm{SO}_{2n}$. If $\rho\in\Irr(\mathrm{SO}_{2n})$
has highest weight $(\lambda_{1},\ldots,\lambda_{n})$, then $\rho^{\tau}:=\rho\circ\tau$
has highest weight $(\lambda_{1},\ldots,\lambda_{n-1},-\lambda_{n})$.
Thus either $\rho$ or $\rho^{\tau}$ is polynomial. This reduction
preserves the quantities in the estimates, since $\tau^{2}=\operatorname{id}$
and
\[
\rho(g)=\rho^{\tau}(\tau(g)),\,\,\,\,\rho(1)=\rho^{\tau}(1),\,\,\,\,\tr(\tau(g)^{k})=\tr(g^{k})\,\,\,\text{ for \,\,}k\geq1.
\]
\item For $\U_{n}$, let $\lambda\in\Lambda_{\U_{n}}$ and set $\mu:=(\lambda_{1}-\lambda_{n},\ldots,\lambda_{n-1}-\lambda_{n},0)$.
Then $\mu$ is a partition and $\rho_{\lambda,\U_{n}}(g)=\det(g)^{\lambda_{n}}\rho_{\mu,\U_{n}}(g)$.
Since $\left|\det(g)\right|=1$, this twist preserves both the degree
and the absolute value of the character.
\end{enumerate}
\end{rem}

In the unitary case, it is useful to choose a different determinant
twist and encode the resulting highest weight by two partitions, each
with at most $\left\lfloor n/2\right\rfloor $ rows. This is the form
needed for the dimension and character estimates in $\mathsection$\ref{sec:Some-estimates-of}.
\begin{defn}
\label{def:breaking rational representations in two parts}Let $\lambda=(\lambda_{1},\ldots,\lambda_{n})\in\Lambda_{\U_{n}}$.
\begin{enumerate}
\item Let $\mu=(\mu_{1},\ldots,\mu_{r})$ be the positive entries of $\lambda$,
and let $\nu=(\nu_{1},\ldots,\nu_{s})$ be the absolute values of
its negative entries, listed in non-increasing order. Then
\[
\lambda=(\mu_{1},\ldots,\mu_{r},\underbrace{0,\ldots,0}_{n-r-s},-\nu_{s},\ldots,-\nu_{1}).
\]
Conversely, every pair of partitions $\mu,\nu$ with $\ell(\mu)+\ell(\nu)\leq n$
determines a dominant weight in this way. We write
\[
\rho_{[\mu,\nu],\U_{n}}:=\rho_{\lambda,\U_{n}}.
\]
\item For the purpose of character estimates, it is convenient to tensor
$\rho_{\lambda,\U_{n}}$ with a power of $\det$, so that $\lambda_{\left\lfloor n/2\right\rfloor +1}=0$.
In this case, we write
\[
\lambda_{-}=(\lambda_{1},...,\lambda_{\left\lfloor n/2\right\rfloor })\text{ \,\,\,\,\,}\lambda_{+}=(-\lambda_{n},-\lambda_{n-1},...,-\lambda_{\left\lfloor n/2\right\rfloor +1}).
\]
Then $\ell(\lambda_{-})+\ell(\lambda_{+})\leq n$ and $\rho_{\lambda,\U_{n}}=\rho_{[\lambda_{-},\lambda_{+}],\U_{n}}$.
\end{enumerate}
The character $\rho_{\lambda,\U_{n}}$ occurs with multiplicity one
in $\rho_{\lambda_{-},\U_{n}}\otimes\rho^{\vee}_{\lambda_{+},\U_{n}}$,
where $\rho_{\lambda_{-},\U_{n}}$ and $\rho_{\lambda_{+},\U_{n}}$
are polynomial characters. Here $\rho_{\lambda_{-},\U_{n}}$ is supported
on the first $\left\lfloor \frac{n}{2}\right\rfloor $ fundamental
weights of $\U_{n}$, and $\rho^{\vee}_{\lambda_{+},\U_{n}}$ is supported
on the last $n-\left\lfloor \frac{n}{2}\right\rfloor $ fundamental
weights of $\U_{n}$.
\end{defn}

\subsection{Dimension formulas for irreducible characters}

Let $G_{n}$ be a compact classical group. We denote by $\widetilde{n}$
the dimension of the standard representation of $G_{n}$, namely,
\[
\widetilde{n}=\begin{cases}
n & \text{if }G_{n}=\U_{n}.\\
2n & \text{if }G_{n}\in\left\{ \mathrm{SO}_{2n},\mathrm{Sp}_{2n}\right\} \\
2n+1 & \text{if }G_{n}=\mathrm{SO}_{2n+1}.
\end{cases}
\]

We first state the Weyl dimension formula in its general form.
\begin{lem}[{Weyl Dimension Formula, \cite[Corollary 24.6]{FH91}}]
\label{lem:Weyl Dimension Formula_general}Let $\lambda\in\Lambda_{G_{n}}$.
Then
\[
\dim\rho_{\lambda,G_{n}}=\rho_{\lambda,G_{n}}(1)=\prod_{\alpha\in\Sigma^{+}_{G_{n}}}\frac{\langle\lambda+\delta_{G_{n}},\alpha\rangle}{\langle\delta_{G_{n}},\alpha\rangle},
\]
where $\Sigma^{+}_{G_{n}}$ is the set of positive roots in $G_{n}$,
$\delta_{G_{n}}$ is the half sum of positive roots\footnote{For $G_{n}=\U_{n}$ we use the convention $\delta_{\U_{n}}:=(n-1,n-2,\dots,1,0)$.},
and $\langle x,y\rangle:=\sum^{n}_{i=1}x_{i}y_{i}$. 
\end{lem}

Specializing to the classical groups yields the following formulas. 
\begin{lem}
\label{lem:Weyl Dimension Formula}For every classical group $G_{n}$
and every dominant weight $\lambda=(\lambda_{1},\ldots,\lambda_{n})\in\Lambda_{G_{n}}$,\allowdisplaybreaks
\begin{align}
\rho_{\lambda,\U_{n}}(1) & =\prod_{1\le i<j\le n}\frac{\lambda_{i}-\lambda_{j}+j-i}{j-i}.\nonumber \\
\rho_{\lambda,\mathrm{SO}_{2n+1}}(1) & =\prod_{1\le i<j\le n}\frac{\lambda_{i}-\lambda_{j}+j-i}{j-i}\cdot\prod_{1\le i\leq j\le n}\frac{\lambda_{i}+\lambda_{j}+2n+1-i-j}{2n+1-i-j}.\nonumber \\
\rho_{\lambda,\mathrm{Sp}_{2n}}(1) & =\prod_{1\le i<j\le n}\frac{\lambda_{i}-\lambda_{j}+j-i}{j-i}\cdot\prod_{1\le i\leq j\le n}\frac{\lambda_{i}+\lambda_{j}+2n-i-j+2}{2n-i-j+2}.\nonumber \\
\rho_{\lambda,\mathrm{SO}_{2n}}(1) & =\prod_{1\le i<j\le n}\frac{\lambda_{i}-\lambda_{j}+j-i}{j-i}\cdot\prod_{1\le i<j\le n}\frac{\lambda_{i}+\lambda_{j}+2n-i-j}{2n-i-j}.\label{eq:Weyl dimension formula}
\end{align}
\end{lem}

Next, we state the following hook content formula for the dimension
of $\rho_{\lambda,G_{n}}$ which will be especially useful for us. 
\begin{lem}[{\cite[I.6, Exc. 6.4]{FH91},\cite[Corollaries 4.6 and 5.4]{CS12},\cite[Eq. 3.28, 3.29]{KS79}}]
\label{lemma:formula for dimension of rep}For each partition $\lambda=(\lambda_{1},\ldots,\lambda_{n})\vdash m$,
we have:
\begin{equation}
\rho_{\lambda,G_{n}}(1)=\kappa_{G_{n},\lambda}\cdot\frac{\prod_{(i,j)\in\lambda}(\widetilde{n}+r_{\lambda,G_{n}}(i,j))}{\prod_{(i,j)\in\lambda}\mathrm{hook}_{\lambda}(i,j)},\text{\,\,\,\,\,\,\,\,\,\,}\kappa_{G_{n},\lambda}:=\begin{cases}
\frac{1}{2} & \text{if }G_{n}=\mathrm{SO}_{2n}\text{ and }\ell(\lambda)=n,\\
1 & \text{otherwise}.
\end{cases}\label{eq:hook content formula for dimension}
\end{equation}
where
\begin{align*}
r_{\lambda,\U_{n}}(i,j) & :=j-i\\
r_{\lambda,\mathrm{Sp}_{2n}}(i,j) & :=\begin{cases}
\lambda_{i}+\lambda_{j}-i-j+2, & \text{if }i>j\\
i+j-(\lambda^{t})_{i}-(\lambda^{t})_{j}, & \text{if }i\leq j.
\end{cases}\\
r_{\lambda,\mathrm{SO}_{2n+1}}(i,j)=r_{\lambda,\mathrm{SO}_{2n}}(i,j) & :=\begin{cases}
\lambda_{i}+\lambda_{j}-i-j, & \text{if }i\geq j\\
i+j-(\lambda^{t})_{i}-(\lambda^{t})_{j}-2, & \text{if }i<j.
\end{cases}
\end{align*}
\end{lem}

We next describe the branching rules between compact classical groups.
\begin{defn}
\label{def:=00005Cmu extansion of a Young diagram}~
\begin{enumerate}
\item Fix a Young diagram $\lambda$ and let $n\in\Z_{\geq0}$. An \emph{$n$-expansion}
of $\lambda$ is any Young diagram obtained by adding $n$ boxes to
$\lambda$ in such a way that no two boxes are added in the same column.
\item Given a partition $\lambda=(\lambda_{1},\ldots,\lambda_{l_{1}})\vdash k$
and a partition $\mu=(\mu_{1},\ldots,\mu_{l_{2}})\vdash l$, a $\mu$-expansion
of $\,\lambda$ is defined to be a $\mu_{l_{2}}$-expansion of a $\mu_{l_{2}-1}$-expansion
of a $\cdots$ of a $\mu_{1}$-expansion of the Young diagram of $\lambda$.
For a $\mu$-expansion of $\lambda$, we label the boxes added in
the $\mu_{j}$-expansion by the number $j$, for $1\leq j\leq l_{2}$,
and order the added boxes lexicographically by their position, first
from top to bottom and then from right to left. We say that a $\mu$-expansion
of $\lambda$ is \emph{strict} if, for every $p\in\{1,\ldots,l_{2}-1\}$
and every box $t$, the number of boxes coming before $t$ that are
labeled $p$ is greater than or equal to the number of boxes coming
before $t$ that are labeled $(p+1)$.
\end{enumerate}
\end{defn}

\begin{prop}[{Littlewood\textendash Richardson rule, see e.g. \cite[I.6, Eq. (6.7)]{FH91}}]
\label{prop:Littlewood-Richardson-unitary}Let $\mu,\nu$ be partitions,
with $\ell(\mu),\ell(\nu)\leq n$. Then:
\[
\rho_{\mu,\U_{n}}\otimes\rho_{\nu,\U_{n}}=\sum_{\lambda:\ell(\lambda)\leq n}N^{\lambda}_{\mu,\nu}\rho_{\lambda,\U_{n}},
\]
where $\{N^{\lambda}_{\mu,\nu}\}$ are the Littlewood-Richardson coefficients,
namely, $N^{\lambda}_{\mu,\nu}$ is the number of strict $\mu$-expansions
of $\nu$ that yield the Young diagram of the partition $\lambda$.
\end{prop}

\begin{prop}[{\cite[Theorem 9.2.3]{GW09}}]
\label{prop:branching to Un-k times Uk}Let $\lambda$ be a partition
with $\ell(\lambda)\leq n$. Then for all $1\leq k\leq n$:
\[
\rho_{\lambda,\U_{n}}|_{\U_{k}\times\U_{n-k}}=\sum_{\mu,\nu:\ell(\mu)\leq k,\ell(\nu)\leq n-k}N^{\lambda}_{\mu,\nu}\rho_{\mu,\U_{k}}\boxtimes\rho_{\nu,\U_{n-k}}.
\]
\end{prop}

The following branching rules are taken from \cite{KT90}.
\begin{thm}[{cf.~\cite[Theorem A.1]{KT90},\cite[Proposition 2.2]{Koi89}}]
\label{thm:branching from G_n to U_n}Let $m,n\in\N$ and let $\lambda\vdash m$
be a partition with either $\ell(\lambda)\leq\left\lfloor \frac{n}{2}\right\rfloor $,
or $\lambda$ is a hook partition with $\ell(\lambda)\leq n$. Then
for every $g\in\U_{n}$: 
\begin{align}
\rho_{\lambda,\mathrm{Sp}_{2n}}(i_{n}(g)) & =\sum_{\lambda',\eta,\mu,\nu}N^{\lambda}_{2\lambda',\eta}N^{\eta}_{\mu,\nu}\rho_{[\mu,\nu],\U_{n}}(g).\nonumber \\
\rho_{\lambda,\mathrm{SO}_{2n+1}}(i_{n}(g)) & =\sum_{\lambda',\eta,\mu,\nu}N^{\lambda}_{\lambda',\eta}N^{\eta}_{\mu,\nu}\rho_{[\mu,\nu],\U_{n}}(g).\nonumber \\
\rho_{\lambda,\mathrm{SO}_{2n}}(i_{n}(g)) & =\sum_{\lambda',\eta,\mu,\nu}N^{\lambda}_{(2\lambda')^{t},\eta}N^{\eta}_{\mu,\nu}\rho_{[\mu,\nu],\U_{n}}(g),\text{ for }\ell(\lambda)<n.\label{eq:Koike formula}
\end{align}
In the sums above $\mu,\nu$ are taken to be partitions with $\ell(\mu)+\ell(\nu)\leq n$.
Moreover, if $\lambda=(a+1)1^{n-1}$ is a hook partition with $\ell(\lambda)=n$,
and $G_{n}=\mathrm{SO}_{2n}$, then setting $\lambda^{+}:=\lambda$
and $\lambda^{-}:=(\lambda_{1},...,\lambda_{n-1},-\lambda_{n})\in\Lambda_{\mathrm{SO}_{2n}}$
we have 
\[
\rho_{\lambda^{+},\mathrm{SO}_{2n}}(i_{n}(g))+\rho_{\lambda^{-},\mathrm{SO}_{2n}}(i_{n}(g))=\sum_{\lambda',\eta,\mu,\nu}N^{\lambda}_{(2\lambda')^{t},\eta}N^{\eta}_{\mu,\nu}\rho_{[\mu,\nu],\U_{n}}(g).
\]
\end{thm}

\begin{rem}
The branching rules in \cite[Theorem A.1]{KT90} are stated in terms
of specializations $\widetilde{\pi}_{n}([\mu,\nu]_{\mathrm{GL}})$
of universal characters $[\mu,\nu]_{\mathrm{GL}}$, rather than the
irreducible characters $\rho_{[\mu,\nu],\U_{n}}$. We explain why
the stated formulas follow under our assumptions. By \cite[Proposition 2.2]{Koi89},
\[
\widetilde{\pi}_{n}([\mu,\nu]_{\mathrm{GL}})=\rho_{[\mu,\nu],\mathrm{U}_{n}}\,\,\,\,\,\text{if }\ell(\mu)+\ell(\nu)\le n.
\]
If $\ell(\mu)+\ell(\nu)>n$, the specialization is either zero or
an irreducible character up to sign, as determined by the modification
rule preceding \cite[Proposition 2.2]{Koi89}. In particular, $\ell(\lambda)\leq\left\lfloor \frac{n}{2}\right\rfloor $
guarantees that $\widetilde{\pi}_{n}([\mu,\nu]_{\mathrm{GL}})=\rho_{[\mu,\nu],\U_{n}}$
for every pair $\mu,\nu$ which appears non-trivially in \cite[Theorem A.1]{KT90},
so that (\ref{eq:Koike formula}) holds. 

Now, suppose $\lambda=(a+1)1^{b}$ is a hook partition, with $b\leq n-1$.
Then any $\mu,\nu$ which appear non-trivially in (\ref{eq:Koike formula})
must satisfy $\ell(\mu)+\ell(\nu)\leq\ell(\lambda)+1=b+2\leq n+1$.
If $\ell(\mu)+\ell(\nu)\leq n$ we are in the stable regime, and by
the discussion above $\widetilde{\pi}_{n}([\mu,\nu]_{\mathrm{GL}})=\rho_{[\mu,\nu],\U_{n}}$.
If $\ell(\mu)+\ell(\nu)=n+1$, then $n+1=(\mu^{t})_{1}+(\nu^{t})_{1}$.
As explained in the discussion preceding \cite[Proposition 2.2]{Koi89},
this implies that $\widetilde{\pi}_{n}([\mu,\nu]_{\mathrm{GL}})=0$.
\end{rem}

Finally, the following version of Stirling's inequality will be useful.
\begin{lem}[Stirling inequality]
\label{lem:Striling}For all $k\in\Z_{\geq1}$ and $n\geq k$, we
have
\begin{equation}
\left(\frac{n}{k}\right)^{k}\leq\prod^{k-1}_{j=0}\left(\frac{n-j}{k-j}\right)=\left(\begin{array}{c}
n\\
k
\end{array}\right)\leq\frac{n^{k}}{k!}\leq\left(\frac{n}{k}\right)^{k}e^{k}.\label{eq:Striling on binomial coefficients}
\end{equation}
\end{lem}

\section{\label{sec:Some-estimates-of}Dimension estimates for representations
and hooks}

Let $G_{n}\in\{\U_{n},\mathrm{Sp}_{2n},\mathrm{SO}_{2n+1},\mathrm{SO}_{2n}\}$,
and let $\widetilde{n}$ be the dimension of its defining representation.
In this section we obtain several dimension estimates which we need
for the later sections. In particular, we compare the dimension of
an irreducible representation of $G_{n}$ with the product of the
dimensions of its diagonal hooks, and further show that the dimension
of any rational character $\rho_{\lambda,\U_{n}}\in\Irr(\U_{n})$
is effectively controlled by the product of the dimensions of two
polynomial representations with at most $\frac{n}{2}$ rows.
\begin{defn}
~\label{def:sum of product of hooks}Let $G_{n}\in\left\{ \U_{n},\mathrm{SO}_{2n},\mathrm{SO}_{2n+1},\mathrm{Sp}_{2n}\right\} $.
Fix $m\in\N$.
\begin{enumerate}
\item For any $a,b\in\mathbb{Z}_{\geq0}$ with $b<n$, set $s_{(a|b),G_{n}}:=\rho_{(a+1,1^{b}),G_{n}}$.
\item For integers $a_{1}>...>a_{r}\geq0$ and $n>b_{1}>...>b_{r}\geq0$,
set $s_{(\overrightarrow{a}|\overrightarrow{b}),G_{n}}:=\prod^{r}_{i=1}s_{(a_{i}|b_{i}),G_{n}}$.
\item Any Young diagram $\lambda\vdash m$ can be decomposed uniquely into
a disjoint union of hooks, where the $k$-th hook consists of the
union of all $(k,j)$-th boxes and $(i,k)$-th boxes in $\lambda$,
for $j,i\geq k$. We use the Frobenius notation $\lambda=(a_{1},...,a_{r}|b_{1},...,b_{r})$
to record the arm and leg lengths of the hooks, with $a_{i}:=\lambda_{i}-i$
and $b_{i}:=(\lambda^{t})_{i}-i$, and write $\rho_{\lambda,G_{n}}=\rho_{(\overrightarrow{a}|\overrightarrow{b}),G_{n}}$
when $\ell(\lambda)\leq n$.
\end{enumerate}
\end{defn}

We start with some useful estimates on hook representations. 
\begin{lem}
\label{lem:bound on hooks of compact Lie groups}For any $a,b\in\mathbb{Z}_{\geq0}$,
and every $n\geq\max\{2,b+1\}$ we have: 
\begin{align*}
s_{(a|b),\U_{n}}(1) & =\frac{(n-b)(a+1)}{(a+b+1)n}{n+a \choose a+1}{n \choose b}=\frac{(a+1)}{(a+b+1)}{n+a \choose a+1}{n-1 \choose b}\\
s_{(a|b),\mathrm{SO}_{\widetilde{n}}}(1) & =\kappa_{\mathrm{SO}_{\widetilde{n}},\lambda}\frac{(\widetilde{n}+2a)(\widetilde{n}-b-1)}{(\widetilde{n}+a)(\widetilde{n}+a-b-1)}\cdot s_{(a|b),\U_{\widetilde{n}}}(1)\\
s_{(a|b),\mathrm{Sp}_{2n}}(1) & =\frac{(2n-2b)(2n+a+1)}{(2n-b)(2n+a-b+1)}\cdot s_{(a|b),\U_{2n}}(1),
\end{align*}
where $\lambda=(a+1,1^{b})$. Moreover, 
\begin{equation}
\frac{1}{(a+b+1)^{3}}{\widetilde{n}+a \choose a+1}{\widetilde{n} \choose b}\leq s_{(a|b),G_{n}}(1)\leq{\widetilde{n}+a \choose a+1}{\widetilde{n} \choose b}.\label{eq:estimates on hooks}
\end{equation}
\end{lem}

\begin{proof}
By Lemma \ref{lemma:formula for dimension of rep}, we have:
\begin{align*}
s_{(a|b),\U_{n}}(1) & =\frac{\prod_{(i,j)\in\lambda}(n+j-i)}{\prod_{(i,j)\in\lambda}\mathrm{hook}_{\lambda}(i,j)}=\frac{n}{a+b+1}\cdot\prod^{a+1}_{j=2}\frac{n+j-1}{a-j+2}\cdot\prod^{b+1}_{i=2}\frac{n+1-i}{b-i+2}\\
 & ={n+a \choose a+1}{n \choose b}\cdot\frac{(n-b)(a+1)}{(a+b+1)n}\geq{n+a \choose a+1}{n \choose b}\cdot\frac{(a+1)}{(a+b+1)(b+1)}.
\end{align*}
Similarly, by Lemma \ref{lemma:formula for dimension of rep},
\[
\frac{s_{(a|b),G_{n}}(1)}{s_{(a|b),\U_{\widetilde{n}}}(1)}=\kappa_{G_{n},\lambda}\cdot\prod^{a+1}_{j=2}\frac{(\widetilde{n}+r_{(a|b),G_{n}}(1,j))}{(\widetilde{n}+j-1)}\prod^{b+1}_{i=1}\frac{(\widetilde{n}+r_{(a|b),G_{n}}(i,1))}{(\widetilde{n}+1-i)}.
\]
Thus, by collecting the terms, 
\[
\frac{s_{(a|b),\mathrm{Sp}_{2n}}(1)}{s_{(a|b),\U_{2n}}(1)}=\frac{(2n-2b)}{2n}\prod^{a+1}_{j=2}\frac{(2n+j-b-1)}{(2n+j-1)}\prod^{b+1}_{i=2}\frac{(2n+a-i+3)}{(2n+1-i)}=\frac{(2n-2b)(2n+a+1)}{(2n-b)(2n+a-b+1)}\geq\frac{1}{b+1}.
\]
Similarly, 
\begin{align*}
\frac{s_{(a|b),\mathrm{SO}_{\widetilde{n}}}(1)}{s_{(a|b),\U_{\widetilde{n}}}(1)} & =\frac{\kappa_{\mathrm{SO}_{\widetilde{n}},\lambda}(\widetilde{n}+2a)}{\widetilde{n}}\prod^{a+1}_{j=2}\frac{(\widetilde{n}+j-b-3)}{(\widetilde{n}+j-1)}\prod^{b+1}_{i=2}\frac{(\widetilde{n}+a-i+1)}{(\widetilde{n}+1-i)}\\
 & =\kappa_{\mathrm{SO}_{\widetilde{n}},\lambda}\frac{(\widetilde{n}+2a)(\widetilde{n}-b-1)}{(\widetilde{n}+a)(\widetilde{n}+a-b-1)}\geq\frac{\kappa_{\mathrm{SO}_{\widetilde{n}},\lambda}}{a+1}.\qedhere
\end{align*}
\end{proof}

For $m\in\mathbb{Z}_{\geq0}$, write $h_{m,\U_{n}}:=\rho_{(m),\U_{n}}$
for the character of the symmetric power $\Sym^{m}(\mathbb{C}^{n})$,
with $h_{0,\U_{n}}=1$. Thus, $h_{m,\U_{n}}=s_{(m-1|0),\U_{n}}$ when
$m\geq1$.
\begin{lem}
\label{lem:lower bound on dimension}Let $n\in\N$ and let $\lambda$
be a partition with at most $n/2$ rows. Then:
\[
\rho_{\lambda,\U_{n}}(1)\geq2^{\frac{\sum_{i:\lambda_{i}\leq n}\lambda_{i}}{2}}\prod_{i:\lambda_{i}>n}\left(1+\frac{\lambda_{i}}{n}\right)^{\frac{n}{2}}\geq2^{\frac{1}{2}\sum^{\ell(\lambda)}_{i=1}\min(n,\lambda_{i})}
\]
In particular, if in addition $\lambda=(a_{1},...,a_{r}|b_{1},...,b_{r})$
consists of $r$ hooks, then $\rho_{\lambda,\U_{n}}(1)\ge2^{r^{2}/2}$.
\end{lem}

\begin{proof}
By Lemma \ref{lem:Weyl Dimension Formula} and the fact that $\left(1+\frac{a}{n}\right)^{\frac{n}{2}}\geq2^{\frac{a}{2}}$
for $0\leq a\leq n$, we have: 
\begin{align}
\rho_{\lambda,\U_{n}}(1) & =\prod_{1\leq i<j\leq n}\frac{\lambda_{i}-\lambda_{j}+j-i}{j-i}\geq\prod_{1\leq i\leq\frac{n}{2}}\prod_{\frac{n}{2}<j\leq n}\frac{\lambda_{i}+j-i}{j-i}\nonumber \\
 & \geq\prod_{1\leq i\leq\ell(\lambda)}\left(1+\frac{\lambda_{i}}{n-i}\right)^{\frac{n}{2}}\geq\prod_{i:\lambda_{i}\leq n}\left(1+\frac{\lambda_{i}}{n}\right)^{\frac{n}{2}}\prod_{i:\lambda_{i}>n}\left(\frac{\lambda_{i}+n}{n}\right)^{\frac{n}{2}}\geq2^{\frac{\sum_{i:\lambda_{i}\leq n}\lambda_{i}}{2}}\prod_{i:\lambda_{i}>n}\left(1+\frac{\lambda_{i}}{n}\right)^{\frac{n}{2}}.\label{eq:lower bound on dimension}
\end{align}
In particular, if $\lambda$ consists of $r$ hooks, its Young diagram
contains a square of size at least $r\times r$. Thus, for each $1\leq i\leq r$,
we have $\lambda_{i}\geq r$, and moreover, if $\lambda_{i}>n$ then
$\left(1+\frac{\lambda_{i}}{n}\right)^{\frac{n}{2}}\geq2^{\frac{n}{2}}\geq2^{r}$.
Applying these lower bounds to (\ref{eq:lower bound on dimension})
implies that $\rho_{(\overrightarrow{a}|\overrightarrow{b}),\U_{n}}(1)\geq2^{r^{2}/2}$.
\end{proof}

\begin{lem}
\label{lem:compare dim in different Lie groups}For every $n\geq2$
and every partition $\lambda$ with at most $n$ parts: 
\[
\rho_{\lambda,G_{n}}(1)\leq\rho_{\lambda,\U_{\widetilde{n}}}(1)\leq\rho_{\lambda,G_{n}}(1)^{4}.
\]
\end{lem}

\begin{proof}
The first inequality follows by observing that $\rho_{\lambda,G_{n}}$
embeds in $\rho_{\lambda,\U_{\widetilde{n}}}|_{G_{n}}$ (see e.g.~\cite[Theorem 1]{EW04}).
For the upper bound, denote $a_{i}=n-i+1$ and $\Psi:=\prod_{1\le i<j\le n}\frac{\lambda_{i}-\lambda_{j}+j-i}{j-i}$.
Then by Lemma \ref{lem:Weyl Dimension Formula},
\begin{equation}
\rho_{\lambda,\U_{2n}}(1)=\Psi\cdot\prod_{1\le i\le n}\prod_{n+1\le j\le2n}\left(\frac{\lambda_{i}}{j-i}+1\right)=\Psi\cdot\prod_{1\le i,j\le n}\left(\frac{\lambda_{i}}{a_{i}+a_{j}-1}+1\right),\label{eq:Weyl dimension simplified}
\end{equation}
and 
\[
\rho_{\lambda,\U_{2n+1}}(1)=\Psi\cdot\prod_{1\le i\le n}\left(\frac{\lambda_{i}}{a_{i}}+1\right)\cdot\prod_{1\le i,j\le n}\left(\frac{\lambda_{i}}{a_{i}+a_{j}}+1\right).
\]
Similarly, since $\left(\frac{\lambda_{i}+\lambda_{j}}{a_{i}+a_{j}}+1\right)^{2}\geq\left(\frac{\lambda_{i}}{a_{i}+a_{j}}+1\right)\left(\frac{\lambda_{j}}{a_{i}+a_{j}}+1\right)$
for $i<j$, by Lemma \ref{lem:Weyl Dimension Formula} we get:
\begin{align*}
\rho_{\lambda,\mathrm{Sp}_{2n}}(1)^{2} & =\Psi^{2}\cdot\left(\prod_{1\le i\leq j\le n}\left(\frac{\lambda_{i}+\lambda_{j}}{a_{i}+a_{j}}+1\right)\right)^{2}\geq\Psi^{2}\cdot\prod_{1\le i\le n}\left(\frac{\lambda_{i}}{a_{i}}+1\right)\prod_{1\le i,j\le n}\left(\frac{\lambda_{i}}{a_{i}+a_{j}}+1\right)\\
 & \geq\rho_{\lambda,\U_{2n+1}}(1)\geq\rho_{\lambda,\U_{2n}}(1).
\end{align*}
For $G_{n}=\mathrm{SO}_{2n+1}$, it is clear from Lemma \ref{lem:Weyl Dimension Formula}
that $\rho_{\lambda,\mathrm{SO}_{2n+1}}(1)\geq\rho_{\lambda,\mathrm{Sp}_{2n}}(1)$,
and therefore $\rho_{\lambda,\mathrm{SO}_{2n+1}}(1)^{2}\geq\rho_{\lambda,\U_{2n+1}}(1)$.
For $G_{n}=\mathrm{SO}_{2n}$, set $\Phi:=\prod_{1\le i<j\le n}\left(\frac{\lambda_{i}+\lambda_{j}}{a_{i}+a_{j}-2}+1\right)$,
so that $\rho_{\lambda,\mathrm{SO}_{2n}}(1)=\Psi\cdot\Phi$. Since
$a_{n}=1$ and $a_{n-1}=2$, we can bound the diagonal terms in (\ref{eq:Weyl dimension simplified}):
\[
\prod_{1\le i\le n}\left(\frac{\lambda_{i}}{2a_{i}-1}+1\right)\leq\left(\lambda_{n-1}+\lambda_{n}+1\right)\prod_{1\le i\le n-1}\left(\frac{\lambda_{i}+\lambda_{n}}{a_{i}-1}+1\right)\leq\Phi^{2},
\]
and the non-diagonal terms are bounded by $\Phi^{2}$ as well. Therefore,
$\rho_{\lambda,\mathrm{SO}_{2n}}(1)^{4}=\Psi^{4}\cdot\Phi^{4}\geq\Psi\cdot\Phi^{4}\geq\rho_{\lambda,\U_{2n}}(1)$,
as required.
\end{proof}

For $\U_{n}$, let $\varpi_{i}:=(\underbrace{1,\ldots,1}_{i},0,\ldots,0)\in\mathbb{Z}^{n}$,
be the \emph{$i$-th fundamental weight}. Any $\lambda\in\Lambda_{\U_{n}}$
can be written as $\lambda=\sum^{n}_{i=1}a_{i}\varpi_{i}$, where
$a_{i}=\lambda_{i}-\lambda_{i+1}\geq0$ for $i<n$, and $a_{n}=\lambda_{n}\in\Z$.
\begin{lem}
\label{lem:upper bound on the number of fundemental weights}For every
$n\in\N$, every $\lambda=\sum^{n}_{i=1}a_{i}\varpi_{i}\in\Lambda_{\U_{n}}$,
and every $1\leq i_{0}\leq\frac{n}{2}$, we have
\begin{equation}
\min(n,\sum^{\left\lfloor \frac{n}{2}\right\rfloor }_{i=i_{0}}a_{i}+\sum^{n-i_{0}}_{i=\left\lfloor \frac{n}{2}\right\rfloor +1}a_{i})\cdot i_{0}\leq4\log_{2}\rho_{\lambda,\U_{n}}(1).\label{eq:number of fundemental weights}
\end{equation}
\end{lem}

\begin{proof}
Write $\mu_{-}:=\sum^{\left\lfloor \frac{n}{2}\right\rfloor }_{i=i_{0}}a_{i}\varpi_{i}$
and $\mu_{+}:=\sum^{n-i_{0}}_{i=\left\lfloor \frac{n}{2}\right\rfloor +1}a_{i}\varpi_{i}$.
Replacing $\rho_{\lambda,\U_{n}}$ with its dual if necessary, we
may assume that $\sum^{\left\lfloor \frac{n}{2}\right\rfloor }_{i=i_{0}}a_{i}\geq\sum^{n-i_{0}}_{i=\left\lfloor \frac{n}{2}\right\rfloor +1}a_{i}$.
By Lemma \ref{lem:lower bound on dimension}, and the inequality $\log_{2}(1+x)\geq\min(x,1)$,
one has:
\begin{align*}
4\log_{2}\rho_{\lambda,\U_{n}}(1) & \geq4\log_{2}\rho_{\mu_{-},\U_{n}}(1)\geq2\sum^{i_{0}}_{i=1}\min(n,(\mu_{-})_{i})\\
 & \geq2\min(n,\sum^{\left\lfloor \frac{n}{2}\right\rfloor }_{i=i_{0}}a_{i})\cdot i_{0}\geq\min(n,\sum^{\left\lfloor \frac{n}{2}\right\rfloor }_{i=i_{0}}a_{i}+\sum^{n-i_{0}}_{i=\left\lfloor \frac{n}{2}\right\rfloor +1}a_{i})\cdot i_{0}.\qedhere
\end{align*}
\end{proof}

\begin{lem}
\label{lem:dimension of rational chacters in terms of hooks}Let $\lambda\in\Lambda_{\U_{n}}$,
such that $\lambda_{\left\lfloor n/2\right\rfloor +1}=0$ and let
$\lambda_{-}$ and $\lambda_{+}$ be the partitions such that $\ell(\lambda_{-})+\ell(\lambda_{+})\leq n$
and $\rho_{\lambda,\U_{n}}=\rho_{[\lambda_{-},\lambda_{+}],\U_{n}}$
as in Definition \ref{def:breaking rational representations in two parts}.
Suppose that $\rho_{\lambda,\U_{n}}(1)=2^{M}$ for $0<M<\frac{n^{2}}{16}$.
Then:
\[
\rho_{\lambda_{-},\U_{n}}(1)\cdot\rho_{\lambda_{+},\U_{n}}(1)\leq\rho_{\lambda,\U_{n}}(1)^{1+\frac{700\sqrt{M}}{n}}.
\]
\end{lem}

\begin{proof}
By the Weyl dimension formula, 
\begin{align*}
\rho_{\lambda,\U_{n}}(1) & =\prod_{1\leq i<j\leq\left\lfloor \frac{n}{2}\right\rfloor }\frac{\lambda_{i}-\lambda_{j}+j-i}{j-i}\prod_{\left\lfloor \frac{n}{2}\right\rfloor <i<j\leq n}\frac{\lambda_{i}-\lambda_{j}+j-i}{j-i}\cdot\prod_{1\leq i\leq\left\lfloor \frac{n}{2}\right\rfloor <j\leq n}\frac{\lambda_{i}-\lambda_{j}+j-i}{j-i}\\
\rho_{\lambda_{-},\U_{n}}(1) & =\prod_{1\leq i<j\leq\left\lfloor \frac{n}{2}\right\rfloor }\frac{\lambda_{i}-\lambda_{j}+j-i}{j-i}\cdot\prod_{1\leq i\leq\left\lfloor \frac{n}{2}\right\rfloor <j\leq n}\frac{\lambda_{i}+j-i}{j-i}\\
\rho_{\lambda_{+},\U_{n}}(1) & =\prod_{\left\lfloor \frac{n}{2}\right\rfloor <i<j\leq n}\frac{\lambda_{i}-\lambda_{j}+j-i}{j-i}\cdot\prod_{1\leq i\leq\left\lfloor \frac{n}{2}\right\rfloor <j\leq n}\frac{-\lambda_{j}+j-i}{j-i}.
\end{align*}
Set $\mathcal{I}:=\left\{ (i,j):1\leq i\leq\left\lfloor \frac{n}{2}\right\rfloor <j\leq n\right\} $.
For each $(i,j)\in\mathcal{I}$, denote:
\[
\delta_{ij}:=\frac{\lambda_{i}}{j-i}\text{ and }\varepsilon_{ij}:=\frac{-\lambda_{j}}{j-i}.
\]
Hence,
\begin{align*}
\frac{\rho_{\lambda_{-},\U_{n}}(1)\rho_{\lambda_{+},\U_{n}}(1)}{\rho_{\lambda,\U_{n}}(1)} & =\prod_{(i,j)\in\mathcal{I}}\frac{(1+\delta_{ij})(1+\varepsilon_{ij})}{(1+\delta_{ij}+\varepsilon_{ij})}=\prod_{(i,j)\in\mathcal{I}}\left(1+\frac{\delta_{ij}\varepsilon_{ij}}{1+\delta_{ij}+\varepsilon_{ij}}\right)
\end{align*}
Write $\lambda=\sum^{n}_{u=1}a_{u}\varpi_{u}$. Note that $\lambda_{i}=\lambda_{i}-\lambda_{\left\lfloor \frac{n}{2}\right\rfloor +1}=\sum^{\left\lfloor \frac{n}{2}\right\rfloor }_{u=i}a_{u}$
and $-\lambda_{j}=\lambda_{\left\lfloor \frac{n}{2}\right\rfloor +1}-\lambda_{j}=\sum^{j-1}_{u=\left\lfloor \frac{n}{2}\right\rfloor +1}a_{u}$.
Set $\eta:=\sqrt{\frac{M}{n^{2}}}<\frac{1}{4}$. We split into cases: 
\begin{itemize}
\item \textbf{Case 1}: If $\min\left(\delta_{ij},\varepsilon_{ij}\right)<\eta$,
then $\delta_{ij}\varepsilon_{ij}\leq\min\left(\delta_{ij},\varepsilon_{ij}\right)\left(\delta_{ij}+\varepsilon_{ij}\right)\leq\eta\left(\delta_{ij}+\varepsilon_{ij}\right)$.
Hence,
\[
(1+\delta_{ij}+\varepsilon_{ij}+\delta_{ij}\varepsilon_{ij})\leq(1+(1+\eta)\left(\delta_{ij}+\varepsilon_{ij}\right))\leq(1+\delta_{ij}+\varepsilon_{ij})^{1+\eta}.
\]
 In this case,
\[
\left(1+\frac{\delta_{ij}\varepsilon_{ij}}{1+\delta_{ij}+\varepsilon_{ij}}\right)\leq(1+\delta_{ij}+\varepsilon_{ij})^{\eta}.
\]
Set $S_{\mathrm{good}}:=\left\{ (i,j)\in\mathcal{I}:\min\left(\delta_{ij},\varepsilon_{ij}\right)<\eta\right\} $.
\item \textbf{Case 2}: Suppose $\delta_{ij},\varepsilon_{ij}\geq\eta$ and
$j-i\geq\frac{n}{4}$. In this case $\lambda_{i},-\lambda_{j}\geq\frac{\eta n}{4}$.
In particular, by Lemma \ref{lem:upper bound on the number of fundemental weights}:
\[
\frac{\eta n}{4}\cdot(n+1-j)\leq\min(n,-\lambda_{j})\cdot(n+1-j)\leq4M\text{\,\,\,\,and\,\,\,\,}\frac{\eta n}{4}\cdot i\leq\min(n,\lambda_{i})\cdot i\leq4M,
\]
so $i,n+1-j\leq\frac{16M}{\eta n}$. Consequently, there are at most
$\frac{16M}{\eta n}$ possible indices $j$. Combining with Lemma
\ref{lem:lower bound on dimension}, 
\begin{align*}
 & \prod_{(i,j)\in S^{C}_{\mathrm{good}}\text{ and }j-i\geq\frac{n}{4}}\left(1+\frac{\delta_{ij}\varepsilon_{ij}}{1+\delta_{ij}+\varepsilon_{ij}}\right)\leq\prod_{(i,j)\in S^{C}_{\mathrm{good}}\text{ and }j-i\geq\frac{n}{4}}\left(1+\frac{\lambda_{i}}{j-i}\right)\\
\leq & \prod^{\left\lfloor \frac{n}{2}\right\rfloor }_{i=1}\left(1+\frac{4\lambda_{i}}{n}\right)^{\frac{16M}{\eta n}}\leq\prod^{\left\lfloor \frac{n}{2}\right\rfloor }_{i=1}\left(1+\frac{\lambda_{i}}{n}\right)^{\frac{64M}{\eta n}}\leq\rho_{\lambda_{-},\U_{n}}(1)^{\frac{128M}{\eta n^{2}}}\leq\rho_{\lambda,\U_{n}}(1)^{\frac{128M}{\eta n^{2}}}=2^{\frac{128M^{2}}{\eta n^{2}}}.
\end{align*}
\item \textbf{Case 3}: Suppose $\delta_{ij},\varepsilon_{ij}\geq\eta$ and
$j-i\leq\frac{n}{4}$. So $i,n+1-j>\frac{n}{4}$, and Lemma \ref{lem:upper bound on the number of fundemental weights}
gives
\[
\min(n,\lambda_{i}),\ \min(n,-\lambda_{j})<\frac{16M}{n}<n,
\]
where the last inequality uses $M<\frac{n^{2}}{16}$. Thus
\[
\eta\leq\frac{\lambda_{i}}{j-i},\frac{-\lambda_{j}}{j-i}<\frac{16M}{n(j-i)}\Rightarrow j-i<\frac{16M}{n\eta}.
\]
This yields the following bound: 
\begin{align*}
 & \log_{2}\prod_{(i,j)\in S^{C}_{\mathrm{good}}:(j-i)\leq\frac{n}{4}}\left(1+\frac{\delta_{ij}\varepsilon_{ij}}{1+\delta_{ij}+\varepsilon_{ij}}\right)\leq\log_{2}\prod_{(i,j)\in S^{C}_{\mathrm{good}}:(j-i)\leq\frac{n}{4}}\left(1+\min\left(\delta_{ij},\varepsilon_{ij}\right)\right)\\
\leq & \log_{2}\prod^{\left\lfloor \frac{16M}{n\eta}\right\rfloor }_{k=1}\left(1+\frac{16M}{nk}\right)^{k}\leq\sum^{\left\lfloor \frac{16M}{n\eta}\right\rfloor }_{k=1}k\log_{2}\left(1+\frac{16M}{nk}\right)\leq\sum^{\left\lfloor \frac{16M}{n\eta}\right\rfloor }_{k=1}\frac{16M}{n\ln2}\leq\frac{500M^{2}}{\eta n^{2}}.
\end{align*}
\end{itemize}
Combining the estimates above, we get:
\[
\frac{\rho_{\lambda_{-},\U_{n}}(1)\rho_{\lambda_{+},\U_{n}}(1)}{\rho_{\lambda,\U_{n}}(1)}\leq\rho_{\lambda,\U_{n}}(1)^{\eta}2^{\frac{128M^{2}}{\eta n^{2}}}2^{\frac{500M^{2}}{\eta n^{2}}}\leq\rho_{\lambda,\U_{n}}(1)^{\frac{700\sqrt{M}}{n}},
\]
as required.
\end{proof}

\begin{lem}
\label{lem:dimension of hooks}For every $n\in\N$ and $\lambda=(a_{1},...,a_{r}|b_{1},...,b_{r})\vdash m$
with $\ell(\lambda)\leq n$ one has
\[
\frac{s_{(\overrightarrow{a}|\overrightarrow{b}),\U_{n}}(1)}{\rho_{\lambda,\U_{n}}(1)}\leq\prod^{r}_{k=1}{a_{k}+b_{k} \choose r-k}^{2}\leq4^{m}.
\]
\end{lem}

\begin{proof}
Note that by Lemma \ref{lemma:formula for dimension of rep}, we have:
\[
\rho_{\lambda,\U_{n}}(1)=\frac{\prod_{(i,j)\in\lambda}(n+j-i)}{\prod_{(i,j)\in\lambda}\mathrm{hook}_{\lambda}(i,j)}=\frac{\prod_{(i,j)\in\lambda}(n+\lambda_{i}+1-j-i)}{\prod_{(i,j)\in\lambda}\mathrm{hook}_{\lambda}(i,j)}=\prod^{\ell(\lambda)}_{i=1}\prod^{\lambda_{i}}_{j=1}\frac{(n+\lambda_{i}+1-j-i)}{\mathrm{hook}_{\lambda}(i,j)}.
\]
We can rewrite this product according to its contribution from each
hook as follows:
\[
\rho_{\lambda,\U_{n}}(1)=\prod^{r}_{k=1}\left(\left(\prod^{\lambda_{k}}_{j=k}F_{\lambda,n}(k,j)\right)\cdot\left(\prod^{(\lambda^{t})_{k}}_{i=k+1}F_{\lambda,n}(i,k)\right)\right)
\]
where $F_{\lambda,n}(i,j):=\frac{(n+\lambda_{i}+1-j-i)}{\mathrm{hook}_{\lambda}(i,j)}$.
Note that
\begin{align*}
\frac{s_{(\overrightarrow{a}|\overrightarrow{b}),\U_{n}}(1)}{\rho_{\lambda,\U_{n}}(1)} & =\frac{s_{(\overrightarrow{a}|\overrightarrow{b}),\U_{n}}(1)}{\prod^{r}_{k=1}\bigg[\left(\prod^{\lambda_{k}}_{j=k}F_{\lambda,n}(k,j)\right)\cdot\left(\prod^{(\lambda^{t})_{k}}_{i=k+1}F_{\lambda,n}(i,k)\right)\bigg]}\\
 & =\prod^{r}_{k=1}\left(\prod^{\lambda_{k}}_{j=k+1}\frac{\mathrm{hook}_{\lambda}(k,j)}{\lambda_{k}-j+1}\cdot\prod^{(\lambda^{t})_{k}}_{i=k+1}\frac{\mathrm{hook}_{\lambda}(i,k)}{(\lambda^{t})_{k}-i+1}\right).
\end{align*}
Since $r$ is the number of diagonal boxes, $(\lambda^{t})_{j}\leq r$
for $j>r$, and $\lambda_{i}\leq r$ for $i>r$. Using also $\mathrm{hook}_{\lambda}(k,j)=\lambda_{k}-j+(\lambda^{t})_{j}-k+1$
and $(\lambda^{t})_{j}\leq(\lambda^{t})_{k}$ for $j>k$, we obtain:
\begin{align*}
\prod^{\lambda_{k}}_{j=k+1}\frac{\mathrm{hook}_{\lambda}(k,j)}{\lambda_{k}-j+1} & =\prod^{r}_{j=k+1}\frac{\mathrm{hook}_{\lambda}(k,j)}{\lambda_{k}-j+1}\cdot\prod^{\lambda_{k}}_{j=r+1}\frac{\mathrm{hook}_{\lambda}(k,j)}{\lambda_{k}-j+1}\\
 & \leq\prod^{r}_{j=k+1}\frac{\lambda_{k}-j+1+(\lambda^{t})_{k}-k}{\lambda_{k}-j+1}\cdot\prod^{\lambda_{k}}_{j=r+1}\frac{\lambda_{k}-j+r-k+1}{\lambda_{k}-j+1}\\
 & =\prod^{r}_{j=k+1}\frac{\lambda_{k}-j+1+(\lambda^{t})_{k}-k}{\lambda_{k}-j+1}\cdot{\lambda_{k}-k \choose r-k}
\end{align*}
Similarly,
\begin{align*}
\prod^{(\lambda^{t})_{k}}_{i=k+1}\frac{\mathrm{hook}_{\lambda}(i,k)}{(\lambda^{t})_{k}-i+1} & \leq\prod^{r}_{i=k+1}\frac{\mathrm{hook}_{\lambda}(i,k)}{(\lambda^{t})_{k}-i+1}\cdot{(\lambda^{t})_{k}-k \choose r-k}\\
 & \leq\prod^{r}_{i=k+1}\frac{\lambda_{k}-k+(\lambda^{t})_{k}-i+1}{(\lambda^{t})_{k}-i+1}\cdot{(\lambda^{t})_{k}-k \choose r-k}.
\end{align*}
Note that in the Frobenius notation $a_{k}=\lambda_{k}-k$ and $b_{k}=(\lambda^{t})_{k}-k$.
Hence,
\begin{align*}
\frac{s_{(\overrightarrow{a}|\overrightarrow{b}),\U_{n}}(1)}{\rho_{\lambda,\U_{n}}(1)} & \leq\prod^{r}_{k=1}{a_{k} \choose r-k}\cdot{b_{k} \choose r-k}\\
 & \cdot\prod^{r}_{k=1}\prod^{r}_{j=k+1}\frac{\lambda_{k}-j+1+(\lambda^{t})_{k}-k}{\lambda_{k}-j+1}\prod^{r}_{i=k+1}\frac{\lambda_{k}-k+(\lambda^{t})_{k}-i+1}{(\lambda^{t})_{k}-i+1}\\
 & =\prod^{r}_{k=1}\left({a_{k} \choose r-k}\cdot{b_{k} \choose r-k}\prod^{r}_{j=k+1}\frac{\lambda_{k}-j+1+b_{k}}{\lambda_{k}-j+1}\prod^{r}_{i=k+1}\frac{a_{k}+(\lambda^{t})_{k}-i+1}{(\lambda^{t})_{k}-i+1}\right)\\
 & =\prod^{r}_{k=1}\left({a_{k} \choose r-k}\cdot{b_{k} \choose r-k}\prod^{r}_{j=k+1}\frac{a_{k}+b_{k}+k-j+1}{a_{k}+k-j+1}\prod^{r}_{i=k+1}\frac{a_{k}+b_{k}+k-i+1}{b_{k}+k-i+1}\right)\\
 & =\prod^{r}_{k=1}\left(\frac{a_{k}\cdot...\cdot(a_{k}-r+k+1)}{(r-k)!}\cdot\frac{b_{k}\cdot...\cdot(b_{k}-r+k+1)}{(r-k)!}\prod^{r-k-1}_{j=0}\frac{(a_{k}+b_{k}-j)^{2}}{(a_{k}-j)(b_{k}-j)}\right)\\
 & =\prod^{r}_{k=1}{a_{k}+b_{k} \choose r-k}^{2}\leq\prod^{r}_{k=1}2^{2(a_{k}+b_{k})}=4^{m-r}\leq4^{m}.\qedhere
\end{align*}
\end{proof}

\begin{cor}
\label{cor:big in tensor of hooks general}Let $\lambda=(a_{1},...,a_{r}|b_{1},...,b_{r})\vdash m$
and $\ell(\lambda)\leq n$. Then
\[
1\leq\frac{s_{(\overrightarrow{a}|\overrightarrow{b}),G_{n}}(1)}{\rho_{(\overrightarrow{a}|\overrightarrow{b}),G_{n}}(1)}\leq\frac{s_{(\overrightarrow{a}|\overrightarrow{b}),\U_{\widetilde{n}}}(1)}{\rho_{(\overrightarrow{a}|\overrightarrow{b}),\U_{\widetilde{n}}}(1)}\prod^{r}_{k=1}{a_{k}+b_{k} \choose r-k}\leq\prod^{r}_{k=1}{a_{k}+b_{k} \choose r-k}^{3}.
\]
\end{cor}

\begin{proof}
The lower bound follows since $\rho_{\lambda,G_{n}}$ occurs in the
tensor product of the diagonal hook representations. We write the
ratio of dimensions using the hook-content formula (Lemma \ref{lemma:formula for dimension of rep}).
We already observed in Lemma \ref{lem:dimension of hooks} that the
ratio of hook lengths is equal to $\frac{s_{(\overrightarrow{a}|\overrightarrow{b}),\U_{\widetilde{n}}}(1)}{\rho_{(\overrightarrow{a}|\overrightarrow{b}),\U_{\widetilde{n}}}(1)}$,
so separating according to the contribution from each hook in $\lambda$
yields the following:
\begin{align*}
\frac{s_{(\overrightarrow{a}|\overrightarrow{b}),G_{n}}(1)}{\rho_{(\overrightarrow{a}|\overrightarrow{b}),G_{n}}(1)} & =\left(\frac{s_{(\overrightarrow{a}|\overrightarrow{b}),\U_{\widetilde{n}}}(1)}{\rho_{(\overrightarrow{a}|\overrightarrow{b}),\U_{\widetilde{n}}}(1)}\right)\cdot\left(\prod^{r}_{k=1}\left[\prod^{a_{k}+1}_{j=2}\frac{\widetilde{n}+r_{(a_{k}|b_{k}),G_{n}}(1,j)}{\widetilde{n}+r_{\lambda,G_{n}}(k,j+k-1)}\prod^{b_{k}+1}_{i=2}\frac{\widetilde{n}+r_{(a_{k}|b_{k}),G_{n}}(i,1)}{\widetilde{n}+r_{\lambda,G_{n}}(i+k-1,k)}\right]\right)\\
 & =(\star)\cdot(\star\star).
\end{align*}
In Lemma \ref{lem:dimension of hooks}, we bounded $(\star)$, so
it is left to deal with $(\star\star)$. We prove for $G_{n}=\mathrm{Sp}_{2n}$.
Observing that $\lambda_{k}=a_{k}+k$, $(\lambda^{t})_{k}=b_{k}+k$
and $\lambda_{i+k-1}\geq k$ for $i\leq b_{k}+1$ and $k\leq r$,
and by (\ref{eq:hook content formula for dimension}), we get
\begin{align*}
(\star\star) & =\prod^{r}_{k=1}\prod^{a_{k}+1}_{j=2}\frac{(2n+j-b_{k}-1)}{(2n+j+k-1-b_{k}-(\lambda^{t})_{j+k-1})}\prod^{b_{k}+1}_{i=2}\frac{(2n+a_{k}-i+3)}{(2n+a_{k}+\lambda_{i+k-1}-k-i+3)}\\
 & \leq\prod^{r}_{k=1}\prod^{a_{k}}_{j=1}\frac{(2n+j-b_{k})}{(2n+j+k-b_{k}-(\lambda^{t})_{j+k})}.
\end{align*}
Finally, observe that $(\lambda^{t})_{j+k}\leq(\lambda^{t})_{k}=b_{k}+k$
for $j\leq r-k$ and $(\lambda^{t})_{j+k}\leq r$ when $j>r-k$. Hence,
\begin{align*}
(\star\star) & \leq\prod^{r}_{k=1}\prod^{r-k}_{j=1}\frac{(2n+j-b_{k})}{(2n+j-2b_{k})}\prod^{a_{k}}_{j=r-k+1}\frac{(2n+j-b_{k})}{(2n+j+k-b_{k}-r)}\\
 & \leq\prod^{r}_{k=1}\prod^{r-k}_{j=1}\frac{b_{k}+j}{j}\prod^{a_{k}}_{j=r-k+1}\frac{b_{k}+j}{b_{k}+j+k-r}=\prod^{r}_{k=1}{a_{k}+b_{k} \choose r-k}.
\end{align*}
Repeating the argument for $G_{n}=\mathrm{SO}_{\widetilde{n}}$ yields
the same upper bound on $(\star\star)$. This concludes the proof.
\end{proof}

\begin{lem}
\label{lem:thin representations are big in the tensor product}Let
$n\in\N$. For every partition $\lambda=(a_{1},...,a_{r}|b_{1},...,b_{r})$
with $\ell(\lambda)\leq\frac{\widetilde{n}}{2}$ one has:
\[
\rho_{(\overrightarrow{a}|\overrightarrow{b}),G_{n}}(1)\geq s_{(\overrightarrow{a}|\overrightarrow{b}),G_{n}}(1)^{\frac{1}{121}}.
\]
\end{lem}

\begin{proof}
First we consider $G_{n}=\U_{n}$. For the $k$-th hook, if $a_{k}\leq n$
then since $k\leq r\leq\frac{n}{2}$, at least $\frac{a_{k}}{2}$
boxes of the horizontal part of the hook, and all of the boxes in
the vertical part, lie in the first $n$ columns. In particular, we
have: 
\begin{equation}
\sum_{1\leq k\leq r:a_{k}\leq n}(a_{k}+b_{k})\leq2\sum^{\ell(\lambda)}_{i=1}\min(n,\lambda_{i}).\label{eq:first bound}
\end{equation}
If $a_{k}>n$ and $k<r$, then by Lemma \ref{lem:Striling}: 
\begin{equation}
{a_{k}+b_{k} \choose r-k}\le\left(\frac{e(a_{k}+b_{k})}{r-k}\right)^{r-k}\le\left(\frac{e(a_{k}+b_{k})}{n}\right)^{n}\le\left(e(1+\frac{a_{k}}{n})\right)^{n}\le(1+\frac{a_{k}}{n})^{3n}.\label{eq:second bound}
\end{equation}
For $k=r$, ${a_{k}+b_{k} \choose r-k}\le1$. In particular, by Lemma
\ref{lem:dimension of hooks}, (\ref{eq:first bound}), (\ref{eq:second bound}),
and Lemma \ref{lem:lower bound on dimension}, and since $a_{k}\leq\lambda_{k}$,
\begin{align*}
\frac{s_{(\overrightarrow{a}|\overrightarrow{b}),\U_{n}}(1)}{\rho_{\lambda,\U_{n}}(1)} & \leq\prod^{r}_{k=1}{a_{k}+b_{k} \choose r-k}^{2}\leq2^{\sum_{k:a_{k}\leq n}2(a_{k}+b_{k})}\cdot\prod_{1\leq k\leq r:a_{k}>n}(1+\frac{\lambda_{k}}{n})^{6n}\\
 & \leq2^{4\sum^{\ell(\lambda)}_{i=1}\min(n,\lambda_{i})}\cdot\prod_{i:\lambda_{i}>n}(1+\frac{\lambda_{i}}{n})^{6n}\leq\rho_{\lambda,\U_{n}}(1)^{8}\cdot\rho_{\lambda,\U_{n}}(1)^{12}=\rho_{\lambda,\U_{n}}(1)^{20}.
\end{align*}
For the other families, we use Lemma \ref{lem:compare dim in different Lie groups}
to conclude the proof: 
\[
\frac{s_{(\overrightarrow{a}|\overrightarrow{b}),G_{n}}(1)}{\rho_{(\overrightarrow{a}|\overrightarrow{b}),G_{n}}(1)}\leq\prod^{r}_{k=1}{a_{k}+b_{k} \choose r-k}^{3}\leq\rho_{(\overrightarrow{a}|\overrightarrow{b}),\U_{\widetilde{n}}}(1)^{30}\leq\rho_{(\overrightarrow{a}|\overrightarrow{b}),G_{n}}(1)^{120}.\qedhere
\]
\end{proof}

Finally, in $\mathsection$\ref{sec:Reduction-to-hook} we will use
the following identity and dimension estimates for $\mathrm{SO}_{2n}$
when $\lambda_{n}\neq0$.
\begin{lem}
\label{lem:non-polynomial reps of SO_2n}Let $\lambda=(\lambda_{1},\dots,\lambda_{n})$
and $\mu=(\mu_{1},\dots,\mu_{n})$ be partitions, with $\lambda_{n}\geq1$,
$\mu_{i}=\lambda_{i}-1$ for every $i$. Let $\lambda^{+}:=\lambda$
and $\lambda^{-}:=(\lambda_{1},\dots,\lambda_{n-1},-\lambda_{n})$.
Then for every $n\geq2$: 
\begin{enumerate}
\item If $T$ is a maximal torus contained in both $\mathrm{SO}_{2n}$ and
$\mathrm{Sp}_{2n}$, then for every $t\in T$: 
\[
\rho_{\lambda^{+},\mathrm{SO}_{2n}}(t)-\rho_{\lambda^{-},\mathrm{SO}_{2n}}(t)=\left(\rho_{(1,...,1),\mathrm{SO}_{2n}}(t)-\rho_{(1,...,1,-1),\mathrm{SO}_{2n}}(t)\right)\cdot\rho_{\mu,\mathrm{Sp}_{2n}}(t).
\]
\item We have $\rho_{\mu,\mathrm{Sp}_{2n}}(1)\leq\rho_{\lambda,\mathrm{SO}_{2n}}(1)^{4}$. 
\item There exists $d''>0$ such that if $\rho_{\lambda,\mathrm{SO}_{2n}}(1)=2^{M}\leq2^{d''n^{2}}$,
then for $n\gg_{d''}1$ 
\[
\frac{\rho_{\mu,\mathrm{Sp}_{2n}}(1)}{\rho_{\lambda,\mathrm{SO}_{2n}}(1)}\leq2{2n \choose n}^{-1}\cdot2^{14\sqrt{M}}\leq2{2n \choose n}^{-1}\rho_{\lambda,\mathrm{SO}_{2n}}(1)^{o(1)}.
\]
\end{enumerate}
\end{lem}

\begin{proof}
Item (1) follows from \cite[Eq. 5.14]{ESK79}. Since $\lambda_{i}=\mu_{i}+1$
for all $i=1,...,n$ it follows from the Weyl dimension formula (\ref{eq:Weyl dimension formula})
that $\rho_{\mu,\U_{\widetilde{n}}}(1)\leq\rho_{\lambda,\U_{\widetilde{n}}}(1)$.
Item (2) now follows from Lemma \ref{lem:compare dim in different Lie groups}:
\[
\rho_{\mu,\mathrm{Sp}_{2n}}(1)\leq\rho_{\mu,\U_{\widetilde{n}}}(1)\leq\rho_{\lambda,\U_{\widetilde{n}}}(1)\leq\rho_{\lambda,\mathrm{SO}_{2n}}(1)^{4}.
\]
Finally, since $\frac{1}{2}{2n \choose n}=\rho_{(1,...,1),\mathrm{SO}_{2n}}(1)=\prod_{1\le i<j\le n}\frac{2n-i-j+2}{2n-i-j}$,
it follows from (\ref{eq:Weyl dimension formula}) that: 
\begin{align*}
\frac{\rho_{\mu,\mathrm{Sp}_{2n}}(1)}{\rho_{\lambda,\mathrm{SO}_{2n}}(1)} & =\frac{\prod_{1\le i\leq j\le n}\frac{\lambda_{i}+\lambda_{j}+2n-i-j}{2n-i-j+2}}{\prod_{1\le i<j\le n}\frac{\lambda_{i}+\lambda_{j}+2n-i-j}{2n-i-j}}=2{2n \choose n}^{-1}\prod^{n}_{i=1}\left(1+\frac{\lambda_{i}-1}{n-i+1}\right).
\end{align*}
For every $1\leq k<\frac{n}{2}$, since $\log_{2}(1+ax)\leq a\log_{2}(1+x)$
for $a\geq1$ and $x\geq0$, we get
\begin{align*}
 & \log_{2}\left(\prod^{n}_{i=1}\left(1+\frac{\lambda_{i}-1}{n-i+1}\right)\right)\leq\sum^{n-k}_{i=1}\log_{2}\left(1+\frac{\lambda_{i}}{k}\right)+\log_{2}\left(\prod^{n}_{i=n-k+1}\left(1+\frac{\lambda_{n-k}-1}{n-i+1}\right)\right)\\
 & \leq\frac{2n}{k}\sum^{n-k}_{i=1}\log_{2}\left(1+\frac{\lambda_{i}}{2n}\right)+\log_{2}{\lambda_{n-k}+k-1 \choose k}.
\end{align*}
Set $\rho_{\lambda,\mathrm{SO}_{2n}}(1)=2^{M}$ so that $\rho_{\lambda,\U_{2n}}(1)\leq\rho_{\lambda,\mathrm{SO}_{2n}}(1)^{4}\leq2^{4M}$.
By (\ref{eq:lower bound on dimension}), $\frac{2n}{k}\sum^{n-k}_{i=1}\log_{2}\left(1+\frac{\lambda_{i}}{2n}\right)\leq\frac{8M}{k}$.
Moreover, by Lemma \ref{lem:upper bound on the number of fundemental weights},
$\min(2n,\lambda_{n-k})\leq\frac{16M}{n-k}\leq\frac{32M}{n}$, so
$\lambda_{n-k}\leq\frac{32M}{n}$ if $M\leq d''n^{2}$ for $d''>0$
small enough. Taking $k=\left\lceil \sqrt{M}\right\rceil $, if $d''>0$
is small enough we deduce that
\[
\log_{2}\left(\prod^{n}_{i=1}\left(1+\frac{\lambda_{i}-1}{n-i+1}\right)\right)\leq\frac{8M}{k}+\log_{2}{\frac{32M}{n}+k \choose k}\leq8\sqrt{M}+\log_{2}{2k \choose k}\leq14\sqrt{M}.\qedhere
\]
\end{proof}

\section{\label{sec:Character-estimates-for_symmetric}Character estimates
for hook representations}

In this section we prove character estimates for hook representations
of classical compact Lie groups. In our first result, we obtain character
estimates for elements whose trace is not too large.
\begin{thm}
\label{thm:full bounds for hooks}There exists an absolute constant
$c>0$ such that for every $n\gg1$, every $a\in\Z_{\geq0}$ and every
integer $0\leq b<n$, the following hold. Set $m:=\max\left\{ 1,a+\min\{n-b-1,b+1\}\right\} $
if $G_{n}=\U_{n}$ and $m=a+b+1$ if $G_{n}\neq\U_{n}$. Then for
every $g\in G_{n}$ with $t:=\max\left\{ 1,\left|\tr(g)\right|\right\} \leq c\widetilde{n}$,
one has: 
\begin{equation}
\left|s_{(a|b),G_{n}}(g)\right|\leq s_{(a|b),G_{n}}(1)^{1-\min\left\{ \frac{(\ln\frac{\widetilde{n}}{t})-17}{\max\left\{ 1,\ln\frac{\widetilde{n}}{m}\right\} },c\right\} }.\label{eq:more explicit character bounds}
\end{equation}
Moreover, there exists an absolute constant $\alpha>0$ such that
for every $\widetilde{n}^{1-\alpha}<t\leq c\widetilde{n}$ one has:
\begin{equation}
\left|s_{(a|b),G_{n}}(g)\right|\leq s_{(a|b),G_{n}}(1)^{1-\frac{\ln\frac{\widetilde{n}}{t}}{\ln\widetilde{n}}(1+o(1))}.\label{eq:cutoff bounds for hooks}
\end{equation}
\end{thm}

In our second result, we obtain improved estimates for elements $g$
such that $\left|\tr(g^{k})\right|$ is small for $1\leq k\leq M$.
\begin{thm}
\label{thm:general bound for hooks for small trace of powers}For
every $0<\epsilon<1$, there exists $M(\epsilon)\in\N$ such that
for every $n\gg_{\epsilon}1$, every $g\in G_{n}$ such that $\left|\tr(g^{k})\right|<\widetilde{n}^{\epsilon/128}$
for every $1\leq k\leq M(\epsilon)$, and for every $a,b\in\Z_{\geq0}$
with $b<n$ we have 
\[
\left|s_{(a|b),G_{n}}(g)\right|\leq\left|s_{(a|b),G_{n}}(1)\right|^{\epsilon}.
\]
\end{thm}

In $\mathsection$\ref{subsec:hooks in unitary} we prove Theorem
\ref{thm:full bounds for hooks} for $\U_{n}$, in $\mathsection$\ref{subsec:Improved-character-estimates for hooks}
we prove Theorem \ref{thm:general bound for hooks for small trace of powers}
for $\U_{n}$, and in $\mathsection$\ref{subsec:The-general-case}
we prove the above theorems by reducing to the unitary case.

\subsection{\label{subsec:hooks in unitary}Character estimates for hook representations
in unitary groups}

For $m\geq0$, write $h_{m,\U_{n}}(g)=\tr(\operatorname{Sym}^{m}(g))$
and $e_{m,\U_{n}}(g)=\tr(\bigwedge^{m}(g))$ for the characters of
the symmetric and exterior powers of the standard representation.
In particular, $h_{0,\U_{n}}=e_{0,\U_{n}}=1$ and $e_{m,\U_{n}}=0$
for $m>n$. For $\lambda\vdash m$, let $\chi_{\lambda}\in\Irr(S_{m})$
denote the irreducible character of $S_{m}$ indexed by $\lambda$.
We write $[m]=\{1,\ldots,m\}$ and $\mathrm{fix}(\sigma)=\#\left\{ j\in[m]:\sigma(j)=j\right\} $.

We recall the relation between Schur polynomials and power sum symmetric
polynomials. 

Fix $m\in\N$. For each permutation $\sigma\in S_{m}$, write $[\sigma]=1^{a_{1}}2^{a_{2}}...m^{a_{m}}\vdash m$
for its cycle type, and set
\begin{equation}
z_{[\sigma]}:=\left|Z_{S_{m}}(\sigma)\right|=\prod^{m}_{i=1}a_{i}!i^{a_{i}},\label{eq:centralizer}
\end{equation}
for the size of the centralizer of $\sigma$. For a partition $\mu=1^{a_{1}}2^{a_{2}}...m^{a_{m}}\vdash m$
we write
\[
\tr_{\mu,\U_{n}}(g)=\prod^{m}_{i=1}\left(\tr(g^{i})\right)^{a_{i}}.
\]
If $\lambda\vdash m$ with $\ell(\lambda)\leq n$, then we have 
\begin{equation}
\rho_{\lambda,\U_{n}}(g)=\frac{1}{m!}\sum_{\sigma\in S_{m}}\chi_{\lambda}(\sigma)\cdot\tr_{[\sigma],\U_{n}}(g).\label{eq:Newton identity}
\end{equation}
In particular, we have 
\begin{align}
e_{m,\U_{n}}(g) & =\frac{1}{m!}\sum_{\sigma\in S_{m}}\sgn(\sigma)\cdot\tr_{[\sigma],\U_{n}}(g)\label{eq:equation for symmetric owers}\\
h_{m,\U_{n}}(g) & =\frac{1}{m!}\sum_{\sigma\in S_{m}}\tr_{[\sigma],\U_{n}}(g).\nonumber 
\end{align}
For the theorems above, we need the following lemma:
\begin{lem}
\label{lem:technical lemma}Let $M\in\N$ and $n\geq2$, and let $0\leq c_{1,n},...,c_{M,n}\leq n$
be real numbers. Let $g\in\U_{n}$ be an element with $\left|\tr(g^{k})\right|\leq c_{k,n}$
for every $1\leq k\leq M$. Then for every $1\leq m$, every $a,b\in\mathbb{Z}_{\geq0}$,
$b<n$ with $a+b=m-1$ and every $0<s<1$, one has:
\[
\left|s_{(a|b),\U_{n}}(g)\right|\leq\frac{e^{2\sum^{M}_{i=1}c_{i,n}\frac{s^{i}}{i}}}{s^{m}(1-s^{M+1})^{2n}}.
\]
\end{lem}

\begin{proof}
By the Murnaghan\textendash Nakayama rule (see e.g.~\cite[Lemma 5]{MSP07})
it follows that $\left|\chi_{(a|b)}(\sigma)\right|\leq2^{\ell}$ for
every $\sigma\in S_{m}$ with $\ell$ cycles. Let $P(m,a_{1},a_{2},...,a_{m})$
be the number of permutations in $S_{m}$ of cycle type $1^{a_{1}}2^{a_{2}}...m^{a_{m}}$.
Set $a_{k}=0$ for $k>m$. By (\ref{eq:Newton identity}), we obtain
the following:
\begin{align}
\left|s_{(a|b),\U_{n}}(g)\right| & \leq\frac{1}{m!}\sum_{\sigma\in S_{m}}\left|\chi_{(a|b)}(\sigma)\right|\left|\tr_{[\sigma],\U_{n}}(g)\right|\nonumber \\
 & \leq\sum_{\substack{0\leq\ell,a_{1},...,a_{m}\leq m\\
\sum_{i}a_{i}=\ell,\,\,\sum ia_{i}=m
}
}\frac{P(m,a_{1},a_{2},...,a_{m})}{m!}2^{\ell}\left|\tr_{1^{a_{1}}2^{a_{2}}...m^{a_{m}},\U_{n}}(g)\right|\nonumber \\
 & \leq\sum_{\substack{0\leq\ell,a_{1},...,a_{m}\leq m\\
\sum_{i}a_{i}=\ell,\,\,\sum ia_{i}=m
}
}P(m,a_{1},a_{2},...,a_{m})\cdot\frac{1}{m!}(2n)^{\ell-a_{1}-...-a_{M}}\prod^{M}_{k=1}(2c_{k,n})^{a_{k}}.\label{eq:bound using Newton identity}
\end{align}
We further use the following identity of power series in $\left\{ x_{i}\right\} ^{\infty}_{i=1}$
(see e.g.~\cite[Theorem 4.7.2]{Wil90}),
\[
e^{\sum^{\infty}_{i=1}x_{i}\frac{s^{i}}{i}}=\sum^{\infty}_{m=0}\frac{s^{m}}{m!}\sum_{\substack{0\leq\ell,a_{1},...,a_{m}\leq m\\
\sum_{i}a_{i}=\ell,\,\,\sum ia_{i}=m
}
}P(m,a_{1},a_{2},...,a_{m})\cdot x^{a_{1}}_{1}x^{a_{2}}_{2}...x^{a_{m}}_{m}.
\]
In particular, taking $x_{i}=2c_{i,n}$ for every $1\leq i\leq M$
and $x_{i}=2n$ for $i>M$, and combining with (\ref{eq:bound using Newton identity}),
the following holds for every $0<s<1$ and every $m\geq1,$
\begin{align}
\left|s_{(a|b),\U_{n}}(g)\right| & \leq s^{-m}e^{\sum^{M}_{i=1}2c_{i,n}\frac{s^{i}}{i}}\cdot e^{2n\sum^{\infty}_{i=M+1}\frac{s^{i}}{i}}\leq e^{2\sum^{M}_{i=1}c_{i,n}\frac{s^{i}}{i}}\cdot\frac{e^{-2n\sum^{M}_{i=1}\frac{s^{i}}{i}}}{s^{m}(1-s)^{2n}}\label{eq:bound from generating function}\\
 & \leq e^{2\sum^{M}_{i=1}c_{i,n}\frac{s^{i}}{i}}\cdot\frac{(1+s+...+s^{M})^{2n}e^{-2n\sum^{M}_{i=1}\frac{s^{i}}{i}}}{s^{m}(1-s^{M+1})^{2n}}\nonumber 
\end{align}
Using the inequality $(1+s+...+s^{M})\leq e^{\sum^{M}_{i=1}\frac{s^{i}}{i}}$
, which holds for $s\geq0$, we deduce that 
\[
\left|s_{(a|b),\U_{n}}(g)\right|\leq\frac{e^{2\sum^{M}_{i=1}c_{i,n}\frac{s^{i}}{i}}}{s^{m}(1-s^{M+1})^{2n}},
\]
as required. 
\end{proof}

We now write the main estimates for hooks of size $m<n$.
\begin{prop}
\label{prop:estimates for low degree hooks}For every $n\geq2$, every
$1\leq m<n$, every $a,b\in\mathbb{Z}_{\geq0}$ with $a+b=m-1$, the
following holds. For every $g\in\U_{n}$ with $t:=\max\left\{ 1,\left|\tr(g)\right|\right\} $,
one has: 
\begin{enumerate}
\item If $t\leq10\sqrt{mn}$, then 
\[
\left|s_{(a|b),\U_{n}}(g)\right|\leq{n \choose m}^{\frac{1}{2}}e^{12m}.
\]
\item If $t\geq10\sqrt{mn}$, then 
\[
\left|s_{(a|b),\U_{n}}(g)\right|\leq\left(\frac{t}{m}\right)^{m}e^{2m}.
\]
\item If $t\geq10m\sqrt{n}$ (and in particular $m\leq\frac{\sqrt{n}}{10}$)
then:
\[
\left|s_{(a|b),\U_{n}}(g)-(\frac{\tr(g)}{n})^{m}s_{(a|b),\U_{n}}(1)\right|\leq5\frac{\sqrt{n}m}{t}s_{(a|b),\U_{n}}(1)\left(\frac{t}{n}\right)^{m}.
\]
\end{enumerate}
\end{prop}

\begin{proof}
By (\ref{eq:bound from generating function}), taking $M=1$ and $c_{1,n}=t$,
for every $0<s\leq\frac{1}{2}$ it follows that:
\[
\left|s_{(a|b),\U_{n}}(g)\right|\leq s^{-m}e^{2ts}\cdot e^{2n\sum^{\infty}_{i=2}\frac{s^{i}}{i}}\leq s^{-m}e^{2ts}\cdot e^{2n\frac{s^{2}}{2}\sum^{\infty}_{j=0}s^{j}}\leq s^{-m}e^{2ts+2ns^{2}}.
\]
Since the upper bound tends to infinity as $s\rightarrow0$ and has
positive derivative at $s=\frac{1}{2}$, it attains its minimum at
its critical point $s=\frac{-t+\sqrt{t^{2}+4mn}}{4n}$ in $(0,\frac{1}{2})$.
We consider two cases: 
\begin{itemize}
\item If $t\geq10\sqrt{mn}$ (and in particular, $t\geq10m$), we take $s:=\frac{m}{2t}$.
This gives an upper bound:
\[
\left|s_{(a|b),\U_{n}}(g)\right|\leq\left(\frac{2t}{m}\right)^{m}e^{m+\frac{m^{2}n}{2t^{2}}}\leq\left(\frac{t}{m}\right)^{m}2^{m}e^{m+\frac{m}{200}}<\left(\frac{t}{m}\right)^{m}e^{2m}.
\]
\item If $t\leq10\sqrt{mn}$ we take $s:=\frac{1}{2}\frac{\sqrt{m}}{\sqrt{n}}$
and get
\[
\left|s_{(a|b),\U_{n}}(g)\right|\leq2^{m}{n \choose m}^{\frac{1}{2}}e^{t\frac{\sqrt{m}}{\sqrt{n}}+\frac{m}{2}}\leq{n \choose m}^{\frac{1}{2}}e^{12m}.
\]
\end{itemize}
This proves Items (1) and (2). For Item (3), we note that by (\ref{eq:Newton identity}),
we get
\begin{equation}
s_{(a|b),\U_{n}}(g)=\frac{\chi_{(a|b)}(1)}{m!}\left(\tr(g)\right)^{m}+\frac{1}{m!}\sum_{\mathrm{id}\neq\sigma\in S_{m}}\chi_{(a|b)}(\sigma)\cdot\tr_{[\sigma],\U_{n}}(g).\label{eq:precise estimates}
\end{equation}
Set $T(m,k):=\left|\left\{ \sigma\in S_{m}:\mathrm{fix}(\sigma)=m-k\right\} \right|$.
Note that $T(m,k)\leq{m \choose k}\cdot k!\leq m^{k}$. By (\ref{eq:precise estimates}):
\begin{align}
 & \left|s_{(a|b),\U_{n}}(g)-\frac{\chi_{(a|b)}(1)}{m!}\left(\tr(g)\right)^{m}\right|\leq\chi_{(a|b)}(1)\sum^{m-1}_{k=0}\frac{T(m,m-k)}{m!}t^{k}\cdot n^{\frac{m-k}{2}}\nonumber \\
 & \leq\chi_{(a|b)}(1)\frac{t^{m}}{m!}\sum^{m}_{k=1}\left(\frac{t}{\sqrt{n}m}\right)^{-k}\leq\chi_{(a|b)}(1)\frac{t^{m}}{m!}\cdot2\frac{\sqrt{n}m}{t}.\label{eq:bound 1}
\end{align}
Similarly, 
\begin{equation}
\left|s_{(a|b),\U_{n}}(1)-\chi_{(a|b)}(1)\frac{n^{m}}{m!}\right|\leq\chi_{(a|b)}(1)\frac{n^{m}}{m!}\cdot(\frac{2m}{\sqrt{n}}).\label{eq:bound 2}
\end{equation}
Since $m\leq\frac{\sqrt{n}}{10}$ and $\frac{\sqrt{n}}{t}\geq\frac{1}{\sqrt{n}}$
we have $\frac{4\frac{\sqrt{n}m}{t}}{(1-\frac{2m}{\sqrt{n}})}\leq5\frac{\sqrt{n}m}{t}$.
Combining (\ref{eq:bound 1}) and (\ref{eq:bound 2}), we obtain
\begin{align*}
 & \left|s_{(a|b),\U_{n}}(g)-s_{(a|b),\U_{n}}(1)\left(\frac{\tr(g)}{n}\right)^{m}\right|\leq\chi_{(a|b)}(1)\frac{t^{m}}{m!}\cdot4\frac{\sqrt{n}m}{t}\\
\leq & s_{(a|b),\U_{n}}(1)\left(\frac{t}{n}\right)^{m}\frac{4\frac{\sqrt{n}m}{t}}{(1-\frac{2m}{\sqrt{n}})}\leq s_{(a|b),\U_{n}}(1)\left(\frac{t}{n}\right)^{m}5\frac{\sqrt{n}m}{t}.
\end{align*}
as required.
\end{proof}

\begin{rem}
\label{rem:polynomial representations character estimate}Proposition
\ref{prop:estimates for low degree hooks}(3) holds for every polynomial
character $\rho_{\lambda,\U_{n}}$ with $\lambda\vdash m$. Namely,
if $t\geq10m\sqrt{n}$, then
\begin{equation}
\left|\rho_{\lambda,\U_{n}}(g)-\left(\frac{\tr(g)}{n}\right)^{m}\rho_{\lambda,\U_{n}}(1)\right|\leq5\frac{m\sqrt{n}}{t}\rho_{\lambda,\U_{n}}(1)\left(\frac{t}{n}\right)^{m},\label{eq:estimates for polynomial characters}
\end{equation}
and similarly 
\begin{equation}
\left|\rho_{\lambda,\U_{n}}(1)-\chi_{\lambda}(1)\frac{n^{m}}{m!}\right|\leq\chi_{\lambda}(1)\frac{n^{m}}{m!}\cdot(\frac{2m}{\sqrt{n}}).\label{eq:dimension formula for very small polynomial representations}
\end{equation}
Indeed, the proof only uses $\left|\chi_{\lambda}(\sigma)\right|\leq\chi_{\lambda}(1)$
in (\ref{eq:Newton identity}).
\end{rem}

Next, we deal with large hooks. 
\begin{prop}
\label{prop:proof for high symmetric}For every $\epsilon>0$ there
exists $\delta>0$ such that for all $n\gg_{\epsilon}1$ the following
holds. Suppose $g\in\U_{n}$ satisfies $\left|\tr(g)\right|<\frac{n}{8}$
and $a,b\in\mathbb{Z}_{\geq0}$ satisfy either of the following conditions.
\begin{enumerate}
\item $\epsilon n\leq b\leq(1-\epsilon)n$, or 
\item $0\leq b<n$ and $a>\epsilon n$. 
\end{enumerate}
\end{prop}

Then 
\[
\left|s_{(a|b),\U_{n}}(g)\right|<s_{(a|b),\U_{n}}(1)^{1-\delta}.
\]

\begin{proof}
By the Littlewood\textendash Richardson rule (Proposition \ref{prop:Littlewood-Richardson-unitary}),
if $a\geq1,\ 1\leq b<n$ then $h_{a,\U_{n}}(g)\cdot e_{b,\U_{n}}(g)=s_{(a|b-1),\U_{n}}(g)+s_{(a-1|b),\U_{n}}(g)$.
Inverting this recursion, as in \cite[I.3, p.47]{Mac95}, we get 
\begin{equation}
s_{(a|b),\U_{n}}(g)=\sum^{b}_{i=0}(-1)^{i}h_{a+1+i,\U_{n}}(g)\cdot e_{b-i,\U_{n}}(g).\label{eq:hook as alternating sum}
\end{equation}
Thus, denoting $H_{g}(x)=\sum^{\infty}_{j=0}h_{j,\U_{n}}(g)x^{j}$
and $E_{g}(y)=\sum^{n}_{j=0}e_{j,\U_{n}}(g)y^{j}$, we have
\begin{equation}
\sum^{\infty}_{a=0}\sum^{n-1}_{b=0}s_{(a|b)}(g)x^{a}y^{b}=\frac{H_{g}(x)E_{g}(y)-1}{x+y}.\label{eq:generating.function.hook}
\end{equation}
Moreover, by Lemma \ref{lem:bound on hooks of compact Lie groups},
\begin{equation}
s_{(a|b),\U_{n}}(1)=\frac{n}{a+b+1}\cdot{n+a \choose a}{n-1 \choose b}.\label{eq:dimension.hook}
\end{equation}
First assume that $a,b>0$ and $\left|\frac{a}{a+n}-\frac{b}{n-b}\right|\geq\frac{1}{4(n+a)^{2}}$.
By (\ref{eq:generating.function.hook}), and by Cauchy's differentiation
formula: 
\begin{equation}
s_{(a|b)}(g)=-\frac{1}{4\pi^{2}}\oint_{C_{1}}\oint_{C_{2}}\frac{H_{g}(z)E_{g}(w)-1}{(z+w)z^{a+1}w^{b+1}}dw\,dz,\label{eq:hook.integral}
\end{equation}
where $C_{1}$ and $C_{2}$ are the circles of radii $r_{1}:=\frac{a}{a+n}$
and $r_{2}:=\frac{b}{n-b}$ around $0$ in $\C$. We will show that
there is $\delta=\delta(\epsilon)>0$ such that, for every $z\in C_{1}$
and $w\in C_{2}$, 
\begin{enumerate}
\item $\left|\frac{H_{g}(z)}{z^{a}}\right|<(a+n)\binom{a+n}{a}$ and if
$a>\epsilon n$ then $\left|\frac{H_{g}(z)}{z^{a}}\right|\leq(a+n)\binom{a+n}{a}^{1-\delta}$. 
\item $\left|\frac{E_{g}(w)}{w^{b}}\right|<n^{2}\binom{n-1}{b}$ and if
$\epsilon n\leq b\leq(1-\epsilon)n$ then $\left|\frac{E_{g}(w)}{w^{b}}\right|\leq n^{2}\binom{n-1}{b}^{1-\delta}$. 
\end{enumerate}
By our assumptions, $\left|\frac{1}{(z+w)zw}\right|<4(a+n)^{4}$ and
at least one of $\binom{a+n-1}{a}$ and $\binom{n}{b}$ is exponential
in $n$. The result follows by applying these bounds to (\ref{eq:hook.integral})
and combining with (\ref{eq:dimension.hook}).

It remains to prove the bounds on $\left|\frac{H_{g}(z)}{z^{a}}\right|$
and $\left|\frac{E_{g}(w)}{w^{b}}\right|$. Denote $\alpha:=\frac{a}{n}$
and $\beta:=\frac{b}{n}$. In these notations, $r_{1}=\frac{\alpha}{1+\alpha}$
and $r_{2}=\frac{\beta}{1-\beta}$. Suppose that the eigenvalues of
$g$ are $\lambda_{1},\ldots,\lambda_{n}$. Then e.g.~by \cite[I.2, Eq.~2.2 and Eq.~2.5]{Mac95}:
\[
H_{g}(z)=\prod^{n}_{k=1}(1-z\lambda_{k})^{-1}\quad\text{ and }\quad E_{g}(w)=\prod^{n}_{k=1}(1+w\lambda_{k}).
\]
If $1\leq k\leq n$ then $\left|1-z\lambda_{k}\right|=\left|\overline{\lambda_{k}}-z\right|\geq1-r_{1}=\frac{1}{1+\alpha}$.
Combining with Stirling's inequality: 
\[
\left|\frac{H_{g}(z)}{z^{a}}\right|\leq\frac{1}{r^{a}_{1}(1-r_{1})^{n}}=\left(\frac{(1+\alpha)^{1+\alpha}}{\alpha^{\alpha}}\right)^{n}=\frac{(a+n)^{a+n}}{a^{a}n^{n}}\leq e^{1/6}\sqrt{\frac{\pi(a+n)}{2}}\binom{a+n}{a}<(a+n)\binom{a+n}{a}.
\]
Similarly, if $1\leq k\leq n$ then $\left|1+w\lambda_{k}\right|=\left|\overline{\lambda_{k}}+w\right|\leq1+r_{2}$,
so 
\[
\left|\frac{E_{g}(w)}{w^{b}}\right|\leq\frac{(1+r_{2})^{n}}{r^{b}_{2}}=\left(\frac{1}{\beta^{\beta}(1-\beta)^{1-\beta}}\right)^{n}=\frac{n^{n}}{b^{b}(n-b)^{n-b}}\leq n\binom{n}{b}\leq n^{2}\binom{n-1}{b}
\]
For $z=r_{1}e^{i\theta}$ denote $S_{\theta}:=\left\{ k\in[n]:\mathrm{Re}(\lambda_{k}e^{i\theta})<\frac{1}{2}\right\} $.
If $k\in S_{\theta}$ then
\[
\left|1-z\lambda_{k}\right|=\left|r_{1}-e^{i\theta}\lambda_{k}\right|\geq\left|r_{1}-\frac{1}{2}-\frac{\sqrt{3}}{2}i\right|=\sqrt{r^{2}_{1}-r_{1}+1}=\frac{\sqrt{1+\alpha+\alpha^{2}}}{1+\alpha}.
\]
The assumption that $\left|\sum^{n}_{k=1}\lambda_{k}\right|=\left|\tr{g}\right|\leq\frac{n}{8}$
implies $\left|S_{\theta}\right|\geq\frac{n}{4}$. Thus,
\[
\left|\frac{H_{g}(z)}{z^{a}}\right|\leq\frac{1}{r^{a}_{1}(1-r_{1})^{\frac{3n}{4}}(r^{2}_{1}-r_{1}+1)^{\frac{n}{8}}}=\left(\frac{(1+\alpha)^{1+\alpha}}{\alpha^{\alpha}}\cdot\frac{1}{(1+\alpha+\alpha^{2})^{\frac{1}{8}}}\right)^{n}.
\]
The function $\frac{\ln(1+\alpha+\alpha^{2})}{(1+\alpha)\ln(1+\alpha)-\alpha\ln\alpha}$
is positive, continuous, and tends to 2 as $\alpha\rightarrow\infty$,
so it is bounded from below on $[\epsilon,\infty)$. Thus there is
$0<\delta<1$ such that $(1+\alpha+\alpha^{2})^{\frac{1}{8}}\geq\left(\frac{(1+\alpha)^{1+\alpha}}{\alpha^{\alpha}}\right)^{\delta}$
for every $\alpha\geq\epsilon$, which implies that $\left|\frac{H_{g}(z)}{z^{a}}\right|\leq(a+n)\binom{a+n}{a}^{1-\delta}$,
as required. 

The bound on $\left|\frac{E_{g}(w)}{w^{b}}\right|$ is proved similarly,
using that if $w=r_{2}e^{i\theta}$ and $k\in S_{\theta}$ then 
\[
\left|1+w\lambda_{k}\right|=\left|r_{2}+e^{i\theta}\lambda_{k}\right|<\left|r_{2}+\frac{1}{2}+\frac{\sqrt{3}}{2}i\right|=\sqrt{r^{2}_{2}+r_{2}+1}=\frac{\sqrt{1-\beta+\beta^{2}}}{1-\beta}.
\]
Finally, in the case that either $\left|\frac{a}{a+n}-\frac{b}{n-b}\right|=\left|r_{1}-r_{2}\right|<\frac{1}{4(n+a)^{2}}$
or $a=0$ or $b=0$, we replace $r_{1}$ and $r_{2}$ by $r'_{1}:=\frac{a+\frac{1}{2}}{a+n}$
and $r'_{2}:=\frac{b+\frac{1}{2}}{n-b-\frac{1}{2}}$ and repeat the
proof. This choice guarantees that $\left|r'_{1}-r'_{2}\right|\geq\frac{1}{4(n+a)^{2}}$
by parity considerations. 
\end{proof}

We can now combine the above results to prove:
\begin{cor}
Theorem \ref{thm:full bounds for hooks} holds for $G_{n}=\U_{n}$.
\end{cor}

\begin{proof}
By Proposition \ref{prop:proof for high symmetric}, taking $c$ and
$\alpha$ sufficiently small, we may assume that $1\leq m<c'n$ for
$c'>0$, as small as we wish. We first assume that $b<\frac{n}{2}$
so that $m=a+b+1<c'n$.

By Proposition \ref{prop:estimates for low degree hooks}, for every
$a,b\in\Z_{\geq0}$ with $a+b=m-1$, 
\[
\left|s_{(a|b),\U_{n}}(g)\right|\leq\begin{cases}
{n \choose m}^{\frac{1}{2}}e^{12m} & \text{if }t\leq10\sqrt{mn}\\
\left(\frac{t}{m}\right)^{m}e^{2m} & \text{if }t>10\sqrt{mn}\\
s_{(a|b),\U_{n}}(1)(\frac{t}{n})^{m}(1+5\frac{\sqrt{n}m}{t}) & \text{if }t>10m\sqrt{n}.
\end{cases}
\]
If $t\leq10\sqrt{mn}$ then ${n \choose m}^{\frac{1}{2}}e^{12m}<{n \choose m}^{\frac{2}{3}}$
whenever $c'$ is small enough. If $t>10\sqrt{mn}$ then 
\[
\left(\frac{t}{m}\right)^{m}e^{2m}=(\frac{n}{m})^{m}\cdot(\frac{n}{t})^{-m}(\frac{n}{m})^{\frac{2m}{\ln\frac{n}{m}}}=(\frac{n}{m})^{m\left(1-\frac{\ln\frac{n}{t}}{\ln\frac{n}{m}}+\frac{2}{\ln\frac{n}{m}}\right)}\leq s_{(a|b),\U_{n}}(1)^{1-\frac{\ln\frac{n}{t}-2}{\ln\frac{n}{m}}}.
\]
This shows (\ref{eq:more explicit character bounds}) for $G_{n}=\U_{n}$
and $b<\frac{n}{2}$. We now show (\ref{eq:cutoff bounds for hooks})
in this case. Note that if $m\geq n^{\frac{1}{4}}$ then for $\sqrt{n}<t<e^{-8}n$:
\[
\frac{\ln\frac{n}{t}-2}{\ln\frac{n}{m}}\geq\frac{\frac{4}{3}\left(\ln\frac{n}{t}-2\right)}{\ln n}\geq\frac{\ln\frac{n}{t}}{\ln n},
\]
and therefore $\left(\frac{t}{m}\right)^{m}e^{2m}\leq s_{(a|b),\U_{n}}(1)^{1-\frac{\ln\frac{n}{t}}{\ln n}}$.

For $m<n^{\frac{1}{4}}$, since $s_{(a|b),\U_{n}}\hookrightarrow(\mathbb{C}^{n})^{\otimes m}$,
we have $s_{(a|b),\U_{n}}(1)\leq n^{m}$ and hence $\left(\frac{t}{n}\right)^{m}\leq s_{(a|b),\U_{n}}(1)^{-\frac{\ln\frac{n}{t}}{\ln n}}$.
If moreover $t>n^{\frac{7}{8}}$, then $\frac{m\sqrt{n}}{t}<n^{-\frac{1}{8}}$,
so by Proposition \ref{prop:estimates for low degree hooks}(3), and
since $s_{(a|b),\U_{n}}(1)\geq n$, 
\[
\left|s_{(a|b),\U_{n}}(g)\right|\leq(\frac{t}{n})^{m}s_{(a|b),\U_{n}}(1)(1+5n^{-\frac{1}{8}})\leq n^{\frac{\ln(1+5n^{-\frac{1}{8}})}{\ln n}}s_{(a|b),\U_{n}}(1)^{1-\frac{\ln\frac{n}{t}}{\ln n}}\leq s_{(a|b),\U_{n}}(1)^{1-\frac{\ln\frac{n}{t}}{\ln n}\left(1-\frac{5n^{-\frac{1}{8}}}{\ln\frac{n}{t}}\right)}.
\]
Since $\frac{5n^{-\frac{1}{8}}}{\ln\frac{n}{t}}\leq\frac{5n^{-\frac{1}{8}}}{\ln\frac{1}{c}}=o(1)$,
we are done. Therefore, Theorem \ref{thm:full bounds for hooks} holds
for $G_{n}=\U_{n}$ for $b<\frac{n}{2}$.

We now assume that $b>\frac{n}{2}$, and that $m=a+n-b-1<c'n$. Using
the character identity $h_{a,\U_{n}}e_{b+1,\U_{n}}=s_{(a|b),\U_{n}}+s_{(a-1|b+1),\U_{n}}$,
with the second summand taken to be zero if $a=0$ or $b=n-1$, one
obtains a similar formula as in (\ref{eq:hook as alternating sum}):
\begin{equation}
s_{(a|b),\U_{n}}(g)=\sum^{\min(a,n-b-1)}_{i=0}(-1)^{i}h_{a-i,\U_{n}}(g)\cdot e_{b+1+i,\U_{n}}(g).\label{eq:formula for hooks}
\end{equation}
By Lemma \ref{lem:bound on hooks of compact Lie groups}, $h_{a,\U_{n}}(1)e_{b+1,\U_{n}}(1)\leq2s_{(a|b),\U_{n}}(1)$
since $b>\frac{n}{2}$. Applying the bounds we already proved gives
the following estimates:
\begin{itemize}
\item If $t\leq10\sqrt{(a-i)n}$ and $t\leq10\sqrt{(n-b-i-1)n}$ then 
\[
\left|h_{a-i,\U_{n}}(g)\right|\cdot\left|e_{b+1+i,\U_{n}}(g)\right|=\left|h_{a-i,\U_{n}}(g)\right|\cdot\left|e_{n-b-1-i,\U_{n}}(g)\right|\leq s_{(a|b),\U_{n}}(1)^{\frac{7}{8}}.
\]
\item If $10\sqrt{(n-b-i-1)n}<t\leq10\sqrt{(a-i)n}$ then
\[
\left|h_{a-i,\U_{n}}(g)\right|\cdot\left|e_{b+1+i,\U_{n}}(g)\right|\leq h_{a,\U_{n}}(1)^{\frac{2}{3}}\cdot e_{b+1,\U_{n}}(1)\leq h_{a,\U_{n}}(1)^{\frac{5}{6}}\cdot e_{b+1,\U_{n}}(1)^{\frac{5}{6}}\leq s_{(a|b),\U_{n}}(1)^{\frac{7}{8}}.
\]
\item If $10\sqrt{(a-i)n}<t\leq10\sqrt{(n-b-i-1)n}$ then $a<n-b-1<\frac{n}{2}$.
For $a\geq1$ and sufficiently small $c'$,
\[
h_{a,\U_{n}}(1)\leq\left(\frac{2en}{a}\right)^{a}\leq{n \choose a}^{\frac{4}{3}}\leq e_{b+1,\U_{n}}(1)^{\frac{4}{3}}.
\]
Thus, the summand is at most
\[
h_{a,\U_{n}}(1)e_{b+1,\U_{n}}(1)^{\frac{2}{3}}\leq\left(h_{a,\U_{n}}(1)e_{b+1,\U_{n}}(1)\right)^{\frac{6}{7}}\leq s_{(a|b),\U_{n}}(1)^{\frac{7}{8}}.
\]
\item If $10\sqrt{\max((n-b-i-1),a-i)n}<t$, then
\[
\left|h_{a-i,\U_{n}}(g)\cdot e_{b+1+i,\U_{n}}(g)\right|\leq\left(\frac{t}{a-i}\right)^{a-i}\left(\frac{t}{n-b-1-i}\right)^{n-b-1-i}e^{2m}\leq e^{4m}(\frac{t}{m})^{m-2i},
\]
where the last inequality follows from $\frac{m^{m-2i}}{(a-i)^{a-i}(n-b-i-1)^{n-b-i-1}}\leq e^{2m}$,
as $m=a+n-b-1$.
\end{itemize}
If $t<m$, the fourth bound is at most $e^{4m}\leq s_{(a|b),\U_{n}}(1)^{\frac{7}{8}}$
for sufficiently small $c'$. Combining the above estimates, and using
$(\frac{n}{m})^{m}\leq{n \choose m}\leq s_{(a|b),\U_{n}}(1)$, we
deduce: 
\begin{align}
\left|s_{(a|b),\U_{n}}(g)\right| & \leq\sum^{\min(a,n-b-1)}_{i=0}\left|h_{a-i,\U_{n}}(g)\right|\cdot\left|e_{b+1+i,\U_{n}}(g)\right|\leq\max\left\{ (m+1)e^{4m}(\frac{t}{m})^{m},(m+1)\cdot s_{(a|b)}(1)^{\frac{7}{8}}\right\} \label{eq:reduction to symmetric powers and exterior powers}\\
 & \leq\max\left\{ (\frac{n}{m})^{m}e^{5m}(\frac{n}{t})^{-m},s_{(a|b)}(1)^{1-\frac{1}{10}}\right\} \leq s_{(a|b),\U_{n}}(1)^{1-\min\left\{ \frac{(\ln\frac{n}{t})-6}{\ln\frac{n}{m}},\frac{1}{10}\right\} }.\nonumber 
\end{align}
Finally, to obtain $\left|s_{(a|b),\U_{n}}(g)\right|\leq s_{(a|b),\U_{n}}(1)^{1-\frac{\ln\frac{n}{t}}{\ln n}(1+o(1))}$,
for $n^{\frac{9}{10}}<t$ it is left to deal with $m<n^{\frac{1}{100}}$.
Here, we apply Proposition \ref{prop:estimates for low degree hooks}(3)
to $h_{a-i,\U_{n}}(g)$ and $e_{n-b-1-i,\U_{n}}(g)$, and deduce
\begin{align*}
\left|h_{a-i,\U_{n}}(g)-(\frac{\tr(g)}{n})^{a-i}h_{a-i,\U_{n}}(1)\right| & \leq5n^{-\frac{1}{8}}\cdot(\frac{t}{n})^{a-i}h_{a-i,\U_{n}}(1)\\
\left|e_{n-b-1-i,\U_{n}}(g)-(\frac{\tr(g)}{n})^{n-b-i-1}e_{n-b-1-i,\U_{n}}(1)\right| & \leq5n^{-\frac{1}{8}}\cdot(\frac{t}{n})^{n-b-i-1}e_{n-b-1-i,\U_{n}}(1).
\end{align*}
Note that $(\frac{t}{n})^{a}h_{a,\U_{n}}(1)>n^{\frac{1}{20}}\cdot(\frac{t}{n})^{a-i}h_{a-i,\U_{n}}(1)$
and similarly
\[
(\frac{t}{n})^{n-b-1}e_{n-b-1,\U_{n}}(1)>n^{\frac{1}{20}}(\frac{t}{n})^{n-b-i-1}e_{n-b-i-1,\U_{n}}(1),
\]
for every $1\leq i\leq\min(a,n-b-1)$. In particular, $h_{a,\U_{n}}(1)>n^{\frac{1}{20}}h_{a-i,\U_{n}}(1)$
and $e_{n-b-1,\U_{n}}(1)>n^{\frac{1}{20}}e_{n-b-i-1,\U_{n}}(1)$.
Thus,
\begin{align*}
\left|s_{(a|b),\U_{n}}(1)-h_{a,\U_{n}}(1)e_{b+1,\U_{n}}(1)\right| & =O(n^{-\frac{1}{20}})h_{a,\U_{n}}(1)e_{b+1,\U_{n}}(1)\\
\left|s_{(a|b),\U_{n}}(g)-h_{a,\U_{n}}(g)e_{b+1,\U_{n}}(g)\right| & =O(n^{-\frac{1}{20}})\left|h_{a,\U_{n}}(g)e_{b+1,\U_{n}}(g)\right|.
\end{align*}
Finally, using the identity $e_{b+1+i,\U_{n}}(g)=\det(g)\overline{e_{n-b-1-i,\U_{n}}(g)}$
 and the triangle inequality,
\begin{align}
 & \left|s_{(a|b),\U_{n}}(g)-\det(g)(\frac{\tr(g)}{n})^{a}(\frac{\overline{\tr(g)}}{n})^{n-b-1}s_{(a|b),\U_{n}}(1)\right|\nonumber \\
= & O(n^{-\frac{1}{20}})\left|h_{a,\U_{n}}(g)e_{b+1,\U_{n}}(g)\right|=(\frac{t}{n})^{m}h_{a,\U_{n}}(1)e_{b+1,\U_{n}}(1)\cdot O(n^{-\frac{1}{20}})=(\frac{t}{n})^{m}s_{(a|b),\U_{n}}(1)O(n^{-\frac{1}{20}}).\label{eq:estimatesfor very small hooks}
\end{align}
In particular, since $n\leq s_{(a|b),\U_{n}}(1)\leq h_{a,\U_{n}}(1)e_{b+1,\U_{n}}(1)\leq(2n)^{m}$,
\[
\left|s_{(a|b),\U_{n}}(g)\right|=(\frac{t}{n})^{m}s_{(a|b),\U_{n}}(1)\left(1+O(n^{-\frac{1}{20}})\right)\leq s_{(a|b),\U_{n}}(1)^{1-\frac{\ln\frac{n}{t}}{\ln n}(1+o(1))}.\qedhere
\]
\end{proof}

\subsection{\label{subsec:Improved-character-estimates for hooks}Improved character
estimates for unitary groups assuming low trace of powers}

In this subsection we prove the following estimates, and deduce Theorem
\ref{thm:general bound for hooks for small trace of powers} for $G_{n}=\U_{n}$.
\begin{thm}
\label{thm:Main theorem estimates for symmetric}For every $0<\epsilon<1$,
there exists $M(\epsilon)\in\N$ such that for every $n\gg_{\epsilon}1$,
every $g\in\U_{n}$ such that $\left|\tr(g^{k})\right|<n^{\epsilon/2}$
for every $1\leq k\leq M(\epsilon)$, and every $m\in\N$: 
\[
\left|h_{m,\U_{n}}(g)\right|\leq h_{m,\U_{n}}(1)^{\epsilon}\text{ and if }m\leq n\text{ then }\left|e_{m,\U_{n}}(g)\right|\leq e_{m,\U_{n}}(1)^{\epsilon}.
\]
\end{thm}

Theorem \ref{thm:Main theorem estimates for symmetric} implies Theorem
\ref{thm:general bound for hooks for small trace of powers} for $G_{n}=\U_{n}$. 
\begin{proof}[Proof of Theorem \ref{thm:general bound for hooks for small trace of powers}
for $G_{n}=\U_{n}$]
Fix $\epsilon>0$, put $\eta:=\frac{\epsilon}{8}$, and let $M$
be the integer supplied by Theorem \ref{thm:Main theorem estimates for symmetric}
with parameter $\eta$. Suppose that $|\operatorname{tr}(g^{k})|<n^{\epsilon/16}=n^{\eta/2}$
for every $1\leq k\leq M$. We work with $a\geq0$ and $0\leq b<n$.
By \cite[I.3, p.47]{Mac95}, we have
\begin{equation}
s_{(a|b),\U_{n}}(g)=\begin{cases}
\sum^{b}_{i=0}(-1)^{i}h_{a+i+1,\U_{n}}(g)\cdot e_{b-i,\U_{n}}(g) & \text{if }b\leq\frac{n-1}{2}\\
\sum^{\min(a,n-b-1)}_{i=0}(-1)^{i}h_{a-i,\U_{n}}(g)\cdot e_{b+1+i,\U_{n}}(g) & \text{if }b>\frac{n-1}{2}.
\end{cases}\label{eq:formula for hook}
\end{equation}
Note that $h_{b,\U_{n}}(1)\leq e_{b,\U_{n}}(1)^{2}$ and $b+1\leq e_{b,\U_{n}}(1)^{\eta}$,
and $a+1\leq h_{a,\U_{n}}(1)^{\eta}$ for every $b\leq(n-1)/2$, and
$n\gg_{\epsilon}1$. Hence, if $b\leq\frac{n-1}{2}$, then for every
$0\leq i\leq b$: 
\begin{align}
 & h_{a+i+1,\U_{n}}(1)\cdot e_{b-i,\U_{n}}(1)\leq h_{a+b+1,\U_{n}}(1)\cdot e_{b,\U_{n}}(1)\nonumber \\
\leq & h_{b,\U_{n}}(1)\cdot h_{a+1,\U_{n}}(1)\cdot e_{b,\U_{n}}(1)\leq\left(h_{a+1,\U_{n}}(1)e_{b,\U_{n}}(1)\right)^{3}.\label{eq:auxilary bound}
\end{align}
By Theorem \ref{thm:Main theorem estimates for symmetric} and by
(\ref{eq:auxilary bound}), for every $n\gg_{\epsilon}1$, we have
\begin{equation}
\left|s_{(a|b),\mathrm{U}_{n}}(g)\right|\leq\begin{cases}
\left(h_{a+1,\mathrm{U}_{n}}(1)e_{b,\mathrm{U}_{n}}(1)\right)^{4\eta}, & \text{if }b\leq(n-1)/2,\\[4pt]
\left(h_{a,\mathrm{U}_{n}}(1)e_{b+1,\mathrm{U}_{n}}(1)\right)^{2\eta}, & \text{if }b>(n-1)/2.
\end{cases}\label{eq:final bound on hook}
\end{equation}
By Lemma \ref{lem:bound on hooks of compact Lie groups}, $s_{(a|b),\mathrm{U}_{n}}(1)\geq\max\{h_{a+1,\mathrm{U}_{n}}(1),e_{b,\mathrm{U}_{n}}(1)\}$
if $b\leq(n-1)/2$, whereas $s_{(a|b),\mathrm{U}_{n}}(1)\geq\max\{h_{a,\mathrm{U}_{n}}(1),e_{b+1,\mathrm{U}_{n}}(1)\}$
if $b>(n-1)/2$. Hence $\left|s_{(a|b),\mathrm{U}_{n}}(g)\right|\leq s_{(a|b),\mathrm{U}_{n}}(1)^{\epsilon}$,
as required.
\end{proof}

\begin{prop}
\label{prop:character estiates for symmetric and exterior- powers of trace}Let
$\rho_{m,n}$ be either $h_{m,\mathrm{U}_{n}}$ or $e_{m,\mathrm{U}_{n}}$,
with $m\leq\frac{n}{2}$ in the exterior case. Then:
\begin{enumerate}
\item For every $c'>0$ and $M\in\Z_{\geq1}$ there exists $\gamma(M,c')>0$
such that the following holds for $n\gg_{c',M}1$. If $g\in\U_{n}$
satisfies $\left|\tr(g^{k})\right|\leq\gamma n$ for every $1\leq k\leq M$,
then for every $c'n\leq m\leq\frac{(M+1)n}{2}$,
\[
\left|\rho_{m,n}(g)\right|\leq\rho_{m,n}(1)^{\frac{30}{\ln(M+1)}}.
\]
\item For every $0<\epsilon<1$, there exists $M_{0}=M_{0}(\epsilon)\in\Z_{\geq1}$
such that for every integer $M\geq M_{0}$ and every $n\gg_{\epsilon,M}1$,
the following holds for $g\in\U_{n}$. If $\left|\tr(g^{k})\right|\leq n^{\epsilon/2}$
for every $1\leq k\leq M$, then for every $1\leq m\leq\frac{(M+1)n}{2}$,
\[
\left|\rho_{m,n}(g)\right|\leq\rho_{m,n}(1)^{\epsilon}.
\]
\end{enumerate}
\end{prop}

\begin{proof}
1) By Lemma \ref{lem:technical lemma}, for every $1\leq m$ and $0<s<1$,
\begin{equation}
\left|\rho_{m,n}(g)\right|\leq\frac{e^{2\gamma n\sum^{M}_{i=1}\frac{s^{i}}{i}}}{s^{m}(1-s^{M+1})^{2n}}.\label{eq:initial bound}
\end{equation}
We take $s:=\left(\frac{\frac{m}{M+1}}{2n+\frac{m}{M+1}}\right)^{\frac{1}{M+1}}$.
Since $\sum^{M}_{i=1}\frac{s^{i}}{i}\leq s(1+\ln(M))\leq s\ln(Me)$,
we deduce:
\begin{align*}
\left|\rho_{m,n}(g)\right| & \leq\frac{e^{2\gamma n\sum^{M}_{i=1}\frac{s^{i}}{i}}}{\left(\frac{\frac{m}{M+1}}{2n+\frac{m}{M+1}}\right)^{\frac{m}{M+1}}(1-\frac{\frac{m}{M+1}}{2n+\frac{m}{M+1}})^{2n}}\leq e^{2\gamma n\left(\frac{\frac{m}{M+1}}{2n+\frac{m}{M+1}}\right)^{\frac{1}{M+1}}\ln(Me)}\frac{\left(2n+\frac{m}{M+1}\right)^{\frac{m}{M+1}+2n}}{\left(\frac{m}{M+1}\right)^{\frac{m}{M+1}}(2n)^{2n}}\\
 & \leq(Me)^{2\gamma n}\cdot\left(1+\frac{m}{2n(M+1)}\right)^{\frac{m}{M+1}+2n}\cdot\frac{(2n)^{\frac{m}{M+1}}}{\left(\frac{m}{M+1}\right)^{\frac{m}{M+1}}}\leq(Me)^{2\gamma n}\cdot e^{\frac{3m}{M+1}}\cdot\frac{n^{\frac{m}{M+1}}}{\left(\frac{m}{M+1}\right)^{\frac{m}{M+1}}}.
\end{align*}
Taking $\gamma\ll_{c',M}1$ yields $(Me)^{2\gamma n}\leq\rho_{m,n}(1)^{\frac{1}{M+1}}$
for $m\geq c'n$. If $m\leq\frac{n}{2}$, then $\rho_{m,n}(1)\geq(\frac{n}{m})^{m}\geq e^{\frac{m}{2}}$,
and hence, 
\[
\left|\rho_{m,n}(g)\right|\leq\rho_{m,n}(1)^{\frac{7}{M+1}}\cdot(M+1)^{\frac{m}{M+1}}\leq\rho_{m,n}(1)^{\frac{7+2\ln(M+1)}{M+1}}.
\]
Suppose $m>\frac{n}{2}$, and write $m=Cn$ for $\frac{1}{2}<C\leq\frac{M+1}{2}$.
For $n\gg_{M}1$:
\[
\rho_{m,n}(1)=h_{m,\U_{n}}(1)\geq\left(1+\frac{m}{n-1}\right)^{n-1}>\frac{1}{M+1}\left(1+C\right)^{n}\geq(1.2)^{n}\geq e^{\frac{n}{6}}.
\]
If $C\leq\sqrt{M+1}$ then $\frac{n^{\frac{m}{M+1}}}{\left(\frac{m}{M+1}\right)^{\frac{m}{M+1}}}\leq(2(M+1))^{\frac{n}{\sqrt{M+1}}}<\rho_{m,n}(1)^{\frac{6\ln(2(M+1))}{\sqrt{M+1}}}$,
so
\[
\left|\rho_{m,n}(g)\right|\leq(Me)^{2\gamma n}\cdot e^{\frac{3m}{M+1}}\cdot\frac{n^{\frac{m}{M+1}}}{\left(\frac{m}{M+1}\right)^{\frac{m}{M+1}}}\leq\rho_{m,n}(1)^{\frac{1}{M+1}+\frac{18}{\sqrt{M+1}}+\frac{6\ln(2(M+1))}{\sqrt{M+1}}}.
\]
If $\sqrt{M+1}\leq C\leq M+1$, then $\rho_{m,n}(1)\geq\left(M+1\right)^{\frac{n}{4}}$
and therefore, 
\[
\left|\rho_{m,n}(g)\right|\leq\rho_{m,n}(1)^{\frac{1}{M+1}}e^{\frac{3m}{M+1}}\cdot\frac{n^{\frac{m}{M+1}}}{\left(\frac{m}{M+1}\right)^{\frac{m}{M+1}}}\leq\rho_{m,n}(1)^{\frac{1}{M+1}}e^{3n}\cdot{n \choose \left\lceil \frac{m}{M+1}\right\rceil }\leq\rho_{m,n}(1)^{\frac{1}{M+1}+\frac{16}{\ln(M+1)}}.
\]
In all cases we have $\left|\rho_{m,n}(g)\right|\leq\rho_{m,n}(1)^{\frac{30}{\ln(M+1)}}$.

2) Set $c_{\epsilon}:=e^{-16/\epsilon}$ and choose $M_{0}=M_{0}(\epsilon)$
such that $\frac{30}{\ln(M_{0}+1)}<\epsilon$. Fix an integer $M\geq M_{0}$.
If $m\geq c_{\epsilon}n$, then by (1), taking $\gamma=\gamma(M,c_{\epsilon})>0$,
for $n\gg_{M,\epsilon}1$ we have $n^{\epsilon/2}\leq\gamma n$ and
therefore
\[
\left|\rho_{m,n}(g)\right|\leq\rho_{m,n}(1)^{\frac{30}{\ln(M+1)}}\leq\rho_{m,n}(1)^{\epsilon}.
\]
It remains to consider $1\leq m<c_{\epsilon}n$. We take $s:=(\frac{m}{n})^{\frac{\epsilon}{2}}<e^{-8}$.
Then $\sum^{M}_{i=1}\frac{s^{i}}{i}<2s$ and $\sum^{\infty}_{i=M+1}\frac{s^{i}}{i}\leq2s^{M+1}$.
Moreover, since $\epsilon(M+1)/2\geq1$, we have $ns^{M+1}=n\left(\frac{m}{n}\right)^{\frac{\epsilon(M+1)}{2}}\leq m$.
By (\ref{eq:bound from generating function}):
\[
\left|\rho_{m,n}(g)\right|\leq s^{-m}e^{4n^{\epsilon/2}s+4ns^{M+1}}\leq\left(\frac{n}{m}\right)^{\frac{\epsilon m}{2}}e^{8m}\leq\left(\frac{n}{m}\right)^{\epsilon m}\leq\rho_{m,n}(1)^{\epsilon}.\qedhere
\]
\end{proof}

We now deal with high symmetric powers, where the method in Proposition
\ref{prop:character estiates for symmetric and exterior- powers of trace}
breaks. To bypass this, we relate the condition that $\left|\tr(g^{k})\right|$
is small for $1\leq k\leq M$ to the property of \emph{spreadness}
introduced in \cite{AGL}, and then bound the character values for
well-spread elements. 
\begin{defn}[{\cite[Definition 3.1]{AGL}}]
\label{def:spread}Given $0<\beta<1$ and $\epsilon>0$, we say that
an element $g\in\U_{n}$ is \emph{$(\beta,\epsilon)$-spread} if at
most $(1-\beta)n$ of the eigenvalues of $g$ lie in any arc of diameter
$2\epsilon$ of $\U_{1}$.
\end{defn}

\begin{prop}
\label{prop:Low traces imply spread}Let $n\geq2$ and $0<\gamma<1$.
Then the following holds for every $0<\delta<\frac{1}{4}$ and every
$M\in\Z\text{ with }2\leq M<\frac{\delta}{4\gamma}$. Every element
$g\in\U_{n}$ such that $\left|\tr(g^{k})\right|<\gamma n$ for all
$1\leq k<M$, is $(1-\frac{(1+\delta)}{M},\frac{\delta}{4M})$-spread. 
\end{prop}

\begin{proof}
Suppose that $g$ is not $(1-\frac{(1+\delta)}{M},\frac{\delta}{4M})$-spread.
Denote by $\mu_{g}=\frac{1}{n}\sum^{n}_{i=1}\delta_{\lambda_{i}}$
the probability measure on $\U_{1}$ giving equal mass to each one
of the eigenvalues $\lambda_{1},...,\lambda_{n}$ of $g$. After multiplying
$g$ by a scalar of modulus $1$, which preserves the hypotheses,
we may assume that $\lambda_{1},...,\lambda_{m}$ are contained in
an arc $I$ of diameter $\frac{\delta}{2M}$ on the unit circle centered
at $1$, where $m\geq\frac{n(1+\delta)}{M}$. Note that for each $\lambda_{j}\in I$,
and each $1\leq k<M$, $\lambda^{k}_{j}$ is of distance at most $\frac{\delta}{2}$
from $1$, and therefore $\mathrm{Re}(\lambda^{k}_{j})=1-\frac{1}{2}\left|1-\lambda^{k}_{j}\right|^{2}\geq1-\frac{\delta^{2}}{8}$
for every $0\leq k<M$. In particular, 
\[
\left|1+\lambda_{j}+...+\lambda^{M-1}_{j}\right|^{2}\geq M^{2}\left(1-\frac{\delta^{2}}{8}\right)^{2}\geq M^{2}\left(1-\frac{\delta^{2}}{4}\right).
\]
Hence, 
\[
\int_{\U_{1}}\left|\sum^{M-1}_{k=0}z^{k}\right|^{2}d\mu_{g}(z)\geq\int_{I}\left|\sum^{M-1}_{k=0}z^{k}\right|^{2}d\mu_{g}(z)\geq\frac{(1+\delta)}{M}M^{2}\left(1-\frac{\delta^{2}}{4}\right)\geq M(1+\frac{\delta}{2}).
\]
On the other hand
\begin{align*}
 & \int_{\U_{1}}\left|\sum^{M-1}_{k=0}z^{k}\right|^{2}\,d\mu_{g}(z)=\int_{\U_{1}}\left(\sum^{M-1}_{k=0}z^{k}\right)\left(\sum^{M-1}_{k=0}\overline{z}^{k}\right)\,d\mu_{g}(z)=\sum^{M-1}_{k=-(M-1)}(M-\left|k\right|)\int_{\U_{1}}z^{k}\,d\mu_{g}(z)\\
= & \sum^{M-1}_{k=-(M-1)}(M-\left|k\right|)\frac{\tr(g^{k})}{n}\leq M+2\gamma M^{2}.
\end{align*}
Taking $M<\frac{\delta}{4\gamma}$ we have $M+2\gamma M^{2}<M(1+\frac{\delta}{2})$
and a contradiction. 
\end{proof}

\begin{cor}
\label{cor:bounds for high symmetric powers}For every $0<\gamma<1$,
$0<\delta<\frac{1}{4},$ every $n\gg_{\delta,\gamma}1$, and every
positive integer $M\text{ with }M+1<\frac{\delta}{4\gamma}$, the
following holds. If $g\in\U_{n}$ is an element such that $\left|\tr(g^{k})\right|<\gamma n$
for all $1\leq k\leq M$, then there exists $C(\delta)>0$ such that
for every $m>n$:
\[
\left|h_{m,\U_{n}}(g)\right|<h_{m,\U_{n}}(1)^{\frac{1+2\delta}{M+1}}C(\delta)^{n}.
\]
\end{cor}

\begin{proof}
By Proposition \ref{prop:Low traces imply spread}, the element $g$
is $(1-\frac{(1+\delta)}{M+1},\frac{\delta}{4(M+1)})$-spread. We
write: 
\[
h_{m,\U_{n}}(g)=\frac{1}{2\pi i}\oint\frac{\prod^{n}_{i=1}(1-\lambda_{i}\xi)^{-1}}{\xi^{m+1}}d\xi,
\]
as in (\ref{eq:hook.integral}), where we take the integral counterclockwise
around the circle of radius $\frac{m}{m+n}$ centered at the origin.
We apply the trivial upper bound on $\left|\frac{1}{\xi^{m+1}}\right|\leq\bigl(1+\frac{n}{m}\bigr)^{m+1}$.
We now bound $\left|\prod^{n}_{i=1}(1-\lambda_{i}\xi)^{-1}\right|$
for each fixed $\xi$. By possibly rotating the eigenvalues (which
preserves spreadness), we may assume that $\xi=r>0$. We then partition
$\U_{1}$ into a central arc $I_{0}$ of angular length $\frac{\delta}{2(M+1)}$,
centered at $1$, and successive adjacent arcs of the same length
on either side, and apply the following: 
\begin{enumerate}
\item The subinterval $I_{0}$ has at most $\frac{(1+\delta)}{(M+1)}n$
eigenvalues, and for each $\lambda_{i}$ in it, we apply the trivial
upper bound $\left|(1-\lambda_{i}\xi)^{-1}\right|\leq1+\frac{m}{n}$.
\item The two adjacent intervals to $I_{0}$ contain at most $\frac{2(1+\delta)}{(M+1)}n$
eigenvalues, where we apply the bound $\left|(1-\lambda_{i}\xi)^{-1}\right|\leq\min\left\{ 1+\frac{m}{n},\frac{\pi}{2}\frac{8(M+1)}{\delta}\right\} $.
\item For the next two adjacent intervals, we bound by $\min\left\{ 1+\frac{m}{n},\frac{\pi}{2}\frac{8(M+1)}{2\delta}\right\} $.
In general, for the $j$-th pair of adjacent intervals, we take $\min\left\{ 1+\frac{m}{n},\frac{4\pi(M+1)}{j\delta}\right\} $.
\item Finally, for each $\lambda_{i}$, we upper bound $\left|(1-\lambda_{i}\xi)^{-1}\right|$
using (1)-(3) above according to the subinterval containing it. Since
the bounds improve as $j$ gets larger, the worst case is when there
are $L:=\left\lfloor \frac{(1+\delta)}{(M+1)}n\right\rfloor $ eigenvalues
in the central interval, $2L$ eigenvalues in the $j$-th pair of
adjacent intervals, for $1\leq j\leq\left\lfloor \frac{n-L}{2L}\right\rfloor $
and the remaining eigenvalues are in the $\left(\left\lfloor \frac{n-L}{2L}\right\rfloor +1\right)$-th
pair of adjacent intervals. Using Stirling's inequality, this yields:
\[
\left|\prod^{n}_{i=1}(1-\lambda_{i}\xi)^{-1}\right|\leq\frac{\bigl(1+\frac{m}{n}\bigr)^{L}\cdot\left(\frac{4\pi(M+1)}{\delta}\right)^{n-L}}{(\left\lfloor \frac{n-L}{2L}\right\rfloor !)^{2L}}\leq\frac{\bigl(1+\frac{m}{n}\bigr)^{L}\cdot\left(\frac{4\pi(M+1)}{\delta}\right)^{n-L}}{\left(\frac{(M+1)}{4(1+\delta)e}\right)^{n-L}}\leq\bigl(1+\frac{m}{n}\bigr)^{L}\left(\frac{16\pi e(1+\delta)}{\delta}\right)^{n}.
\]
\end{enumerate}
Write $C'(\delta):=\frac{16\pi e(1+\delta)}{\delta}$. Combining the
bounds above, for $n\gg_{\delta}1$, we get: 
\[
\left|h_{m,\U_{n}}(g)\right|\leq C'(\delta)^{n}\bigl(\frac{n+m}{n}\bigr)^{\frac{(1+\delta)}{(M+1)}n}\bigl(1+\frac{n}{m}\bigr)^{m+1}<C(\delta)^{n}\cdot h_{m,\U_{n}}(1)^{\frac{1+2\delta}{M+1}}.\qedhere
\]
\end{proof}

We can now combine the results above to deduce Theorem \ref{thm:Main theorem estimates for symmetric}. 
\begin{proof}[Proof of Theorem \ref{thm:Main theorem estimates for symmetric}]
Let $0<\epsilon<1$. Set $\delta=\frac{1}{8}$, $M':=\left\lceil \frac{2}{\epsilon}\right\rceil -1$
and $\gamma=\frac{\epsilon}{100}$. In particular, $n^{\epsilon/2}<\gamma n$
for $n\gg_{\epsilon}1$. By Corollary \ref{cor:bounds for high symmetric powers}
with $\gamma,\delta$ and $M'$, there exists $C_{\epsilon}>1$ such
that for every $m\geq C_{\epsilon}\cdot n$, every $n\gg_{\epsilon}1$
and every $g\in\U_{n}$ with $\left|\tr(g^{k})\right|\leq n^{\frac{\epsilon}{2}}$
for $1\leq k\leq M'$:
\[
\left|h_{m,\U_{n}}(g)\right|<h_{m,\U_{n}}(1)^{\frac{1+\frac{1}{4}}{M'+1}}C(\frac{1}{8})^{n}<h_{m,\U_{n}}(1)^{\epsilon}.
\]
Let $\ensuremath{M_{0}=M_{0}(\epsilon)}$ be as chosen in Proposition
\ref{prop:character estiates for symmetric and exterior- powers of trace}(2).
Choose an integer $\ensuremath{M\ge\max\{2C_{\epsilon},M_{0},M'\}}$.
Then by Proposition \ref{prop:character estiates for symmetric and exterior- powers of trace}(2),
$\left|\rho_{m,n}(g)\right|\leq\rho_{m,n}(1)^{\epsilon}$ for every
$1\leq m\leq C_{\epsilon}n\leq\frac{(M+1)n}{2}$, and every $n\gg_{\epsilon}1$.
The proof is concluded.
\end{proof}

\subsection{\label{subsec:The-general-case}The general case}

Let $G_{n}\in\{\mathrm{SO}_{2n},\mathrm{SO}_{2n+1},\mathrm{Sp}_{2n}\}$
and let $i_{n}:\U_{n}\hookrightarrow G_{n}$ be the standard embedding
defined in $\mathsection$\ref{subsec:Irreducible-representations-of}.
Let $\epsilon_{G_{n}}=1$ if $G_{n}=\mathrm{SO}_{2n+1}$ and $0$
otherwise. 

In this subsection we prove Theorems \ref{thm:full bounds for hooks}
and \ref{thm:general bound for hooks for small trace of powers}.
To find character estimates for $\left|s_{(a|b),G_{n}}(g)\right|$,
for $g\in G_{n}$ with $\left|\tr(g)\right|<c\widetilde{n}$, we use
the following steps:
\begin{enumerate}
\item If $g=i_{n}(\widetilde{g})$, one has $\mathrm{Re}\tr(\widetilde{g})=\frac{\tr(g)-\epsilon_{G_{n}}}{2}$,
so there might be elements, such as $\widetilde{g}=\mathrm{diag}(i,...,i)$,
with $\tr(g)=0$ but $\left|\tr(\widetilde{g})\right|=n$. However,
we show that $g\in G_{n}$ is conjugate to an element $i_{n}(\widetilde{g})=g'$,
where $\left|\tr(\widetilde{g}^{k})-\frac{1}{2}\tr(g^{k})\right|\leq2(M+1)$
for every $1\leq k\leq M$ with fixed $M\in\N$.
\item We observe that when restricting each hook representation $s_{(a|b),G_{n}}$
to $\U_{n}$, the corresponding irreducible summands are hook-like
characters of $\U_{n}$, so one can give an exponential upper bound
on the restricted character values via the results of the previous
subsections in the unitary case. Item (1) guarantees the desired exponent.
\item Since the total multiplicity of the irreducible summands is negligible,
the exponential character estimates for the restricted characters
successfully translate into the desired exponential character estimate
for $\left|s_{(a|b),G_{n}}(g)\right|$.
\end{enumerate}
To prove Item (1) above, we use the following vector balancing result
of B\'ar\'any and Grinberg.
\begin{lem}[{\cite{BG81},\cite[Exercise 13.6.2]{AS16}}]
\label{lem:vector_balancing}Let $n,M\in\N$ and let $0\leq c\leq1$.
Let $v_{1},...,v_{n}\in[-c,c]^{M}$ be a tuple of vectors. Then there
exist $\epsilon_{1},...,\epsilon_{n}\in\left\{ \pm1\right\} $ such
that
\[
\left\Vert \sum^{n}_{u=1}\epsilon_{u}v_{u}\right\Vert _{\infty}\leq2cM.
\]
Here $\left\Vert x\right\Vert _{\infty}=\max_{1\leq j\leq M}\left|x_{j}\right|$
for $x\in\mathbb{R}^{M}$.
\end{lem}

\begin{lem}
\label{lem:reduction of trace to U_n}Fix $M\in\N$. Then every element
$g\in G_{n}$ is conjugated to an element $g'\in i_{n}(\U_{n})$,
with $g'=i_{n}(\widetilde{g})$, such that for every $1\leq k\leq M$
\[
\left|\tr(\widetilde{g}^{k})-\frac{1}{2}\tr(g^{k})\right|\leq2M+2.
\]
\end{lem}

\begin{proof}
We prove for $G_{n}=\mathrm{SO}_{2n}$. The other cases are dealt
with in a similar way. Let $T\subseteq\U_{n}$ be the torus of diagonal
matrices as in $\mathsection$\ref{subsec:Irreducible-representations-of}.
Then $i_{n}(T)=T'\hookrightarrow\mathrm{SO}_{2n}$ is a maximal torus
of $\mathrm{SO}_{2n}$. Now let $g\in\mathrm{SO}_{2n}$. Without loss
of generality, we may assume that $g\in T'$, and $g=i_{n}(\widetilde{g})$
for $\widetilde{g}=\mathrm{diag}(e^{i\theta_{1}},...,e^{i\theta_{n}})$.
Note that
\[
\tr(g)=2\mathrm{Re}\tr(\widetilde{g}).
\]
Note that for every $\epsilon_{1},...,\epsilon_{n}\in\left\{ \pm1\right\} $
with $\prod^{n}_{i=1}\epsilon_{i}=1$, $\widetilde{g}=\mathrm{diag}(e^{i\theta_{1}},...,e^{i\theta_{n}})$
is conjugated to $\widehat{g}=\mathrm{diag}(e^{i\epsilon_{1}\theta_{1}},...,e^{i\epsilon_{n}\theta_{n}})$,
under the Weyl group $W(\mathrm{SO}_{2n},T')$ of $\mathrm{SO}_{2n}$.
Moreover, $\mathrm{Im}\left(\tr\left(\widehat{g}^{k}\right)\right)=\sum^{n}_{j=1}\epsilon_{j}\sin(k\theta_{j})$.
Setting $v_{j}:=\left(\sin(\theta_{j}),\sin(2\theta_{j}),...,\sin(M\theta_{j})\right)$
for $j=1,...,n$, and invoking Lemma \ref{lem:vector_balancing},
we find $\epsilon_{1},...,\epsilon_{n}\in\left\{ \pm1\right\} $ such
that 
\begin{equation}
\left|\sum^{n}_{j=1}\epsilon_{j}\sin(k\theta_{j})\right|\leq2\underset{j,k}{\max}\left|\sin(k\theta_{j})\right|\cdot M\leq2M,\text{ for }1\leq k\leq M.\label{concrete error of trace}
\end{equation}
After possibly replacing $\epsilon_{1}$ with $-\epsilon_{1}$ to
make $\prod^{n}_{i=1}\epsilon_{i}=1$ we deduce that $\left|\mathrm{Im}\left(\tr\left(\widehat{g}^{k}\right)\right)\right|\leq2M+2$.
Replacing $\widetilde{g}$ with $\widehat{g}$ concludes the proof. 

For the other classical groups, the argument is essentially the same,
where now the elements $\widetilde{g}=\mathrm{diag}(e^{i\theta_{1}},...,e^{i\theta_{n}})$
and $\widehat{g}=\mathrm{diag}(e^{i\epsilon_{1}\theta_{1}},...,e^{i\epsilon_{n}\theta_{n}})$
have conjugate images under $i_{n}$ for every $\epsilon_{1},...,\epsilon_{n}\in\left\{ \pm1\right\} $,
since the Weyl group of $\mathrm{SO}_{2n+1}$ and $\mathrm{Sp}_{2n}$
is the group of signed permutations. 
\end{proof}

The following will be used in the proof of Theorem \ref{thm:large reps small trace}. 
\begin{cor}
\label{cor:comparing traces}For every $n\geq3$, let $g\in G_{n}$
be an element, and let $0\leq\delta\leq1$ satisfy $\left|\tr(g)\right|=\widetilde{n}(1-\delta)$.
Then $g$ is conjugated to an element $g'\in i_{n}(\U_{n})$, with
$g'=i_{n}(\widetilde{g})$, such that 
\[
\left|\tr(\widetilde{g})\right|\leq\begin{cases}
n(1-\frac{\delta}{4}+\frac{1}{4n}) & \text{if }G_{n}=\mathrm{SO}_{2n+1}\text{ and }\tr(g)<0\\
n(1-\frac{\delta}{4}) & \text{otherwise.}
\end{cases}
\]
\end{cor}

\begin{proof}
Let $g\in G_{n}$. Then $g$ is conjugate to $i_{n}(\widetilde{g})$
with $\widetilde{g}=\mathrm{diag}(e^{i\theta_{1}},\dots,e^{i\theta_{n}})$,
and is also conjugate to $i_{n}(\widehat{g}_{\overrightarrow{\epsilon}})$
with $\widehat{g}_{\overrightarrow{\epsilon}}=\mathrm{diag}(e^{i\epsilon_{1}\theta_{1}},...,e^{i\epsilon_{n}\theta_{n}})$
for every $\overrightarrow{\epsilon}\in\left\{ \pm1\right\} ^{n}$
with $\prod^{n}_{i=1}\epsilon_{i}=1$. Note that 
\[
\left|\mathrm{Re}\tr(\widetilde{g})\right|=\left|\mathrm{Re}\tr(\widehat{g}_{\overrightarrow{\epsilon}})\right|=\frac{1}{2}\left|\tr(g)-\epsilon_{G_{n}}\right|.
\]
Let $S(\overrightarrow{\epsilon}):=\mathrm{Im}\tr(\widehat{g}_{\overrightarrow{\epsilon}})=\sum^{n}_{j=1}\sin(\epsilon_{j}\theta_{j})=\sum^{n}_{j=1}y_{j}$
for $y_{j}:=\epsilon_{j}\sin(\theta_{j})$. Choosing $\overrightarrow{\epsilon}_{0}$
which minimizes $S(\overrightarrow{\epsilon})^{2}$, any change of
sign of a pair $(\epsilon_{0,i},\epsilon_{0,j})$ cannot decrease
$S(\overrightarrow{\epsilon}_{0})^{2}$, so $\left(S(\overrightarrow{\epsilon}_{0})\right)^{2}\leq\left(S(\overrightarrow{\epsilon}_{0})-2(y_{i}+y_{j})\right)^{2}$
for every $i\neq j$. In particular,
\[
S(\overrightarrow{\epsilon}_{0})(y_{i}+y_{j})\leq(y_{i}+y_{j})^{2}\leq y^{2}_{i}+y^{2}_{j}+2y_{i}y_{j}.
\]
Summing over all pairs $(i,j)$ with $i\neq j$ gives:
\begin{align*}
2(n-1)S(\overrightarrow{\epsilon}_{0})^{2} & \leq\sum_{i,j:i\neq j}\left(y^{2}_{i}+y^{2}_{j}+2y_{i}y_{j}\right)\leq2(n-1)\sum^{n}_{i=1}y^{2}_{i}+\sum_{i,j:i\neq j}2y_{i}y_{j}\\
 & \leq2(n-2)\sum^{n}_{i=1}y^{2}_{i}+\sum^{n}_{i,j=1}2y_{i}y_{j}=2(n-2)\sum^{n}_{i=1}y^{2}_{i}+2S(\overrightarrow{\epsilon}_{0})^{2}.
\end{align*}
Since $n\geq3$, this implies $S(\overrightarrow{\epsilon}_{0})^{2}\leq\sum^{n}_{i=1}y^{2}_{i}$.
Combining this with the Cauchy-Schwarz inequality, one has: 
\begin{align*}
\left|\mathrm{Im}\tr(\widehat{g}_{\overrightarrow{\epsilon}_{0}})\right|^{2} & \leq\sum^{n}_{j=1}\sin^{2}(\theta_{j})=n-\sum^{n}_{j=1}\cos^{2}(\theta_{j})\leq n-\frac{1}{n}\left(\sum^{n}_{j=1}\cos(\theta_{j})\right)^{2}\\
 & =n-\frac{\left|\mathrm{Re}\tr(\widetilde{g})\right|^{2}}{n}=n-\frac{\left|\mathrm{Re}\tr(\widehat{g}_{\overrightarrow{\epsilon}_{0}})\right|^{2}}{n}.
\end{align*}
Hence, 
\begin{align*}
\left|\tr(\widehat{g}_{\overrightarrow{\epsilon}_{0}})\right|^{2} & =\left|\mathrm{Im}\tr(\widehat{g}_{\overrightarrow{\epsilon}_{0}})\right|^{2}+\left|\mathrm{Re}\tr(\widehat{g}_{\overrightarrow{\epsilon}_{0}})\right|^{2}\\
 & \leq n+(1-\frac{1}{n})\left|\mathrm{Re}\tr(\widetilde{g})\right|^{2}=n+\frac{1}{4}(1-\frac{1}{n})\left|\tr(g)-\epsilon_{G_{n}}\right|^{2}.
\end{align*}
If $G_{n}\in\left\{ \mathrm{SO}_{2n},\mathrm{Sp}_{2n}\right\} $ then
$\epsilon_{G_{n}}=0$ and $\left|\tr(\widehat{g}_{\overrightarrow{\epsilon}_{0}})\right|^{2}\leq n+(n^{2}-n)(1-\delta)^{2}\leq n^{2}(1-\frac{\delta}{4})^{2}$.
Now suppose $G_{n}=\mathrm{SO}_{2n+1}$, so $\epsilon_{G_{n}}=1$.
If $\tr(g)\geq1$, then $\left|\tr(g)-1\right|=(2n+1)(1-\delta)-1=2n(1-\delta)-\delta\leq2n(1-\delta)$,
and the preceding argument gives $\left|\tr(\widehat{g}_{\overrightarrow{\epsilon}_{0}})\right|\leq n(1-\frac{\delta}{4})$.
If $0\leq\tr(g)\leq1$ then $\left|\tr(g)-1\right|\leq1$, so $\left|\tr(\widehat{g}_{\overrightarrow{\epsilon}_{0}})\right|^{2}\leq n+\frac{1}{4}\leq n^{2}(1-\frac{\delta}{4})^{2}$.
If $\tr(g)<0$ then $\left|\tr(g)-1\right|=(2n+1)(1-\delta)+1,$ and,
using $\delta\geq\frac{2}{2n+1}$ (since every odd-dimensional special
orthogonal matrix has an eigenvalue equal to 1), simplifying gives
$\left|\tr(\widehat{g}_{\overrightarrow{\epsilon}_{0}})\right|\leq n(1-\frac{\delta}{4}+\frac{1}{4n})$.
\end{proof}

We now turn to Items (2) and (3). Specializing the branching rules
in Theorem \ref{thm:branching from G_n to U_n} to the case of hook
representations yields:
\begin{lem}
\label{lem:branching of hooks to U_n}For every $n\geq2$, every $a\in\Z_{\geq0}$
and $0\leq b<n$ we have:
\[
s_{(a|b),G_{n}}|_{\U_{n}}=\sum_{\mu,\nu:\ell(\mu)+\ell(\nu)\leq n}m^{(a|b)}_{\mu,\nu}\rho_{[\mu,\nu],\U_{n}},
\]
where $0\leq m^{(a|b)}_{\mu,\nu}\leq4$, $m^{(a|b)}_{\mu,\nu}=0$
unless each of $\mu,\nu$ is either the empty partition or a hook
partition. In particular, 
\[
\sum_{\mu,\nu:\ell(\mu)+\ell(\nu)\leq n}m^{(a|b)}_{\mu,\nu}\leq4\left((a+1)(b+1)+1\right)^{2}\leq16(a+1)^{2}(b+1)^{2}.
\]
\end{lem}

\begin{proof}
Let $\lambda=(a|b)$. By Theorem \ref{thm:branching from G_n to U_n},
the multiplicities in $\rho_{(a|b),G_{n}}|_{\U_{n}}$ satisfy
\[
m^{(a|b)}_{\mu,\nu}\le\sum_{\xi,\eta}N^{\lambda}_{\xi,\eta}N^{\eta}_{\mu,\nu}\tag{\ensuremath{\star}}
\]
For $\mathrm{SO}_{2n+1}$, this is an equality. For $\mathrm{SO}_{2n}$
and $\mathrm{Sp}_{2n}$, the branching formula restricts $\xi$ to
partitions with even rows or even columns. When $G_{n}=\mathrm{SO}_{2n}$
and $b=n-1$, we apply the branching formula to $\rho_{\lambda^{-},\mathrm{SO}_{2n}}+\rho_{\lambda^{+},\mathrm{SO}_{2n}}$.
Since $\rho_{\lambda,\mathrm{SO}_{2n}}=\rho_{\lambda^{+},\mathrm{SO}_{2n}}$
is embedded inside, $(\star)$ still holds. 

A summand $N^{\lambda}_{\xi,\eta}N^{\eta}_{\mu,\nu}$ in $(\star)$
is zero, unless both $\mu,\nu\subseteq\eta\subseteq\lambda$ and $\xi\subseteq\lambda$.
In particular, all four partitions are hooks or empty. For nonempty
hooks, by the definition of the Littlewood\textendash Richardson coefficients
(see Definition \ref{def:=00005Cmu extansion of a Young diagram})
one has
\[
N^{(a|b)}_{(c|d),(e|f)}=\begin{cases}
1 & (a,b)=(c+e+1,d+f)\text{ or }(a,b)=(c+e,d+f+1),\\
0 & \text{otherwise}.
\end{cases}\tag{\ensuremath{\star}\ensuremath{\star}}
\]
For fixed nonempty pair $(\mu,\nu)$, $(\star\star)$ permits at most
two hook partitions $\eta$, and for each $\eta$, there are at most
two partitions $\xi$ with $N^{\lambda}_{\xi,\eta}\neq0$, so $m^{(a|b)}_{\mu,\nu}\le4$.
If one of $\mu,\nu$ is empty, there is only one possible $\eta$,
so the same bound holds.
\end{proof}

Note that if $\mu=(c|d)$ and $\nu=(c'|d')$ are nonempty hooks with
$\ell(\mu)+\ell(\nu)\leq n$, then by rational Giambelli's formula
(see Theorem \ref{thm:generalized Giambelli}):
\begin{equation}
\rho_{[\mu,\nu],\U_{n}}(g)=\rho_{[(c|d),(c'|d')],\U_{n}}(g)=\overline{s_{(c'|d'),\U_{n}}(g)}s_{(c|d),\U_{n}}(g)-s_{(c|n-1-d'),\U_{n}}(g)\overline{s_{(c'|n-1-d),\U_{n}}(g)}.\label{eq:rational Giambelli for hooks}
\end{equation}
For these two nonempty hooks, applying Lemma \ref{lem:bound on hooks of compact Lie groups}
to (\ref{eq:rational Giambelli for hooks}) yields: 
\begin{equation}
\frac{1}{m_{\mu}+m_{\nu}}s_{(c'|d'),\U_{n}}(1)s_{(c|d),\U_{n}}(1)\leq\rho_{[\mu,\nu],\U_{n}}(1)\leq s_{(c'|d'),\U_{n}}(1)s_{(c|d),\U_{n}}(1),\label{eq:estimates of rational hooks}
\end{equation}
where $m_{\mu}:=c+\min\left\{ n-d-1,d+1\right\} $ and $m_{\nu}:=c'+\min\left\{ n-d'-1,d'+1\right\} $.

We now have all the ingredients to prove Theorems \ref{thm:full bounds for hooks}
and \ref{thm:general bound for hooks for small trace of powers}.
\begin{proof}[Proof of Theorem \ref{thm:full bounds for hooks}]
We take $c_{u}>0$ to be the absolute constant so that (\ref{eq:more explicit character bounds})
holds for $G_{n}=\U_{n}$, and set $c:=\frac{1}{2}c_{u}$. Let $g\in G_{n}$
with $t:=\max\left\{ 1,\left|\tr(g)\right|\right\} \leq c\widetilde{n}$.
By Lemma \ref{lem:reduction of trace to U_n}, $g$ is conjugated
to an element $g'=i_{n}(\widetilde{g})$ for $\widetilde{g}\in\U_{n}$
where
\[
\widetilde{t}:=\max\left\{ 1,\left|\tr(\widetilde{g})\right|\right\} \leq\frac{1}{2}t+4\leq\frac{1}{2}c\widetilde{n}+4\leq c_{u}n,
\]
for $n\gg1$. We further have $\widetilde{t}=\frac{1}{2}t+O(1)$. 

By Lemma \ref{lem:branching of hooks to U_n}, for every $n\geq2$,
every $g\in G_{n}$ , every $a\in\Z_{\geq0}$ and $0\leq b<n$ we
have:
\begin{equation}
s_{(a|b),G_{n}}(g)=\sum_{\mu,\nu:\ell(\mu)+\ell(\nu)\leq n}m^{(a|b)}_{\mu,\nu}\cdot\rho_{[\mu,\nu],\U_{n}}(\widetilde{g}),\label{eq:decomposition}
\end{equation}
and moreover $m^{(a|b)}_{\mu,\nu}\leq4$. By Lemmas \ref{lem:branching of hooks to U_n}
and \ref{lem:bound on hooks of compact Lie groups}, the total multiplicity
in (\ref{eq:decomposition}) is at most $16(a+1)^{2}(b+1)^{2}=s_{(a|b),G_{n}}(1)^{o(1)}$. 

Suppose that $m\geq c'n$ for $c'>0$. Then it is enough to show that
for $t\leq c\widetilde{n}$, $\left|\rho_{(a|b),G_{n}}(g)\right|\leq\rho_{(a|b),G_{n}}(1)^{1-c''}$
for some constant $c''>0$ depending on $c',c$. Hence, it is enough
to show that $\left|\rho_{[\mu,\nu],\U_{n}}(\widetilde{g})\right|\leq\rho_{[\mu,\nu],\U_{n}}(1)^{1-2c''}$
for every $\mu,\nu$ in (\ref{eq:decomposition}) with $\rho_{[\mu,\nu],\U_{n}}(1)>\rho_{(a|b),G_{n}}(1)^{\frac{1}{2}}$.
By (\ref{eq:estimates of rational hooks}) and the preceding multiplicity
estimate, each product of hook dimensions in (\ref{eq:rational Giambelli for hooks})
is at most $\rho_{[\mu,\nu],\U_{n}}(1)^{1+o(1)}$. If such a product
exceeds $\rho_{[\mu,\nu],\U_{n}}(1)^{\frac{1}{2}}$, its larger factor
exceeds $\rho_{[\mu,\nu],\U_{n}}(1)^{\frac{1}{4}}$, which is exponentially
large in $n$ since $m\geq c'n$. Applying Proposition \ref{prop:proof for high symmetric}
for some $\epsilon=\epsilon(c')>0$ gives a fixed power saving on
it. Bounding the other factor by its dimension gives the claim.

Suppose now that $m\leq c'n$ for $c'>0$ as small as we wish. By
Lemma \ref{lem:bound on hooks of compact Lie groups}, in particular
$\rho_{(a|b),G_{n}}(1)\geq(\widetilde{n}/m)^{m}\geq e^{Cm}$ for $C$
as large as we wish depending on $c'$.

Suppose $\widetilde{t}>10\sqrt{mn}$. Then in particular, $\widetilde{t}$
is larger than $10\sqrt{m_{\mu}n},10\sqrt{m_{\nu}n}$ and $10m$.
By (\ref{eq:rational Giambelli for hooks}) and the estimates in the
proof of Theorem \ref{thm:full bounds for hooks} for $\U_{n}$:
\begin{align*}
\left|\rho_{[\mu,\nu],\U_{n}}(\widetilde{g})\right| & \leq2e^{5(m_{\mu}+m_{\nu})}(\frac{\widetilde{t}}{m_{\mu}})^{m_{\mu}}(\frac{\widetilde{t}}{m_{\nu}})^{m_{\nu}}\leq e^{7(m_{\mu}+m_{\nu})}(\frac{\widetilde{t}}{m_{\mu}+m_{\nu}})^{m_{\mu}+m_{\nu}}\\
 & \leq e^{7m}{\widetilde{t} \choose m_{\mu}+m_{\nu}}\leq e^{7m}{\widetilde{t} \choose m}.
\end{align*}
By (\ref{eq:decomposition}) and Lemma \ref{lem:branching of hooks to U_n}
we deduce that 
\begin{align}
\left|s_{(a|b),G_{n}}(g)\right| & \leq\sum_{\mu,\nu:\ell(\mu)+\ell(\nu)\leq n}m^{(a|b)}_{\mu,\nu}\cdot e^{7m}{\widetilde{t} \choose m}\leq16m^{4}e^{7m}{\widetilde{t} \choose m}\leq e^{15m}{\widetilde{t} \choose m}\nonumber \\
 & \leq e^{16m}(\frac{\widetilde{t}}{m})^{m}\leq s_{(a|b),G_{n}}(1)^{1-\frac{(\ln\frac{\widetilde{n}}{\widetilde{t}})-16}{\ln\frac{\widetilde{n}}{m}}}\leq s_{(a|b),G_{n}}(1)^{1-\frac{(\ln\frac{\widetilde{n}}{t})-17}{\ln\frac{\widetilde{n}}{m}}},\label{eq:bounds for the interesting case}
\end{align}
as required. Now suppose that $\widetilde{t}\leq10\sqrt{mn}$. Then,
if $\rho_{[\mu,\nu],\U_{n}}(1)>\rho_{(a|b),G_{n}}(1)^{\frac{1}{2}}\geq{n \choose m}^{\frac{1}{2}}$,
then also $m_{\nu}+m_{\mu}\geq\frac{m}{4}$ for $n\gg1$. Hence, by
the proof of Theorem \ref{thm:full bounds for hooks} for $\U_{n}$
and (\ref{eq:rational Giambelli for hooks}), we get
\[
\left|\rho_{[\mu,\nu],\U_{n}}(\widetilde{g})\right|\leq\rho_{[\mu,\nu],\U_{n}}(1)^{1-c''}.
\]
This concludes the proof of Item (1) of Theorem \ref{thm:full bounds for hooks}.

To prove (\ref{eq:cutoff bounds for hooks}), take $c>0$ sufficiently
small and then take $0<\alpha<c''$ sufficiently small. It suffices
to consider $m\leq c'n$ and $\widetilde{t}>10\sqrt{mn}$. By (\ref{eq:bounds for the interesting case}),
we have $\left|s_{(a|b),G_{n}}(g)\right|\leq s_{(a|b),G_{n}}(1)^{1-\frac{(\ln\frac{\widetilde{n}}{t})}{\ln\widetilde{n}}(1+o(1))}$
as long as $m\geq n^{\frac{1}{4}}$. 

Suppose that $m\leq n^{\frac{1}{4}}$. Set $\delta:=\frac{\ln\frac{\widetilde{n}}{t}}{\ln\widetilde{n}}$
and note that $\delta=\frac{(\ln\frac{n}{\widetilde{t}})}{\ln n}(1+o(1))$.
By (\ref{eq:rational Giambelli for hooks}) and by Lemma \ref{lem:bound on hooks of compact Lie groups}:
\begin{align*}
\rho_{[\mu,\nu],\U_{n}}(1) & =s_{(c'|d'),\U_{n}}(1)s_{(c|d),\U_{n}}(1)-s_{(c|n-1-d'),\U_{n}}(1)s_{(c'|n-1-d),\U_{n}}(1)\\
 & =\left(1-O(\frac{m^{2}}{n^{2}})\right)s_{(c'|d'),\U_{n}}(1)s_{(c|d),\U_{n}}(1)=\left(1-O(n^{-1})\right)\rho_{\mu,\U_{n}}(1)\rho_{\nu,\U_{n}}(1).
\end{align*}
By Theorem \ref{thm:full bounds for hooks} for $\U_{n}$:
\[
\left|\rho_{[\mu,\nu],\U_{n}}(\widetilde{g})\right|\leq\left(\rho_{\mu,\U_{n}}(1)\rho_{\nu,\U_{n}}(1)\right)^{1-\delta(1+o(1))}\left(1+O(n^{-1})\right)\leq\left(\rho_{[\mu,\nu],\U_{n}}(1)\right)^{1-\delta(1+o(1))}.
\]
By (\ref{eq:decomposition}), since $\sum_{\mu,\nu:\ell(\mu)+\ell(\nu)\leq n}m^{(a|b)}_{\mu,\nu}\leq\rho_{(a|b),G_{n}}(1)^{o(1)}$
and using Jensen's inequality:
\begin{align*}
\left|\rho_{(a|b),G_{n}}(g)\right| & \leq\sum_{\mu,\nu}m^{(a|b)}_{\mu,\nu}\left(\rho_{[\mu,\nu],\U_{n}}(1)\right)^{1-\delta(1+o(1))}\\
 & \leq\rho_{(a|b),G_{n}}(1)^{\delta o(1)}\left(\sum_{\mu,\nu}m^{(a|b)}_{\mu,\nu}\rho_{[\mu,\nu],\U_{n}}(1)\right)^{1-\delta(1+o(1))}\leq\rho_{(a|b),G_{n}}(1)^{1-\delta(1+o(1))}.
\end{align*}
This concludes the proof. 
\end{proof}

\begin{proof}[Proof of Theorem \ref{thm:general bound for hooks for small trace of powers}]
Let $0<\epsilon<1$, and let $M(\frac{\epsilon}{4})$ be the one
given by the proof of Theorem \ref{thm:general bound for hooks for small trace of powers}
for $G_{n}=\U_{n}$. Let $g\in G_{n}$ such that $\left|\tr(g^{k})\right|<\widetilde{n}^{\epsilon/128}$
for every $1\leq k\leq M(\frac{\epsilon}{4})$. By Lemma \ref{lem:reduction of trace to U_n},
$g\in G_{n}$ is conjugated to an element $g'=i_{n}(\widetilde{g})$
for $\widetilde{g}\in\U_{n}$ where 
\[
\left|\tr(\widetilde{g}^{k})\right|=\frac{1}{2}\left|\tr(g^{k})\right|+O_{\epsilon}(1)<n^{\epsilon/64},
\]
for $n\gg_{\epsilon}1$. By Lemma \ref{lem:branching of hooks to U_n},
by (\ref{eq:rational Giambelli for hooks}) by Theorem \ref{thm:Main theorem estimates for symmetric},
for every $n\gg_{\epsilon}1$ , every $a\in\Z_{\geq0}$ and $0\leq b<n$,
\begin{align*}
 & \left|\rho_{(a|b),G_{n}}(g)\right|\leq\sum_{\mu,\nu:\ell(\mu)+\ell(\nu)\leq n}m^{(a|b)}_{\mu,\nu}\cdot\left|\rho_{[\mu,\nu],\U_{n}}(\widetilde{g})\right|\leq\sum_{\mu,\nu:\ell(\mu)+\ell(\nu)\leq n}m^{(a|b)}_{\mu,\nu}\cdot2\left(\rho_{\nu,\U_{n}}(1)\rho_{\mu,\U_{n}}(1)\right)^{\frac{\epsilon}{4}}\\
\leq & 2\sum_{\mu,\nu:\ell(\mu)+\ell(\nu)\leq n}m^{(a|b)}_{\mu,\nu}\cdot\left(\rho_{[\mu,\nu],\U_{n}}(1)\right)^{\frac{\epsilon}{2}}\leq\rho_{(a|b),G_{n}}(1)^{\frac{\epsilon}{2}}\sum_{\mu,\nu:\ell(\mu)+\ell(\nu)\leq n}2m^{(a|b)}_{\mu,\nu}
\end{align*}
By Lemma \ref{lem:branching of hooks to U_n} and Lemma \ref{lem:bound on hooks of compact Lie groups},
the number of summands, including multiplicities, is at most $16(a+1)^{2}(b+1)^{2}=\rho_{(a|b),G_{n}}(1)^{o(1)}$,
so $\left|\rho_{(a|b),G_{n}}(g)\right|\leq\rho_{(a|b),G_{n}}(1)^{\epsilon}$,
for $n\gg_{\epsilon}1$, as required.
\end{proof}

Finally, we conclude the section with character estimates for low
dimensional representations, generalizing (\ref{eq:estimates for polynomial characters})
to $G_{n}$ (and non-polynomial representations of $\U_{n}$).
\begin{lem}
\label{lem:characters with few boxes}Let $n\gg1$ and let $\lambda=(\lambda_{1},\ldots,\lambda_{n})\in\Lambda_{G_{n}}$.
If $G_{n}=\U_{n}$, assume that $\lambda_{\lfloor\frac{n}{2}\rfloor+1}=0$
and let $\lambda_{-}$ and $\lambda_{+}$ be the partitions such that
$\ell(\lambda_{-})+\ell(\lambda_{+})\leq n$ and $\rho_{\lambda,\U_{n}}=\rho_{[\lambda_{-},\lambda_{+}],\U_{n}}$
as in Definition \ref{def:breaking rational representations in two parts}.
If $G_{n}\neq\U_{n}$, assume that $\lambda_{n}=0$. Let $M$ be the
total number of boxes, namely $M=\left|\lambda_{-}\right|+\left|\lambda_{+}\right|$
for $G_{n}=\U_{n}$ and $M=\left|\lambda\right|$ for $G_{n}\neq\U_{n}$.
If $M<n^{\frac{1}{100}}$, then for every $g\in G_{n}$ with $t:=\left|\tr(g)\right|>n^{\frac{8}{9}}$,
one has 
\begin{equation}
1-n^{-\frac{1}{6}}\leq\frac{\left|\rho_{\lambda,G_{n}}(g)\right|}{\left(\frac{t}{\widetilde{n}}\right)^{M}\rho_{\lambda,G_{n}}(1)}\leq1+n^{-\frac{1}{6}}.\label{eq:concrete character estimate for low dimensional characters}
\end{equation}
\end{lem}

\begin{proof}
We may assume $M\geq1$. We first assume that $G_{n}=\U_{n}$, and
prove (\ref{eq:concrete character estimate for low dimensional characters})
in the larger range $t>n^{\frac{7}{8}}$ by induction on $M$. Suppose
that for every pair of partitions $\mu,\nu$ with $m=\left|\mu\right|+\left|\nu\right|<M$
we have 
\[
\left|\frac{\left|\rho_{[\mu,\nu],\U_{n}}(g)\right|}{\left(\frac{t}{n}\right)^{m}\rho_{[\mu,\nu],\U_{n}}(1)}-1\right|\leq n^{-\frac{1}{6}}.
\]
 Since $\frac{M\sqrt{n}}{t}\leq n^{-\frac{1}{4}}$, Remark \ref{rem:polynomial representations character estimate}
gives 
\begin{equation}
\rho_{\lambda_{\pm},\U_{n}}(g)=(1+O(n^{-\frac{1}{4}}))\left(\frac{\tr(g)}{n}\right)^{\left|\lambda_{\pm}\right|}\rho_{\lambda_{\pm},\U_{n}}(1).\label{eq:estimates for polynomial}
\end{equation}
By \cite[Main Theorem, 2.1.1]{HTW05}, we have 
\begin{equation}
\rho_{\lambda,\U_{n}}=\rho_{\lambda_{-},\U_{n}}\otimes\rho^{\vee}_{\lambda_{+},\U_{n}}-\sum_{j\geq1}\sum_{\mu,\nu:\left|\mu\right|+\left|\nu\right|=M-2j}\sum_{\eta\vdash j}N^{\lambda_{-}}_{\mu,\eta}N^{\lambda_{+}}_{\nu,\eta}\rho_{[\mu,\nu],\U_{n}}.\label{eq:branching for non-polynomial}
\end{equation}

By Lemma \ref{lem:dimension of rational chacters in terms of hooks},
since $\rho_{\lambda,\U_{n}}(1)\leq n^{M}$ and $\frac{(M\log_{2}n)^{\frac{3}{2}}}{n}=o(n^{-\frac{1}{2}})$,
\begin{align}
 & \rho_{\lambda_{-},\U_{n}}(1)\rho_{\lambda_{+},\U_{n}}(1)-\rho_{\lambda,\U_{n}}(1)\leq\rho_{\lambda,\U_{n}}(1)(\rho_{\lambda,\U_{n}}(1)^{\frac{700\sqrt{\log_{2}\rho_{\lambda,\U_{n}}(1)}}{n}}-1)\nonumber \\
\leq & \rho_{\lambda,\U_{n}}(1)(n^{\frac{700M^{\frac{3}{2}}\sqrt{\log_{2}n}}{n}}-1)\leq\rho_{\lambda,\U_{n}}(1)(e^{\frac{700(M\log_{2}n)^{\frac{3}{2}}}{n}}-1)\leq n^{-\frac{1}{2}}\rho_{\lambda,\U_{n}}(1).\label{eq:estimates for rational representations}
\end{align}
Every summand $\rho_{[\mu,\nu],\U_{n}}$ in (\ref{eq:branching for non-polynomial})
for $j=1$ (i.e.~$\left|\mu\right|+\left|\nu\right|=M-2$) is obtained
by deleting one box from each of $\lambda_{-}$ and $\lambda_{+}$.
In particular, (\ref{eq:estimates for rational representations})
implies that $\rho_{[\mu,\nu],\U_{n}}(1)\leq n^{-\frac{1}{2}}\rho_{\lambda,\U_{n}}(1)$.
Repeating $j$ times, we deduce that if $N^{\lambda_{-}}_{\mu,\eta}N^{\lambda_{+}}_{\nu,\eta}\neq0$
and $\eta\vdash j$, and $\left|\mu\right|+\left|\nu\right|=M-2j$,
then: 
\[
\rho_{[\mu,\nu],\U_{n}}(1)\leq n^{-\frac{j}{2}}\rho_{\lambda,\U_{n}}(1).
\]
For each fixed $j$, there are at most $M^{j}$ options for deleting
$j$ boxes from $\lambda_{+}$, and similarly from $\lambda_{-}$.
So there are at most $M^{2j}$ options for $\mu,\nu$. For each fixed
$\mu,\nu$, we have $N^{\lambda_{-}}_{\mu,\eta},N^{\lambda_{+}}_{\nu,\eta}\leq\chi_{\eta}(1)$.
Therefore, 
\[
\sum_{\mu,\nu:\left|\mu\right|+\left|\nu\right|=M-2j}\sum_{\eta\vdash j}N^{\lambda_{-}}_{\mu,\eta}N^{\lambda_{+}}_{\nu,\eta}\leq M^{2j}\sum_{\eta\vdash j}\chi_{\eta}(1)^{2}=M^{2j}j!\leq M^{4j}.
\]
By the induction hypothesis and the bound $M^{4}n^{-\frac{1}{2}}\left(\frac{n}{t}\right)^{2}\leq n^{-\frac{21}{100}}\leq n^{-\frac{1}{5}}$,
we obtain
\begin{align*}
 & \left|\rho_{\lambda,\U_{n}}(g)-\rho_{\lambda_{-},\U_{n}}(g)\overline{\rho_{\lambda_{+},\U_{n}}(g)}\right|\leq(1+n^{-\frac{1}{6}})\sum^{\left\lfloor \frac{M}{2}\right\rfloor }_{j=1}\left(\frac{t}{n}\right)^{M-2j}n^{-\frac{j}{2}}\sum_{\mu,\nu:\left|\mu\right|+\left|\nu\right|=M-2j}\sum_{\eta\vdash j}N^{\lambda_{-}}_{\mu,\eta}N^{\lambda_{+}}_{\nu,\eta}\rho_{\lambda,\U_{n}}(1)\\
\leq & \left(\frac{t}{n}\right)^{M}\cdot2\sum^{\lfloor\frac{M}{2}\rfloor}_{j=1}\left(M^{4}n^{-\frac{1}{2}}\left(\frac{n}{t}\right)^{2}\right)^{j}\rho_{\lambda,\U_{n}}(1)\leq\left(\frac{t}{n}\right)^{M}\rho_{\lambda,\U_{n}}(1)\cdot2\sum_{j\geq1}n^{-\frac{j}{5}}=\left(\frac{t}{n}\right)^{M}\rho_{\lambda,\U_{n}}(1)\cdot O(n^{-\frac{1}{5}}).
\end{align*}
By (\ref{eq:estimates for polynomial}) and (\ref{eq:estimates for rational representations}),
we have
\[
\rho_{\lambda_{-},\U_{n}}(g)\overline{\rho_{\lambda_{+},\U_{n}}(g)}=\left(\frac{\tr(g)}{n}\right)^{\left|\lambda_{-}\right|}\left(\frac{\overline{\tr(g)}}{n}\right)^{\left|\lambda_{+}\right|}\rho_{\lambda,\U_{n}}(1)\bigl(1+O(n^{-\frac{1}{4}})\bigr).
\]
The product of the two trace factors has absolute value $\left(\frac{t}{n}\right)^{M}$.
Thus the preceding error bound gives
\begin{equation}
\rho_{\lambda,\U_{n}}(g)=\left(\frac{\tr(g)}{n}\right)^{\left|\lambda_{-}\right|}\left(\frac{\overline{\tr(g)}}{n}\right)^{\left|\lambda_{+}\right|}\rho_{\lambda,\U_{n}}(1)\bigl(1+O(n^{-\frac{1}{5}})\bigr).\label{eq:unitary character with trace phase}
\end{equation}
Taking absolute values proves (\ref{eq:concrete character estimate for low dimensional characters}). 

Suppose now that $G_{n}\neq\U_{n}$. By Lemma \ref{lem:reduction of trace to U_n},
we may conjugate $g$ so that $g=i_{n}(\widetilde{g})$, and $\operatorname{tr}(\widetilde{g})=\frac{1}{2}\operatorname{tr}(g)+O(1)$.
In particular, if $\left|\operatorname{tr}(g)\right|\geq n^{\frac{8}{9}}$
then $\left|\operatorname{tr}(\widetilde{g})\right|\geq n^{\frac{7}{8}}$
for $n\gg1$. By (\ref{eq:Koike formula}),
\begin{equation}
\rho_{\lambda,G_{n}}(g)=\rho_{\lambda,G_{n}}|_{\U_{n}}(\widetilde{g})=\sum_{\mu,\nu}N^{\lambda}_{\mu,\nu}\rho_{[\mu,\nu],\U_{n}}(\widetilde{g})+\sum^{M-1}_{j=0}\sum_{\xi,\eta:\left|\xi\right|=M-j,\left|\eta\right|=j}N^{\lambda}_{\xi,\eta}\sum_{\mu,\nu}N^{\eta}_{\mu,\nu}\rho_{[\mu,\nu],\U_{n}}(\widetilde{g}),\label{eq:branching rule}
\end{equation}
Here $\xi$ and $\eta$ are as in (\ref{eq:Koike formula}). We first
show that the dimension of the top layer is the dominant term. Concretely,
by (\ref{eq:dimension formula for very small polynomial representations}),
we have $\rho_{\mu,\U_{n}}(1)=\chi_{\mu}(1)\frac{n^{\left|\mu\right|}}{\left|\mu\right|!}(1\pm n^{-\frac{1}{3}})$,
and $\rho_{\nu,\U_{n}}(1)=\chi_{\nu}(1)\frac{n^{\left|\nu\right|}}{\left|\nu\right|!}(1\pm n^{-\frac{1}{3}})$.
By (\ref{eq:estimates for rational representations}), we deduce that
\[
\rho_{[\mu,\nu],\U_{n}}(1)=\frac{\chi_{\mu}(1)\chi_{\nu}(1)n^{\left|\mu\right|+\left|\nu\right|}}{\left|\mu\right|!\left|\nu\right|!}(1+O(n^{-\frac{1}{3}})).
\]
The branching rules from $S_{M}$ to $S_{j'}\times S_{M-j'}$ are
given by $\chi_{\lambda}|_{S_{j'}\times S_{M-j'}}=\sum_{\mu\vdash j',\nu\vdash M-j'}N^{\lambda}_{\mu,\nu}\chi_{\mu}\boxtimes\chi_{\nu}$
(see e.g.~\cite{FH91}). We deduce that:
\begin{align}
\sum_{\mu,\nu}N^{\lambda}_{\mu,\nu}\rho_{[\mu,\nu],\U_{n}}(1) & =\bigl(1+O(n^{-\frac{1}{3}})\bigr)\sum^{M}_{j'=0}\frac{n^{M}}{j'!(M-j')!}\sum_{\substack{\mu\vdash j'\\
\nu\vdash M-j'
}
}N^{\lambda}_{\mu,\nu}\chi_{\mu}(1)\chi_{\nu}(1)\nonumber \\
 & =\bigl(1+O(n^{-\frac{1}{3}})\bigr)\frac{n^{M}}{M!}\sum^{M}_{j'=0}\binom{M}{j'}\chi_{\lambda}(1)=\bigl(1+O(n^{-\frac{1}{3}})\bigr)\frac{(2n)^{M}}{M!}\chi_{\lambda}(1).\label{eq:dominant term}
\end{align}
For each $0\leq j<M$, applying the same calculation to $\eta\vdash j$
gives 
\begin{align}
 & \sum^{M-1}_{j=0}\sum_{\substack{\left|\xi\right|=M-j\\
\left|\eta\right|=j
}
}N^{\lambda}_{\xi,\eta}\sum_{\mu,\nu}N^{\eta}_{\mu,\nu}\rho_{[\mu,\nu],\mathrm{U}_{n}}(1)\leq\bigl(1+O(n^{-\frac{1}{3}})\bigr)\sum^{M-1}_{j=0}\frac{n^{j}}{j!}\sum_{\substack{\left|\xi\right|=M-j\\
\left|\eta\right|=j
}
}N^{\lambda}_{\xi,\eta}\sum^{j}_{j'=0}{j \choose j'}\chi_{\eta}(1)\nonumber \\
\leq & \sum^{M-1}_{j=0}\frac{n^{j}2^{j+1}}{j!}\sum_{\xi,\eta:\left|\xi\right|=M-j,\left|\eta\right|=j}N^{\lambda}_{\xi,\eta}\chi_{\eta}(1)\chi_{\xi}(1)\leq\sum^{M-1}_{j=0}n^{j}\frac{2^{j+1}}{j!}\chi_{\lambda}(1)\leq\frac{n^{M-1}2^{M+1}}{(M-1)!}\chi_{\lambda}(1).\label{eq:non-dominant}
\end{align}
Combining (\ref{eq:dominant term}) and (\ref{eq:non-dominant}),
we deduce
\[
\rho_{\lambda,G_{n}}(1)=(1+O(n^{-\frac{1}{3}}))\frac{(2n)^{M}}{M!}\chi_{\lambda}(1)=(1+O(n^{-\frac{1}{3}}))\sum_{\mu,\nu}N^{\lambda}_{\mu,\nu}\rho_{[\mu,\nu],\U_{n}}(1)
\]
Since $\left|\tr(\widetilde{g})\right|>n^{\frac{7}{8}}$, we may apply
(\ref{eq:unitary character with trace phase}) to each $\mu$ and
$\nu$ with~$j=\left|\mu\right|+\left|\nu\right|$ and get:
\begin{align}
\frac{\rho_{[\mu,\nu],\U_{n}}(\widetilde{g})}{\rho_{[\mu,\nu],\U_{n}}(1)} & =\left(\frac{\tr(\widetilde{g})}{n}\right)^{\left|\mu\right|}\left(\frac{\overline{\tr(\widetilde{g})}}{n}\right)^{\left|\nu\right|}\bigl(1+O(n^{-\frac{1}{5}})\bigr)\nonumber \\
 & =\left(\frac{\tr(g)}{2n}\right)^{j}\bigl(1+O(n^{-\frac{1}{5}})\bigr).\label{eq:estimates for each summand}
\end{align}
Here we used that $\tr(g)$ is real and that the relative error in
the product of the $j$ trace factors is $O(\frac{j}{t})=o(n^{-\frac{1}{5}})$.
Plugging (\ref{eq:estimates for each summand}) in the non-dominant
term (\ref{eq:branching rule}) gives:
\begin{align*}
 & \left|\sum^{M-1}_{j=0}\sum_{\xi,\eta:\left|\xi\right|=M-j,\left|\eta\right|=j}N^{\lambda}_{\xi,\eta}\sum_{\mu,\nu}N^{\eta}_{\mu,\nu}\rho_{[\mu,\nu],\U_{n}}(\widetilde{g})\right|\leq2\sum^{M-1}_{j=0}n^{j}\frac{2^{j+1}}{j!}\left(\frac{t}{2n}\right)^{j}\chi_{\lambda}(1)\\
\leq & 4\chi_{\lambda}(1)\sum^{M-1}_{j=0}\frac{t^{j}}{j!}\leq\frac{4t^{M}}{M!}\chi_{\lambda}(1)\sum^{M-1}_{j=0}\left(\frac{M}{t}\right)^{M-j}\leq2n^{-\frac{1}{4}}\frac{t^{M}}{M!}\chi_{\lambda}(1)\leq O(n^{-\frac{1}{4}})\left(\frac{t}{2n}\right)^{M}\rho_{\lambda,G_{n}}(1).
\end{align*}
Using (\ref{eq:estimates for each summand}) for the top layer as
well, we conclude the proof, 
\[
\frac{\left|\rho_{\lambda,G_{n}}(g)\right|}{(\frac{t}{\widetilde{n}})^{M}\rho_{\lambda,G_{n}}(1)}=1+O(n^{-\frac{1}{5}})\leq1+n^{-\frac{1}{6}}\text{ for }n\gg1.\qedhere
\]
\end{proof}

\section{\label{sec:Reduction-to-hook}Reduction to hook representations via
Giambelli's identity}

Giambelli's identity expresses irreducible characters of $G_{n}$
as the determinant of a matrix whose entries are hook characters.
This allows us to reduce the problem of obtaining character estimates
for $\rho\in\Irr(G_{n})$ to obtaining character estimates for hook
representations, which were established in Section \ref{sec:Character-estimates-for_symmetric}
(Theorem \ref{thm:full bounds for hooks}). 

We first state Giambelli's identity. Since this formula is expressed
for $\Irr(\mathrm{O}_{\widetilde{n}})$ rather than of $\Irr(\mathrm{SO}_{\widetilde{n}})$,
a mild adaptation is needed in the even orthogonal case. If $G_{n}=\mathrm{SO}_{2n}$,
let $\tau$ be the (outer) automorphism of $\mathrm{SO}_{2n}$ (see
Remark \ref{rem:almost everything is polynomial}(2)). If $\lambda=(\lambda_{1},\dots,\lambda_{n})\in\Lambda_{\mathrm{SO}_{2n}}$
is a partition, set $\widehat{\rho}_{\lambda,\mathrm{SO}_{2n}}:=\rho_{\lambda,\mathrm{SO}_{2n}}$
if $\lambda_{n}=0$ and $\widehat{\rho}_{\lambda,\mathrm{SO}_{2n}}:=\rho_{\lambda,\mathrm{SO}_{2n}}+\rho^{\tau}_{\lambda,\mathrm{SO}_{2n}}$
if $\lambda_{n}>0$. Then $\widehat{\rho}_{\lambda,\mathrm{SO}_{2n}}$
extends to an irreducible character of $\mathrm{O}_{2n}$, where in
the latter case $\widehat{\rho}_{\lambda,\mathrm{SO}_{2n}}$ extends
to $\mathrm{Ind}^{\mathrm{O}_{2n}}_{\mathrm{SO}_{2n}}\rho_{\lambda,\mathrm{SO}_{2n}}$.
Every $\rho\in\Irr(\mathrm{O}_{2n})$ is obtained in this way. In
particular, set $\widehat{s}_{(a|b),G_{n}}:=s_{(a|b),\mathrm{SO}_{2n}}$
if $b<n-1$ and $\widehat{s}_{(a|b),G_{n}}:=s_{(a|b),\mathrm{SO}_{2n}}+s^{\tau}_{(a|b),\mathrm{SO}_{2n}}$
otherwise. 
\begin{thm}[{Giambelli's identity, \cite[I.3, p.47]{Mac95}, \cite[Eq. 24.47]{FH91},\cite{AJK73}}]
\label{thm:Giambelli}For every $n\in\N$, every $G_{n}\in\left\{ \U_{n},\mathrm{SO}_{2n+1},\mathrm{Sp}_{2n}\right\} $,
$a_{1},...,a_{r},b_{1},...,b_{r}\in\Z_{\geq0}$ with $a_{1}>...>a_{r}$
and $n>b_{1}>...>b_{r}$, and every $g\in G_{n}$, we have: 
\begin{equation}
\rho_{(\overrightarrow{a}|\overrightarrow{b}),G_{n}}(g)=\det\left(s_{(a_{i}|b_{j}),G_{n}}(g)\right)_{1\leq i,j\leq r}.\label{eq:Giambelli}
\end{equation}
If $G_{n}=\mathrm{SO}_{2n}$ one has: 
\begin{equation}
\widehat{\rho}_{(\overrightarrow{a}|\overrightarrow{b}),\mathrm{SO}_{2n}}(g)=\det\left(\hat{s}_{(a_{i}|b_{j}),\mathrm{SO}_{2n}}(g)\right)_{1\leq i,j\leq r}.\label{eq:Giambelli for SO_2n expecsional case}
\end{equation}
\end{thm}

\begin{rem}
\label{rem:exceptional case}Note that the proofs of Theorems \ref{thm:full bounds for hooks}
and \ref{thm:general bound for hooks for small trace of powers} also
give the stated estimates for the non-irreducible character $\hat{s}_{(a|n-1),\mathrm{SO}_{2n}}(g)$
for every $a\in\Z_{\geq0}$, after decreasing $c$ if necessary. 
\end{rem}

For $G_{n}\in\left\{ \mathrm{SO}_{2n},\mathrm{SO}_{2n+1},\mathrm{Sp}_{2n}\right\} $,
each of the product of hook characters appearing in Giambelli's identity
for $\rho_{\lambda,G_{n}}$ is of smaller or comparable dimension
to $\rho_{\lambda,G_{n}}$. For $\U_{n}$, however, it is not always
the case, and we need to work with a slightly more general version
of Giambelli's identity for rational Schur polynomials, which is stated
in \cite[Theorem 3.5]{WY05}.
\begin{thm}[{\textbf{Generalized Giambelli's identity}, c.f.~\cite[Theorem 3.5]{WY05}}]
\label{thm:generalized Giambelli}Let $\rho_{\lambda,\U_{n}}\in\Irr(\U_{n})$
be the irreducible character corresponding to a dominant weight $\lambda$
such that $\lambda_{\left\lfloor n/2\right\rfloor +1}=0$. Let $\lambda_{-}$
and $\lambda_{+}$ be the partitions, with $\ell(\lambda_{-}),\ell(\lambda_{+})\leq n/2$,
such that $\rho_{\lambda,\U_{n}}=\rho_{[\lambda_{-},\lambda_{+}],\U_{n}}$
as in Definition \ref{def:breaking rational representations in two parts}.
Write $\lambda_{-}=(\overrightarrow{a}|\overrightarrow{b})$ and $\lambda_{+}=(\overrightarrow{c}|\overrightarrow{d})$
in Frobenius coordinates, where $\lambda_{-}$ consists of $r_{1}$
hooks, and $\lambda_{+}$ consists of $r_{2}$ hooks. Then, for every
$g\in\U_{n}$,
\begin{equation}
\rho_{\lambda,\U_{n}}(g)=\det\left(\begin{array}{cc}
\left(\overline{s_{(c_{r_{2}+1-j}|d_{r_{2}+1-i}),\U_{n}}(g)}\right)_{1\leq i,j\leq r_{2}} & \left(s_{(a_{j}|n-1-d_{r_{2}+1-i}),\U_{n}}(g)\right)_{1\leq i\leq r_{2},1\leq j\leq r_{1}}\\
\left(\overline{s_{(c_{r_{2}+1-j}|n-1-b_{i}),\U_{n}}(g)}\right)_{1\leq i\leq r_{1},1\leq j\leq r_{2}} & \left(s_{(a_{j}|b_{i}),\U_{n}}(g)\right)_{1\leq i,j\leq r_{1}}
\end{array}\right).\label{eq:rational Giambelli}
\end{equation}
\end{thm}

For the proof of the main theorem of this section, we need the following
lemma: 
\begin{lem}
\label{lem:Number of summands in Giambelli}For every $n\in\N$, and
every $\lambda\in\Lambda_{G_{n}}$ the following holds. If $\rho_{\lambda,G_{n}}(1)=2^{M}$
for $0<M<\frac{1}{8}\widetilde{n}^{2}$, the number of summands in
(\ref{eq:Giambelli}), (\ref{eq:Giambelli for SO_2n expecsional case})
and (\ref{eq:rational Giambelli}) is bounded by $2^{\frac{4M}{\ln\widetilde{n}}}$
for $n\gg1$.
\end{lem}

\begin{proof}
If $G_{n}\neq\U_{n}$ and $\lambda$ is a partition with at most $n$
parts, then by Lemma \ref{lem:compare dim in different Lie groups},
$\rho_{\lambda,\U_{\widetilde{n}}}(1)\leq2^{4M}$. By Lemma \ref{lem:lower bound on dimension}
it follows that $r\leq\sqrt{8M}$. Hence, the number of summands in
(\ref{eq:Giambelli}) or (\ref{eq:Giambelli for SO_2n expecsional case})
is bounded by $r!\leq2^{r\log r}<2^{\sqrt{8M}\log M}<2^{M^{\frac{2}{3}}}$.
Similarly, when $G_{n}=\U_{n}$, by Lemma \ref{lem:lower bound on dimension}
and the Weyl dimension formula,
\[
2^{\frac{(r_{1}+r_{2})^{2}}{8}}\leq2^{\frac{r^{2}_{1}+r^{2}_{2}}{4}}\leq\sqrt{\rho_{\lambda_{-},\U_{n}}(1)\cdot\rho_{\lambda_{+},\U_{n}}(1)}\leq\rho_{\lambda,\U_{n}}(1)=2^{M},
\]
so $r_{1}+r_{2}\leq\sqrt{8M}$. Hence, the number of summands in (\ref{eq:rational Giambelli})
is bounded by $(r_{1}+r_{2})!<2^{M^{\frac{2}{3}}}$.

If $M\geq\widetilde{n}^{\frac{1}{4}}$ then $M^{\frac{2}{3}}\leq\frac{4M}{\ln\widetilde{n}}$
for $\widetilde{n}\gg1$. Suppose $M\leq\widetilde{n}^{\frac{1}{4}}$.
If $m$ is the total number of boxes in $\lambda$ for $G_{n}\neq\U_{n}$
and $\lambda_{-}$ and $\lambda_{+}$ for $\U_{n}$, then $2^{M}\geq(\sqrt{\widetilde{n}})^{m}$
so $M\geq\frac{m}{2}\log\widetilde{n}\geq\frac{m}{4}\ln\widetilde{n}$.
Hence, the number of summands is bounded by $r^{r}\leq2^{r\log r}\leq2^{m}\leq2^{\frac{4M}{\ln\widetilde{n}}}$,
as required. 
\end{proof}

We now use Theorem \ref{thm:full bounds for hooks} to obtain character
estimates for every $\rho\in\Irr(G_{n})$ of dimension less than $2^{d'n^{2}}$.
The strategy is to express $\rho$ as a signed sum of products of
hook characters and their duals, using the above Giambelli formulas.
We apply the theorem to each factor and use Lemma \ref{lem:Number of summands in Giambelli}
to bound the number of summands. Together with the dimension estimates
in $\mathsection$\ref{sec:Some-estimates-of}, this proves the first
assertion below. The same argument proves the second assertion when
$\rho(1)>2^{\widetilde{n}^{\frac{1}{100}}}$. For the remaining representations,
we invoke Lemma \ref{lem:characters with few boxes}.
\begin{prop}
\label{prop:character bounds for representations}There exists an
absolute constant $\epsilon_{0}>0$ such that for every $0<\epsilon<\epsilon_{0}$,
the following holds. There exist $c,d'>0$, depending on $\epsilon$,
such that for every $n\gg_{\epsilon}1$, every $g\in G_{n}$ with
$t:=\max\left\{ 1,\left|\tr(g)\right|\right\} <cn$, and every $\rho\in\Irr(G_{n})$
of dimension $<2^{d'n^{2}}$, one has
\[
\left|\rho(g)\right|\leq\rho(1)^{1-\min\left\{ c,\frac{\ln\frac{\widetilde{n}}{t}}{(1+\epsilon)\ln\frac{\widetilde{n}}{\sqrt{\log\rho(1)}}}\right\} }.
\]
Moreover, there exists an absolute constant $\alpha>0$ such that
for every $\widetilde{n}^{1-\alpha}<t\leq c\widetilde{n}$ one has:
\[
\left|\rho(g)\right|\leq\rho(1)^{1-\min\left\{ \frac{\ln\frac{\widetilde{n}}{t}}{\ln\widetilde{n}}(1+o(1)),c\right\} }.
\]
\end{prop}

\begin{proof}
Let $\rho_{\lambda,G_{n}}\in\Irr(G_{n})$ with $\rho_{\lambda,G_{n}}(1)=2^{M}$,
where $0<M<d'n^{2}$. We first assume that $\lambda_{n}=0$ if $G_{n}=\mathrm{SO}_{2n}$.
For $\U_{n}$, we tensor by a power of the determinant so that $\lambda_{\lfloor\frac{n}{2}\rfloor+1}=0$,
and write $\rho_{\lambda,G_{n}}=\rho_{[\lambda_{-},\lambda_{+}],\U_{n}}$,
where each of $\lambda_{-},\lambda_{+}$ has at most $\frac{n}{2}$
rows. Let $r':=r$ if $G_{n}\neq\U_{n}$ or $r':=r_{1}+r_{2}$ if
$G_{n}=\U_{n}$. Write $A=(A_{ij})$ for the $r'\times r'$-matrix
given in (\ref{eq:Giambelli}) or (\ref{eq:Giambelli for SO_2n expecsional case})
or the transpose of the matrix in (\ref{eq:rational Giambelli}).
By the Giambelli identities (Theorems \ref{thm:Giambelli} and \ref{thm:generalized Giambelli}),
and by Lemma \ref{lem:Number of summands in Giambelli}, we have 
\begin{equation}
\left|\rho_{\lambda,G_{n}}(g)\right|=\left|\det(A(g))\right|=\left|\sum_{\sigma\in S_{r'}}\sgn(\sigma)\prod^{r'}_{i=1}A_{i\sigma(i)}(g)\right|\leq2^{\frac{4M}{\ln\widetilde{n}}}\underset{\sigma\in S_{r'}}{\max}\prod^{r'}_{i=1}\left|A_{i\sigma(i)}(g)\right|.\label{eq:reduction to each term}
\end{equation}
Hence, it is enough to bound each term $\prod^{r'}_{i=1}\left|A_{i\sigma(i)}(g)\right|$.
Set 
\[
(t_{i},s_{i})=\begin{cases}
(a_{i},b_{i}), & G_{n}\neq\U_{n},\\
(c_{r_{2}+1-i},d_{r_{2}+1-i}), & G_{n}=\U_{n},\,\,\,1\leq i\leq r_{2},\\
(a_{i-r_{2}},b_{i-r_{2}}), & G_{n}=\U_{n},\,\,\,r_{2}<i\leq r',
\end{cases}
\]
Set $m_{\sigma,i}:=t_{i}+s_{\sigma(i)}+1$ and $m_{i}:=m_{\mathrm{id},i}$.
Then $\left|A_{ij}(g)\right|=\left|s_{(t_{i}|s_{j}),G_{n}}(g)\right|$
for $G_{n}\neq\U_{n}$ and is either $\left|s_{(t_{i}|s_{j}),\U_{n}}(g)\right|$
or $\left|s_{(t_{i}|n-1-s_{j}),\U_{n}}(g)\right|$ in the unitary
case. In either case the effective size $m$ in Theorem \ref{thm:full bounds for hooks}
lies between $m_{\sigma,i}-1$ and $m_{\sigma,i}$, and $s_{(t_{i}|n-1-s_{j}),\U_{n}}(1)\leq s_{(t_{i}|s_{j}),\U_{n}}(1)$
by Lemma \ref{lem:bound on hooks of compact Lie groups}. By Theorem
\ref{thm:full bounds for hooks}, there exists $0<c'\leq\frac{1}{4}$
such that for $t\leq c\widetilde{n}$ and $c>0$ sufficiently small,
\begin{align*}
\left|A_{i\sigma(i)}(g)\right| & \leq\left({\widetilde{n}+t_{i} \choose t_{i}+1}{\widetilde{n} \choose s_{\sigma(i)}}\right)^{1-\min\left\{ \frac{\ln\frac{\widetilde{n}}{t}-18}{\max\left\{ 1,\ln\frac{\widetilde{n}}{m_{\sigma,i}}\right\} },c'\right\} }\\
 & \leq{\widetilde{n}+t_{i} \choose t_{i}+1}^{1-\min\left\{ \frac{\ln\frac{\widetilde{n}}{t}-18}{\max\left\{ 1,\ln\frac{\widetilde{n}}{t_{i}+1}\right\} },c'\right\} }{\widetilde{n} \choose s_{\sigma(i)}}^{1-\min\left\{ \frac{\ln\frac{\widetilde{n}}{t}-18}{\max\left\{ 1,\ln\frac{\widetilde{n}}{s_{\sigma(i)}}\right\} },c'\right\} }.
\end{align*}
Looking at (\ref{eq:Giambelli}) and (\ref{eq:rational Giambelli}),
we observe that for every $\sigma\in S_{r'}$, each arm $t_{i}$ and
each leg $s_{j}$ appears exactly once in the entries of $\prod^{r'}_{i=1}A_{i\sigma(i)}(g)$,
with the possible replacement of $s_{j}$ by $n-1-s_{j}$ for $\U_{n}$.
Combining with (\ref{eq:reduction to each term}) gives:
\begin{align}
\left|\rho_{\lambda,G_{n}}(g)\right| & \leq2^{\frac{4M}{\ln\widetilde{n}}}\prod^{r'}_{i=1}{\widetilde{n}+t_{i} \choose t_{i}+1}^{1-\min\left\{ \frac{\ln\frac{\widetilde{n}}{t}-18}{\max\left\{ 1,\ln\frac{\widetilde{n}}{t_{i}+1}\right\} },c'\right\} }{\widetilde{n} \choose s_{i}}^{1-\min\left\{ \frac{\ln\frac{\widetilde{n}}{t}-18}{\max\left\{ 1,\ln\frac{\widetilde{n}}{s_{i}}\right\} },c'\right\} }:=2^{\frac{4M}{\ln\widetilde{n}}}\prod^{r'}_{i=1}\Psi_{i}.\label{eq:5.5}
\end{align}
We claim that if $c>0$ is small enough, then 
\[
\prod^{r'}_{i=1}\Psi_{i}\leq\prod^{r'}_{i=1}\left({\widetilde{n}+t_{i} \choose t_{i}+1}{\widetilde{n} \choose s_{i}}\right)^{1-\min\left\{ \frac{\ln\frac{\widetilde{n}}{t}-22}{\max\left\{ 1,\ln\frac{\widetilde{n}}{m_{i}}\right\} },\frac{c'}{4}\right\} }.\tag{(\ensuremath{\star})}
\]
Indeed, if either one of the minimas in (\ref{eq:5.5}) is $c'$,
then we bound ${\widetilde{n}+t_{i} \choose t_{i}+1}^{1-c'}{\widetilde{n} \choose s_{i}}$
or ${\widetilde{n}+t_{i} \choose t_{i}+1}{\widetilde{n} \choose s_{i}}^{1-c'}$
by $\left({\widetilde{n}+t_{i} \choose t_{i}+1}{\widetilde{n} \choose s_{i}}\right)^{1-\frac{c'}{4}}$.
Suppose now that $\frac{\ln\frac{\widetilde{n}}{t}-18}{\max\left\{ 1,\ln\frac{\widetilde{n}}{t_{i}+1}\right\} },\frac{\ln\frac{\widetilde{n}}{t}-18}{\max\left\{ 1,\ln\frac{\widetilde{n}}{s_{i}}\right\} }\leq c'$.
In particular, for $c>0$ small enough we have $m_{i}\leq\frac{\widetilde{n}}{e}$.
By Stirling's inequality:
\begin{align*}
 & \frac{\Psi_{i}}{{\widetilde{n}+t_{i} \choose t_{i}+1}{\widetilde{n} \choose s_{i}}}\leq e^{2m_{i}}\left(\frac{\widetilde{n}}{t_{i}+1}\right)^{-(t_{i}+1)\left(\frac{\ln\frac{\widetilde{n}}{t}-18}{\ln\frac{\widetilde{n}}{t_{i}+1}}\right)}\left(\frac{\widetilde{n}}{s_{i}}\right)^{-s_{i}\left(\frac{\ln\frac{\widetilde{n}}{t}-18}{\ln\frac{\widetilde{n}}{s_{i}}}\right)}\\
= & e^{2m_{i}}e^{-(t_{i}+1)\left(\ln\frac{\widetilde{n}}{t}-18\right)}e^{-s_{i}\left(\ln\frac{\widetilde{n}}{t}-18\right)}\leq e^{-m_{i}\left(\ln\frac{\widetilde{n}}{t}-20\right)}\\
= & \left(\frac{\widetilde{n}}{m_{i}}\right)^{-m_{i}\left(\frac{\ln\frac{\widetilde{n}}{t}-20}{\ln\frac{\widetilde{n}}{m_{i}}}\right)}\leq\left({\widetilde{n}+t_{i} \choose t_{i}+1}{\widetilde{n} \choose s_{i}}\right)^{-\left(\frac{\ln\frac{\widetilde{n}}{t}-22}{\ln\frac{\widetilde{n}}{m_{i}}}\right)},
\end{align*}
as required. Note that $\prod^{r'}_{i=1}s_{(t_{i}|s_{i}),G_{n}}(1)=s_{\lambda,G_{n}}(1)$
for $G_{n}\neq\U_{n}$ and $\prod^{r'}_{i=1}s_{(t_{i}|s_{i}),\U_{n}}(1)=s_{\lambda_{-},G_{n}}(1)\cdot s_{\lambda_{+},G_{n}}(1)$.
Applying $(\star)$ to (\ref{eq:5.5}), by Lemma \ref{lem:bound on hooks of compact Lie groups},
by Lemma \ref{lem:dimension of rational chacters in terms of hooks},
and by Corollary \ref{cor:big in tensor of hooks general}, if $\frac{M}{\widetilde{n}^{2}}\leq d'$
with $d'$ sufficiently small, then 
\begin{align}
 & \left|\rho_{\lambda,G_{n}}(g)\right|\leq\rho_{\lambda,G_{n}}(1)^{\frac{4}{\ln\widetilde{n}}}\left(\prod^{r'}_{i=1}s_{(t_{i}|s_{i}),G_{n}}(1)m^{3}_{i}\right)\prod^{r'}_{i=1}s_{(t_{i}|s_{i}),G_{n}}(1)^{-\min\left\{ \frac{\ln\frac{\widetilde{n}}{t}-22}{\max\left\{ 1,\ln\frac{\widetilde{n}}{m_{i}}\right\} },\frac{c'}{4}\right\} }\nonumber \\
\leq & \rho_{\lambda,G_{n}}(1)^{1+\frac{4}{\ln\widetilde{n}}+\frac{700\sqrt{M}}{\widetilde{n}}}\prod^{r'}_{i=1}s_{(t_{i}|s_{i}),G_{n}}(1)^{-\min\left\{ \frac{\ln\frac{\widetilde{n}}{t}-30}{\max\left\{ 1,\ln\frac{\widetilde{n}}{m_{i}}\right\} },\frac{c'}{8}\right\} }.\label{eq:5.6}
\end{align}
In the last inequality we absorb $m^{3}_{i}$ and the binomial coefficients
from Corollary \ref{cor:big in tensor of hooks general} in the RHS
of (\ref{eq:5.6}). Let $\epsilon>0$ small enough. Denote by $M':=\frac{M^{\frac{1}{2}(1+\epsilon)}}{\widetilde{n}^{\epsilon}}$.
We now set: 
\[
S_{1}:=\left\{ 1\leq i\leq r':m_{i}\geq M'\right\} \,\text{ and }\,S_{2}:=\left\{ 1\leq i\leq r':m_{i}<M'\right\} .
\]
 Note that $\left|S_{2}\right|\leq2M'$, since each of the at most
two lists of hook lengths is strictly decreasing. In particular, for
$d'$ small enough, 
\begin{align*}
 & \prod_{i\in S_{2}}{\widetilde{n}+t_{i} \choose t_{i}+1}{\widetilde{n} \choose s_{i}}\leq\left({\widetilde{n}+\lfloor M'\rfloor \choose \lfloor M'\rfloor}{\widetilde{n} \choose \lfloor M'\rfloor}\right)^{2M'}\\
\leq & \left(\frac{4\widetilde{n}}{M'}\right)^{4M'^{2}}\leq2^{4M'^{2}\log(\frac{4\widetilde{n}}{M'})}\leq2^{M\left(\left(\frac{\sqrt{M}}{\widetilde{n}}\right)^{2\epsilon}(4+4\epsilon)\log(\frac{4\widetilde{n}}{\sqrt{M}})\right)}.
\end{align*}
Since $x^{2\epsilon}(1+\epsilon)\log(\frac{4}{x})\rightarrow0$ as
$x\rightarrow0$, by taking $d'=d'(\epsilon)$ small enough, we can
guarantee that $\prod_{i\in S_{2}}{\widetilde{n}+t_{i} \choose t_{i}+1}{\widetilde{n} \choose s_{i}}\leq\rho_{\lambda,G_{n}}(1)^{\frac{\epsilon}{2}}$,
so $\prod_{i\in S_{1}}s_{(t_{i}|s_{i}),G_{n}}(1)\geq\rho_{\lambda,G_{n}}(1)^{1-\frac{\epsilon}{2}}$.
Taking $d'$ and $c$ small enough (depending on $\epsilon$), and
restricting (\ref{eq:5.6}) to the contribution from $S_{1}$ yields
\begin{align*}
\left|\rho_{\lambda,G_{n}}(g)\right| & \leq\rho_{\lambda,G_{n}}(1)^{1+\frac{4}{\ln\widetilde{n}}+\frac{700\sqrt{M}}{\widetilde{n}}}\prod_{i\in S_{1}}s_{(t_{i}|s_{i}),G_{n}}(1)^{-\min\left\{ \frac{\ln\frac{\widetilde{n}}{t}-30}{(1+\epsilon)\ln\frac{\widetilde{n}}{\sqrt{M}}},\frac{c'}{8}\right\} }\\
 & \leq\rho_{\lambda,G_{n}}(1)^{1+\frac{4}{\ln\widetilde{n}}+\frac{700\sqrt{M}}{\widetilde{n}}-\min\left\{ \frac{\ln\frac{\widetilde{n}}{t}}{(1+2\epsilon)\ln\frac{\widetilde{n}}{\sqrt{M}}},\frac{c'}{9}\right\} }\leq\rho_{\lambda,G_{n}}(1)^{1-\min\left\{ \frac{\ln\frac{\widetilde{n}}{t}}{(1+3\epsilon)\ln\frac{\widetilde{n}}{\sqrt{M}}},\frac{c'}{10}\right\} },
\end{align*}
where the last inequality follows since $\underset{x\rightarrow0}{\lim}x\ln(\frac{1}{x})\rightarrow0$
with $x=\frac{\sqrt{M}}{\widetilde{n}}$. This proves the first part
of the proposition. The second part holds for $M>\widetilde{n}^{\frac{1}{100}}$
as well, since $(1+\epsilon)\ln\frac{\widetilde{n}}{\sqrt{M}}\leq(1+\epsilon)\frac{199}{200}\ln\widetilde{n}\leq\ln\widetilde{n}$
for $\epsilon_{0}\leq\frac{1}{200}$. For $M\leq\widetilde{n}^{\frac{1}{100}}$,
the total number of boxes $m$ satisfies $m\leq\frac{2M}{\log_{2}\widetilde{n}}<n^{\frac{1}{100}}$
by the proof of Lemma \ref{lem:Number of summands in Giambelli}.
By Lemma \ref{lem:characters with few boxes}, and since $\rho_{\lambda,G_{n}}(1)\leq\widetilde{n}^{m}$,
\[
\frac{\left|\rho_{\lambda,G_{n}}(g)\right|}{\rho_{\lambda,G_{n}}(1)}\leq(1+n^{-\frac{1}{6}})\left(\frac{t}{\widetilde{n}}\right)^{m}\leq\rho_{\lambda,G_{n}}(1)^{-(1-o(1))\frac{\ln\frac{\widetilde{n}}{t}}{\ln\widetilde{n}}}.
\]
Now suppose that $G_{n}=\mathrm{SO}_{2n}$ and $\lambda_{n}>0$. We
already proved the proposition for $\widehat{\rho}_{\lambda,\mathrm{SO}_{2n}}=\rho_{\lambda^{+},\mathrm{SO}_{2n}}+\rho_{\lambda^{-},\mathrm{SO}_{2n}}$.
It is enough to show that
\[
\left|\rho_{\lambda^{+},\mathrm{SO}_{2n}}(g)-\rho_{\lambda^{-},\mathrm{SO}_{2n}}(g)\right|\leq\rho_{\lambda,\mathrm{SO}_{2n}}(1)^{1-\delta(1+o(1))},\tag{\ensuremath{\star}}
\]
for the exponent $\delta$ in the proposition for $\rho_{\lambda,\mathrm{SO}_{2n}}$,
and then the proposition would follow from the triangle inequality.
We may assume $g$ is contained in a maximal torus $T$ embedded in
$\mathrm{SO}_{2n}$ and $\mathrm{Sp}_{2n}$. If $g=(t_{1},\dots,t_{n})\in T$,
then 
\[
\left|\rho_{(1,...,1),\mathrm{SO}_{2n}}(g)-\rho_{(1,...,1,-1),\mathrm{SO}_{2n}}(g)\right|=\left|\prod^{n}_{i=1}(t_{i}-t^{-1}_{i})\right|\leq2^{n}.
\]
By Lemma \ref{lem:non-polynomial reps of SO_2n}, if $d'$ is small
enough, then:
\begin{equation}
\left|\rho_{\lambda^{+},\mathrm{SO}_{2n}}(g)-\rho_{\lambda^{-},\mathrm{SO}_{2n}}(g)\right|\leq2^{n}\rho_{\mu,\mathrm{Sp}_{2n}}(1)^{1-\delta'(1+o(1))}.\label{eq:5.7}
\end{equation}
where $\delta'$ is the exponent in the proposition for $\rho_{\mu,\mathrm{Sp}_{2n}}$.
Note that $t=\max\left\{ 1,\left|\tr(g)\right|\right\} $ and $\widetilde{n}=2n$
are the same in $\mathrm{SO}_{2n}$ and $\mathrm{Sp}_{2n}$. Write
$M':=\log_{2}\rho_{\mu,\mathrm{Sp}_{2n}}(1)$. If $d'$ is small enough,
then by Lemma \ref{lem:non-polynomial reps of SO_2n}, $M'\leq M-\frac{3}{2}n$.
Moreover, setting $f(x):=x\left(1-\min\left\{ \frac{c'}{10},\frac{\ln\frac{\widetilde{n}}{t}}{(1+\frac{\epsilon}{2})\ln\frac{1}{\sqrt{x}}}\right\} \right)$
with $f(0):=0$, we have that $f(x)-\frac{3}{4}x$ is non-decreasing
on $[0,d']$. Thus,
\[
M'(1-\delta')=\widetilde{n}^{2}f\left(\frac{M'}{\widetilde{n}^{2}}\right)\leq\widetilde{n}^{2}f\left(\frac{M}{\widetilde{n}^{2}}\right)-\frac{3}{4}(M-M')\leq M(1-\delta)-\frac{9n}{8}.
\]
Combining with (\ref{eq:5.7}) implies $(\star)$. This concludes
the proof. 
\end{proof}

\subsection{Proof of Theorem \ref{thm:Main theorem character estimates}}
\begin{proof}[Proof of Theorem \ref{thm:Main theorem character estimates}]
Fix $0<\epsilon<\frac{1}{128}$. By Theorem \ref{thm:general bound for hooks for small trace of powers},
there exists $M(\epsilon)\in\N$ such that for every $n\gg_{\epsilon}1$,
every $g\in G_{n}$ with $\left|\tr(g^{k})\right|<\widetilde{n}^{\epsilon}$
for $1\leq k\leq M(\epsilon)$, and every $a,b\in\Z_{\geq0}$ with
$b<n$,
\begin{equation}
\left|s_{(a|b),G_{n}}(g)\right|\leq\left|s_{(a|b),G_{n}}(1)\right|^{128\epsilon}.\label{eq:bounds on hook representations}
\end{equation}
Let $\rho_{\lambda,G_{n}}\in\Irr(G_{n})$, for a dominant weight $\lambda\in\Lambda_{G_{n}}$.
First assume $\lambda_{n}=0$ if $G_{n}=\mathrm{SO}_{2n}$.  Let $r'$
and $A=(A_{ij})$ be as in the proof of Proposition \ref{prop:character bounds for representations},
so that 
\begin{equation}
\left|\rho_{\lambda,G_{n}}(g)\right|=\left|\det(A(g))\right|=\left|\sum_{\sigma\in S_{r'}}\sgn(\sigma)\prod^{r'}_{i=1}A_{i\sigma(i)}(g)\right|.\label{eq:Giambelli for all cases}
\end{equation}
By Lemma \ref{lem:compare dim in different Lie groups} and Lemma
\ref{lem:lower bound on dimension} it follows that $\rho_{\lambda,G_{n}}(1)\geq2^{\frac{r'^{2}}{16}}.$
Indeed, if $G_{n}\in\left\{ \mathrm{SO}_{\widetilde{n}},\mathrm{Sp}_{\widetilde{n}}\right\} $,
then $\rho_{\lambda,G_{n}}(1)\geq\rho_{\lambda,\U_{\widetilde{n}}}(1)^{\frac{1}{4}}\geq2^{\frac{r'^{2}}{8}}$,
and if $G_{n}=\U_{n}$, then
\[
\rho_{\lambda,\U_{n}}(1)\geq\sqrt{\rho_{\lambda_{-},n}(1)\rho_{\lambda_{+},n}(1)}\geq2^{\frac{r^{2}_{1}+r^{2}_{2}}{4}}\geq2^{\frac{r'^{2}}{8}}.
\]

Moreover, the number of summands in (\ref{eq:Giambelli for all cases})
is at most $r'!\leq\rho_{\lambda,G_{n}}(1)^{\epsilon}$ for $n\gg_{\epsilon}1$.
Indeed, if $r'>R(\epsilon)$ for $R(\epsilon)$ large enough, then
$r'!\leq2^{\frac{\epsilon r'{}^{2}}{8}}\leq\rho_{\lambda,G_{n}}(1)^{\epsilon}$.
Otherwise, if $r'\leq R(\epsilon)$ then $r'!\leq\rho_{\lambda,G_{n}}(1)^{\epsilon}$
for every $n\gg_{\epsilon}1$. 

As in the proof of Proposition \ref{prop:character bounds for representations},
for every $\sigma\in S_{r'}$, each arm $t_{i}$ and each leg $s_{j}$
appears exactly once in $\prod^{r'}_{i=1}A_{i\sigma(i)}(g)$, with
the possible replacement of $s_{j}$ by $n-1-s_{j}$ for $\U_{n}$.
Combining with (\ref{eq:bounds on hook representations}) and (\ref{eq:estimates on hooks}),
we obtain an analogous formula to (\ref{eq:5.5}):
\begin{align}
\left|\rho_{\lambda,G_{n}}(g)\right| & \leq\rho_{\lambda,G_{n}}(1)^{\epsilon}\prod^{r'}_{i=1}{\widetilde{n}+t_{i} \choose t_{i}+1}^{128\epsilon}{\widetilde{n} \choose s_{i}}^{128\epsilon}\leq\rho_{\lambda,G_{n}}(1)^{\epsilon}\left(\prod^{r'}_{i=1}s_{(t_{i}|s_{i}),G_{n}}(1)\right)^{256\epsilon}.\label{eq:5.11}
\end{align}
Note that $\prod^{r'}_{i=1}s_{(t_{i}|s_{i}),G_{n}}(1)=s_{\lambda,G_{n}}(1)$
for $G_{n}\neq\U_{n}$ and $\prod^{r'}_{i=1}s_{(t_{i}|s_{i}),\U_{n}}(1)=s_{\lambda_{-},G_{n}}(1)\cdot s_{\lambda_{+},G_{n}}(1)$.
By Lemma \ref{lem:thin representations are big in the tensor product},
$\prod^{r'}_{i=1}s_{(t_{i}|s_{i}),G_{n}}(1)\leq\rho_{\lambda,G_{n}}(1)^{242}.$
Plugging in Eq.~(\ref{eq:5.11}), we deduce that $\left|\rho_{\lambda,G_{n}}(g)\right|\leq\rho_{\lambda,G_{n}}(1)^{10^{5}\epsilon}$,
for all cases except $G_{n}=\mathrm{SO}_{2n}$ and $\lambda_{n}\neq0$. 

Now suppose that $G_{n}=\mathrm{SO}_{2n}$ and $\lambda_{n}>0$. As
in the end of the proof of Proposition \ref{prop:character bounds for representations},
it is enough to prove 
\[
\left|\rho_{\lambda^{+},\mathrm{SO}_{2n}}(g)-\rho_{\lambda^{-},\mathrm{SO}_{2n}}(g)\right|\leq\rho_{\lambda,\mathrm{SO}_{2n}}(1)^{8\cdot10^{5}\epsilon},\tag{\ensuremath{\star}}
\]
and together with $\left|\widehat{\rho}_{\lambda,\mathrm{SO}_{2n}}(g)\right|\leq(2\rho_{\lambda,\mathrm{SO}_{2n}}(1))^{10^{5}\epsilon}$,
this would imply $\left|\rho_{\lambda,\mathrm{SO}_{2n}}(g)\right|\leq\rho_{\lambda,\mathrm{SO}_{2n}}(1)^{10^{6}\epsilon}$.
By Lemma \ref{lem:non-polynomial reps of SO_2n}(1), by Theorem \ref{thm:general bound for hooks for small trace of powers},
and since we already proved for $\mathrm{Sp}_{2n}$: 
\[
\left|\rho_{\lambda^{+},\mathrm{SO}_{2n}}(g)-\rho_{\lambda^{-},\mathrm{SO}_{2n}}(g)\right|\leq2\rho_{(1,...,1),\mathrm{SO}_{2n}}(1)^{128\epsilon}\cdot\rho_{\mu,\mathrm{Sp}_{2n}}(1)^{10^{5}\epsilon}\leq\rho_{\lambda,\mathrm{SO}_{2n}}(1)^{8\cdot10^{5}\epsilon},
\]
where we used $\rho_{(1,...,1),\mathrm{SO}_{2n}}(1)\leq\rho_{\lambda,\mathrm{SO}_{2n}}(1)$
and $\rho_{\mu,\mathrm{Sp}_{2n}}(1)\leq\rho_{\lambda,\mathrm{SO}_{2n}}(1)^{4}$.
This implies $(\star)$, and the proof is concluded. 
\end{proof}

\begin{rem}
\label{rem:small powers for spin}Theorem \ref{thm:Main theorem character estimates}
also holds for $\mathrm{Spin}_{\widetilde{n}}$, with $\tr(g):=\tr(\pi(g))$
for the covering map $\pi:\mathrm{Spin}_{\widetilde{n}}\to\mathrm{SO}_{\widetilde{n}}$. 

Indeed, characters descending to $\mathrm{SO}_{\widetilde{n}}$ are
already covered. The remaining irreducible representations, are of
the form $\rho_{\mu',\mathrm{Spin}_{2n+1}}$, for a highest weight
$\mu':=\mu+(\frac{1}{2},\ldots,\frac{1}{2})$ for a partition $\mu=(\mu_{1},\dots,\mu_{n})$,
and of the form $\rho_{\mu'^{\pm},\mathrm{Spin}_{2n}}$, for $\mu'^{\pm}:=(\frac{1}{2}+\mu_{1},\dots,\frac{1}{2}+\mu_{n-1},\pm(\frac{1}{2}+\mu_{n}))$. 

Denote by $\tau_{\pm}:=\rho_{(\frac{1}{2},\dots,\frac{1}{2},\pm\frac{1}{2}),\mathrm{Spin}_{2n}}$
and by $\tau:=\rho_{(\frac{1}{2},\dots,\frac{1}{2}),\mathrm{Spin}_{2n+1}}$.
Let $t^{\pm1}_{1},\dots,t^{\pm1}_{n}$ be the eigenvalues of $\pi(g)$,
together with $1$ in the odd case. If $\widetilde{n}=2n+1$, let
$t\in\mathrm{Sp}_{2n}$ be an element with these eigenvalues $t^{\pm1}_{1},\dots,t^{\pm1}_{n}$,
and if $\widetilde{n}=2n$, let $g_{\pm}:=\operatorname{diag}(\pm\pi(g),1)\in\mathrm{SO}_{2n+1}$.
It follows from the Weyl character formula (see \cite[Theorem 10.1, Eq. 10.1.2-10.1.6]{Koi97}\footnote{Note that in Koike's notation, $\lambda^{(\pm)}_{\mathrm{Spin}(2n)}=\rho_{\mu'^{+},\mathrm{Spin}_{2n}}(g)\pm\rho_{\mu'^{-},\mathrm{Spin}_{2n}}(g)$,
see \cite[pp.~41]{Koi97}.}), that: 
\begin{align*}
\rho_{\mu',\mathrm{Spin}_{2n+1}}(g) & =\tau(g)\cdot\rho_{\mu,\mathrm{Sp}_{2n}}(t),\text{\,\,\,\,\,and,}\\
\rho_{\mu'^{\pm},\mathrm{Spin}_{2n}}(g) & =(-1)^{\left|\mu\right|}\left(\frac{\tau_{+}(g)+\tau_{-}(g)}{2}\right)\rho_{\mu,\mathrm{SO}_{2n+1}}(g_{-})\pm\left(\frac{\tau_{+}(g)-\tau_{-}(g)}{2}\right)\rho_{\mu,\mathrm{SO}_{2n+1}}(g_{+}).
\end{align*}
In the odd case, $\tau\otimes\tau^{\vee}=\bigoplus^{n}_{j=0}\rho_{1^{j},\mathrm{SO}_{2n+1}}$,
so the result for $\mathrm{SO}_{2n+1}$, yields $\left|\tau(g)\right|^{2}\leq\sum^{n}_{j=0}\rho_{1^{j},\mathrm{SO}_{2n+1}}(1)^{\epsilon}\leq(n+1)2^{(2n+1)\epsilon}\leq\tau(1)^{4\epsilon}$,
for $n\gg_{\epsilon}1$. Hence,
\[
\left|\rho_{\mu',\mathrm{Spin}_{2n+1}}(g)\right|\leq\tau(1)^{2\epsilon}\cdot\rho_{\mu,\mathrm{Sp}_{2n}}(1)^{\epsilon}\leq\rho_{\mu',\mathrm{Spin}_{2n+1}}(1)^{2\epsilon}.
\]
For the even case, we similarly have that $\tau_{\pm}\otimes\tau^{\vee}_{\pm}$
is a multiplicity free sum of $O(n)$ irreducible $\mathrm{SO}_{2n}$-representations
of degree $\leq\tau_{\pm}(1)^{2}\leq2^{2n}$. The same argument as
above, along with the proof of Lemma \ref{lem:compare dim in different Lie groups},
yield the following bound: 
\begin{align*}
\left|\rho_{\mu'^{\pm},\mathrm{Spin}_{2n}}(g)\right| & \leq O(n)2^{2\epsilon n}\cdot\rho_{\mu,\mathrm{SO}_{2n+1}}(1)^{\epsilon}\leq2^{4\epsilon n}\rho_{\mu,\U_{2n+1}}(1)^{\epsilon}\leq2^{4\epsilon n}\rho_{\mu,\mathrm{Sp}_{2n}}(1)^{2\epsilon}\leq2^{4\epsilon n}\rho_{\mu,\U_{2n}}(1)^{2\epsilon}\\
 & \leq2^{4\epsilon n}\rho_{\mu,\mathrm{SO}_{2n}}(1)^{8\epsilon}\leq2^{4\epsilon n}\rho_{\mu'^{\pm},\mathrm{Spin}_{2n}}(1)^{8\epsilon},
\end{align*}
where the last inequality follows directly from the Weyl dimension
formula (Lemma \ref{lem:Weyl Dimension Formula}). Since $\rho_{\mu'^{\pm},\mathrm{Spin}_{2n}}(1)\geq\tau_{\pm}(1)=2^{n-1}$,
we deduce that $\left|\rho_{\mu'^{\pm},\mathrm{Spin}_{2n}}(g)\right|\leq\rho_{\mu'^{\pm},\mathrm{Spin}_{2n}}(1)^{16\epsilon}$.
Rescaling $\epsilon$ and adjusting $c$ and $M(\epsilon)$, if necessary,
completes the proof.
\end{rem}

\section{\label{sec:Some-branching-results}Some branching results in compact
classical groups}

In this section we bound the multiplicity of irreducible representations
appearing in the restriction $\rho|_{H}$ of $\rho\in\Irr(G)$ from
a compact classical group $G$ to a closed subgroup $H$. This is
used in later sections, as some of the character estimates are obtained
by first throwing a subset of the eigenvalues (which amounts to restricting
from $\U_{n}$ to $\U_{m}$), or by reducing to the unitary case by
restricting from $G_{n}$ to $\U_{n}$. 
\begin{defn}
\label{def:Gelfand pairs}Let $G$ be a compact Lie group, and let
$H\leq G$ be a closed subgroup. The pair $(G,H)$ is called a \emph{Gelfand
pair} if for every irreducible representation $V_{\rho}$ of $G$,
we have $\dim V^{H}_{\rho}=\langle\rho|_{H},\mathrm{triv}\rangle_{H}\leq1$.
\end{defn}

It is well known that the pairs $\left(\U_{n},\U_{m}\times\U_{n-m}\right)$
and $\left(G_{n},\U_{n}\right)$ for $G_{n}\in\left\{ \mathrm{SO}_{2n},\mathrm{SO}_{2n+1},\mathrm{Sp}_{2n}\right\} $
are Gelfand pairs (see e.g.~\cite[Table 1]{Kra79}). In \cite[Lemma 7.1]{AGL},
the first two authors and Larsen have shown that if $(G,H)$ is a
Gelfand pair with $G$ a compact connected Lie group, then for every
$\rho\in\Irr(G)$ and every $\tau\in\Irr(H)$, one has
\begin{equation}
m_{\tau,\rho}:=\langle\rho|_{H},\tau\rangle_{H}\leq\tau(1).\label{eq:branching to Gelfand pairs}
\end{equation}
Since $\rho(1)\geq m_{\tau,\rho}\tau(1)$, this immediately implies:
\begin{lem}
\label{lem:branching to U_n}For every $n\in\N$, every $\rho\in\Irr(G_{n})$
and every $\tau\in\Irr(\U_{n})$, one has
\[
m_{\tau,\rho}\leq\min\left\{ \tau(1),\rho(1)^{\frac{1}{2}}\right\} .
\]
\end{lem}

Our next goal is to use the bound (\ref{eq:branching to Gelfand pairs}),
as well as the representation growth of compact classical groups \cite{LL08,GLM12},
to obtain branching estimates for $(\U_{n},\U_{m})$, which in general
is not a Gelfand pair. These estimates are needed in $\mathsection$\ref{sec:Improved-character-estimates}.
We start with the following lemma:
\begin{lem}
\label{lem:branching induction step}Let $n\in\N$, let $G_{n}\in\left\{ \mathrm{SU}_{n+1},\U_{n},\mathrm{SO}_{2n},\mathrm{SO}_{2n+1},\mathrm{Sp}_{2n}\right\} $
and let $H\leq G_{n}$ be a closed subgroup. Suppose there exist $A\geq1$
and $0<\epsilon\leq1$ such that for every $\rho\in\Irr(G_{n})$:
\[
\langle\rho|_{H},\mathrm{triv}\rangle_{H}\leq A\rho(1)^{1-\epsilon}.
\]
Then, for every $0<\delta<\frac{1}{2}$, if $n\gg_{\delta}1$, for
every $\rho\in\Irr(G_{n})$ and every $\tau\in\Irr(H)$ we have:
\[
\langle\rho|_{H},\tau\rangle_{H}\leq A^{\frac{1}{2}}\rho(1)^{1-\epsilon(\frac{1}{2}-\delta)}.
\]
\end{lem}

\begin{proof}
Let $\rho\in\Irr(G_{n})$. Write $\rho\otimes\rho^{\vee}=\sum_{\rho'\in\Irr(G_{n})}a_{\rho'}\rho'$
with $a_{\rho'}\in\Z_{\geq0}$. Since $\rho\otimes\rho^{\vee}=(\rho\boxtimes\rho^{\vee})|_{\Delta G_{n}}$,
where $\Delta G_{n}\leq G_{n}\times G_{n}$ is the diagonal subgroup,
and since $\left(G_{n}\times G_{n},\Delta G_{n}\right)$ is a Gelfand
pair, (\ref{eq:branching to Gelfand pairs}) gives
\[
a_{\rho'}=\langle\rho',\rho\otimes\rho^{\vee}\rangle_{G_{n}}\leq\rho'(1).
\]
By \cite[Corollary 3]{GLM12}, we have $\#\left\{ \rho'\in\Irr(G_{n}):a_{\rho'}\neq0\right\} \leq\rho(1)^{\delta}$
for every $n\gg_{\delta}1$\footnote{For $G_{n}=\U_{n}$, we use the fact that all constituents of $\rho\otimes\rho^{\vee}$
have trivial central character. Thus at most one determinant twist
of each irreducible character can occur, and we may apply the estimate
for $\mathrm{SU}_{n}$.}.

Write $\rho|_{H}=\sum_{\tau\in\Irr(H)}m_{\tau,\rho}\tau$ with $m_{\tau,\rho}:=\langle\rho|_{H},\tau\rangle_{H}$.
Then,
\[
(\rho\otimes\rho^{\vee})|_{H}=\sum_{\tau,\tau'\in\Irr(H)}m_{\tau,\rho}m_{\tau',\rho}\tau\otimes\tau'^{\vee}.
\]
By the discussion above, and by Jensen's inequality, for all $n\gg_{\delta}1$
we have:
\begin{align*}
 & \sum_{\tau\in\Irr(H)}m^{2}_{\tau,\rho}=\langle(\rho\otimes\rho^{\vee})|_{H},\mathrm{triv}\rangle_{H}=\sum_{\rho'\in\Irr(G_{n})}a_{\rho'}\langle\rho'|_{H},\mathrm{triv}\rangle_{H}\leq A\sum_{\rho'\in\Irr(G_{n})}a_{\rho'}\rho'(1)^{1-\epsilon}\\
\leq & A\sum_{\rho'\in\Irr(G_{n})}\left(a_{\rho'}\rho'(1)\right)^{1-\frac{\epsilon}{2}}\leq A\cdot\#\left\{ \rho'\in\Irr(G_{n}):a_{\rho'}\neq0\right\} ^{\frac{\epsilon}{2}}\left(\sum_{\rho'\in\Irr(G_{n})}a_{\rho'}\rho'(1)\right)^{1-\frac{\epsilon}{2}}\\
\leq & A\rho(1)^{2-\epsilon+\frac{\epsilon\delta}{2}}\leq A\rho(1)^{2-\epsilon(1-2\delta)}.
\end{align*}
This concludes the proof of the lemma.
\end{proof}

We can now use Lemma \ref{lem:branching induction step} to deduce
the following branching result:
\begin{prop}
\label{prop:branching of Un to Uk for large k}There exist $C,c'>0$
such that for every $n\gg1$, every integer $1\leq k<c'n$, every
$\rho\in\Irr(\U_{n})$ and every $\tau\in\Irr(\U_{n-k})$:
\[
\langle\rho|_{\U_{n-k}},\tau\rangle_{\U_{n-k}}\leq2^{Ck^{2}}\rho(1)^{\frac{7}{8}}.
\]
\end{prop}

\begin{proof}
By Lemma \ref{lem:branching induction step}, it is enough to prove
that $\langle\rho|_{\U_{n-k}},\mathrm{triv}\rangle_{\U_{n-k}}\leq2^{Ck^{2}}\rho(1)^{\frac{3}{4}-\frac{1}{120}}$.
Choose an integer $l$ such that $\rho\otimes\det^{l}=\rho_{\lambda,\U_{n}}$
for a partition $\lambda$ with $\lambda_{n}=0$. Then $\langle\rho|_{\U_{n-k}},\mathrm{triv}\rangle_{\U_{n-k}}=\langle\rho_{\lambda,\U_{n}}|_{\U_{n-k}},\det^{l}\rangle_{\U_{n-k}}$.
For $l\geq0$, write $\mu_{l,n-k}=(l,\ldots,l)$, with $n-k$ entries.
By Proposition \ref{prop:branching to Un-k times Uk},
\[
\rho_{\lambda,\U_{n}}|_{\U_{n-k}\times\U_{k}}=\sum_{\mu,\nu:\ell(\mu)\leq n-k,\ell(\nu)\leq k}N^{\lambda}_{\mu,\nu}\rho_{\mu,\U_{n-k}}\boxtimes\rho_{\nu,\U_{k}}.
\]
In particular,
\begin{equation}
\langle\rho_{\lambda,\U_{n}}|_{\U_{n-k}},\det\nolimits^{l}\rangle_{\U_{n-k}}=\sum_{\nu:\ell(\nu)\leq k}N^{\lambda}_{\mu_{l,n-k},\nu}\rho_{\nu,\U_{k}}(1).\label{eq:branching formula}
\end{equation}
Note that for every $\delta>0$, and $n\gg_{\delta}1$, the number
of non-equivalent summands in (\ref{eq:branching formula}) is at
most $\rho_{\lambda,\U_{n}}(1)^{\delta}$. Indeed, if $k,n-k\gg_{\delta}1$,
this follows from \cite[Corollary 3]{GLM12}. If $k$ is bounded by
$K=K(\delta)$, then $\#\left\{ \nu\subseteq\lambda:\ell(\nu)\leq k\right\} \leq(\lambda_{1}+1)^{K}\leq\rho_{\lambda,\U_{n}}(1)^{\delta}$
for $n\gg_{\delta}1$.

By Lemma \ref{lem:branching induction step}, we have $N^{\lambda}_{\mu_{l,n-k},\nu}\leq\rho_{\lambda,\U_{n}}(1)^{\frac{1}{2}+\frac{1}{120}}$,
for $n\gg1$. Hence, it is enough to show there exists $C>0$ such
that: 
\[
\rho_{\nu,\U_{k}}(1)\leq2^{Ck^{2}}\rho_{\lambda,\U_{n}}(1)^{\frac{1}{4}-\frac{1}{60}-\delta}\text{\, for all partitions }\nu\text{ with }\ell(\nu)\leq k,N^{\lambda}_{\mu_{l,n-k},\nu}\neq0\tag{\ensuremath{\star}}
\]
Note that $N^{\lambda}_{\mu_{l,n-k},\nu}\neq0$ only if $\rho_{\lambda,\U_{n}}$
is supported on the fundamental weights $\varpi_{1},...,\varpi_{k},\varpi_{n-k},...,\varpi_{n-1}$.
Write $\lambda=\lambda_{+}+\lambda_{-}$, where $\lambda_{-}:=\sum^{k}_{j=1}a_{j}\varpi_{j}$
and $\lambda_{+}:=\sum^{n-1}_{j=n-k}a_{j}\varpi_{j}$. Set $\widetilde{\lambda_{+}}=\sum^{2k-1}_{j=k}a_{j+n-2k}\varpi_{j}$,
so that $\lambda_{-}+\widetilde{\lambda_{+}}=(\lambda_{1},\dots,\lambda_{k},\lambda_{n-k+1},\dots,\lambda_{n})\in\Lambda_{\U_{2k}}$.

Then $(\rho_{\lambda_{-},\U_{2k}}\otimes\rho_{\widetilde{\lambda_{+}},\U_{2k}})|_{\U_{k}\times\U_{k}}$
contains $\rho_{\mu_{l,k},\U_{k}}\boxtimes\rho_{\nu,\U_{k}}$, by
Propositions \ref{prop:Littlewood-Richardson-unitary} and \ref{prop:branching to Un-k times Uk}.
Write $\widetilde{\lambda_{+}}^{\vee}:=\sum^{2k-1}_{j=k}a_{j+n-2k}\varpi_{2k-j}=\sum^{k}_{j=1}a_{n-j}\varpi_{j}$,
so that $\left(\rho_{\widetilde{\lambda_{+}},\U_{2k}}\right)^{\vee}=\det^{-l}\otimes\rho_{\widetilde{\lambda_{+}}^{\vee},\U_{2k}}$,
and both $\lambda_{-}$ and $\widetilde{\lambda_{+}}^{\vee}$ are
partitions with at most $k$ rows. Hence,
\begin{equation}
\rho_{\nu,\U_{k}}(1)\leq\rho_{\lambda_{-},\U_{2k}}(1)\rho_{\widetilde{\lambda_{+}},\U_{2k}}(1)=\rho_{\lambda_{-},\U_{2k}}(1)\rho_{\widetilde{\lambda_{+}}^{\vee},\U_{2k}}(1)\leq s_{\lambda_{-},\U_{2k}}(1)s_{\widetilde{\lambda_{+}}^{\vee},\U_{2k}}(1).\label{eq:6.3}
\end{equation}
By Lemmas \ref{lem:bound on hooks of compact Lie groups} and \ref{lem:Striling},
by the inequality $(1+rx)<(1+x)^{r}$, for $r>1$ and $x>0$, and
since $s_{(a|b),\U_{n}}(1)\geq{n+a \choose n-1}$, for every $0\leq b<k$
and every $a\in\Z_{\geq0}$, we have 
\begin{align}
s_{(a|b),\U_{2k}}(1) & \leq{2k+a \choose 2k-1}{2k \choose b}\leq(2e)^{2k}(1+\frac{a+1}{2k-1})^{2k-1}\leq(\frac{e}{c'})^{2k}(1+\frac{2c'(a+1)}{2k-1})^{2k-1}\label{eq:comparing hooks of different n's}\\
 & \leq(\frac{e}{c'})^{2k}(1+\frac{(a+1)}{n-1})^{2c'(n-1)}\leq(\frac{e}{c'})^{2k}s_{(a|b),\U_{n}}(1)^{2c'}.\nonumber 
\end{align}
Applying (\ref{eq:comparing hooks of different n's}) for each of
the constituents of $s_{\lambda_{-},\U_{2k}}(1)$ and $s_{\widetilde{\lambda_{+}}^{\vee},\U_{2k}}(1)$,
we get 
\begin{equation}
s_{\lambda_{-},\U_{2k}}(1)s_{\widetilde{\lambda_{+}}^{\vee},\U_{2k}}(1)\leq(\frac{e}{c'})^{4k^{2}}\cdot\left(s_{\lambda_{-},\U_{n}}(1)s_{\widetilde{\lambda_{+}}^{\vee},\U_{n}}(1)\right)^{2c'}.\label{eq:6.6}
\end{equation}
By Lemma \ref{lem:thin representations are big in the tensor product}
and since $\rho_{\lambda_{+},\U_{n}}(1)=\rho_{\widetilde{\lambda_{+}}^{\vee},\U_{n}}(1)$,
we can find an absolute constant $C'>1$ such that:
\begin{equation}
s_{\lambda_{-},\U_{n}}(1)s_{\widetilde{\lambda_{+}}^{\vee},\U_{n}}(1)\leq\rho_{\lambda_{-},\U_{n}}(1)^{C'}\rho_{\lambda_{+},\U_{n}}(1)^{C'}\leq\rho_{\lambda,\U_{n}}(1)^{2C'}.\label{eq:6.7}
\end{equation}
 Combining (\ref{eq:6.3}), (\ref{eq:6.6}), and (\ref{eq:6.7}),
and taking $c'<\frac{1}{32C'}$ and $C:=4\log_{2}(\frac{e}{c'})$,
we get: 
\[
\rho_{\nu,\U_{k}}(1)\leq(\frac{e}{c'})^{4k^{2}}\rho_{\lambda,\U_{n}}(1)^{4C'c'}\leq2^{Ck^{2}}\rho_{\lambda,\U_{n}}(1)^{\frac{1}{8}}.
\]
Taking $\delta=\frac{1}{100}$, we obtain $(\star)$, which concludes
the proof.
\end{proof}

\begin{cor}
\label{cor:branching of Un to Uk for small k}For every $0<\beta<1$,
there exist $C(\beta),\epsilon(\beta)>0$ such that for every $n\gg_{\beta}1$,
every $1\leq k\leq(1-\beta)n$, every $\rho\in\Irr(\U_{n})$ and every
$\tau\in\Irr(\U_{n-k})$:
\[
\langle\rho|_{\U_{n-k}},\tau\rangle_{\U_{n-k}}\leq2^{C(\beta)n^{2}}\rho(1)^{1-\epsilon(\beta)}.
\]
\end{cor}

\begin{proof}
Choose $C,c'>0$ so that Proposition \ref{prop:branching of Un to Uk for large k}
holds. Set $n_{0}=n$ and, while $n_{j}>n-k$, set $n_{j+1}=\max\{n-k,\lceil(1-\frac{c'}{2})n_{j}\rceil\}$.
For $n\gg_{\beta}1$ this gives integers $n=n_{0}>n_{1}>\cdots>n_{t}=n-k$
with $n_{j}-n_{j+1}<c'n_{j}$ and $t=O_{\beta}(1)$. We prove the
corollary by induction along this sequence.

The base case is Proposition \ref{prop:branching of Un to Uk for large k}.
Let $\rho\in\Irr(\U_{n})$, and suppose that $m_{\tau,\rho}:=\langle\rho|_{\U_{n_{j}}},\tau\rangle_{\U_{n_{j}}}\leq2^{C_{j}(\beta)n^{2}}\rho(1)^{1-\epsilon_{j}(\beta)}$
for every $\tau\in\Irr(\U_{n_{j}})$. Applying Proposition \ref{prop:branching of Un to Uk for large k},
for every $\tau'\in\Irr(\U_{n_{j+1}})$ we obtain:
\begin{align*}
 & \langle\rho|_{\U_{n_{j+1}}},\tau'\rangle_{\U_{n_{j+1}}}=\sum_{\tau\in\Irr(\U_{n_{j}})}m_{\tau,\rho}\langle\tau|_{\U_{n_{j+1}}},\tau'\rangle_{\U_{n_{j+1}}}=\sum_{\tau\in\Irr(\U_{n_{j}})}m_{\tau,\rho}m_{\tau',\tau}\\
 & \leq2^{Cn^{2}}\sum_{\tau\in\Irr(\U_{n_{j}})}m_{\tau,\rho}\tau(1)^{\frac{7}{8}}\leq2^{Cn^{2}+\frac{C_{j}(\beta)n^{2}}{8}}\rho(1)^{\frac{1-\epsilon_{j}(\beta)}{8}}\sum_{\tau\in\Irr(\U_{n_{j}})}\left(m_{\tau,\rho}\tau(1)\right)^{\frac{7}{8}}.
\end{align*}
For $1\leq j<t$, both $n_{j}$ and $n-n_{j}$ are bounded below by
a positive multiple of $n$ depending only on $\beta$. Thus \cite[Proposition 7.2(2)]{AGL}
gives $\#\left\{ \tau\in\Irr(\U_{n_{j}}):m_{\tau,\rho}>0\right\} \leq\rho(1)^{\delta}$
for $n\gg_{\beta,\delta}1$. Applying Jensen's inequality and using
$\sum_{\tau}m_{\tau,\rho}\tau(1)=\rho(1)$, we deduce
\[
\langle\rho|_{\U_{n_{j+1}}},\tau'\rangle_{\U_{n_{j+1}}}\leq2^{Cn^{2}+\frac{C_{j}(\beta)n^{2}}{8}}\rho(1)^{1-\frac{\epsilon_{j}(\beta)}{8}+\delta}.
\]
Taking $\delta=\frac{\epsilon_{j}(\beta)}{16}$ proves the induction
step, with $\epsilon_{j+1}(\beta)=\frac{\epsilon_{j}(\beta)}{16}$
and $C_{j+1}(\beta)=C+\frac{C_{j}(\beta)}{8}$. Since $t$ is bounded
in terms of $\beta$, this proves the corollary.
\end{proof}

\section{\label{sec:Improved-character-estimates}Improved character estimates
for well separated elements}

Given $\rho\in\Irr(\U_{n})$, $\left|\rho(g)\right|$ can be bounded
away from $\rho(1)$ only if the eigenvalues of $g$ are not all contained
in a small disk in $\C$. This motivates the following definition,
which quantitatively measures the distance from the center.
\begin{defn}
\label{def:separated and spread}Given $0<\beta<1$, $0<\gamma\leq\frac{1}{2}$
and $\epsilon>0$, we say that $g\in\U_{n}$ is:
\begin{enumerate}
\item \emph{$(\gamma,\epsilon)$-separated} if its eigenvalues can be partitioned
in two subsets $S_{1},S_{2}$ of size at least $\gamma n$ such that
their Euclidean distance is at least $\epsilon$. 
\item $(\beta,\gamma,\epsilon)$-\emph{separated, }if there are at least
$\beta n$ eigenvalues $\lambda_{1},...,\lambda_{\lceil\beta n\rceil}$
of $g$, such that the diagonal element $(\lambda_{1},...,\lambda_{\lceil\beta n\rceil})\in\U_{\lceil\beta n\rceil}$
is $(\gamma,\epsilon)$-separated.
\item \emph{$(\beta,\epsilon)$-spread} if at most $(1-\beta)n$ of its
eigenvalues lie in any arc of diameter $2\epsilon$ of $\U_{1}$.
\end{enumerate}
\end{defn}

The notions of $(\gamma,\epsilon)$-separation and $(\beta,\epsilon)$-spreadness
were introduced in \cite[Section 3]{AGL}. The former is especially
useful for obtaining character estimates for large representations
via the Weyl character formula. However, it is not robust enough:
generic elements of $\U_{n}$ have small gaps of $\sim\frac{1}{n}$
between consecutive eigenvalues, which means they are poorly separated,
even though their trace could be as small as $0$. To fix this, we
introduce $(\beta,\gamma,\epsilon)$-separation, which is amenable
to the techniques of \cite[Section 3]{AGL}, with the help of Section
\ref{sec:Some-branching-results}, while still capturing elements
of small trace.

The main result of this section is: 
\begin{thm}
\label{thm:large reps small trace}There exist absolute constants
$C',\delta'>0$ such that for every $n\gg1$, every $0<\delta\leq1$,
every element $g\in G_{n}$ with $|\tr(g)|=\widetilde{n}(1-\delta)$
and every $\rho\in\Irr(G_{n})$ with $\rho(1)>(\frac{16}{\delta})^{C'n^{2}}$,
one has
\begin{equation}
\left|\rho(g)\right|\leq\rho(1)^{1-\min\{\delta',\frac{\delta}{20000}\}}.\label{low trace estimates}
\end{equation}
If $\delta<\frac{1}{n}$, then in fact $\left|\rho(g)\right|\leq\rho(1)^{1-\frac{1}{300\widetilde{n}}}$.
\end{thm}

We first prove the theorem for $G_{n}=\U_{n}$ and then treat the
other classical groups at the end of the proof. For $\U_{n}$, we
connect the trace to $(\beta,\gamma,\epsilon)$-separation and then
obtain character estimates for such elements.
\begin{lem}
\label{lem:elements of small trace are separated}For every $n\gg1$,
every $0<\delta\leq1$ and every $g\in\U_{n}$ with $\left|\tr(g)\right|=n(1-\delta),$
the element $g$ is $(1-\frac{\sqrt{\delta}}{4},\max\{\frac{\delta}{8},\frac{1}{n}\},\frac{\delta}{8})$-separated.
\end{lem}

\begin{proof}
Firstly, fewer than $(1-\frac{3\delta}{8})n$ eigenvalues are contained
in an arc $I$ of angular length $\sqrt{\delta}$. Indeed, after rotating
its midpoint to $1$, every $t_{i}\in I$ satisfies $\mathrm{Re}(t_{i})\geq\cos\frac{\sqrt{\delta}}{2}\geq1-\frac{\delta}{8}$.
If $I$ contained at least $(1-\frac{3\delta}{8})n$ eigenvalues,
then
\[
\left|\tr(g)\right|\geq\sum^{n}_{i=1}\mathrm{Re}(t_{i})\geq\left(1-\frac{3\delta}{8}\right)n\left(1-\frac{\delta}{8}\right)-\frac{3\delta n}{8}>n(1-\delta),
\]
a contradiction. Set $M:=\lceil\frac{20}{\delta}\rceil$. By the pigeonhole
principle, there is an arc $I$ of angular length $\frac{2\pi}{M}$
containing at most $\frac{n}{M}\leq\frac{\delta n}{20}$ eigenvalues.
We remove this arc and, after rotating, assume that $I=[0,\frac{2\pi}{M})$.
We write the angles of the remaining $N$ eigenvalues, counted with
multiplicity, as $\frac{2\pi}{M}\leq\alpha_{1}\leq\cdots\leq\alpha_{N}<2\pi$.
We set $\theta_{1}:=\alpha_{\left\lceil \frac{\delta n}{8}\right\rceil }$
and $\theta_{2}:=\alpha_{N-\left\lceil \frac{\delta n}{8}\right\rceil +1}$.
The interval $J:=[\theta_{1},\theta_{2}]$ contains at least
\[
N-2(\left\lceil \frac{\delta n}{8}\right\rceil -1)>\left(1-\frac{\delta}{20}-\frac{\delta}{4}\right)n>\left(1-\frac{3\delta}{8}\right)n
\]
eigenvalues. By the observation above, its angular length exceeds
$\sqrt{\delta}$, so $(\theta_{1},\theta_{2})$ contains at least
$\lfloor\frac{6}{\sqrt{\delta}}\rfloor\geq\frac{5}{\sqrt{\delta}}$
disjoint subarcs of angular length $\frac{\delta}{6}$. By the pigeonhole
principle, one of them, denoted by $I'$, contains at most $\frac{n\sqrt{\delta}}{5}$
eigenvalues. After removing $I'$, we have omitted at most $\frac{\delta n}{20}+\frac{\sqrt{\delta}n}{5}\leq\frac{\sqrt{\delta}n}{4}$
eigenvalues. Since $\frac{2\pi}{M}>\frac{\delta}{6}$, the remaining
eigenvalues lie in two regions, of Euclidean distance at least $\frac{\delta}{8}$,
each containing at least $\frac{\delta n}{8}$ eigenvalues.
\end{proof}

We next prove character estimates for \emph{$(\gamma,\epsilon)$-}separated
elements, improving the dimension threshold in \cite[Theorem 3.6]{AGL}
for fixed $\gamma$ and $\epsilon$:
\begin{prop}
\label{prop:improved exponential bound for separated}For every $n\geq2$,
every $0<\gamma\leq\frac{1}{2}$ and every $\epsilon>0$, the following
holds. If $g\in\U_{n}$ is $(\gamma,\epsilon)$-separated, then for
every $\rho\in\Irr(\U_{n})$ with $\rho(1)>(\frac{2^{8}}{\epsilon})^{2n^{2}}$,
one has
\[
\left|\rho(g)\right|\leq(\frac{2^{8}}{\epsilon})^{n^{2}\gamma(1-\gamma)}\rho(1)^{1-\frac{\gamma(1-\gamma)}{2}}.
\]
In particular, if $\rho(1)>(\frac{2^{8}}{\epsilon})^{4n^{2}}$, then
\[
\left|\rho(g)\right|\leq\rho(1)^{1-\frac{\gamma(1-\gamma)}{4}}.
\]
\end{prop}

The proof is based on Proposition \ref{Prop:Dim ineq} below. 

We first recall some notation from Section \ref{subsec:Irreducible-representations-of}.
Let $1\leq m<n$ be integers, and let $T:=\U^{n}_{1}\subseteq\U_{m}\times\U_{n-m}\subseteq\U_{n}$
be a common maximal torus. We identify its weights with ordered $n$-tuples
of integers. Denote by $\Lambda_{\U_{n}}$ and $\Lambda_{\U_{m}\times\U_{n-m}}$
the sets of dominant weights for the corresponding groups: $(\lambda_{1},\ldots,\lambda_{n})\in\Z^{n}$
is dominant for $\U_{n}$ if $\lambda_{1}\geq\cdots\geq\lambda_{n}$,
and for $\U_{m}\times\U_{n-m}$ if $\lambda_{1}\geq\cdots\geq\lambda_{m}$
and $\lambda_{m+1}\geq\cdots\geq\lambda_{n}$. Denote by $\delta_{\U_{n}}:=(n-1,n-2,\ldots,0)$
and $\delta_{\U_{m}\times\U_{n-m}}:=(m-1,\ldots,0,n-m-1,\ldots,0)$.
Finally, for a weight $\lambda\in\Z^{n}$, write $\psi_{\lambda}(t_{1},\ldots,t_{n}):=\prod^{n}_{i=1}t^{\lambda_{i}}_{i}$.

We now state an improved version of \cite[Proposition 3.4]{AGL}.
In particular, for $\gamma n<m\leq\frac{n}{2}$ for a constant $\gamma>0$,
it is effective for representations of dimension $>2^{O(n^{2})}$
instead of $>n^{O(n^{2})}$ in \cite[Proposition 3.4]{AGL}.
\begin{prop}
\label{Prop:Dim ineq}Let $n\geq2$, $1\le m\le\frac{n}{2}$, let
$\lambda\in\Lambda_{\U_{n}}$ and let $\mu\in\Lambda_{\U_{m}\times\U_{n-m}}$
be dominant weights. Suppose that $\lambda+\delta_{\U_{n}}$ and $\mu+\delta_{\U_{m}\times\U_{n-m}}$
lie in the same $S_{n}$-orbit. Then 
\begin{equation}
\rho_{\mu,\U_{m}\times\U_{n-m}}(1)\le2^{6m(n-m)}\rho_{\lambda,\U_{n}}(1)^{1-\frac{m(n-m)}{2n^{2}}}.\label{eq:improved upper bound on dimension}
\end{equation}
\end{prop}

In order to prove Proposition \ref{Prop:Dim ineq} we need the following
lemma:
\begin{lem}
\label{lem:technical lemma on products}Let $n\in\N$ and $1\leq k\leq n$.
Then for every subset $R=\left\{ r_{1}<r_{2}<...<r_{k}\right\} \subseteq\{1,\dots,n\}$
of size $k$, we have: 
\[
\prod_{1\le a<b\le k}\frac{r_{b}-r_{a}}{b-a}\le e^{k(n-k)}.
\]
\end{lem}

\begin{proof}
Note that
\[
\ln\frac{r_{b}-r_{a}}{b-a}=\ln\left(1+\frac{\sum^{b-1}_{u=a}(r_{u+1}-r_{u}-1)}{b-a}\right)\leq\frac{\sum^{b-1}_{u=a}(r_{u+1}-r_{u}-1)}{b-a}.
\]
Summing over $a<b$ and interchanging the order of summation gives
\begin{align*}
 & \ln\left(\prod_{1\le a<b\le k}\frac{r_{b}-r_{a}}{b-a}\right)\le\sum_{1\le a<b\le k}\sum^{b-1}_{u=a}\frac{r_{u+1}-r_{u}-1}{b-a}=\sum^{k-1}_{u=1}(r_{u+1}-r_{u}-1)\sum_{1\le a\leq u}\sum_{u<b\leq k}\frac{1}{b-a}\\
\leq & \sum^{k-1}_{u=1}(r_{u+1}-r_{u}-1)\sum^{k-1}_{t=1}\frac{\#\left\{ a\leq u<b:b-a=t\right\} }{t}\leq k\sum^{k-1}_{u=1}(r_{u+1}-r_{u}-1)\leq k(n-k).
\end{align*}
This concludes the lemma.
\end{proof}

\begin{proof}[Proof of Proposition \ref{Prop:Dim ineq}]
If $\lambda=(\lambda_{1},\ldots,\lambda_{n})$, then the coordinates
of $\lambda+\delta_{\U_{n}}=(\lambda_{1}+n-1,\lambda_{2}+n-2,\ldots,\lambda_{n})$
are all distinct. Write $(x_{1},...,x_{n}):=(\lambda_{1}+n-1,\lambda_{2}+n-2,\ldots,\lambda_{n})$.
For $1\le i<j\le n$, define $A_{ij}=A_{ji}:=\frac{x_{i}-x_{j}}{j-i}$
and note that $A_{ij}\ge1$. By Weyl's dimension formula, 
\begin{equation}
\rho_{\lambda,\U_{n}}(1)=\prod_{1\le i<j\le n}A_{ij}.\label{eq:formula forrho_lambda}
\end{equation}
The hypothesis that $\lambda+\delta_{\U_{n}}$ and $\mu+\delta_{\U_{m}\times\U_{n-m}}$
lie in the same $S_{n}$-orbit means that the entries of $\mu+\delta_{\U_{m}\times\U_{n-m}}$
are obtained from $x_{1},\ldots,x_{n}$ by splitting them into two
blocks. Thus there is a partition 
\[
\{1,\ldots,n\}=I\sqcup J,\,\,\,\,\,\left|I\right|=m,\,\,\,\,\,\left|J\right|=n-m,
\]
such that the $\U_{m}$-part corresponds to $I$, and the $\U_{n-m}$-part
corresponds to $J$. Write 
\[
I=\{i_{1}<\cdots<i_{m}\},\,\,\,\,J=\{j_{1}<\cdots<j_{n-m}\}.
\]
Denote $\mathrm{Er}_{1}:=\prod_{1\le a<b\le m}\frac{i_{b}-i_{a}}{b-a}$,
$\mathrm{Er}_{2}:=\prod_{1\le a<b\le n-m}\frac{j_{b}-j_{a}}{b-a}$,
\[
D_{\lambda,+}:=\prod_{1\le a<b\le m}A_{i_{a}i_{b}}\prod_{1\le a<b\le n-m}A_{j_{a}j_{b}}\text{\,\,\,\,\,\,and\,\,\,\,\,}D_{\lambda,-}:=\prod_{1\le a\le m}\prod_{1\le b\le n-m}A_{i_{a}j_{b}}.
\]
Applying Weyl's dimension formula to $\U_{m}\times\U_{n-m}$, we obtain
\begin{align*}
\rho_{\mu,\U_{m}\times\U_{n-m}}(1) & =\prod_{1\le a<b\le m}\frac{x_{i_{a}}-x_{i_{b}}}{b-a}\prod_{1\le a<b\le n-m}\frac{x_{j_{a}}-x_{j_{b}}}{b-a}=\mathrm{Er}_{1}\cdot\mathrm{Er}_{2}\cdot D_{\lambda,+},
\end{align*}
and similarly
\[
\rho_{\lambda,\U_{n}}(1)=D_{\lambda,+}D_{\lambda,-}.
\]
Hence, to conclude the proposition, it is enough to show that $\mathrm{Er}_{1}\cdot\mathrm{Er}_{2}\leq2^{O(m(n-m))}$
and that $D_{\lambda,+}\leq2^{O(m(n-m))}\left(D_{\lambda,+}D_{\lambda,-}\right)^{1-\frac{m(n-m)}{2n^{2}}}$. 

Applying Lemma \ref{lem:technical lemma on products} to $I$ and
$J$, we have $\mathrm{Er}_{1}\cdot\mathrm{Er}_{2}\leq e^{2m(n-m)}$.
It remains to bound $D_{\lambda,+}$.

First, we claim that for $i<j$ and $r\notin\{i,j\}$, we have
\begin{equation}
\ln A_{ij}\leq\ln A_{ir}+\ln A_{rj}+\ln\frac{2n}{j-i}.\label{eq:almost triangle inequality}
\end{equation}
Indeed, if $i<r<j$ then $A_{ij}=\frac{(r-i)A_{ir}+(j-r)A_{rj}}{j-i}\le A_{ir}+A_{rj}\le2A_{ir}A_{rj}$.
If $i<j<r$, then 
\[
A_{ij}=\frac{x_{i}-x_{j}}{j-i}\leq\frac{r-i}{j-i}A_{ri}\le\frac{n}{j-i}A_{ri}\le\frac{n}{j-i}A_{ri}A_{rj},
\]
and similarly if $r<i<j$. Summing over all $i'<i''$ in $I$, and
averaging (\ref{eq:almost triangle inequality}) over all $j\in J$
gives: 
\begin{align*}
\sum_{i'<i'':i',i''\in I}\ln A_{i'i''} & \le\frac{1}{n-m}\sum_{i'<i'':i',i''\in I}\sum_{j\in J}\bigl(\ln A_{i'j}+\ln A_{i''j}+\ln\frac{2n}{i''-i'})\\
 & \leq\sum_{i'<i'':i',i''\in I}\ln\frac{2n}{i''-i'}+\frac{m-1}{n-m}\sum_{i'\in I}\sum_{j\in J}\ln A_{i'j}.
\end{align*}
Note that since $i_{b}-i_{a}\geq b-a$, for $I=\left\{ i_{1}<...<i_{m}\right\} $,
we have
\[
\sum_{i'<i'':i',i''\in I}\ln\frac{2n}{i''-i'}\leq\sum_{1\leq a<b\leq m}\ln\frac{2n}{b-a}\leq m\sum^{m-1}_{t=1}\ln\frac{2n}{t}\leq m\sum^{n-1}_{t=1}\ln\frac{2n}{t}\leq2mn,
\]
Hence, 
\[
\sum_{i'<i'':i',i''\in I}\ln A_{i'i''}\leq2mn+\frac{m}{n-m}\ln D_{\lambda,-}
\]
and similarly, 
\[
\sum_{j'<j'':j',j''\in J}\ln A_{j'j''}\leq2(n-m)n+\frac{n-m}{m}\ln D_{\lambda,-}.
\]
Altogether, we get 
\[
\ln D_{\lambda,+}\leq2n^{2}+\left(\frac{m}{n-m}+\frac{n-m}{m}\right)\left(\ln D_{\lambda,-}\right)\leq2n^{2}+\frac{n^{2}}{(n-m)m}\ln\left(D_{\lambda,-}\right).
\]
Multiplying by $\frac{m(n-m)}{n^{2}}$ and taking $\exp$ yields $\left(D_{\lambda,+}\right)^{\frac{(n-m)m}{n^{2}}}\leq e^{2(n-m)m}D_{\lambda,-}$.
In particular, 
\[
\left(D_{\lambda,+}\right)^{1+\frac{(n-m)m}{n^{2}}}\leq e^{2(n-m)m}D_{\lambda,-}D_{\lambda,+}\Rightarrow D_{\lambda,+}\leq e^{2(n-m)m}\left(D_{\lambda,-}D_{\lambda,+}\right)^{1-\frac{(n-m)m}{2n^{2}}}.
\]
Combining both estimates, and using $\frac{1}{1+\alpha}\leq1-\frac{\alpha}{2}$
for $0\leq\alpha\leq\frac{1}{4}$, we get:
\[
\rho_{\mu,\U_{m}\times\U_{n-m}}(1)=\mathrm{Er}_{1}\cdot\mathrm{Er}_{2}\cdot D_{\lambda,+}\leq e^{4m(n-m)}\rho_{\lambda,\U_{n}}(1)^{1-\frac{(n-m)m}{2n^{2}}}.\qedhere
\]
\end{proof}

\begin{proof}[Proof of Proposition \ref{prop:improved exponential bound for separated}]
By assumption, the eigenvalues of $g$ can be partitioned in two
subsets $S_{1},S_{2}$ of sizes $m$ and $n-m$, at distance at least
$\epsilon$, with $\gamma n\leq m\leq n/2$. Repeating the proof of
\cite[Proposition 3.5]{AGL}, using the improved upper bound of (\ref{eq:improved upper bound on dimension}),
and the assumption that $\rho(1)>(\frac{2^{8}}{\epsilon})^{2n^{2}}$
yields the desired estimate:
\[
\left|\rho(g)\right|\leq\binom{n}{m}(\frac{2^{6}}{\epsilon})^{m(n-m)}\rho(1)^{1-\frac{m(n-m)}{2n^{2}}}\leq\rho(1)\cdot(\frac{2^{8}}{\epsilon}\rho(1)^{-\frac{1}{2n^{2}}})^{m(n-m)}\leq(\frac{2^{8}}{\epsilon})^{n^{2}\gamma(1-\gamma)}\rho(1)^{1-\frac{\gamma(1-\gamma)}{2}}.\qedhere
\]
\end{proof}

We now state similar estimates for $(\beta,\gamma,\epsilon)$-separated
elements. 
\begin{cor}
\label{cor:character bounds for almost separated}Given $0<\beta<1$
and $0<\gamma\leq\frac{1}{2}$, there exist $C',\delta'>0$ such that
for every $0<\epsilon<1$ and $n\gg_{\beta}1$ the following holds.
If $g$ is any element of $\U_{n}$ which is $(\beta,\gamma,\epsilon)$-separated,
then for every $\rho\in\Irr(\U_{n})$ with $\rho(1)>(\frac{2}{\epsilon})^{C'n^{2}}$,
one has: 
\begin{equation}
\left|\rho(g)\right|\le\rho(1)^{1-\delta'}.\label{delta bound for almost separated}
\end{equation}
Moreover, there exists an absolute constant $c'>0$ such that if $1-\beta<c'$,
then (\ref{delta bound for almost separated}) holds with $\delta'=\frac{\gamma(1-\gamma)}{80}$
and $C'$ absolute, for every $n\gg1$. 
\end{cor}

\begin{proof}
We may assume that $g=\operatorname{diag}(t_{1},\ldots,t_{n})$ and
that $t':=\operatorname{diag}(t_{k+1},\ldots,t_{n})\in\U_{n-k}$ is
$(\gamma,\epsilon)$-separated, where $0\leq k\leq(1-\beta)n$. If
$k=0$, we apply Proposition \ref{prop:improved exponential bound for separated}.
Assume $k\geq1$. In particular, we may replace $\gamma$ by $\max\{\gamma,\frac{1}{n}\}$.
Setting $m_{\tau,\rho}:=\langle\rho|_{\U_{n-k}},\tau\rangle_{\U_{n-k}}$,
restricting $\rho$ to $\U_{k}\times\U_{n-k}$, and applying the trivial
bound $\left|\pi(t_{1},...,t_{k})\right|\leq\pi(1)$, yields:
\begin{align}
 & \left|\rho(g)\right|=\left|\sum_{\pi\in\Irr(\U_{k}),\tau\in\Irr(\U_{n-k})}\langle\pi\boxtimes\tau,\rho|_{\U_{k}\times\U_{n-k}}\rangle_{\U_{k}\times\U_{n-k}}\pi(t_{1},...,t_{k})\cdot\tau(t')\right|\nonumber \\
\leq & \sum_{\tau\in\Irr(\U_{n-k})}\left|\sum_{\pi\in\Irr(\U_{k})}\langle\pi\boxtimes\tau,\rho|_{\U_{k}\times\U_{n-k}}\rangle_{\U_{k}\times\U_{n-k}}\pi(1)\right|\left|\tau(t')\right|\leq\sum_{\tau\in\Irr(\U_{n-k})}m_{\tau,\rho}\left|\tau(t')\right|.\label{eq:7.6}
\end{align}
By the argument of \cite[Proposition 7.2(2)]{AGL}, the number of
summands in (\ref{eq:7.6}) is at most $\rho(1)^{\widetilde{\delta}}$
for any $\widetilde{\delta}$, if $n\gg_{\widetilde{\delta}}1$. Moreover,
by Corollary \ref{cor:branching of Un to Uk for small k}, we have
$m_{\tau,\rho}\leq2^{C(\beta)n^{2}}\rho(1)^{1-\epsilon(\beta)}$. 

Choose $C'=C'(\beta)>1$ large enough such that $(\frac{2^{8}}{\epsilon})^{4}<(\frac{2}{\epsilon})^{\frac{C'\epsilon(\beta)}{2}}$
and moreover, $2^{C(\beta)}\leq2^{\frac{\epsilon(\beta)}{4}C'}\leq(\frac{2}{\epsilon})^{\frac{\epsilon(\beta)}{4}C'}$.
Hence, for each $\tau\in\Irr(\U_{n-k})$, either:
\begin{enumerate}
\item $\tau(1)\leq\rho(1)^{\frac{\epsilon(\beta)}{2}}$, and then $m_{\tau,\rho}\left|\tau(t')\right|\leq2^{C(\beta)n^{2}}\rho(1)^{1-\frac{\epsilon(\beta)}{2}}\leq\rho(1)^{1-\frac{\epsilon(\beta)}{4}}$. 
\item $\tau(1)>\rho(1)^{\frac{\epsilon(\beta)}{2}}$. Here, since $\tau(1)>\rho(1)^{\frac{\epsilon(\beta)}{2}}\geq(\frac{2}{\epsilon})^{\frac{C'\epsilon(\beta)}{2}n^{2}}>(\frac{2^{8}}{\epsilon})^{4n^{2}}$,
by Proposition \ref{prop:improved exponential bound for separated},
we have $\left|\tau(t')\right|\leq\tau(1)^{1-\frac{\gamma(1-\gamma)}{4}}\leq\tau(1)\cdot\rho(1)^{-\frac{\gamma(1-\gamma)\epsilon(\beta)}{8}}$. 
\end{enumerate}
Hence, for $n\gg_{\beta}1$, taking $\delta'=\frac{\gamma(1-\gamma)\epsilon(\beta)}{10}$
and possibly increasing $C'$, we deduce: 
\[
\left|\rho(g)\right|\leq\sum_{\tau:m_{\tau,\rho}>0}\max\left\{ m_{\tau,\rho}\tau(1)\cdot\rho(1)^{-\frac{\gamma(1-\gamma)\epsilon(\beta)}{8}},\rho(1)^{1-\frac{\epsilon(\beta)}{4}}\right\} \leq2\rho(1)^{1-\frac{\gamma(1-\gamma)\epsilon(\beta)}{8}}\leq\rho(1)^{1-\frac{\gamma(1-\gamma)\epsilon(\beta)}{10}},
\]
where we used $2\leq\rho(1)^{\frac{\epsilon(\beta)}{200n}}\leq\rho(1)^{\frac{\gamma(1-\gamma)\epsilon(\beta)}{100}}$
for $n\gg_{\beta}1$. 

Finally, if $1-\beta<c'$ for $c'>0$ from Proposition \ref{prop:branching of Un to Uk for large k},
then $C(\beta)=C(1-\beta)^{2}$ and $\epsilon(\beta)=\frac{1}{8}$.
Hence, for $n\gg1$,
\[
\left|\rho(g)\right|\leq\rho(1)^{1-\frac{\gamma(1-\gamma)}{80}}.\qedhere
\]
 
\end{proof}

We can now prove Theorem \ref{thm:large reps small trace}.
\begin{proof}[Proof of Theorem \ref{thm:large reps small trace}]
We first consider the case that $G_{n}=\U_{n}$. By Lemma \ref{lem:elements of small trace are separated},
$g$ is $(1-\frac{\sqrt{\delta}}{4},\max\{\frac{\delta}{8},\frac{1}{n}\},\frac{\delta}{8})$-separated. 

If $\frac{\sqrt{\delta}}{4}\ll1$, then by Corollary \ref{cor:character bounds for almost separated},
we have $\left|\rho(g)\right|\le\rho(1)^{1-\frac{\delta}{1000}}$
for every $\rho\in\Irr(\U_{n})$ such that $\rho(1)>(\frac{16}{\delta})^{C'n^{2}}$.
Moreover, if $\delta<\frac{8}{n}$ then $g$ is $(1-\frac{\sqrt{\delta}}{4},\frac{1}{n},\frac{\delta}{8})$-separated,
so $\left|\rho(g)\right|\leq\rho(1)^{1-\frac{1}{100n}}$ for every
$\rho\in\Irr(\U_{n})$ such that $\rho(1)>(\frac{16}{\delta})^{C'n^{2}}$.

Otherwise, $\delta\geq\delta_{0}$, for some absolute $\delta_{0}<\frac{1}{5}$,
and Lemma \ref{lem:elements of small trace are separated} implies
that $g$ is $(\frac{3}{4},\frac{\delta_{0}}{8},\frac{\delta_{0}}{8})$-separated.
Hence, by Corollary \ref{cor:character bounds for almost separated},
there is an absolute constant $\delta'>0$ such that $\left|\rho(g)\right|\le\rho(1)^{1-\delta'}$
for every $\rho\in\Irr(\U_{n})$ with $\rho(1)>(\frac{16}{\delta})^{C'n^{2}}$
for $C'$ large enough. This proves the theorem for $\U_{n}$.

Now let $G_{n}\in\{\mathrm{Sp}_{2n},\mathrm{SO}_{2n},\mathrm{SO}_{2n+1}\}$,
and let $g\in G_{n}$ with $\left|\tr(g)\right|=\widetilde{n}(1-\delta)$.
If $G_{n}=\mathrm{SO}_{2n+1}$, and $\tr(g)<0$, further suppose that
$\delta\geq\frac{2}{n}.$ Corollary \ref{cor:comparing traces} gives
an element $\widetilde{g}\in\U_{n}$ such that $g$ is conjugate to
$i_{n}(\widetilde{g})$ with $\left|\tr(\widetilde{g})\right|\leq n(1-\frac{\delta}{8})$.
By the proof for $\U_{n}$, we deduce that $\left|\tau(\widetilde{g})\right|\le\tau(1)^{1-\min\left\{ \delta',\frac{\delta}{8000}\right\} }$
for every $\tau\in\Irr(\U_{n})$ such that $\tau(1)>(\frac{160}{\delta})^{C'n^{2}}$.
Increasing the constant in the degree hypothesis if necessary, this
estimate applies whenever $\tau(1)>\rho(1)^{\frac{1}{3}}$. By Lemma
\ref{lem:branching to U_n}, by Jensen's inequality, and by \cite[Corollary 3]{GLM12},
for $n\gg1$,
\begin{align*}
\left|\rho(g)\right| & =\left|\sum_{\tau\in\Irr(\U_{n})}m_{\tau,\rho}\tau(\widetilde{g})\right|\leq\sum_{\tau\in\Irr(\U_{n}):\tau(1)>\rho(1)^{\frac{1}{3}}}m_{\tau,\rho}\tau(1)^{1-\min\left\{ \delta',\frac{\delta}{8000}\right\} }+\sum_{\tau\in\Irr(\U_{n}):\tau(1)\leq\rho(1)^{\frac{1}{3}}}m_{\tau,\rho}\tau(1).\\
 & \leq\sum_{\tau\in\Irr(\U_{n}):\tau(1)>\rho(1)^{\frac{1}{3}}}\left(m_{\tau,\rho}\tau(1)\right)^{1-\min\left\{ \frac{\delta'}{2},\frac{\delta}{16000}\right\} }+\sum_{\tau:\,\tau(1)\leq\rho(1)^{\frac{1}{3}},\,m_{\tau,\rho}>0}\rho(1)^{\frac{5}{6}}\\
 & \leq\left(\#\left\{ \tau\in\Irr(\U_{n}):m_{\tau,\rho}>0\right\} \right)^{\min\left\{ \frac{\delta'}{2},\frac{\delta}{16000}\right\} }\rho(1)^{1-\min\left\{ \frac{\delta'}{2},\frac{\delta}{16000}\right\} }+\rho(1)^{\frac{5}{6}+o(1)}\leq\rho(1)^{1-\min(\frac{\delta'}{3},\frac{\delta}{20000})}.
\end{align*}
If $\delta<\frac{1}{n}$, then $\left|\tr(\widetilde{g})\right|\geq n(1-2\delta)$,
so the stronger $\U_{n}$-estimate above and the same argument give
$\left|\rho(g)\right|\leq\rho(1)^{1-\frac{1}{300\widetilde{n}}}$. 

It is left to deal with $\mathrm{SO}_{2n+1}$, and $\delta<\frac{2}{n}$
and $\tr(g)<0$. Write the eigenvalues of $g$ as $1,e^{\pm i\theta_{1}},\ldots,e^{\pm i\theta_{n}}$,
and let $\rho=\rho_{\lambda,\mathrm{SO}_{2n+1}}$ for a partition
$\lambda=(\lambda_{1},\dots,\lambda_{n})$. Set $\mu:=(\lambda_{1}+\frac{1}{2},\dots,\lambda_{n}+\frac{1}{2})$.
Since $\delta<\frac{2}{n}$, for each $1\leq j\leq n$ we have: 
\[
3-2n+2\cos(\theta_{j})\leq1+2\sum^{n}_{u=1}\cos(\theta_{u})=\tr(g)=-(2n+1)(1-\delta)<-2n+3+\frac{2}{n},
\]
so $\cos(\theta_{j})\leq\frac{1}{n}$, and in particular, $\left|1-e^{i\theta_{j}}\right|^{2}=2-2\cos(\theta_{j})\geq2-\frac{2}{n}\geq1$
for every $j$. Comparing the type $B_{n}$ and $D_{n}$ Weyl character
formulas gives:
\[
\left|\rho_{\lambda,\mathrm{SO}_{2n+1}}(g)\right|\leq\frac{2\rho_{\mu,\mathrm{Spin}_{2n}}(1)}{\prod^{n}_{j=1}\left|1-e^{-i\theta_{j}}\right|}\leq2\rho_{\mu,\mathrm{Spin}_{2n}}(1),
\]
where $\rho_{\mu,\mathrm{Spin}_{2n}}$ is the irreducible $\mathrm{Spin}_{2n}$-representation
with highest weight $\mu$. Since $\rho_{\lambda,\mathrm{SO}_{2n+1}}\hookrightarrow\bigotimes^{n}_{i=1}\Sym^{\lambda_{i}}(\mathbb{C}^{2n+1})$,
we have: 
\[
\rho_{\lambda,\mathrm{SO}_{2n+1}}(1)\leq\prod^{n}_{i=1}{2n+\lambda_{i} \choose 2n}\leq e^{2n^{2}}\prod^{n}_{i=1}\left(1+\frac{\lambda_{i}}{2n}\right)^{2n}\leq e^{2n^{2}}\left(\prod^{n}_{i=1}\left(1+\frac{\lambda_{i}}{n+\frac{1}{2}-i}\right)\right)^{2n}.
\]
In particular, 
\[
\left|\rho_{\lambda,\mathrm{SO}_{2n+1}}(g)\right|\leq2\rho_{\mu,\mathrm{Spin}_{2n}}(1)\leq2\cdot\frac{2^{n-1}\rho_{\lambda,\mathrm{SO}_{2n+1}}(1)}{\prod^{n}_{i=1}\left(1+\frac{\lambda_{i}}{n+\frac{1}{2}-i}\right)}\leq(2e)^{n}\rho_{\lambda,\mathrm{SO}_{2n+1}}(1)^{1-\frac{1}{2n}}\leq\rho_{\lambda,\mathrm{SO}_{2n+1}}(1)^{1-\frac{1}{4n}},
\]
after possibly increasing $C'$. The proof is concluded.
\end{proof}

\section{\label{sec:Flattening-lemma}Flattening lemma}

In this section, we establish the main flattening result, showing
that the convolution of two class functions flattens significantly
in the range $\left\Vert f\right\Vert _{2}=2^{\Theta(n^{2})}$. This
section serves as a bridge, in the case when $\frac{\left|\tr(g)\right|}{\widetilde{n}}\ll1$,
between the results of $\mathsection$\ref{sec:Reduction-to-hook}
which are effective for characters of degree $<2^{c'n^{2}}$, for
a small absolute $c'>0$, and the results of $\mathsection$\ref{sec:Improved-character-estimates},
which are effective when the degree is $2^{C'n^{2}}$ for a large
absolute $C'>0$. 

Throughout this section, $\mu_{G}$ denotes normalized Haar measure,
and we write $\mu=\mu_{\SU_{n}}$ when the group is clear. We set
$C_{g}=g^{\SU_{n}}$ and denote its invariant probability measure
by $\mu_{C_{g}}$.
\begin{thm}
\label{thm:flattening}For every $c,C>0$, there exists $\epsilon>0$
such that for every $n\gg_{C,c}1$ and all conjugation-invariant functions
$f,h\in L^{2}(\mathrm{SU}_{n})$ with $\left\Vert f\right\Vert _{1},\left\Vert h\right\Vert _{1}\le1$
and $2^{cn^{2}}\leq\left\Vert f\right\Vert _{2},\left\Vert h\right\Vert _{2}\leq2^{Cn^{2}}$,
we have 
\[
\left\Vert f*h\right\Vert ^{2}_{2}\le\frac{\left\Vert f\right\Vert _{2}\left\Vert h\right\Vert _{2}}{2^{\epsilon n^{2}}}.
\]
\end{thm}

Following the strategy of Bourgain and Gamburd \cite{BG08b}, we first
split the functions into \emph{approximate level sets}, where an approximate
level set for a function $f$ is defined as $f^{-1}(U)$ for some
open set $U\subseteq\mathbb{C}$. This allows us to reduce the problem
to the case where $f$ and $h$ are normalized indicator functions. 
\begin{lem}
\label{lem: from functions to level sets}Let $f,h\in L^{2}(\mathrm{SU}_{n})$
be nonzero functions with $\left\Vert f\right\Vert _{1},\left\Vert h\right\Vert _{1}\le1$.
There exists an absolute constant $K_{0}\in\N$, such that if $K\geq K_{0}$,
and if 
\[
\left\Vert f*h\right\Vert ^{2}_{2}\ge\frac{\left\Vert f\right\Vert _{2}\left\Vert h\right\Vert _{2}}{K},
\]
then there exist approximate level sets $A,B$ for $f,h$ such that
\[
\left\Vert 1_{A}*1_{B}\right\Vert ^{2}_{2}\ge\frac{\mu(A)^{1.5}\mu(B)^{1.5}}{2^{24}K\log^{4}K},
\]
where $\mu(A),\mu(B)\in\left(\frac{1}{K^{8}\left\Vert f\right\Vert _{2}\left\Vert h\right\Vert _{2}},\frac{K^{5}}{\left\Vert f\right\Vert _{2}\left\Vert h\right\Vert _{2}}\right)$.
\end{lem}

\begin{proof}
Let $\frac{\left\Vert f\right\Vert ^{2}_{2}}{2(6rK)^{3}}<M_{f}<\frac{\left\Vert f\right\Vert ^{2}_{2}}{(6rK)^{3}}$
and $\frac{\left\Vert h\right\Vert ^{2}_{2}}{2(6rK)^{3}}<M_{h}<\frac{\left\Vert h\right\Vert ^{2}_{2}}{(6rK)^{3}}$
with $r=\lfloor5\log_{2}K\rfloor$. We decompose $f$ and $h$ into
approximate level sets
\begin{align*}
f_{-1}(g) & :=f(g)\mathbf{1}_{\left|f(g)\right|<M_{f}},\\
f_{i}(g) & :=f(g)\mathbf{1}_{\left|f(g)\right|\in(M_{f}2^{i},M_{f}2^{i+1})},\,\,\text{for }0\le i\le r-1,\\
f_{r}(g) & :=f(g)\mathbf{1}_{\left|f(g)\right|>M_{f}2^{r}},
\end{align*}
and similarly for $h$. We choose the thresholds $M_{h}$ and $M_{f}$
so that all boundary level sets have measure zero, which is possible
because only countably many levels have positive measure. Then $f=\sum^{r}_{i=-1}f_{i}$
and $h=\sum^{r}_{i=-1}h_{i}$ almost everywhere. By the triangle inequality,
$\left\Vert f*h\right\Vert _{2}\le\sum_{i,j}\left\Vert f_{i}*h_{j}\right\Vert _{2}$.
Since there are $(r+2)^{2}$ pairs of indices, there must exist some
pair $(i_{0},j_{0})$ such that: 
\begin{equation}
\left\Vert f_{i_{0}}*h_{j_{0}}\right\Vert ^{2}_{2}\ge\frac{\left\Vert f*h\right\Vert ^{2}_{2}}{(r+2)^{4}}\ge\frac{\left\Vert f\right\Vert _{2}\left\Vert h\right\Vert _{2}}{K(r+2)^{4}}.\label{eq:lower bound via pigeonhole}
\end{equation}
We claim that the indices $i_{0}$ and $j_{0}$ must lie in the range
$\left\{ 0,\dots,r-1\right\} $. For $i=-1$, by Young's convolution
inequality and since $\left\Vert h_{j}\right\Vert _{1}\le\left\Vert h\right\Vert _{1}\le1$,
we have $\left\Vert f_{-1}*h_{j}\right\Vert ^{2}_{2}\le\left\Vert f_{-1}\right\Vert ^{2}_{2}\left\Vert h_{j}\right\Vert ^{2}_{1}\le\left\Vert f_{-1}\right\Vert ^{2}_{2}$.
By H\"older's inequality, and since $K\geq\frac{\left\Vert f\right\Vert _{2}\left\Vert h\right\Vert _{2}}{\left\Vert f*h\right\Vert ^{2}_{2}}\geq\max\left\{ \frac{\left\Vert f\right\Vert _{2}}{\left\Vert h\right\Vert _{2}},\frac{\left\Vert h\right\Vert _{2}}{\left\Vert f\right\Vert _{2}}\right\} $,
we have: 
\[
\left\Vert f_{-1}*h_{j}\right\Vert ^{2}_{2}\le\left\Vert f_{-1}\right\Vert ^{2}_{2}\le\left\Vert f_{-1}\right\Vert _{\infty}\left\Vert f_{-1}\right\Vert _{1}\le M_{f}\leq\frac{\left\Vert f\right\Vert _{2}\left\Vert h\right\Vert _{2}}{(6r)^{3}K^{2}},
\]
which contradicts the lower bound of (\ref{eq:lower bound via pigeonhole})
if $K\gg1$. Thus $i_{0}\ne-1$, and similarly $j_{0}\ne-1$.

For $i=r$, we observe 
\[
\left\Vert f_{r}*h_{j}\right\Vert ^{2}_{2}\le\left\Vert f_{r}\right\Vert ^{2}_{1}\left\Vert h_{j}\right\Vert ^{2}_{2}\le\frac{\left\Vert f_{r}\right\Vert ^{4}_{2}}{M^{2}_{f}2^{2r}}\left\Vert h_{j}\right\Vert ^{2}_{2}\le\frac{\left\Vert f\right\Vert ^{4}_{2}\left\Vert h\right\Vert ^{2}_{2}}{M^{2}_{f}2^{2r}}\leq\frac{4\left\Vert h\right\Vert ^{2}_{2}(6rK)^{6}}{2^{2r}}\le\frac{\left\Vert h\right\Vert _{2}\left\Vert f\right\Vert _{2}(6r)^{7}}{K^{3}}.
\]
This contradicts (\ref{eq:lower bound via pigeonhole}), implying
$i_{0}\ne r$ (and similarly $j_{0}\ne r$).

Therefore, there exist $i,j\in\{0,\dots,r-1\}$ such that $\left\Vert f_{i}*h_{j}\right\Vert ^{2}_{2}\ge\frac{\left\Vert f\right\Vert _{2}\left\Vert h\right\Vert _{2}}{4Kr^{4}}$.
Let $A$ and $B$ be the supports of $f_{i}$ and $h_{j}$ respectively.
Then: 
\[
\left\Vert f_{i}*h_{j}\right\Vert ^{2}_{2}\le(M_{f}2^{i+1})^{2}(M_{h}2^{j+1})^{2}\left\Vert 1_{A}*1_{B}\right\Vert ^{2}_{2}.
\]
Additionally, since $\left\Vert f_{i}\right\Vert _{2}\left\Vert h_{j}\right\Vert _{2}\ge M_{f}M_{h}2^{i+j}\sqrt{\mu(A)\mu(B)}$,
we obtain: 
\[
\left\Vert f_{i}*h_{j}\right\Vert ^{2}_{2}\ge\frac{M_{f}M_{h}2^{i+j}\sqrt{\mu(A)\mu(B)}}{4Kr^{4}}.
\]
Combining these inequalities yields: 
\[
\left\Vert 1_{A}*1_{B}\right\Vert ^{2}_{2}\ge\frac{\sqrt{\mu(A)\mu(B)}}{2^{6}Kr^{4}M_{f}M_{h}2^{i+j}}.
\]
Noting that $M_{f}2^{i}\mu(A)\le\left\Vert f_{i}\right\Vert _{1}\le1$
(and similarly for $B$), we substitute $M_{f}2^{i}\le1/\mu(A)$ to
conclude: 
\[
\left\Vert 1_{A}*1_{B}\right\Vert ^{2}_{2}\ge\frac{\mu(A)^{1.5}\mu(B)^{1.5}}{2^{6}Kr^{4}}.
\]
Finally, since $\frac{1}{K}\leq\frac{\left\Vert f\right\Vert _{2}}{\left\Vert h\right\Vert _{2}}\leq K$,
for $K\gg1$, we have:
\[
\frac{1}{K^{8}\left\Vert f\right\Vert _{2}\left\Vert h\right\Vert _{2}}\leq\frac{\left\Vert h\right\Vert _{2}}{4Kr^{4}}\frac{(6rK)^{6}}{\left\Vert f\right\Vert ^{3}_{2}K^{10}}\leq\left\Vert f_{i}*h_{j}\right\Vert ^{2}_{2}\cdot\frac{(6rK)^{6}}{\left\Vert f\right\Vert ^{4}_{2}2^{2r}}\leq\frac{\left\Vert f_{i}\right\Vert ^{2}_{2}}{M^{2}_{f}2^{2i+2}}\leq\mu(A)\leq\frac{2(6rK)^{3}}{\left\Vert f\right\Vert ^{2}_{2}}\leq\frac{K^{5}}{\left\Vert f\right\Vert _{2}\left\Vert h\right\Vert _{2}},
\]
and similarly for $\mu(B)$. This concludes the proof.
\end{proof}

The following lemma is a non-commutative analogue of the Balog\textendash Szemer\'edi\textendash Gowers
theorem, due to Tao \cite[Theorem 5.4]{Tao08}. A subset $H\subseteq G$
of a group $G$ is called a \emph{$K$-approximate subgroup} if $H$
contains the identity, is symmetric ($H=H^{-1}$) and the product
set $H^{2}$ is contained in at most $K$ left translates of $H$.
\begin{lem}
\label{lem:non commutative Balog--Szemeredi--Gowers.}Let $A,B$ be
nonempty open sets in a compact Lie group $G$. Let $K\geq2$ and
suppose that 
\[
\left\Vert 1_{A}*1_{B}\right\Vert ^{2}_{2}\ge\frac{\mu_{G}(A)^{1.5}\mu_{G}(B)^{1.5}}{K}.
\]
Then there exists an open $K^{O(1)}$-approximate subgroup $H$, and
$a,b\in G$ such that 
\[
\mu_{G}(aH\cap A)\ge\frac{\mu_{G}(A)}{K^{O(1)}},\text{ \,\,\,\,\,}\mu_{G}(Hb\cap B)\ge\frac{\mu_{G}(B)}{K^{O(1)}},
\]
where $\left(\mu_{G}(A)\mu_{G}(B)\right)^{\frac{1}{2}}K^{-O(1)}\leq\mu_{G}(H)\leq K^{O(1)}\left(\mu_{G}(A)\mu_{G}(B)\right)^{\frac{1}{2}}$.
\end{lem}

We now specialize to conjugation-invariant (class) functions $f,h\in L^{2}(\SU_{n})$,
and show that if $\left\Vert f*h\right\Vert ^{2}_{2}$ remains large
compared to $\left\Vert f\right\Vert _{2}\left\Vert h\right\Vert _{2}$,
then we can identify a specific conjugacy class with discriminant
bounded below that correlates with an approximate subgroup.

Before the next lemmas, we recall the following fact: 
\begin{fact}
\label{fact:Weyl integration formula}For every $f\in L^{1}(\SU_{n})$
the following holds:
\[
\int_{\mathrm{SU}_{n}}f(x)\mu_{\mathrm{SU}_{n}}=\frac{1}{n!}\int_{T}\left(\int_{t^{\mathrm{SU}_{n}}}f(x)\mu_{t^{\mathrm{SU}_{n}}}\right)\triangle_{n}(t)^{2}\mu_{T},
\]
where $T\subseteq\SU_{n}$ is a maximal torus, and $\triangle_{n}:\SU_{n}\rightarrow\R_{\geq0}$
is defined by $\triangle_{n}(g):=\prod_{1\leq i<j\leq n}\left|t_{i}-t_{j}\right|$
for $g$ with eigenvalues $t_{1},...,t_{n}$. In particular, if $f$
is a class function, then
\[
\int_{\mathrm{SU}_{n}}f(x)\mu_{\mathrm{SU}_{n}}=\frac{1}{n!}\int_{T}f(t)\triangle_{n}(t)^{2}\mu_{T}.
\]
 
\end{fact}

\begin{lem}
\label{lem:reduction to discriminant}Let $n\geq2$ and $K\geq\max\{K_{0},2\}$,
where $K_{0}$ is as in Lemma \ref{lem: from functions to level sets}.
Suppose $f,h\in L^{2}(\mathrm{SU}_{n})$ are non-zero class functions
satisfying $\left\Vert f*h\right\Vert ^{2}_{2}\geq\left\Vert f\right\Vert _{2}\left\Vert h\right\Vert _{2}/K$
and $\left\Vert f\right\Vert _{1},\left\Vert h\right\Vert _{1}\le1$.
Then there exists a conjugacy class $C=g^{\SU_{n}}$ with $\triangle_{n}(g)^{2}\ge(K^{O(1)}\left\Vert f\right\Vert _{2}\left\Vert h\right\Vert _{2})^{-1}$,
and an open $K^{O(1)}$-approximate subgroup $H$ such that 
\[
\mu_{C}(H)=\Pr_{x\sim\mu_{\mathrm{SU}_{n}}}[xgx^{-1}\in H]\ge K^{-O(1)}\,\,\,\text{and}\,\,\,\frac{K^{-O(1)}}{\left\Vert f\right\Vert _{2}\left\Vert h\right\Vert _{2}}\leq\mu_{\mathrm{SU}_{n}}(H)\leq\frac{K^{O(1)}}{\left\Vert f\right\Vert _{2}\left\Vert h\right\Vert _{2}}.
\]
\end{lem}

\begin{proof}
By approximation in $L^{2}$ by continuous class functions with $L^{1}$-norm
at most one, allowing $K$ to be replaced by $2K$ and the $L^{2}$-norms
to change by factors at most two, we may assume that $f$ and $h$
are continuous class functions. The resulting fixed factors are absorbed
into the powers of $K$, since $K\geq2$. 

For simplicity, set $\mu:=\mu_{\SU_{n}}$. By Lemma \ref{lem: from functions to level sets},
there exist approximate level sets $A,B$ such that $\left\Vert 1_{A}*1_{B}\right\Vert ^{2}_{2}\ge K^{-O(1)}\mu(A)^{1.5}\mu(B)^{1.5}$,
where $\mu(A)$ and $\mu(B)$ are comparable to $(\left\Vert f\right\Vert _{2}\left\Vert h\right\Vert _{2})^{-1}$
within polynomial factors of $K$. Since $f$ and $h$ are continuous
class functions, both $A$ and $B$ are open and conjugation-invariant
(unions of conjugacy classes). Applying Lemma \ref{lem:non commutative Balog--Szemeredi--Gowers.},
we find an open $K^{O(1)}$-approximate subgroup $H'$ and an element
$a\in\SU_{n}$ such that $\mu(H')\ge\mu(A\cap aH')\ge K^{-O(1)}\mu(A)\ge(K^{O(1)}\left\Vert f\right\Vert _{2}\left\Vert h\right\Vert _{2})^{-1}$.

Define normalized indicators $f_{A}=\frac{1_{A}}{\mu(A)}$ and $f'_{A}(g)=f_{A}(g^{-1})$.
The convolution $f_{A}*f'_{A}$ represents the probability density
of $xy^{-1}$ where $x,y$ are drawn uniformly from $A$. Such an
element falls into the approximate subgroup $H:=aH'H'^{-1}a^{-1}=aH'^{2}a^{-1}$
with probability $\alpha\ge K^{-O(1)}$. Note that $H=aH'^{2}a^{-1}$
is an open $K^{O(1)}$-approximate subgroup, and
\[
\frac{1}{K^{O(1)}\left\Vert f\right\Vert _{2}\left\Vert h\right\Vert _{2}}\leq\mu(H')\leq\mu(H'{}^{2})=\mu(H)\leq\frac{K^{O(1)}}{\left\Vert f\right\Vert _{2}\left\Vert h\right\Vert _{2}}.
\]
Since $A$ is a union of conjugacy classes, $f_{A}*f'_{A}$ is also
a class function. By Young's inequality, $\left\Vert f_{A}*f'_{A}\right\Vert _{2}\le\left\Vert f_{A}\right\Vert _{2}$.
Let $\delta=\frac{\alpha}{\left\Vert f_{A}\right\Vert _{2}}$. By
Fact \ref{fact:Weyl integration formula}, the set $S=\left\{ g\in\SU_{n}:\triangle_{n}(g)\le\delta\right\} $
has measure bounded by $\frac{\delta^{2}}{n!}$. We bound the probability
that $xy^{-1}$ falls into $S$: 
\[
\langle f_{A}*f'_{A},1_{S}\rangle\le\left\Vert f_{A}*f'_{A}\right\Vert _{2}\left\Vert 1_{S}\right\Vert _{2}\le\left\Vert f_{A}\right\Vert _{2}\frac{\delta}{\sqrt{n!}}=\frac{\alpha}{\sqrt{n!}}.
\]
Thus, $xy^{-1}$ lies in $H$ but \emph{not} in $S$ with probability
at least $\alpha(1-1/\sqrt{n!})$. Applying Fact \ref{fact:Weyl integration formula}
to $f_{A}*f'_{A}\cdot1_{H\backslash S}$ gives 
\begin{align*}
K^{-O(1)} & \leq\alpha(1-\frac{1}{\sqrt{n!}})\leq\frac{1}{n!}\int_{T}\left(\int_{t^{\mathrm{SU}_{n}}}f_{A}*f'_{A}\cdot1_{H\backslash S}(x)\mu_{t^{\mathrm{SU}_{n}}}\right)\triangle_{n}(t)^{2}\mu_{T}\\
 & =\frac{1}{n!}\int_{T}f_{A}*f'_{A}(t)\left(\int_{t^{\mathrm{SU}_{n}}}1_{H\backslash S}(x)\mu_{t^{\mathrm{SU}_{n}}}\right)\triangle_{n}(t)^{2}\mu_{T}\leq\underset{t\in T}{\sup}\mu_{t^{\mathrm{SU}_{n}}}(H\backslash S).
\end{align*}
This guarantees the existence of a conjugacy class $C=t^{\mathrm{SU}_{n}}$
disjoint from $S$ such that $\mu_{C}(H)\ge K^{-O(1)}$. Since $t\notin S$,
we have $\triangle_{n}(t)^{2}>\delta^{2}\ge(K^{O(1)}\left\Vert f\right\Vert _{2}\left\Vert h\right\Vert _{2})^{-1}$,
completing the proof. 
\end{proof}

The following lemma is a Kronecker-type result, asserting that the
eigenvalues of $g^{r}$ have small low-order Fourier coefficients
for some $r$ in a sufficiently large interval.
\begin{lem}
\label{lem: Kronecker Fourier}For every $\gamma,C>0$ and every $M\in\N$,
there exists $R\in\mathbb{N}$ such that the following holds for every
$n\gg_{\gamma,M}1$. For every $g\in\mathrm{SU}_{n}$ with $\triangle_{n}(g)>2^{-Cn^{2}}$,
there exists $1\leq r\leq R$ such that:
\[
\left|\tr(g^{rk})\right|\le\gamma n
\]
for every $1\le k\le M$.
\end{lem}

\begin{proof}
We choose a large integer $R$ (dependent on $C,M,\gamma$) and take
$r$ uniformly at random from the interval $[1,R]$. We aim to bound
the following quantity:
\[
\mathbb{E}_{r}\left[\sum^{M}_{k=1}\left|\tr(g^{rk})\right|^{2}\right]=\sum^{M}_{k=1}\mathbb{E}_{r}[\left|\tr(g^{rk})\right|^{2}].
\]
Let $\lambda_{1},\dots,\lambda_{n}$ be the eigenvalues of $g$. For
a fixed $k$,
\begin{equation}
\mathbb{E}_{r}[\left|\tr(g^{rk})\right|^{2}]=\sum^{n}_{i=1}\sum^{n}_{j=1}\mathbb{E}_{r}[(\lambda_{i}\overline{\lambda_{j}})^{rk}].\label{eq:expectation}
\end{equation}
Using the bound on the geometric series, for terms where $(\lambda_{i}\overline{\lambda_{j}})^{k}\neq1$:
\[
\left|\mathbb{E}_{r}[(\lambda_{i}\overline{\lambda_{j}})^{rk}]\right|=\frac{1}{R}\left|\sum^{R}_{r=1}(\lambda_{i}\overline{\lambda_{j}})^{rk}\right|=\frac{1}{R}\left|\frac{(\lambda_{i}\overline{\lambda_{j}})^{kR}-1}{(\lambda_{i}\overline{\lambda_{j}})^{k}-1}\right|=\frac{1}{R}\left|\frac{\lambda^{kR}_{i}-\lambda^{kR}_{j}}{\lambda^{k}_{i}-\lambda^{k}_{j}}\right|\leq\min\left(1,\frac{2}{R\left|\lambda^{k}_{i}-\lambda^{k}_{j}\right|}\right).
\]
We define a threshold parameter $\gamma'=\frac{\gamma^{2}}{M}$. For
a fixed $k$, let $\mathcal{G}_{k}=(\mathcal{V},\mathcal{E}_{k})$
be the graph with vertices $\mathcal{V}=\{1,...,n\}$, and edges $\mathcal{E}_{k}$,
where, for $i\neq j$, $\{i,j\}\in\mathcal{E}_{k}$ if $\left|\lambda^{k}_{i}-\lambda^{k}_{j}\right|<\frac{4}{\gamma'R}$.
For distinct pairs not in $\mathcal{E}_{k}$, the absolute value of
each contribution to (\ref{eq:expectation}) is at most $\frac{\gamma'}{2}$,
hence: 
\begin{equation}
\mathbb{E}_{r}[\left|\tr(g^{rk})\right|^{2}]\le n+\frac{\gamma'n^{2}}{2}+2\left|\mathcal{E}_{k}\right|.\label{eq:8.3}
\end{equation}
We now show that:
\begin{claim*}
If $R\gg_{C,\gamma,M}1$, then for every $1\le k\le M$, one has $\left|\mathcal{E}_{k}\right|\le\frac{\gamma'n^{2}}{8}$.
\end{claim*}
\begin{proof}
Suppose there exists $k\in[1,M]$ such that $\left|\mathcal{E}_{k}\right|>\frac{\gamma'n^{2}}{8}$.
Then there exists a vertex $v\in\{1,\dots,n\}$ of degree $\ge\frac{\gamma'n}{4}$.
We denote by $S\subseteq\{1,\dots,n\}$ the set of indices $j$ such
that $\{v,j\}\in\mathcal{E}_{k}$. Note that $\left|S\right|\ge\frac{\gamma'n}{4}$.

Denote by $\omega_{k}\in\U_{1}$ a primitive $k$-th root of unity.
For every $j\in S$, since $\left|\lambda^{k}_{j}-\lambda^{k}_{v}\right|<\frac{4}{\gamma'R}$,
there exists an integer $0\leq m_{j}\leq k-1$ such that: 
\[
\left|\lambda_{j}-\lambda_{v}\omega^{m_{j}}_{k}\right|\leq4\frac{\left|\lambda^{k}_{j}-\lambda^{k}_{v}\right|}{k}<\frac{16}{k\gamma'R}.\tag{\ensuremath{\star}}
\]
We partition $S$ based on the choice of $m_{j}$. By the Pigeonhole
Principle, there exists a subset $S'\subseteq S$ and a fixed exponent
$m_{0}$ such that $\left|S'\right|\ge\frac{\left|S\right|}{k}\ge\frac{\gamma'n}{4k}$,
and $(\star)$ holds for all $j\in S'$. Consequently, for any pair
$i,j\in S'$, by the triangle inequality: 
\[
\left|\lambda_{i}-\lambda_{j}\right|\le\left|\lambda_{i}-\lambda_{v}\omega^{m_{0}}_{k}\right|+\left|\lambda_{v}\omega^{m_{0}}_{k}-\lambda_{j}\right|<\frac{32}{k\gamma'R},
\]
so a significant fraction of pairs of eigenvalues are extremely close.
In particular,
\[
\triangle_{n}(g)=\prod_{i,j\in S',i<j}\left|\lambda_{i}-\lambda_{j}\right|\prod_{i\notin S'\text{ or }j\notin S',i<j}\left|\lambda_{i}-\lambda_{j}\right|\le2^{n^{2}}\prod_{i,j\in S',i<j}\left|\lambda_{i}-\lambda_{j}\right|\le2^{n^{2}}\left(\frac{32}{k\gamma'R}\right)^{\binom{\left|S'\right|}{2}}.
\]
Since $\left|S'\right|\ge\frac{\gamma'n}{4k}$, for $R\gg_{C,\gamma,M}1$,
we have $\triangle_{n}(g)\le2^{-Cn^{2}}$, and a contradiction. 
\end{proof}

Since $\gamma'=\frac{\gamma^{2}}{M}$, by the claim and by (\ref{eq:8.3}),
for $n>\frac{4}{\gamma'}=\frac{4M}{\gamma^{2}}$,
\[
\mathbb{E}_{r}\left[\sum^{M}_{k=1}\left|\tr(g^{rk})\right|^{2}\right]\le\sum^{M}_{k=1}\left(n+\frac{\gamma'n^{2}}{2}+2\frac{\gamma'n^{2}}{8}\right)\leq M\gamma'n^{2}=\gamma^{2}n^{2}.
\]
In particular, there exists $r_{0}\in[1,R]$ such that $\sum^{M}_{k=1}\left|\tr(g^{r_{0}k})\right|^{2}\le\gamma^{2}n^{2}$
and therefore $\left|\tr(g^{r_{0}k})\right|\le\gamma n$, for every
$k\in[1,M]$. This concludes the proof.
\end{proof}

\begin{lem}
\label{lem:small_traces_imply_small_chars}For every $\delta>0$,
there exist $\gamma>0$ and $M\in\mathbb{N}$ such that for every
$n\gg_{\delta}1$, and every $g\in\mathrm{SU}_{n}$ with $\left|\tr(g^{k})\right|\le\gamma n$
for every $1\le k\le M$, one has: 
\[
\left|\rho(g)\right|\le\rho(1)^{\delta}
\]
for every $\rho\in\Irr(\SU_{n})$ with $\rho(1)\ge2^{\delta n^{2}}$.
In particular, $\left\Vert \mu_{C_{g}}*\mu_{C_{g}}*\mu_{C_{g}}\right\Vert _{\infty}\le2^{3\delta n^{2}+1}.$
\end{lem}

\begin{proof}
It suffices to treat $0<\delta\leq\frac{1}{12}$. Take $M>e^{\frac{10^{6}}{\delta}}$,
and choose $c'=c'(\delta)>0$ sufficiently small in terms of $\delta$
as specified below. By following the proof of Theorem \ref{thm:Main theorem estimates for symmetric},
only applying Proposition \ref{prop:character estiates for symmetric and exterior- powers of trace}(1)
instead of Proposition \ref{prop:character estiates for symmetric and exterior- powers of trace}(2),
we get there exists $\gamma(\delta,M,c')>0$, such that for $n\gg_{\delta}1$,
if $\left|\tr(g^{k})\right|\leq\gamma n$ for every $1\leq k\leq M$,
then $\left|h_{m,\U_{n}}(g)\right|\leq h_{m,\U_{n}}(1)^{\frac{\delta}{4000}}$
for every $c'n\leq m\leq\frac{(M+1)n}{2}$, and $\left|e_{m,\U_{n}}(g)\right|\leq e_{m,\U_{n}}(1)^{\frac{\delta}{4000}}$
for every $c'n\leq m\leq(1-c')n$. By Corollary \ref{cor:bounds for high symmetric powers},
by possibly enlarging $M$, and decreasing $\gamma>0$, we deduce
that 
\[
\left|h_{m,\U_{n}}(g)\right|<h_{m,\U_{n}}(1)^{\frac{\delta}{4000}},\text{ for every }m\geq\frac{(M+1)n}{2}.
\]
In particular, from the discussion around (\ref{eq:final bound on hook}),
it follows that $\left|s_{(a|b),\U_{n}}(g)\right|\leq n^{2}(\frac{2e}{c'})^{2c'n}\cdot s_{(a|b),\U_{n}}(1)^{\frac{\delta}{500}}$,
for every $a,b\in\Z_{\geq0}$ with $b<n$. By the generalized Giambelli's
identity (Theorem \ref{thm:generalized Giambelli}), as in the proof
of Theorem \ref{thm:Main theorem character estimates}, it follows
that $\left|\rho(g)\right|<\rho(1)^{\delta},$ whenever $\rho(1)>2^{cn^{2}}$
for $0<c<\delta$ fixed, provided $c'$ is sufficiently small in terms
of $c,\delta$. In particular, taking $c=\delta/2$, for every $g\in\SU_{n}$
as above we have 
\begin{align*}
\left\Vert \mu^{*3}_{C_{g}}\right\Vert _{\infty} & =\underset{x\in\SU_{n}}{\sup}\left|\sum_{\rho\in\Irr(\SU_{n})}\frac{\rho(g)^{3}}{\rho(1)^{2}}\overline{\rho(x)}\right|\le\sum_{\rho\in\Irr(\SU_{n})}\frac{\left|\rho(g)\right|^{3}}{\rho(1)}\\
 & \le\sum_{\rho:\,\rho(1)>2^{cn^{2}}}\rho(1)^{3\delta-1}+\sum_{\rho:\,\rho(1)\leq2^{cn^{2}}}\rho(1)^{2}.
\end{align*}
By \cite[Theorem 2]{GLM12}, $\sum_{\rho:\,\rho(1)>2^{cn^{2}}}\rho(1)^{3\delta-1}<2$
for $\delta\leq\frac{1}{12}$ and $n\gg_{\delta}1$, and by \cite[Theorem 1]{GLM12},
$\sum_{\rho:\,\rho(1)\leq2^{cn^{2}}}\rho(1)^{2}\leq2^{3\delta n^{2}}$.
The lemma is concluded.
\end{proof}

\begin{lem}
\label{lem:measure_growth}For every $0<c<1$ and $C>0$, there exists
$\epsilon>0$ and $L\in\mathbb{N}$ such that for every $n\gg_{c}1$,
if $g\in\SU_{n}$ satisfies $\triangle_{n}(g)>2^{-Cn^{2}}$, then
for every Borel $\tilde{A}\subseteq C_{g}$ with $\mu_{C_{g}}(\tilde{A})\ge2^{-\epsilon n^{2}}$,
there exists $1\leq l\leq L$, such that:
\[
\mu_{\SU_{n}}(\tilde{A}^{l})\ge2^{-cn^{2}}.
\]
\end{lem}

\begin{proof}
Fix $C,c>0$. For each $r\in\mathbb{N}$, denote $\varphi_{r}:\SU_{n}\to\SU_{n}$
by $X\mapsto X^{r}$. Note that $(\varphi_{r})_{*}\mu_{C_{g}}=\mu_{C_{g^{r}}}$
for every $r\in\mathbb{N}$. If $\mu_{C_{g}}(\tilde{A})\ge2^{-\epsilon n^{2}}$,
then we also have: 
\[
\mu_{C_{g^{r}}}(\varphi_{r}(\tilde{A}))=(\varphi_{r})_{*}\mu_{C_{g}}(\varphi_{r}(\tilde{A}))\ge\mu_{C_{g}}(\tilde{A})\ge2^{-\epsilon n^{2}}.
\]
Applying Lemma \ref{lem:small_traces_imply_small_chars} with $\delta=\frac{c}{12}$,
we can find $\gamma(c)>0$ and $M(c)\in\mathbb{N}$ so that the statement
of the lemma holds. By Lemma \ref{lem: Kronecker Fourier}, there
exists $R(c,C)\in\N$ and $1\leq r\leq R$ (depending on $g$), such
that if we write $\tilde{g}:=g^{r}$, then: 
\begin{equation}
\left|\tr(\tilde{g}^{k})\right|\le\gamma n\quad\text{for all }1\le k\le M,\label{eq:trace_bound}
\end{equation}
so that the assumption of Lemma \ref{lem:small_traces_imply_small_chars}
is satisfied. In particular, $\left|\rho(\tilde{g})\right|\le\rho(1)^{\frac{c}{12}}$
for every $\rho\in\Irr(\SU_{n})$ with $\rho(1)\ge2^{\frac{c}{12}n^{2}}$.
We now use the fact that $\varphi_{r}(\tilde{A})\subseteq\tilde{A}^{r}$
has a large density in $C_{\tilde{g}}$, and the flattening of the
distribution $\mu^{*3}_{C_{\tilde{g}}}$ to deduce that $\mu(\tilde{A}^{3r})$
is large. More precisely, for $t\in\N$, let $\mathrm{mult}_{t}:\left(C_{\widetilde{g}}\right)^{t}\rightarrow\SU_{n}$
be the map $(x_{1},...,x_{t})\mapsto x_{1}\cdot...\cdot x_{t}$, so
that $(\mathrm{mult}_{t})_{*}\mu^{t}_{C_{\widetilde{g}}}=\mu^{*t}_{C_{\widetilde{g}}}$.
Let $S:=\operatorname{mult}_{3}(\left(\varphi_{r}(\widetilde{A})\right)^{\times3})\subseteq\tilde{A}^{3r}$.
Then:
\begin{equation}
\mu^{*3}_{C_{\tilde{g}}}(S)=(\mathrm{mult}_{3})_{*}\mu^{3}_{C_{\widetilde{g}}}(S)\ge\left(\mu_{C_{\tilde{g}}}(\varphi_{r}(\tilde{A}))\right)^{3}\ge2^{-3\epsilon n^{2}}.\label{eq:lower bound}
\end{equation}
To pass to the Haar measure on $\SU_{n}$, we use the density bound
from Lemma \ref{lem:small_traces_imply_small_chars}: 
\begin{equation}
\mu^{*3}_{C_{\tilde{g}}}(S)=\int_{S}\frac{d\mu^{*3}_{C_{\tilde{g}}}}{d\mu_{\SU_{n}}}d\mu_{\SU_{n}}\le\left\Vert \mu^{*3}_{C_{\tilde{g}}}\right\Vert _{\infty}\cdot\mu_{\SU_{n}}(S).\label{eq:upper bound}
\end{equation}
Rearranging (\ref{eq:lower bound}) and (\ref{eq:upper bound}) implies:
\[
\mu_{\SU_{n}}(\tilde{A}^{3r})\ge\mu_{\SU_{n}}(S)\ge\frac{2^{-3\epsilon n^{2}}}{2^{\frac{c}{2}n^{2}}}=2^{-(\frac{c}{2}+3\epsilon)n^{2}}.
\]
Taking $\epsilon<\frac{c}{12}$ and $l=3r$, with $L=3R$, implies
the lemma.
\end{proof}

We can now prove the main theorem of the section.
\begin{proof}[Proof of Theorem \ref{thm:flattening}]
Fix $C,c>0$. Let $0<\epsilon\ll_{C,c}1$, and let $K:=2^{\epsilon n^{2}}.$
Let $f,h$ be with $\left\Vert f\right\Vert _{1}\le1,\left\Vert h\right\Vert _{1}\le1$
and $\left\Vert f\right\Vert _{2},\left\Vert h\right\Vert _{2}\in[2^{cn^{2}},2^{Cn^{2}}]$.
We would like to prove that $\left\Vert f*h\right\Vert ^{2}_{2}\le\frac{\left\Vert f\right\Vert _{2}\left\Vert h\right\Vert _{2}}{K}$.
Suppose that this fails to hold, then by Lemma \ref{lem:reduction to discriminant},
there exists a conjugacy class $A:=g^{\SU_{n}}$ with $\triangle_{n}(g)^{2}\ge\frac{1}{K^{O(1)}2^{2Cn^{2}}}\ge2^{-3Cn^{2}}$,
and a $K^{O(1)}$-approximate subgroup $H$ with $\mu_{A}(H)\ge K^{-O(1)}$
and $\mu_{\SU_{n}}(H)\le\frac{K^{O(1)}}{2^{cn^{2}}}\le2^{-cn^{2}/2}$.

By Lemma \ref{lem:measure_growth}, taking $\tilde{A}:=A\cap H$,
for $n\gg_{C,c}1$, we have $\mu_{\SU_{n}}((A\cap H)^{l})\geq2^{-cn^{2}/8}$
for some $1\leq l\leq L$, where $L$ depends only on $C,c$. Now
for $0<\epsilon\ll_{C,c}1$: 
\[
2^{-\frac{cn^{2}}{8}}\leq\mu_{\SU_{n}}((A\cap H)^{l})\leq\mu_{\SU_{n}}(H^{l})\le K^{O(l)}\mu_{\SU_{n}}(H)\le2^{-\frac{cn^{2}}{2}}K^{O(l)}\le2^{-\frac{cn^{2}}{4}},
\]
and a contradiction.
\end{proof}

\section{\label{sec:Concentration-inequalities-for}Concentration inequalities
for small conjugacy classes in compact Lie groups}

In the previous sections we obtained all ingredients for obtaining
character estimates for elements $g$ of $G_{n}$ with $\left|\tr(g)\right|=\widetilde{n}(1-\delta)<c\widetilde{n}$
for some absolute constant $c>0$. To deal with the elements $g$
satisfying $\left|\tr(g)\right|\geq c\widetilde{n}$, we will show
in Section \ref{sec:Proof-of-the} that with very high probability,
after $t=\Theta(\frac{1}{\delta})$ convolutions, the trace of a random
element with law $\mu^{*t}_{C_{g}}$ is concentrated around its expectation,
whose absolute value is $<c\widetilde{n}$, so that we can reduce
to this regime. In this section we prove concentration inequalities
for trace of convolutions of conjugacy classes, needed for this proof. 
\begin{defn}
\label{def:Lipschitz}Let $r\in\N$ , let $G_{n}\in\left\{ \U_{n},\mathrm{SO}_{2n},\mathrm{SO}_{2n+1},\mathrm{Sp}_{2n}\right\} $
and let $\ggm_{n}$ be its Lie algebra. We endow $G_{n}$ with the
$\mathrm{HS}$-distance given by 
\[
d(A,B):=\left\Vert A-B\right\Vert _{\mathrm{HS}}=\sqrt{\tr((A-B)(A-B)^{*})}.
\]
We endow $G^{r}_{n}$ with the metric $d((A_{1},\dots,A_{r}),(B_{1},\dots,B_{r})):=\sqrt{\sum^{r}_{i=1}d(A_{i},B_{i})^{2}}$.
We say that a function $f:G^{r}_{n}\rightarrow\C$ is \emph{$L$-Lipschitz},
for a constant $L\geq0$ if for every $\overrightarrow{A},\overrightarrow{B}\in G^{r}_{n}$
it holds that
\[
\left|f(\overrightarrow{B})-f(\overrightarrow{A})\right|\leq L\cdot d(\overrightarrow{A},\overrightarrow{B}).
\]
We say that a function $f:G_{n}\rightarrow\C$ is \emph{$L$-Lipschitz},
for a constant $L\geq0$ if for every pair of distinct $A,B\in G_{n}$
it holds that
\[
\frac{\left|f(B)-f(A)\right|}{\left\Vert A-B\right\Vert _{\mathrm{HS}}}\leq L.
\]
If $f$ is a smooth function, then it is $L$-Lipschitz whenever it
satisfies: 
\[
\underset{g\in G_{n}}{\max}\left\Vert \nabla f(g)\right\Vert :=\underset{g\in G_{n}}{\max}\underset{X\in\mathfrak{g}_{n}:\left\Vert X\right\Vert _{\mathrm{HS}}=1}{\sup}\left|\frac{d}{dt}f(\exp(tX)g)|_{t=0}\right|\leq\frac{2L}{\pi}.
\]
\end{defn}

We use a concentration inequality due to Bakry\textendash \'Emery
(see \cite[Theorem 5.17]{Mec19} and \cite{BE85}). We state here
the version for $\C$-valued functions, which follows by applying
\cite[Theorem 5.17]{Mec19} for $\mathrm{Re}f$ and $\mathrm{Im}f$. 
\begin{thm}[{cf.~\cite[Theorems 5.16 and 5.17]{Mec19}}]
\label{thm:Bakry-Emery}Let $G_{n}\in\left\{ \U_{n},\mathrm{SO}_{2n},\mathrm{SO}_{2n+1},\mathrm{Sp}_{2n}\right\} $,
let $r\in\N$ and let $f:G^{r}_{n}\rightarrow\C$ be an $L$-Lipschitz
function with $L>0$. Then for every $s>0$: 
\[
\mu_{G^{r}_{n}}\left[\left|f(x)-\E(f)\right|\geq s\right]<4e^{-\frac{\widetilde{n}}{100L^{2}}s^{2}}.
\]
\end{thm}

Let $A,B\in G_{n}$, with $\left|\tr(A)\right|=\widetilde{n}(1-\delta)$
and $\left|\tr(B)\right|=\widetilde{n}(1-\varepsilon)$ for $0\leq\varepsilon,\delta\leq1$.
Denote
\[
f_{G_{n},A,B}(g)=\tr(BgAg^{-1}).
\]

\begin{lem}
\label{lem:bound on Lipschitz}Let $G_{n}\in\left\{ \U_{n},\mathrm{SO}_{2n},\mathrm{SO}_{2n+1},\mathrm{Sp}_{2n}\right\} $.
Then $f_{G_{n},A,B}:G_{n}\rightarrow\C$ is $L$-Lipschitz for
\[
L\leq\min\left\{ 4\widetilde{n}\sqrt{\delta\varepsilon},4\sqrt{2\min(\delta,\varepsilon)\widetilde{n}}\right\} .
\]
\end{lem}

\begin{proof}
Since $\left|\tr(A)\right|=\widetilde{n}(1-\delta)$ and $\left|\tr(B)\right|=\widetilde{n}(1-\varepsilon)$,
we can write $\tr(A)=\alpha\widetilde{n}(1-\delta)$, $\tr(B)=\beta\widetilde{n}(1-\varepsilon)$
for some $\alpha,\beta\in\U_{1}$. Hence, $A=\alpha I_{\widetilde{n}}+A_{0}$
and $B=\beta I_{\widetilde{n}}+B_{0}$, where $\tr(A_{0})=-\alpha\widetilde{n}\delta$
and $\tr(B_{0})=-\beta\widetilde{n}\varepsilon$. By Cauchy\textendash Schwarz
and the invariance of the Hilbert\textendash Schmidt norm under multiplication
by unitary matrices, for every $g,h\in G_{n}$ one has: 
\begin{align*}
 & \left|f_{G_{n},A,B}(g)-f_{G_{n},A,B}(h)\right|=\left|\tr\left(B_{0}(gA_{0}g^{-1}-hA_{0}h^{-1})\right)\right|\\
= & \left|\tr\left(B_{0}\left((g-h)A_{0}g^{-1}+hA_{0}(g^{-1}-h^{-1})\right)\right)\right|\\
\leq & 2\min\left\{ \left\Vert A_{0}\right\Vert _{\mathrm{HS}}\left\Vert B_{0}\right\Vert _{\mathrm{op}},\left\Vert B_{0}\right\Vert _{\mathrm{HS}}\left\Vert A_{0}\right\Vert _{\mathrm{op}}\right\} \left\Vert g-h\right\Vert _{\mathrm{HS}}.
\end{align*}
Note that $\left\Vert A_{0}\right\Vert _{\mathrm{HS}}=\left\Vert A-\alpha I_{\widetilde{n}}\right\Vert _{\mathrm{HS}}=\sqrt{2\delta\widetilde{n}}$
and similarly $\left\Vert B_{0}\right\Vert _{\mathrm{HS}}=\left\Vert B-\beta I_{\widetilde{n}}\right\Vert _{\mathrm{HS}}=\sqrt{2\varepsilon\widetilde{n}}$.
Moreover, 
\[
\left\Vert B_{0}\right\Vert _{\mathrm{op}}\leq\min\left\{ 2,\left\Vert B_{0}\right\Vert _{\mathrm{HS}}\right\} =\min\left\{ 2,\sqrt{2\varepsilon\widetilde{n}}\right\} ,
\]
and similarly $\left\Vert A_{0}\right\Vert _{\mathrm{op}}\leq\min\left\{ 2,\sqrt{2\delta\widetilde{n}}\right\} $.
Combining the above, we deduce that:
\[
L\leq2\min\left\{ \left\Vert A_{0}\right\Vert _{\mathrm{HS}}\left\Vert B_{0}\right\Vert _{\mathrm{op}},\left\Vert B_{0}\right\Vert _{\mathrm{HS}}\left\Vert A_{0}\right\Vert _{\mathrm{op}}\right\} \leq\min\left\{ 4\widetilde{n}\sqrt{\delta\varepsilon},4\sqrt{2\min(\delta,\varepsilon)\widetilde{n}}\right\} .\qedhere
\]
\end{proof}

\begin{lem}
\label{lem:convolving two conjugacy classes}Let $A,B\in G_{n}$ with
$\tr(A)=\alpha\widetilde{n}(1-\delta)$ and $\tr(B)=\beta\widetilde{n}(1-\varepsilon)$
for $0<\varepsilon,\delta\leq1$ and $\alpha,\beta\in\U_{1}$.
\begin{enumerate}
\item Suppose that $\min(\delta,\varepsilon)<\frac{2}{\widetilde{n}}$.
Then for every $u>0$, 
\[
\mu_{G_{n}}\left[\left|\tr(BgAg^{-1})-\alpha\beta\widetilde{n}(1-\delta)(1-\varepsilon)\right|\geq\frac{\delta\widetilde{n}}{u}\right]<4e^{-\frac{\widetilde{n}\delta}{1600\varepsilon u^{2}}}.
\]
\item If $\min(\delta,\varepsilon)\geq\frac{2}{\widetilde{n}}$, then for
every $u>0$, 
\[
\mu_{G_{n}}\left[\left|\tr(BgAg^{-1})-\alpha\beta\widetilde{n}(1-\delta)(1-\varepsilon)\right|\geq\frac{\delta\widetilde{n}}{u}\right]<4e^{-\frac{\delta^{2}\widetilde{n}^{2}}{3200u^{2}\min(\delta,\varepsilon)}}.
\]
\end{enumerate}
\end{lem}

\begin{proof}
Note that $\E_{g\sim\mu_{G_{n}}}f_{G_{n},A,B}(g)$ is the Fourier
coefficient of $\mu_{C_{A}}*\mu_{C_{B}}$ at the standard representation.
Schur's lemma gives:
\[
\E_{g\sim\mu_{G_{n}}}f_{G_{n},A,B}(g)=\frac{\tr(A)\tr(B)}{\widetilde{n}}=\alpha\beta\widetilde{n}(1-\delta)(1-\varepsilon).
\]
By Lemma \ref{lem:bound on Lipschitz}, the Lipschitz constant of
$f_{G_{n},A,B}:G_{n}\rightarrow\C$ is bounded by $4\widetilde{n}\sqrt{\delta\varepsilon}$
in the case of Item (1), and by $4\sqrt{2\min(\delta,\varepsilon)\widetilde{n}}$
in the case of Item (2). Hence, the lemma follows by applying $s=\frac{\delta\widetilde{n}}{u}$
to Theorem \ref{thm:Bakry-Emery}.
\end{proof}

We now state a corollary:
\begin{cor}
\label{cor:result for elements of delta>c/n^2}Let $A\in G_{n}$ be
an element with $\tr(A)=\widetilde{n}(1-\delta)$ for $0<\delta<1$.
Let $C>1$, and let $g_{1},...,g_{k}$ be independent Haar-random
elements of $G_{n}$. Then: 
\begin{enumerate}
\item If $\delta\geq\widetilde{n}^{-1.7}$, then for every $n\gg_{C}1$,
every integer $1\leq k\leq\frac{C}{\delta}$, and every $1\leq s\leq n^{0.1}$:
\begin{equation}
\mu^{\otimes k}_{G_{n}}\left[\left|\tr(Ag_{1}Ag^{-1}_{1}...g_{k}Ag^{-1}_{k})-\widetilde{n}(1-\delta)^{k+1}\right|\geq\frac{2\delta\widetilde{n}k}{s}\right]\leq e^{-\frac{\delta\widetilde{n}^{2}k}{40000s^{2}}}.\label{eq:probability on iterated conv}
\end{equation}
\item For every $n\gg1$, every integer $1\leq k\leq\widetilde{n}^{\frac{3}{4}}$
and every $1\leq s\leq\widetilde{n}^{0.1}$, 
\[
\mu^{\otimes k}_{G_{n}}\left[\left|\tr(Ag_{1}Ag^{-1}_{1}...g_{k}Ag^{-1}_{k})-\widetilde{n}(1-\delta)^{k+1}\right|\geq\frac{2\delta\widetilde{n}k}{s}\right]\leq e^{-\frac{\widetilde{n}}{60000s^{2}}}.
\]
\end{enumerate}
\end{cor}

\begin{proof}
Set $B_{0}=A$, and for each $1\leq i\leq k$, define $B_{i}=B_{i-1}g_{i}Ag^{-1}_{i}=Ag_{1}Ag^{-1}_{1}...g_{i}Ag^{-1}_{i}$.
In each step, we consider the error term:
\[
\mathrm{Err}_{i}:=\left|\tr(B_{i-1}g_{i}Ag^{-1}_{i})-\tr(B_{i-1})(1-\delta)\right|.
\]
We define $\mathcal{A}_{\mathrm{i,good}}:=\left\{ \mathrm{Err}_{i}<\frac{\delta\widetilde{n}}{s}\right\} $
and $\mathcal{A}_{i,\mathrm{bad}}:=\left\{ \mathrm{Err}_{i}\geq\frac{\delta\widetilde{n}}{s}\right\} $.
Further set $J:=\left\lceil \log_{2}(2k)\right\rceil $ and define
the following events: 
\[
\mathcal{A}_{i,j,\mathrm{bad}}:=\begin{cases}
\left\{ \frac{2^{j-1}\delta\widetilde{n}}{s}\leq\mathrm{Err}_{i}<\frac{2^{j}\delta\widetilde{n}}{s}\right\}  & \text{if }1\leq j<J\\
\left\{ \mathrm{Err}_{i}\geq\frac{2^{J-1}\delta\widetilde{n}}{s}\right\}  & \text{if }j=J.
\end{cases}
\]
Note that $\mathcal{A}_{i,\mathrm{bad}}$ is a disjoint union $\mathcal{A}_{i,\mathrm{bad}}=\bigcup^{J}_{j=1}\mathcal{A}_{i,j,\mathrm{bad}}$.
Note that the matrix $B_{i-1}$ is determined if $g_{1},...,g_{i-1}$
are known. By Lemma \ref{lem:bound on Lipschitz}, for every fixed
$B_{i-1}$, the Lipschitz constant of $f_{G_{n},A,B_{i-1}}$ is bounded
by $4\sqrt{2\delta\widetilde{n}}$. By Lemma \ref{lem:convolving two conjugacy classes},
taking $u=\frac{s}{2^{j-1}}$ it follows that: 
\begin{equation}
\mathrm{Pr}\left[\mathcal{A}_{i,j,\mathrm{bad}}|g_{1},...,g_{i-1}\right]\leq4e^{-\frac{\delta\widetilde{n}^{2}2^{2j-2}}{3200s^{2}}}.\label{eq:conditional probability}
\end{equation}
Next, note that 
\begin{align}
\left|\tr(B_{k})-\widetilde{n}(1-\delta)^{k+1}\right| & =\left|\sum^{k}_{i=1}(1-\delta)^{k-i}\left(\tr(B_{i})-\tr(B_{i-1})(1-\delta)\right)\right|\nonumber \\
 & \leq\sum^{k}_{i=1}(1-\delta)^{k-i}\cdot\mathrm{Err}_{i}\leq\sum^{k}_{i=1}\mathrm{Err}_{i}.\label{eq:telescoping error}
\end{align}
Let $k_{j}$ be the number of occurrences of the event $\mathcal{A}_{i,j,\mathrm{bad}}$.
Note that the contribution of the good events to $\sum^{k}_{i=1}\mathrm{Err}_{i}$
is at most $\frac{k\delta\widetilde{n}}{s}$. If $k_{J}>0$, then
$k_{J}\geq1\geq\frac{k}{2^{2J+1}}$. Otherwise, by (\ref{eq:telescoping error}),
in order for the event in (\ref{eq:probability on iterated conv})
to hold, we must have:
\[
\frac{k\delta\widetilde{n}}{s}+\sum^{J}_{j=1}k_{j}\frac{2^{j}\delta\widetilde{n}}{s}\geq\sum^{k}_{i=1}\mathrm{Err}_{i}\geq\frac{2\delta\widetilde{n}k}{s},
\]
and hence $\sum^{J-1}_{j=1}k_{j}2^{j}\geq k$. In particular, there
must exist $1\leq j_{0}\leq J$ such that $k_{j_{0}}\geq\frac{k}{2^{2j_{0}+1}}$.
Finally, by union bound on the index $j_{0}$ and the possible $k_{j_{0}}$,
and by the uniform bound on the conditional probability in (\ref{eq:conditional probability}),
we deduce, for $\delta\geq\widetilde{n}^{-1.7}$ and $k\leq\frac{C}{\delta}\leq C\widetilde{n}^{1.7}$,
for $n\gg_{C}1$: 
\begin{align*}
 & \Pr\left[\left|\tr(B_{k})-\widetilde{n}(1-\delta)^{k+1}\right|\geq\frac{2\delta\widetilde{n}k}{s}\right]\leq\sum^{J}_{j_{0}=1}\sum^{k}_{k_{j_{0}}=\left\lceil \frac{k}{2^{2j_{0}+1}}\right\rceil }\sum_{I\subseteq[k]:\left|I\right|=k_{j_{0}}}\mathrm{Pr}\left[\bigcap_{i\in I}\mathcal{A}_{i,j_{0},\mathrm{bad}}\right]\\
\leq & \sum^{J}_{j_{0}=1}\sum^{k}_{k_{j_{0}}=\left\lceil \frac{k}{2^{2j_{0}+1}}\right\rceil }\left(4ke^{-\frac{\delta\widetilde{n}^{2}2^{2j_{0}-2}}{3200s^{2}}}\right)^{k_{j_{0}}}\leq\sum^{J}_{j_{0}=1}\sum^{k}_{k_{j_{0}}=\left\lceil \frac{k}{2^{2j_{0}+1}}\right\rceil }e^{-\frac{\delta\widetilde{n}^{2}2^{2j_{0}-2}k_{j_{0}}}{4000s^{2}}}\leq2ke^{-\frac{\delta\widetilde{n}^{2}k}{32000s^{2}}}<e^{-\frac{\delta\widetilde{n}^{2}k}{40000s^{2}}},
\end{align*}
where we used the fact that $\frac{\delta\widetilde{n}^{2}}{s^{2}}\geq\widetilde{n}^{0.1}$,
so that $4ke^{-\frac{\delta\widetilde{n}^{2}2^{2j_{0}-2}}{3200s^{2}}}\leq e^{-\frac{\delta\widetilde{n}^{2}2^{2j_{0}-2}}{4000s^{2}}}$
for $n\gg_{C}1$. This proves Item (1). 

We turn to Item (2). Let $i_{\min}$ be the first step $1\leq i\leq k$
such that $\left|\tr(B_{i})-\widetilde{n}(1-\delta)^{i+1}\right|\geq\frac{2\delta\widetilde{n}i}{s}$,
and set $i_{\min}=\infty$ if no such step exists. For such $i_{\min}$,
if $\left|\tr(B_{i})\right|=\widetilde{n}(1-\varepsilon_{i})$, then
$\varepsilon_{i}\leq4\delta(i+1)$ for every $0\leq i\leq k$ with
$i<i_{\min}$. Set $\widetilde{\mathcal{A}}_{i,j,\mathrm{bad}}:=\mathcal{A}_{i,j,\mathrm{bad}}\cap\left\{ i_{\min}\geq i\right\} $.
We then repeat the argument above, only replacing (\ref{eq:conditional probability})
by the following: 
\[
\mathrm{Pr}\left[\widetilde{\mathcal{A}}_{i,j,\mathrm{bad}}|g_{1},...,g_{i-1}\right]\leq4e^{-\frac{\widetilde{n}2^{2j-2}}{6400is^{2}}},
\]
which follows from the proof of Lemma \ref{lem:convolving two conjugacy classes},
using $\varepsilon_{i-1}\leq4\delta i$ on $\{i_{\min}\geq i\}$.
Since $u\leq k\leq\widetilde{n}^{\frac{3}{4}}$, and $s\leq\widetilde{n}^{0.1}$
we have $4ue^{-\frac{\widetilde{n}2^{2j_{0}-2}}{6400us^{2}}}\leq e^{-\frac{\widetilde{n}2^{2j_{0}-2}}{7000us^{2}}}$
for $n\gg1$. In particular, for $n\gg1$:
\begin{align*}
 & \Pr\left[\left|\tr(B_{k})-\widetilde{n}(1-\delta)^{k+1}\right|\geq\frac{2\delta\widetilde{n}k}{s}\right]\leq\sum^{k}_{u=1}\sum^{J}_{j_{0}=1}\sum^{u}_{k_{j_{0}}=\left\lceil \frac{u}{2^{2j_{0}+1}}\right\rceil }\sum_{I\subseteq[u]:\left|I\right|=k_{j_{0}}}\mathrm{Pr}\left[\bigcap_{i\in I}\widetilde{\mathcal{A}}_{i,j_{0},\mathrm{bad}}\right]\\
\leq & \sum^{k}_{u=1}\sum^{J}_{j_{0}=1}\sum^{u}_{k_{j_{0}}=\left\lceil \frac{u}{2^{2j_{0}+1}}\right\rceil }\left(4ue^{-\frac{\widetilde{n}2^{2j_{0}-2}}{6400us^{2}}}\right)^{k_{j_{0}}}\leq\sum^{k}_{u=1}\sum^{J}_{j_{0}=1}2e^{-\frac{\widetilde{n}}{56000s^{2}}}\leq e^{-\frac{\widetilde{n}}{60000s^{2}}}.\qedhere
\end{align*}
\end{proof}

To deal with very small values of $\delta$, we use Chebyshev's inequality.
\begin{lem}
\label{lem:very small delta}Let $A\in G_{n}$ satisfy $\left|\operatorname{tr}(A)\right|=\widetilde{n}(1-\delta)$
for some $0<\delta<1$. Then for every $n\gg1$, and every $k\in\mathbb{Z}_{\geq1}$,
we have: 
\[
\Pr\left[\left|\operatorname{tr}B_{k}-\widetilde{n}\left(\frac{\operatorname{tr}(A)}{\widetilde{n}}\right)^{k+1}\right|>\sqrt{\widetilde{n}}(k+1)\delta\right]\leq\frac{10}{\widetilde{n}}.
\]
\end{lem}

\begin{proof}
We first prove the lemma for $G_{n}=\U_{n}$. Then $\operatorname{tr}\otimes\operatorname{tr}^{\vee}=\rho\oplus\mathrm{triv}$,
where $\rho=\rho_{(1,0,....,0,-1),\mathrm{U}_{n}}$ is the adjoint
representation. If $\left|\operatorname{tr}(A)\right|=\widetilde{n}(1-\delta)$,
then $\rho(A)=\left|\operatorname{tr}(A)\right|^{2}-1=\widetilde{n}^{2}(1-\delta)^{2}-1$.
By Schur's lemma, 
\begin{equation}
\mathbb{E}_{g_{1},...,g_{k}}\left(\operatorname{tr}B_{k}\right)=n\left(\frac{\operatorname{tr}(A)}{n}\right)^{k+1},\label{eq:formula for expectation}
\end{equation}
 and moreover, 
\[
\mathbb{E}_{g_{1},...,g_{k}}\left(\left|\operatorname{tr}B_{k}\right|^{2}\right)=\frac{\rho(A)^{k+1}}{\rho(1)^{k}}+1=(\widetilde{n}^{2}-1)\cdot\left(1-\delta'\right)^{k+1}+1,
\]
where $\delta':=(1+\frac{1}{\widetilde{n}^{2}-1})\delta(2-\delta)$.
Applying Taylor's theorem for $(1-x)^{k+1}$ near $\delta(2-\delta)$,
since its second derivative in $[0,2]$ is bounded by $(k+1)^{2}$,
we get
\begin{align*}
 & (\widetilde{n}^{2}-1)\cdot\left(\left(1-\delta'\right)^{k+1}-(1-\delta(2-\delta))^{k+1}\right)\\
\leq & -(k+1)\left(1-\delta(2-\delta)\right)^{k}\delta(2-\delta)+(\widetilde{n}^{2}-1)(k+1)^{2}\left(\delta'-\delta(2-\delta)\right)^{2}.
\end{align*}
Moreover, $\left(1-(1-\delta(2-\delta))^{k+1}\right)\leq(k+1)\delta(2-\delta)$.
Applying both inequalities yields: 
\begin{align*}
 & \E_{g_{1},...,g_{k}}\left(\left|\tr B_{k}-\E_{g_{1},...,g_{k}}\left(\tr B_{k}\right)\right|^{2}\right)=\E_{g_{1},...,g_{k}}\left(\left|\tr B_{k}\right|^{2}\right)-\left|\E_{g_{1},...,g_{k}}\left(\tr B_{k}\right)\right|^{2}\\
= & (\widetilde{n}^{2}-1)\cdot\left(1-\delta'\right)^{k+1}+1-\widetilde{n}^{2}(1-\delta(2-\delta))^{k+1}\\
= & (\widetilde{n}^{2}-1)\cdot\left(\left(1-\delta'\right)^{k+1}-(1-\delta(2-\delta))^{k+1}\right)+\left(1-(1-\delta(2-\delta))^{k+1}\right)\\
\leq & k(k+1)\delta^{2}(2-\delta)^{2}+(\widetilde{n}^{2}-1)(k+1)^{2}\left(\delta'-\delta(2-\delta)\right)^{2}\leq6(k+1)^{2}\delta^{2}.
\end{align*}
By Chebyshev's inequality, we conclude 
\[
\Pr\left[\left|\operatorname{tr}B_{k}-\widetilde{n}\left(\frac{\operatorname{tr}(A)}{\widetilde{n}}\right)^{k+1}\right|>\sqrt{\widetilde{n}}(k+1)\delta\right]\leq\frac{6}{\widetilde{n}}.
\]
For $G_{n}\in\left\{ \mathrm{Sp}_{\widetilde{n}},\mathrm{SO}_{\widetilde{n}}\right\} $
the proof strategy is similar, with an additional complication that
$\operatorname{tr}\otimes\operatorname{tr}^{\vee}$ splits into three
irreducible summands $\mathrm{triv}+s_{(1|0),G_{n}}\oplus s_{(0|1),G_{n}}$.
Note that $s_{(1|0),\mathrm{\mathrm{SO}}_{\widetilde{n}}}\oplus\mathrm{triv}=\mathrm{Sym}^{2}\mathbb{C}^{\widetilde{n}}$
and $s_{(0|1),\mathrm{\mathrm{SO}}_{\widetilde{n}}}=\wedge^{2}\mathbb{C}^{\widetilde{n}}$,
and $s_{(1|0),\mathrm{\mathrm{Sp}}_{\widetilde{n}}}=\mathrm{Sym}^{2}\mathbb{C}^{\widetilde{n}}$
and $s_{(0|1),\mathrm{\mathrm{Sp}}_{\widetilde{n}}}\oplus\mathrm{triv}=\wedge^{2}\mathbb{C}^{\widetilde{n}}$.
If $\left|\operatorname{tr}(A)\right|=\widetilde{n}(1-\delta)$, then
similarly to (\ref{eq:formula for expectation}):
\[
\mathbb{E}_{g_{1},...,g_{k}}\left(\operatorname{tr}B_{k}\right)=\widetilde{n}\left(\frac{\operatorname{tr}(A)}{\widetilde{n}}\right)^{k+1},
\]
and furthermore,
\[
\mathbb{E}_{g_{1},...,g_{k}}\left(\left|\operatorname{tr}B_{k}\right|^{2}\right)=1+\frac{\left(s_{(1|0),G_{n}}(A)\right)^{k+1}}{s_{(1|0),G_{n}}(1)^{k}}+\frac{\left(s_{(0|1),G_{n}}(A)\right)^{k+1}}{s_{(0|1),G_{n}}(1)^{k}}.
\]
Set $M=s_{(1|0),G_{n}}(1)$, $N=\widetilde{n}^{2}-1$, so that $s_{(0|1),G_{n}}(1)=N-M$.
Write $s_{(1|0),G_{n}}(A)=M(1-x)$ and $s_{(0|1),G_{n}}(A)=(N-M)(1-y)$.
Note that $s_{(1|0),G_{n}}(A)+s_{(0|1),G_{n}}(A)=(N+1)(1-\delta(2-\delta))-1$
and hence $Mx+(N-M)y=(N+1)\delta(2-\delta)$. Furthermore, we have:
\begin{equation}
\left|x-\delta(2-\delta)\right|,\left|y-\delta(2-\delta)\right|\leq\frac{4\delta}{\widetilde{n}}.\label{eq:bounds on x and y}
\end{equation}
Indeed, since $\operatorname{tr}(A)$ is real in these cases,
\begin{align*}
\left|\operatorname{tr}(A^{2})-\widetilde{n}(1-\delta)^{2}\right| & =\left|\operatorname{tr}\left(\left(A-\frac{\operatorname{tr}(A)}{\widetilde{n}}I_{\widetilde{n}}\right)^{2}\right)\right|\leq\left\Vert A-\frac{\operatorname{tr}(A)}{\widetilde{n}}I_{\widetilde{n}}\right\Vert ^{2}_{\mathrm{HS}}\\
 & =\widetilde{n}-\frac{\left|\operatorname{tr}(A)\right|^{2}}{\widetilde{n}}=\widetilde{n}\left(1-(1-\delta)^{2}\right)\leq2\delta\widetilde{n}.
\end{align*}
In particular, since $\tr(\wedge^{2}(A))=\frac{\tr(A)^{2}-\tr(A^{2})}{2}$
and $\tr(\mathrm{Sym}^{2}(A))=\frac{\tr(A)^{2}+\tr(A^{2})}{2}$, and
since $\tr(A)^{2}=\widetilde{n}^{2}(1-\delta(2-\delta))$, plugging
in $s_{(1|0),G_{n}}(A)$ and $s_{(0|1),G_{n}}(A)$ implies (\ref{eq:bounds on x and y}). 

Finally, by Taylor's theorem, since $x,y\in[0,2]$ and the absolute
value of the second derivative of $(1-z)^{k+1}$ on $[0,2]$ is bounded
by $(k+1)^{2}$, and since the linear terms in the expansion below
vanish, we obtain: 
\begin{align*}
 & \E\left(\left|\tr B_{k}-\E\left(\tr B_{k}\right)\right|^{2}\right)=\E\left(\left|\tr B_{k}\right|^{2}\right)-\left|\E\left(\tr B_{k}\right)\right|^{2}\\
= & 1+M(1-x)^{k+1}+(N-M)(1-y)^{k+1}-(N+1)(1-\delta(2-\delta))^{(k+1)}\\
= & \left(1-(1-\delta(2-\delta))^{k+1}\right)+M\left((1-x)^{k+1}-(1-\delta(2-\delta))^{k+1}\right)\\
+ & (N-M)\left((1-y)^{k+1}-(1-\delta(2-\delta))^{k+1}\right)\\
\leq & 2(k+1)^{2}\delta^{2}+\frac{(k+1)^{2}}{2}\left(M\left|x-\delta(2-\delta)\right|^{2}+(N-M)\left|y-\delta(2-\delta)\right|^{2}\right)\\
\leq & 2(k+1)^{2}\delta^{2}+8\delta^{2}(k+1)^{2}=10\delta^{2}(k+1)^{2}.
\end{align*}
By Markov's inequality, we conclude the proof. 
\end{proof}

Corollary \ref{cor:result for elements of delta>c/n^2} and Lemma
\ref{lem:very small delta} will be used in the next section to obtain
character estimates for irreducible representations whose dimension
is not too large, while Theorem \ref{thm:large reps small trace}
is effective for high-dimensional representations. When $\delta\sim n^{-\alpha}$
for some $0<\alpha\leq1$, we are left with a small window of representations
of dimension $n^{\Theta(n^{2})}$, where the rare events above are
not negligible enough, and Theorem \ref{thm:large reps small trace}
is ineffective. Proposition \ref{prop:extremely rare event} in $\mathsection$\ref{subsec:Estimates-for-extremely}
is designed to deal with this window, by estimating the probability
for an even rarer event than in Corollary \ref{cor:result for elements of delta>c/n^2}.
The last ingredient needed for this proposition is Lemma \ref{lem:better estimates with small operator norm}
below. 
\begin{lem}
\label{lem:More Lipschitz bounds}Let $A,B\in\U_{n}$ be matrices,
with $\tr(A)=n(1-\delta)$, for $\delta>0$. Set $f(g):=\mathrm{Re}\tr(BgAg^{-1})$
for $g\in\U_{n}$. Then: 
\begin{enumerate}
\item $\left|\nabla f(g)\right|$ is $4\left\Vert A-I\right\Vert _{\mathrm{op}}$-Lipschitz. 
\item $\E_{g\in\U_{n}}(\left|\nabla f(g)\right|^{2})\leq8\delta\left\Vert B-I\right\Vert ^{2}_{\mathrm{HS}}$. 
\end{enumerate}
\end{lem}

\begin{proof}
1) For each $X\in\mathfrak{u}_{n}$, we have
\begin{align*}
 & \frac{d}{dt}f(\exp(tX)g)|_{t=0}=\underset{t\rightarrow0}{\lim}\mathrm{Re}\frac{\tr(B\exp(tX)gAg^{-1}\exp(-tX))-\tr(BgAg^{-1})}{t}\\
= & \mathrm{Re}\tr([B,X]\cdot gAg^{-1})=\mathrm{Re}\tr([B,X]\cdot g(A-I)g^{-1}).
\end{align*}
Since $\left|\nabla f(g)\right|=\underset{X\in\mathfrak{u}_{n}:\left\Vert X\right\Vert _{\mathrm{HS}}=1}{\max}\left|\frac{d}{dt}f(\exp(tX)g)|_{t=0}\right|$,
taking $X_{0},Y_{0}\in\mathfrak{u}_{n}$ attaining the maximum in
$\left|\nabla f(g)\right|$ and $\left|\nabla f(h)\right|$ respectively,
and using the unitary invariance of $\mathrm{HS}$-norm, and the fact
that $\left\Vert X_{0}\right\Vert _{\mathrm{HS}}=1$, we get:
\begin{align*}
 & \left|\nabla f(g)\right|-\left|\nabla f(h)\right|=\left|\frac{d}{dt}f(\exp(tX_{0})g)|_{t=0}\right|-\left|\frac{d}{dt}f(\exp(tY_{0})h)|_{t=0}\right|\\
\leq & \left|\frac{d}{dt}f(\exp(tX_{0})g)|_{t=0}\right|-\left|\frac{d}{dt}f(\exp(tX_{0})h)|_{t=0}\right|\leq\left|\frac{d}{dt}f(\exp(tX_{0})g)|_{t=0}-\frac{d}{dt}f(\exp(tX_{0})h)|_{t=0}\right|\\
= & \left|\mathrm{Re}\tr([B,X_{0}]\cdot(g(A-I)g^{-1}-h(A-I)h^{-1}))\right|\\
= & \left|\mathrm{Re}\tr([B,X_{0}]\cdot((g-h)(A-I)g^{-1}+h(A-I)(g^{-1}-h^{-1})))\right|\\
\leq & \left\Vert [B,X_{0}]\right\Vert _{\mathrm{HS}}\left\Vert (g-h)(A-I)g^{-1}+h(A-I)(g^{-1}-h^{-1})\right\Vert _{\mathrm{HS}}\\
\leq & 2\left\Vert X_{0}\right\Vert _{\mathrm{HS}}\cdot2\left\Vert (g-h)(A-I)\right\Vert _{\mathrm{HS}}\leq4\left\Vert A-I\right\Vert _{\mathrm{op}}\left\Vert g-h\right\Vert _{\mathrm{HS}}.
\end{align*}
Interchanging $g$ and $h$, and applying the same estimates, proves
Item 1. For Item 2, a similar calculation of $\frac{d}{dt}f(\exp(tX)g)|_{t=0}$
yields $\left|\frac{d}{dt}f(\exp(tX)g)|_{t=0}\right|\leq\left\Vert [B,gAg^{-1}]\right\Vert _{\mathrm{HS}}$
for $\left\Vert X\right\Vert _{\mathrm{HS}}=1$. Hence, 
\[
\left|\nabla f(g)\right|^{2}\leq\left\Vert [B,gAg^{-1}]\right\Vert ^{2}_{\mathrm{HS}}=\left\Vert [B-I,g\left(A-(1-\delta)I\right)g^{-1}]\right\Vert ^{2}_{\mathrm{HS}}.
\]
Finally, by the multiplicativity of Fourier coefficients under convolutions
(see e.g.~\cite[Theorem 4.2.1]{App14}): 
\begin{align*}
 & \E_{g\in\U_{n}}\left\Vert [B-I,g\left(A-(1-\delta)I\right)g^{-1}]\right\Vert ^{2}_{\mathrm{HS}}\leq4\E_{g\in\U_{n}}\left\Vert (B-I)\cdot\left(g\left(A-(1-\delta)I\right)g^{-1}\right)\right\Vert ^{2}_{\mathrm{HS}}\\
\leq & \frac{4}{n}\left\Vert B-I\right\Vert ^{2}_{\mathrm{HS}}\left\Vert A-(1-\delta)I\right\Vert ^{2}_{\mathrm{HS}}=\frac{4}{n}\left\Vert B-I\right\Vert ^{2}_{\mathrm{HS}}\cdot n(1-(1-\delta)^{2})\leq8\delta\left\Vert B-I\right\Vert ^{2}_{\mathrm{HS}}.\qedhere
\end{align*}
\end{proof}

\begin{lem}
\label{lem:better estimates with small operator norm}Let $0<\eta<\frac{1}{2000}$.
For every $n\gg1$, let $A\in\U_{n}$ satisfy $\left|\tr(A)\right|=n(1-\delta)$,
where $0<\delta<1$, and $\left\Vert A-I\right\Vert _{\mathrm{op}}\leq\eta$.
Set $k=\left\lceil \frac{1}{8\delta}\right\rceil $, and let $g_{1},\ldots,g_{k}$
be independent Haar-random elements of $\U_{n}$. Then 
\[
\mu^{\otimes k}_{\U_{n}}\left[\left|\tr(Ag_{1}Ag^{-1}_{1}\cdots g_{k}Ag^{-1}_{k})\right|\geq n(1-\eta)\right]\leq(16\eta)^{\frac{n^{2}}{1600}}.
\]
\end{lem}

\begin{proof}
First, $2\delta n=2(n-\left|\tr(A)\right|)\leq\left\Vert A-I\right\Vert ^{2}_{\mathrm{HS}}\leq n\eta^{2}$,
and hence $\delta\leq\frac{\eta^{2}}{2}$. Multiplying by a central
element, we may assume that $\tr(A)=n(1-\delta)$ and $\left\Vert A-I\right\Vert _{\mathrm{op}}\leq2\eta$.
As above, set $B_{0}=A$, and $B_{i}=B_{i-1}g_{i}Ag^{-1}_{i}=Ag_{1}Ag^{-1}_{1}\cdots g_{i}Ag^{-1}_{i}$.
Denote 
\[
f_{i}(g):=\mathrm{Re}\bigl(\tr(B_{i-1}gAg^{-1})-(1-\delta)\tr(B_{i-1})\bigr).
\]
By Lemma \ref{lem:More Lipschitz bounds}, $\left|\nabla f_{i}\right|$
is $8\eta$-Lipschitz, and setting $H_{i}=n-\mathrm{Re}\tr(B_{i})$,
conditionally on $g_{1},\ldots,g_{i-1}$, we have 
\[
\E_{g_{i}}\left[\left|\nabla f_{i}(g_{i})\right|^{2}\right]\leq8\delta\left\Vert B_{i-1}-I\right\Vert ^{2}_{\mathrm{HS}}=16\delta H_{i-1}.
\]
For every $0<\lambda\leq\frac{1}{400\eta}$, denoting $F_{\lambda,i}=12\lambda f_{i}$,
we get that $\left|\nabla F_{\lambda,i}\right|$ is $1$-Lipschitz,
and $\E_{g_{i}}\left[F_{\lambda,i}(g_{i})\right]=0$. Since $\U_{n}$
satisfies log-Sobolev inequality with constant $\frac{6}{n}$ (\cite[Theorem 5.16]{Mec19}),
applying \cite[Proposition 2.1]{BCG17} to $F_{\lambda,i}$, yields,
conditionally on $g_{1},\ldots,g_{i-1}$, 
\[
\E_{g_{i}}e^{n\lambda f_{i}(g_{i})}=\E_{g_{i}}e^{\frac{n}{12}F_{\lambda,i}(g_{i})}\leq e^{\frac{n}{12}\E_{g_{i}}\left|\nabla F_{\lambda,i}(g_{i})\right|^{2}}\leq e^{12n\lambda^{2}\E_{g_{i}}\left|\nabla f_{i}(g_{i})\right|^{2}}\leq e^{200n\lambda^{2}\delta H_{i-1}}.
\]
Finally, since $H_{i}=n-\mathrm{Re}\tr(B_{i})=(1-\delta)H_{i-1}+n\delta-f_{i}(g_{i})$,
for $0<\lambda\leq\frac{1}{400\eta}$, we have: 
\begin{equation}
\E_{g_{i}}\left[e^{-n\lambda H_{i}}\mid g_{1},\ldots,g_{i-1}\right]\leq e^{200n\lambda^{2}\delta H_{i-1}}e^{-n\lambda\left((1-\delta)H_{i-1}+n\delta\right)}=e^{-n^{2}\lambda\delta}e^{-n\lambda(1-\delta-200\delta\lambda)H_{i-1}}.\label{eq:expectation_H_i}
\end{equation}
Set $\lambda_{i}=\frac{1}{400(\eta+i\delta)}$ for $0\leq i\leq k$.
The bounds $\eta+i\delta\leq\frac{1}{4}$ and $\frac{\delta}{\eta+i\delta}\leq\frac{1}{16}$
imply $\lambda_{i+1}\leq\lambda_{i}(1-\delta-200\delta\lambda_{i})$
for $0\leq i<k$. Iterating (\ref{eq:expectation_H_i}), using $H_{0}\geq0$
and $k\delta\geq\frac{1}{16}$, yields 
\begin{align*}
 & \E_{g_{1},\dots,g_{k}}\left[e^{-\frac{nH_{k}}{400\eta}}\right]=\E_{g_{1},\dots,g_{k}}\left[e^{-n\lambda_{0}H_{k}}\right]=\E_{g_{1},\dots,g_{k-1}}\left[\E_{g_{k}}\left[e^{-n\lambda_{0}H_{k}}\mid g_{1},\dots,g_{k-1}\right]\right]\\
\leq & e^{-n^{2}\lambda_{0}\delta}\E_{g_{1},\dots,g_{k-1}}\left[e^{-n\lambda_{0}(1-\delta-200\delta\lambda_{0})H_{k-1}}\right]\leq e^{-n^{2}\lambda_{0}\delta}\E_{g_{1},\dots,g_{k-1}}\left[e^{-n\lambda_{1}H_{k-1}}\right]\\
\leq & \dots\leq e^{-n^{2}\sum^{k-1}_{i=0}\lambda_{i}\delta}\leq e^{-\frac{n^{2}}{400}\sum^{k-1}_{i=0}\frac{\delta}{\eta+i\delta}}\leq e^{-\frac{n^{2}}{400}\int^{k\delta}_{0}\frac{1}{\eta+x}dx}=e^{-\frac{n^{2}}{400}\ln(\frac{\eta+k\delta}{\eta})}\leq\exp\left[-\frac{n^{2}}{400}\ln\frac{1}{16\eta}\right].
\end{align*}
By Markov's inequality, one has: 
\begin{equation}
\Pr\left[H_{k}\leq2\eta n\right]=\Pr\left[\mathrm{Re}\tr(B_{k})\geq n(1-2\eta)\right]\leq\exp\left[-\frac{n^{2}}{400}\left(\ln\frac{1}{16\eta}-2\right)\right]\leq(16\eta)^{\frac{n^{2}}{800}}.\label{eq:Markov}
\end{equation}
Since the preceding estimates hold uniformly for every initial matrix
$B_{0}\in\U_{n}$, they also hold for $B_{0}=\zeta A$, keeping $A$
unchanged in all subsequent conjugated factors. This multiplies $B_{k}$
by $\zeta$. Hence, taking $\zeta$ in an $\eta$-net $T$ in $\U_{1}$
of size $<\frac{4}{\eta}$, 
\[
\Pr\left[\left|\tr(B_{k})\right|\geq n(1-\eta)\right]\leq\sum_{\zeta\in T}\Pr\left[\mathrm{Re}\tr(\zeta B_{k})\geq n(1-2\eta)\right]\leq\frac{4}{\eta}(16\eta)^{\frac{n^{2}}{800}}\leq(16\eta)^{\frac{n^{2}}{1600}}
\]
For the last inequality, we used $\ln\frac{1}{16\eta}>4$ and, uniformly
for $0<\eta<\frac{1}{2000}$ and $n\gg1$, $\ln\frac{4}{\eta}\leq\frac{n^{2}}{1600}\ln\frac{1}{16\eta}$.
\end{proof}

\section{\label{sec:Proof-of-the}Proof of the main character estimates}

In this section we collect the results of Sections 4-9 to prove Theorem
\ref{thm:trace determines mixing}. 

Let $g\in G_{n}$ be an element, with $\left|\tr(g)\right|=\widetilde{n}(1-\delta)$.
In order to prove the theorem we use the following steps. 
\begin{enumerate}
\item[\textbf{Step 1}:] We first deal with the case that $\delta>1-c$, for an absolute constant
$c>0$, using the results of Sections 4-9 (see Proposition \ref{prop:general proof for small trace}). 
\item[\textbf{Step 2}:] Using Lemma \ref{lem:very small delta}, we reduce to the case that
$\delta>\frac{1}{\widetilde{n}^{2.2}}$.
\item[\textbf{Step 3}:] Using Theorem \ref{thm:large reps small trace}, we obtain character
estimates for $\rho\in\Irr(G_{n})$ of dimension $>(\frac{16}{\delta})^{C'n^{2}}$.

Combining Steps 2 and 3, we may now assume that $\delta>\frac{1}{\widetilde{n}^{2.2}}$,
and that $\rho\in\Irr(G_{n})$ of dimension $\leq n^{C_{2}n^{2}}$
for an absolute constant $C_{2}>1$. Next, we use concentration inequalities
for Lipschitz functions on compact Lie groups, to show that if $0<\delta\ll1$,
then after $t=\Theta(\frac{1}{\delta})$ convolutions of $\mu_{C_{g}}$
we obtain, ``with very high probability'', an element $h$ whose
trace is very close to the expectation $\E_{x\sim\mu^{*t}_{C_{g}}}\tr(x)$,
whose absolute value is in particular smaller than $c\widetilde{n}$,
and thus in the region where we already have good character estimates.
Concretely, we continue with the following steps: 
\item[\textbf{Step 4}:] If $\frac{1}{\widetilde{n}^{2.2}}<\delta\leq\frac{1}{\widetilde{n}^{1.5}}$,
we use Corollary \ref{cor:result for elements of delta>c/n^2}(2)
and reduce to the case that $\delta>\frac{1}{\widetilde{n}^{1.5}}$. 
\item[\textbf{Step 5}:] If $\rho(1)<n^{C_{1}n^{2}}$ for some $C_{1}>0$, we again apply
Corollary \ref{cor:result for elements of delta>c/n^2}.

After Steps 4 and 5, we may assume that $n^{C_{1}n^{2}}\leq\rho(1)\leq n^{C_{2}n^{2}}$
and $\delta>\frac{1}{\widetilde{n}^{1.5}}$. In this dimensional regime,
the dependence of the exponent of the character estimates in the trace
is significantly larger, which gives us more flexibility when applying
concentration results. 
\item[\textbf{Step 6}:] For the remaining dimensions, Proposition \ref{prop:extremely rare event}
gives $\left|\rho(g)\right|\leq\rho(1)e^{-K\delta n^{2}}$ in $\U_{n}$,
for any fixed $K>1$. We use almost-separation (as in Definition \ref{def:separated and spread})
or apply Lemma \ref{lem:better estimates with small operator norm}
to a large block close to the identity in operator norm. Restriction
to $\U_{n}$ then finishes the proof for the other classical groups.
\end{enumerate}
We now follow the steps above, starting with the low trace elements:
\begin{prop}
\label{prop:general proof for small trace}Theorem \ref{thm:trace determines mixing}
holds for $\left|\tr(g)\right|\leq c\widetilde{n}$.
\end{prop}

For the proof of Proposition \ref{prop:general proof for small trace}
we need the following lemma: 
\begin{lem}
\label{lem:proof for low trace high dimension}For every $d'>0$,
there exists $\delta>0$ such that for every $n\gg_{d'}1$ and every
$\rho\in\Irr(G_{n})$ such that $\rho(1)>2^{d'n^{2}}$, one has $\left|\rho(g)\right|\le\rho(1)^{1-\delta}$
for every $g\in G_{n}$ with $\left|\tr(g)\right|\leq\frac{\widetilde{n}}{16}$. 
\end{lem}

\begin{proof}
We start with $G_{n}=\U_{n}$. To prove it, it is enough to consider
$g\in\mathrm{SU}_{n}$. By Theorem \ref{thm:large reps small trace},
if $\left|\tr(g)\right|\leq\frac{n}{2}$ then we have $\left|\rho(g)\right|\le\rho(1)^{1-\delta'}$
for every $\rho\in\Irr(\mathrm{SU}_{n})$ with $\rho(1)>2^{C'n^{2}}$
for absolute constants $\delta',C'>0$. In particular, if $\mu_{C_{g}}$
is invariant probability measure on $g^{\mathrm{SU}_{n}}\subseteq\mathrm{SU}_{n}$,
by Plancherel\textquoteright s identity \cite[Theorem 2.3.1]{App14}
we have 
\[
\left\Vert \mu^{*t}_{C_{g}}\right\Vert ^{2}_{2}=\sum_{\rho\in\Irr(\SU_{n})}\frac{\left|\rho(g)\right|^{2t}}{\rho(1)^{2t-2}}\leq\sum_{\rho:\,\rho(1)\leq2^{C'n^{2}}}\rho(1)^{2}+\sum_{\rho:\,\rho(1)>2^{C'n^{2}}}\rho(1)^{2-2t\delta'}.
\]
By representation growth estimates on compact simple Lie groups (\cite{LL08},
\cite[Theorem 2]{GLM12}), setting $\ell:=\left\lceil \frac{4}{\delta'}\right\rceil $
it follows that $\left\Vert \mu^{*\ell}_{C_{g}}\right\Vert _{2}\leq2^{3C'n^{2}}$
for $n\gg1$. By Theorem \ref{thm:flattening}, there is a constant
$t'=t'(d')\in\N$ such that $\left\Vert \mu^{*\ell t'}_{C_{g}}\right\Vert _{2}\leq2^{\frac{d'}{2}n^{2}}$.
In particular, for every $\rho\in\Irr(G_{n})$ with $\rho(1)>2^{d'n^{2}}$,
one has $\left|\rho(g)\right|^{2\ell t'}\leq\rho(1)^{2\ell t'-2}2^{d'n^{2}}\leq\rho(1)^{2\ell t'-1}$.
Taking $\delta:=\frac{1}{2\ell t'}$ proves the lemma for $G_{n}=\U_{n}$.
The same reduction to $\U_{n}$ as in the proof of Theorem \ref{thm:large reps small trace}
finishes the proof.
\end{proof}

We can now prove Proposition \ref{prop:general proof for small trace}.
\begin{proof}[Proof of Proposition \ref{prop:general proof for small trace}]
By Proposition \ref{prop:character bounds for representations},
there exist absolute constants $d',c_{1},c>0$ such that, after decreasing
$c$, for $t:=\max\left\{ 1,\left|\tr(g)\right|\right\} \le c\widetilde{n}$
and $1\leq\rho(1)<2^{d'n^{2}}$, 
\[
\left|\rho(g)\right|\le\rho(1)^{1-\min\{c_{1},\frac{\log\frac{\widetilde{n}}{t}}{2\log\widetilde{n}}\}}.
\]
For $\rho(1)\ge2^{d'n^{2}}$, decrease $c$ further so that $c<\frac{1}{16}$
and apply Lemma \ref{lem:proof for low trace high dimension}. This
gives $\left|\rho(g)\right|\le\rho(1)^{1-\kappa}$ for a fixed $\kappa>0$.
This proves Item (2) of Theorem \ref{thm:trace determines mixing}
for $t\le c\widetilde{n}$. 

For $\widetilde{n}^{1-\alpha}\leq t\leq c\widetilde{n}$, the moreover
assertion of Proposition \ref{prop:character bounds for representations}
gives $\left|\rho(g)\right|\leq\rho(1)^{1-\min\left\{ \frac{\ln\frac{\widetilde{n}}{t}}{\ln\widetilde{n}}(1+o(1)),c\right\} }$
if $\rho(1)<2^{d'n^{2}}$. Taking $\alpha>0$ small enough in terms
of $\kappa$, the same bound $\left|\rho(g)\right|\le\rho(1)^{1-\kappa}$
when $\rho(1)\ge2^{d'n^{2}}$, yields the bound $\left|\rho(g)\right|\leq\rho(1)^{1-\min\left\{ \frac{\ln\frac{\widetilde{n}}{t}}{\ln\widetilde{n}}(1+o(1)),c\right\} }$
for every $\rho\in\Irr(G_{n})$ as required. 
\end{proof}

We move to Step 2. 
\begin{prop}[\textbf{Step 2}]
In the setting of Theorem \ref{thm:trace determines mixing}, we
may assume that $\frac{1}{\widetilde{n}^{2.2}}<\delta<1-c$.
\end{prop}

\begin{proof}
Suppose that $0<\delta\leq\frac{1}{\widetilde{n}^{2.2}}$. We we may
assume that $\rho\in\Irr(G_{n})$ satisfies $1<\rho(1)\leq\left(\frac{16}{\delta}\right)^{C'n^{2}}$.
Indeed, otherwise Theorem \ref{thm:large reps small trace} implies
that $\left|\rho(g)\right|\le\rho(1)^{1-\frac{1}{300\widetilde{n}}}$,
which is stronger than required. Set $k:=\left\lceil \frac{\ln(\widetilde{n})}{\delta\ln(\rho(1))}\right\rceil $.
Since $\delta\leq\frac{1}{\widetilde{n}^{2.2}}$, we have $\delta\ln\left(\frac{16}{\delta}\right)\leq\frac{1}{\widetilde{n}^{2.1}}$
for $n\gg1$, so
\[
\frac{\delta\ln(\rho(1))}{\ln(\widetilde{n})}\leq\frac{C'n^{2}\delta\ln(\frac{16}{\delta})}{\ln(\widetilde{n})}=o(1).
\]
Hence $(k+1)\delta=\frac{\ln(\widetilde{n})}{\ln(\rho(1))}(1+o(1)).$
Since $\rho(1)>1$ implies $\rho(1)\geq n$, we also have $(k+1)\delta\leq1+o(1)$.
Applying Lemma \ref{lem:very small delta}, for $n\gg1,$ yields
\[
\Pr\left[\left|\left|\tr B_{k}\right|-\widetilde{n}(1-\delta)^{k+1}\right|>\sqrt{\widetilde{n}}(k+1)\delta\right]\leq\frac{10}{\widetilde{n}}.
\]
For every $x\in G_{n}$ satisfying $\left|\left|\tr(x)\right|-\widetilde{n}(1-\delta)^{k+1}\right|\leq\sqrt{\widetilde{n}}(k+1)\delta$,
we have 
\[
\left|\tr(x)\right|=\widetilde{n}(1-\delta)^{k+1}\left(1+O\left(\frac{(k+1)\delta}{\sqrt{\widetilde{n}}}\right)\right)=\widetilde{n}(1-\delta'),\text{ \,\,for }\delta'\geq\frac{(k+1)\delta}{2}\geq\frac{\ln(\widetilde{n})}{2\ln(\rho(1))}.
\]
If $\rho(1)\geq n^{C''n^{2}}$ for $C''\gg_{C'}1$, then $\rho(1)>\left(32\ln(\rho(1))\right)^{C'n^{2}}>\left(\frac{16}{\delta'}\right)^{C'n^{2}}$,
and moreover $\delta'\leq2(k+1)\delta=O(n^{-2})$, so by Theorem \ref{thm:large reps small trace}:
\[
\left|\rho(x)\right|\leq\rho(1)^{1-\frac{1}{300\widetilde{n}}}\leq\rho(1)^{1-(k+1)\log\frac{1}{(1-\delta)}}.
\]
If $\rho(1)\leq n^{C''n^{2}}$, then $\delta'\geq\frac{\ln(\widetilde{n})}{2C''n^{2}\ln(n)}>\frac{1}{\widetilde{n}^{2.2}}$.
Hence, by our assumption that Theorem \ref{thm:trace determines mixing}
holds for $\delta'>\frac{1}{\widetilde{n}^{2.2}}$, we get $\left|\rho(x)\right|\leq\rho(1)^{1-\frac{(k+1)\log(\frac{1}{1-\delta})}{\log\widetilde{n}}(1+o(1))}$.
Combining the above estimates, for every $n\gg1$, and $\rho\in\Irr(G_{n})$
with $\rho(1)\leq\left(\frac{16}{\delta}\right)^{C'n^{2}}$ and $k:=\left\lceil \frac{\ln(\widetilde{n})}{\delta\ln(\rho(1))}\right\rceil $
we get: 
\begin{align}
\frac{\left|\rho(g)\right|^{k+1}}{\rho(1)^{k}} & =\left|\int_{G_{n}}\rho(x)\,d\mu^{*(k+1)}_{C_{g}}(x)\right|\leq\frac{10\rho(1)}{\widetilde{n}}+\int_{\left|\left|\tr(x)\right|-\widetilde{n}(1-\delta)^{k+1}\right|\leq\sqrt{\widetilde{n}}(k+1)\delta}\left|\rho(x)\right|\,d\mu^{*(k+1)}_{C_{g}}(x)\nonumber \\
 & \leq\rho(1)^{1-\frac{(k+1)\delta}{4}}+\rho(1)^{1-\frac{(k+1)\log(\frac{1}{1-\delta})}{\log\widetilde{n}}(1+o(1))}\leq\rho(1)^{1-\frac{(k+1)\log\frac{1}{(1-\delta)}}{\log\widetilde{n}}(1+o(1))},\label{eq:after convolution}
\end{align}
where we used $\frac{10}{\widetilde{n}}\leq\frac{1}{\sqrt{\widetilde{n}}}\leq\rho(1)^{-\frac{(k+1)\delta}{4}}$,
for $n\gg1$. Therefore, $\left|\rho(g)\right|\leq\rho(1)^{1-\frac{\log\frac{1}{(1-\delta)}}{\log\widetilde{n}}(1+o(1))}$
as required.
\end{proof}

\begin{prop}[\textbf{Steps 3+4}]
In the setting of Theorem \ref{thm:trace determines mixing}, we
may assume that both:
\end{prop}

\begin{itemize}
\item $\rho(1)\leq n^{C_{2}n^{2}}$ for an absolute constant $C_{2}>1$.
\item $\frac{1}{\widetilde{n}^{1.5}}<\delta<1-c$.
\end{itemize}
\begin{proof}
By the previous step, we may assume that $\delta>\frac{1}{\widetilde{n}^{2.2}}$.
Taking $C_{2}>1$ large enough, so that $n^{C_{2}n^{2}}>\left(\frac{16}{\delta}\right)^{C'n^{2}}$,
we get that Theorem \ref{thm:large reps small trace} implies the
estimates in Theorem \ref{thm:trace determines mixing} whenever $\rho(1)>n^{C_{2}n^{2}}$.

Now assume that $\rho(1)\leq n^{C_{2}n^{2}}$ and suppose that $\frac{1}{\widetilde{n}^{2.2}}\leq\delta\leq\frac{1}{\widetilde{n}^{1.5}}$.
Set $k=\left\lceil \frac{2}{\widetilde{n}^{1.5}\delta}\right\rceil -1$
and $s=\ln(n)$. By Corollary \ref{cor:result for elements of delta>c/n^2}(2),
and since $\frac{\widetilde{n}}{60000s^{2}}\geq\widetilde{n}^{0.9}$
for $n\gg1$, a random $x\sim\mu^{*k+1}_{C_{g}}$ satisfies that $\left|\tr(x)\right|=\widetilde{n}(1-\delta)^{k+1}+O(\frac{\widetilde{n}(k+1)\delta}{\ln(\widetilde{n})})=\widetilde{n}(1-\delta')$,
with probability $>1-e^{-\widetilde{n}^{0.9}}$, where $\delta'=(k+1)\delta\cdot(1+o(1))>\frac{1}{\widetilde{n}^{1.5}}$.
Set $E:=\frac{(k+1)\log\frac{1}{1-\delta}}{\log\widetilde{n}}\log\rho(1)$
and note that $\widetilde{n}^{-1.5}\ll E\ll\widetilde{n}^{0.5}$.
In particular, $e^{-\widetilde{n}^{0.9}}\leq o(E)e^{-2E}$. Assuming
the theorem for $\delta'>\widetilde{n}^{-1.5}$, and splitting the
Fourier coefficient over the good and bad events therefore gives 
\[
\left(\frac{\left|\rho(g)\right|}{\rho(1)}\right)^{k+1}\leq e^{-E(1+o(1))}+e^{-\widetilde{n}^{0.9}}\leq e^{-E(1+o(1))}\left(1+o(E)\right)\leq e^{-E(1+o(1))}e^{o(E)}=e^{-E(1+o(1))}.
\]
Taking $(k+1)$-st roots proves the required reduction.
\end{proof}

We now prove step 5: 
\begin{prop}[\textbf{Step 5}]
\label{prop:step 5}In the setting of Theorem \ref{thm:trace determines mixing},
we may assume that $\frac{1}{\widetilde{n}^{1.5}}<\delta<1-c$ and
that $n^{C_{1}n^{2}}\leq\rho(1)\leq n^{C_{2}n^{2}}$ for absolute
constants $C_{2}>C_{1}>0$.
\end{prop}

\begin{proof}
Let $A\in G_{n}$ with $\left|\tr(A)\right|=\widetilde{n}(1-\delta)$.
As shown in previous steps, we may assume that $\frac{1}{\widetilde{n}^{1.5}}<\delta<1-c$,
where $c<\frac{1}{16}$. It is enough to find $C_{1}>0$ such that
$\left|\rho(A)\right|\leq\rho(1)^{1-\frac{\log\frac{1}{(1-\delta)}}{\log\widetilde{n}}(1+o(1))}$
for every $\rho\in\Irr(G_{n})$ with $\rho(1)\leq n^{C_{1}n^{2}}$.

The proof of Corollary \ref{cor:result for elements of delta>c/n^2}
also applies when $\tr(A)$ has a scalar phase, with center $\widetilde{n}(\frac{\tr(A)}{\widetilde{n}})^{k+1}$.
Choose $C:=2\ln(\frac{2}{c})$, and take $C_{1}<\frac{c^{3}}{10^{8}\cdot C^{2}}$.
Set $s=\frac{8C}{c}\min\left\{ \sqrt{\frac{C_{1}n^{2}\ln n}{\ln(\rho(1))}},n^{\frac{1}{20}}\right\} \geq\frac{8C}{c}$,
$k:=\left\lceil \frac{C}{\delta}\right\rceil $, and:
\[
\mathcal{A}_{\mathrm{bad}}:=\left\{ x\in G_{n}:\left|\tr(x)-\widetilde{n}\left(\frac{\tr(A)}{\widetilde{n}}\right)^{k+1}\right|\geq\frac{2\delta\widetilde{n}k}{s}\right\} .
\]
By Corollary \ref{cor:result for elements of delta>c/n^2}(1), with
convolution-range constant $C+1$, and since $\log\frac{1}{1-\delta}\leq\frac{\delta}{c}$
and $k+1\leq2k$, we get:
\[
\mu^{*(k+1)}_{C_{A}}(\mathcal{A}_{\mathrm{bad}})\leq\rho(1)^{-\frac{\delta kc^{2}}{10^{7}\cdot C^{2}C_{1}\ln n}}\leq\rho(1)^{-\frac{2(k+1)\log(\frac{1}{1-\delta})}{\log\widetilde{n}}}.
\]
Since $s\leq\frac{8C}{c}n^{\frac{1}{20}}$ and $\delta k\geq C$,
the same corollary also gives $\mu^{*(k+1)}_{C_{A}}(\mathcal{A}_{\mathrm{bad}})\leq e^{-n^{1.8}}$
for $n\gg1$. In particular, 
\[
\mu^{*(k+1)}_{C_{A}}(\mathcal{A}_{\mathrm{bad}})\leq e^{-\frac{1}{2}n^{1.8}}\rho(1)^{-\frac{(k+1)\log\frac{1}{1-\delta}}{\log\widetilde{n}}}.
\]
On the other hand, suppose $x\in\mathcal{A}^{c}_{\mathrm{bad}}$.
Since $\frac{2\delta k}{s}<\frac{c}{2}$ and $(1-\delta)^{k+1}<e^{-C}<\frac{c}{2}$,
we have $\left|\tr(x)\right|<c\widetilde{n}$. Moreover, $(k+1)\log\frac{1}{1-\delta}\leq\frac{(k+1)\delta}{c}\leq\frac{C+2}{c}$,
so $(1-\delta)^{k+1}$ is bounded below by a positive constant. We
distinguish two cases:
\begin{enumerate}
\item If $\rho(1)>2^{n^{2}}$, then by Lemma \ref{lem:proof for low trace high dimension},
for some absolute constant $c'>0$ and $n\gg1$, 
\begin{equation}
\left|\rho(x)\right|\leq\rho(1)^{1-c'}\leq\rho(1)^{1-\frac{(k+1)\log\frac{1}{1-\delta}}{\log\widetilde{n}}}.\label{eq:large reps}
\end{equation}
\item If $\rho(1)\leq2^{n^{2}}$, then $s\geq\frac{8C}{c}\min\left\{ \sqrt{\frac{C_{1}\ln n}{\ln2}},n^{\frac{1}{20}}\right\} $,
and hence $\left|\tr(x)\right|=\widetilde{n}(1-\delta)^{k+1}\left(1+O\left((\ln n)^{-\frac{1}{2}}\right)\right)$.
By Proposition \ref{prop:general proof for small trace}, 
\begin{equation}
\left|\rho(x)\right|\leq\rho(1)^{1-\frac{(k+1)\log\frac{1}{1-\delta}}{\log\widetilde{n}}(1+o(1))}.\label{eq:small reps}
\end{equation}
\end{enumerate}
Combining (\ref{eq:large reps}) and (\ref{eq:small reps}) with the
bound on $\mathcal{A}_{\mathrm{bad}}$, if $\rho(1)\leq n^{C_{1}n^{2}}$,
we deduce 
\begin{align}
\frac{\left|\rho(A)\right|^{k+1}}{\rho(1)^{k}} & =\left|\int_{G_{n}}\rho(x)\,d\mu^{*(k+1)}_{C_{A}}(x)\right|\leq\rho(1)\mu^{*(k+1)}_{C_{A}}(\mathcal{A}_{\mathrm{bad}})+\int_{\mathcal{A}^{c}_{\mathrm{bad}}}\left|\rho(x)\right|\,d\mu^{*(k+1)}_{C_{A}}(x)\nonumber \\
 & \leq e^{-\frac{1}{2}n^{1.8}}\rho(1)^{1-\frac{(k+1)\log\frac{1}{1-\delta}}{\log\widetilde{n}}}+\rho(1)^{1-\frac{(k+1)\log\frac{1}{1-\delta}}{\log\widetilde{n}}(1+o(1))}\leq\rho(1)^{1-\frac{(k+1)\log\frac{1}{1-\delta}}{\log\widetilde{n}}(1+o(1))}.\label{eq:spliting the Fourier coefficients}
\end{align}
Here, $e^{-\frac{1}{2}n^{1.8}}$ is absorbed into the $o(1)$ uniformly,
since $(k+1)\log\frac{1}{1-\delta}\geq C$ and $\ln\rho(1)\geq\ln2$.
Hence, $\left|\rho(A)\right|\leq\rho(1)^{1-\frac{\log\frac{1}{1-\delta}}{\log\widetilde{n}}(1+o(1))}$,
and the proof is concluded.
\end{proof}

\subsection{\label{subsec:Estimates-for-extremely}Estimates for the remaining
dimensions and the proof of Theorem \ref{thm:trace determines mixing}}
\begin{prop}
\label{prop:extremely rare event} For every $C_{1}>0$ and $K>1$,
the following holds for $n\gg_{C_{1},K}1$. Let $A\in\U_{n}$ satisfy
$\left|\tr(A)\right|=n(1-\delta)$, where $n^{-2}\leq\delta\leq1$.
Then, for every $\rho\in\Irr(\U_{n})$ with $\rho(1)\geq n^{C_{1}n^{2}}$,
\[
\left|\rho(A)\right|\leq\rho(1)e^{-K\delta n^{2}}.
\]
\end{prop}

\begin{proof}
Multiplying by a central element and conjugating, we may assume that
$A=\operatorname{diag}(\lambda_{1},\ldots,\lambda_{n})$ and $\tr(A)=n(1-\delta)$,
so that $\sum^{n}_{j=1}\left|\lambda_{j}-1\right|^{2}=2\delta n$. 

The strategy is to split in two cases: either almost all eigenvalues
of $A$ are $\eta$-close to $1$, or not. If not, we show that the
element is almost separated, and Corollary \ref{cor:character bounds for almost separated}
applies. Otherwise, using branching, we reduce to the case that \textbf{all}
eigenvalues of $A$ are $\eta$-close to $1$, and use the improved
concentration estimates of Lemma \ref{lem:better estimates with small operator norm}.

Concretely, we choose $0<\eta<\frac{1}{2000}$ such that $\frac{1}{1600}\ln\frac{1}{16\eta}\geq8K$.
Let $0<c'<\frac{1}{4}$ be small enough for Proposition \ref{prop:branching of Un to Uk for large k}
and the moreover assertion of Corollary \ref{cor:character bounds for almost separated},
and choose $0<\delta_{0}<\frac{c'\eta^{2}}{16}$. If $\delta\geq\delta_{0}$,
Theorem \ref{thm:large reps small trace} gives the required estimate
for $n\gg_{C_{1},K}1$. We may therefore assume $\delta<\delta_{0}$.
In particular, at least $(1-\frac{8\delta}{\eta^{2}})n$ eigenvalues
satisfy $\left|\lambda_{j}-1\right|\leq\frac{\eta}{2}$. Let $q$
be the number of eigenvalues satisfying $\left|\lambda_{j}-1\right|>\eta$.
We distinguish two cases.

\textbf{Case a:} suppose $q\geq\frac{\delta n}{4}$. Then these $q$
eigenvalues satisfying $\left|\lambda_{j}-1\right|>\eta$ are of Euclidean
distance at least $\frac{\eta}{2}$ from the eigenvalues satisfying
$\left|\lambda_{j}-1\right|\leq\frac{\eta}{2}$. By the choice of
$\delta_{0}$, we get that $A$ is $(1-\frac{c'}{2},\frac{\delta}{8},\frac{\eta}{2})$-separated
in the sense of Definition \ref{def:separated and spread}. Corollary
\ref{cor:character bounds for almost separated} therefore gives,
for $n\gg_{C_{1},K}1$, and for every $\rho\in\Irr(\U_{n})$ with
$\rho(1)\geq n^{C_{1}n^{2}}$:
\[
\left|\rho(A)\right|\leq\rho(1)^{1-\frac{\delta}{1280}}\leq\rho(1)e^{-K\delta n^{2}}.
\]
Here its degree hypothesis holds because $\rho(1)\geq n^{C_{1}n^{2}}>(\frac{4}{\eta})^{C'n^{2}}$
for sufficiently large $n$.

\textbf{Case b:} suppose $q<\frac{\delta n}{4}$. Reorder the eigenvalues
and write $A=\operatorname{diag}(A_{0},B)$, where $A_{0}\in\U_{q}$,
and $B\in\U_{n-q}$, and $\left\Vert B-I\right\Vert _{\mathrm{op}}\leq\eta$.
Set $m:=n-q$ and $|\tr(B)|=m(1-\delta_{B})$. Since $\left|\tr(B)\right|\leq\left|\tr(A)\right|+q$,
we have: 
\[
m\delta_{B}\geq n\delta-2q>\frac{n\delta}{2},\,\,\,m\geq\frac{n}{2},\,\,\text{ and \,\,\,}\frac{\delta}{2}\leq\delta_{B}\leq\frac{\eta^{2}}{2}.
\]
Put $m_{\tau,\rho}=\langle\rho|_{\U_{m}},\tau\rangle_{\U_{m}}$. As
in (\ref{eq:7.6}), we have $\left|\rho(A)\right|\leq\sum_{\tau\in\Irr(\U_{m})}m_{\tau,\rho}\left|\tau(B)\right|$
and $\sum_{\tau}m_{\tau,\rho}\tau(1)=\rho(1)$. Proposition \ref{prop:branching of Un to Uk for large k}
gives $m_{\tau,\rho}\leq2^{Cq^{2}}\rho(1)^{7/8}$. As in the proof
of Corollary \ref{cor:character bounds for almost separated}, there
are $\rho(1)^{o(1)}$ distinct constituents, uniformly for $m\geq n/2$.
Consequently, 
\begin{equation}
\sum_{\tau(1)\leq\rho(1)^{\frac{1}{32}}}m_{\tau,\rho}\tau(1)\leq2^{Cq^{2}}\rho(1)^{\frac{7}{8}+\frac{1}{32}+o(1)}\leq\rho(1)^{\frac{15}{16}}.\label{eq:small block constituents}
\end{equation}
If $q=0$, the only constituent is $\tau=\rho$, so the left-hand
side of \ref{eq:small block constituents} is zero.

For every remaining constituent, $\tau(1)>\rho(1)^{\frac{1}{32}}\geq n^{C_{1}\frac{n^{2}}{32}}$.
Set $k=\lceil\frac{1}{8\delta_{B}}\rceil$. Lemma \ref{lem:better estimates with small operator norm}
gives 
\[
\mu^{*(k+1)}_{C_{B}}\bigl[\left|\tr(x)\right|\geq m(1-\eta)\bigr]\leq(16\eta)^{\frac{m^{2}}{1600}}\leq e^{-8Km^{2}}.
\]
On the complementary event, Theorem \ref{thm:large reps small trace}
gives
\[
\frac{\left|\tau(x)\right|}{\tau(1)}\leq\tau(1)^{-\min\{\delta',\frac{\eta}{20000}\}}\leq e^{-8Km^{2}},
\]
 for $n\gg_{C_{1},K}1$, since $\tau(1)>(\frac{16}{\eta})^{C'm^{2}}$,
where $C',\delta'>0$ are the constants in that theorem. Splitting
the Fourier coefficient as before yields 
\[
\left(\frac{\left|\tau(B)\right|}{\tau(1)}\right)^{k+1}\leq2e^{-8Km^{2}}\leq e^{-4Km^{2}}.
\]
Since $k+1\leq\frac{1}{4\delta_{B}}$, we obtain $\left|\tau(B)\right|\leq\tau(1)e^{-16K\delta_{B}m^{2}}\leq\tau(1)e^{-2K\delta n^{2}}$.
Combining this with (\ref{eq:small block constituents}), and using
$\rho(1)\geq n^{C_{1}n^{2}}$ and $\delta n^{2}\geq1$, we conclude
that 
\[
\frac{\left|\rho(A)\right|}{\rho(1)}\leq\rho(1)^{-\frac{1}{16}}+e^{-2K\delta n^{2}}\leq2e^{-2K\delta n^{2}}\leq e^{-K\delta n^{2}}.\qedhere
\]
\end{proof}

We can now conclude the proof of Theorem \ref{thm:trace determines mixing}.
\begin{proof}[Proof of Theorem \ref{thm:trace determines mixing}]
By Step 5 (Proposition \ref{prop:step 5}), it remains to consider
\[
\widetilde{n}^{-1.5}<\delta<1-c,\,\,\,\,n^{C_{1}n^{2}}\leq\rho(1)\leq n^{C_{2}n^{2}}.
\]
Choose $K>\max\{1,\frac{32C_{2}}{c}\}$. If $G_{n}=\U_{n}$, Proposition
\ref{prop:extremely rare event} gives the required bound, since $\frac{\ln\frac{1}{1-\delta}}{\ln n}\ln\rho(1)\leq\frac{C_{2}}{c}\delta n^{2}\leq K\delta n^{2}$.

Now let $G_{n}\in\{\mathrm{SO}_{2n},\mathrm{SO}_{2n+1},\mathrm{Sp}_{2n}\}$.
First suppose that we are not in the case $G_{n}=\mathrm{SO}_{2n+1}$,
$\tr(g)<0$, and $\delta<\frac{2}{n}$. Corollary \ref{cor:comparing traces}
gives $\widetilde{g}\in\U_{n}$ such that $g$ is conjugate to $i_{n}(\widetilde{g})$
and $\left|\tr(\widetilde{g})\right|=n(1-\widetilde{\delta})$, for
$\widetilde{\delta}\geq\frac{\delta}{8}\geq n^{-2}$. Write $m_{\tau,\rho}=\langle\rho|_{\U_{n}},\tau\rangle_{\U_{n}}$.
For $\tau(1)>\rho(1)^{\frac{1}{3}}$, Proposition \ref{prop:extremely rare event}
with $C_{1}/3$ gives 
\[
\left|\tau(\widetilde{g})\right|\leq\tau(1)e^{-K\widetilde{\delta}n^{2}}\leq\tau(1)e^{-K\frac{\delta n^{2}}{8}}.
\]
For the other constituents, Lemma \ref{lem:branching to U_n} and
the same constituent-counting argument as in the proof of Theorem
\ref{thm:large reps small trace} give total dimension at most $\rho(1)^{\frac{5}{6}+o(1)}$.
Therefore, 
\[
\frac{\left|\rho(g)\right|}{\rho(1)}\leq\rho(1)^{-\frac{1}{6}+o(1)}+e^{-K\frac{\delta n^{2}}{8}}\leq2e^{-K\frac{\delta n^{2}}{8}}\leq e^{-K\frac{\delta n^{2}}{16}}\leq\rho(1)^{-\frac{\ln\frac{1}{1-\delta}}{\ln\widetilde{n}}},
\]
where we used $\delta n^{2}\to\infty$ uniformly in the remaining
range and the choice of $K$.

Finally, if $G_{n}=\mathrm{SO}_{2n+1}$, $\tr(g)<0$, and $\delta<\frac{2}{n}$,
by the end of the proof of Theorem \ref{thm:large reps small trace}
we have $\left|\rho(g)\right|\leq\rho(1)^{1-\frac{1}{4n}}\leq\rho(1)^{1-\frac{\delta}{8}}$.
The proof is concluded.
\end{proof}

As a consequence, we prove Theorem \ref{thm:cutoff for conjugacy classes}.
\begin{proof}[Proof of Theorem \ref{thm:cutoff for conjugacy classes}]
(1) Since $T_{n}\to\infty$, we have $t_{n}=\left|\tr(g_{n})\right|=\widetilde{n}^{1-1/T_{n}}>n^{1-\alpha}$
for $n\gg1$, where $\alpha$ is as in Theorem \ref{thm:trace determines mixing}(1).
For the upper bound, fix $0<c<1$ and let $k\geq(1+c)T_{n}$ be an
integer. By Theorem \ref{thm:trace determines mixing}(1), for $n\gg_{c}1$,
one has $\left|\frac{\rho(g_{n})}{\rho(1)}\right|^{k}\leq\rho(1)^{-1-\frac{c}{2}}$
for every $\rho\in\Irr(G_{n})$. By Schur's lemma, the Fourier coefficients
of $\mu^{*k}_{g_{n}}$ are given by 
\begin{equation}
\int_{G_{n}}\rho(x)\,d\mu^{*k}_{g_{n}}(x)=\rho(1)\left(\frac{\rho(g_{n})}{\rho(1)}\right)^{k}.\label{eq:Fourier coefficients of conj classes}
\end{equation}
By Plancherel's theorem \cite[Theorem 2.3.1(2)]{App14} and the representation
growth estimate (\ref{eq:word representation growth}) below, we obtain
\[
\left\Vert \mu^{*k}_{g_{n}}-\mu_{G_{n}}\right\Vert ^{2}_{2}=\sum_{\mathrm{triv}\neq\rho\in\Irr(G_{n})}\rho(1)^{2}\left|\frac{\rho(g_{n})}{\rho(1)}\right|^{2k}\leq\sum_{\mathrm{triv}\neq\rho\in\Irr(G_{n})}\rho(1)^{-c}=o(1).
\]
For the lower bound, let $1\leq k\leq(1-c)T_{n}$ be an integer and
let $x_{n}$ have law $\mu^{*k}_{g_{n}}$. Taking $\rho=\tr$ in (\ref{eq:Fourier coefficients of conj classes})
gives 
\[
\left|\E[\tr(x_{n})]\right|=\widetilde{n}\left(\frac{t_{n}}{\widetilde{n}}\right)^{k}\geq\widetilde{n}\left(\frac{t_{n}}{\widetilde{n}}\right)^{(1-c)T_{n}}=\widetilde{n}^{c}.
\]
Note that $\tr(x_{n})$ has the same law as $\tr(B_{k-1})$ in Lemma
\ref{lem:very small delta} with $A=g_{n}$. The variance estimate
in the proof of Lemma \ref{lem:very small delta} gives: 
\[
\mathrm{Var}(\tr(x_{n}))\leq10k^{2}\left(1-\frac{t_{n}}{\widetilde{n}}\right)^{2}\leq10\left(k\log\frac{\widetilde{n}}{t_{n}}\right)^{2}\leq10(\log\widetilde{n})^{2}.
\]
By Chebyshev's inequality, 
\[
\mu^{*k}_{g_{n}}\left[\left|\tr(x)\right|<\tfrac{1}{2}\widetilde{n}^{c}\right]\leq\frac{40(\log\widetilde{n})^{2}}{\widetilde{n}^{2c}}=o(1).
\]
Since $\mu_{G_{n}}\left[\left|\tr(x)\right|<\tfrac{1}{2}\widetilde{n}^{c}\right]=1-o(1)$,
we have $\left\Vert \mu^{*k}_{g_{n}}-\mu_{G_{n}}\right\Vert _{1}\to2$.

2) We choose an integer $k_{0}>\max\{1,\alpha^{-1}\}$. Suppose that
$T_{n}\to T\in(k,k+1)$ with $k\geq k_{0}$. Then again $t_{n}=\left|\tr(g_{n})\right|=\widetilde{n}^{1-1/T_{n}}>n^{1-\alpha}$
for $n\gg1$. Further choose $0<c<\min\{1-\frac{k}{T},\frac{k+1}{T}-1\}$.
Then $k\leq(1-c)T_{n}$ and $k+1\geq(1+c)T_{n}$ for $n\gg1$. The
lower and upper bounds proved in (1) therefore apply at $k$ and $k+1$,
respectively.
\end{proof}

\section{\label{sec:Applications-to-word}Applications to word measures}

In this section we prove Theorem \ref{thm:Main theorem word maps}.
We first introduce the notation for word measures and their Fourier
coefficients, following \cite[Section 6]{AGL}.

Let $1\neq w\in F_{r}$, and let $G$ be a compact group, with normalized
Haar measure $\mu_{G}$. The word measure associated to $w$ is 
\[
\tau_{w,G}:=(w_{G})_{*}(\mu^{\otimes r}_{G}),\,\,\,\,w_{G}:G^{r}\longrightarrow G.
\]
Equivalently, $\tau_{w,G}$ is the distribution of $w(\sG_{1},\ldots,\sG_{r})$,
where $\sG_{1},\ldots,\sG_{r}$ are independent Haar random elements
of $G$. It is conjugation invariant, since the word map commutes
with simultaneous conjugation. If $w_{1}\in F_{r_{1}}$ and $w_{2}\in F_{r_{2}}$
are words on disjoint sets of variables, then $\tau_{w_{1}*w_{2},G}=\tau_{w_{1},G}*\tau_{w_{2},G}$,
where $w_{1}*w_{2}\in F_{r_{1}+r_{2}}$ is their concatenation. Thus
$\tau^{*t}_{w,G}$ is the word measure of the product of $t$ copies
of $w$, on disjoint sets of variables. 

For conjugation-invariant finite measures $\nu,\eta$ on $G$ and
$\rho\in\Irr(G)$, we use the convention $\widehat{\nu}(\rho):=\int_{G}\rho(g)\,d\nu(g)$.
It is a consequence of Schur's lemma (see e.g.~\cite[Theorem 4.2.1]{App14})
that: 
\begin{equation}
\widehat{\nu*\eta}(\rho)=\frac{\widehat{\nu}(\rho)\cdot\widehat{\eta}(\rho)}{\rho(1)},\,\,\,\,\,\widehat{\nu^{*t}}(\rho)=\frac{\widehat{\nu}(\rho)^{t}}{\rho(1)^{t-1}}.\label{eq:conjugation invariant convolution Fourier}
\end{equation}
In particular, for $\rho\in\Irr(G)$, we have: 
\begin{equation}
a_{w,G,\rho}:=\int_{G}\rho(g)\,d\tau_{w,G}(g)=\E\left(\rho(w(\mathsf{G}_{1},\ldots,\mathsf{G}_{r}))\right),\text{ and }a_{w_{1}*\dots*w_{t},G,\rho}=\frac{a_{w_{1},G,\rho}\cdot\ldots\cdot a_{w_{t},G,\rho}}{\rho(1)^{t-1}}.\label{eq:Fourier coefficients of words}
\end{equation}
The Fourier expansion of $\tau_{w,G}$ is given by $\sum_{\rho\in\Irr(G)}\overline{a_{w,G,\rho}}\cdot\rho$.
If $\sum_{\rho\in\Irr(G)}\left|a_{w,G,\rho}\right|^{2}<\infty$, then
$\tau_{w,G}$ has a square-integrable density, and 
\begin{equation}
\left\Vert \tau_{w,G}-\mu_{G}\right\Vert ^{2}_{1}\leq\left\Vert \tau_{w,G}-\mu_{G}\right\Vert ^{2}_{2}=\sum_{\mathrm{triv}\neq\rho\in\Irr(G)}\left|a_{w,G,\rho}\right|^{2}.\label{eq:word Plancherel}
\end{equation}
If moreover, $\sum_{\rho\in\Irr(G)}\rho(1)\left|a_{w,G,\rho}\right|<\infty$,
then the Fourier series converges uniformly to a continuous density,
and 
\begin{equation}
\left\Vert \tau_{w,G}-\mu_{G}\right\Vert _{\infty}\leq\sum_{\mathrm{triv}\neq\rho\in\Irr(G)}\rho(1)\left|a_{w,G,\rho}\right|.\label{eq:word uniform Fourier}
\end{equation}
Throughout this section, unless otherwise stated, 
\[
G_{n}\in\{\SU_{n},\mathrm{SO}_{2n},\mathrm{SO}_{2n+1},\mathrm{Sp}_{2n}\},
\]
and $\widetilde{n}$ is the dimension of its defining complex representation,
as before. The character estimates proved for $\U_{n}$ apply to $\SU_{n}$,
since every irreducible character of $\SU_{n}$ extends to $\U_{n}$.
We will use the representation growth estimate \cite[Theorem 2]{GLM12}
in the form 
\begin{equation}
\sum_{\mathrm{triv}\neq\rho\in\Irr(G_{n})}\rho(1)^{-s}=o(1),\,\,\,\,n\rightarrow\infty\,\,\,\,\text{for every fixed }s>0.\label{eq:word representation growth}
\end{equation}
This estimate also holds for the spin groups and for all compact connected
simple groups of rank tending to infinity.

\subsection{\label{subsec:L^1-mixing-time-of}$L^{1}$-mixing time of word measures}

When bounding $L^{1}$-mixing time, unlike the $L^{\infty}$-case,
it is possible to ignore events which occur with probability $o(1)$.
The following results from free probability show that with probability
$1-o(1)$, boundedly many powers of a generic element $g$ in $G_{n}$
have small trace.

Denote by $N(\mu,\sigma^{2})$ the normal distribution with mean $\mu$
and variance $\sigma^{2}$. By $N_{\C}(0,\sigma^{2})$, we mean a
random $Z=X+iY$ with independent $X,Y\sim N(0,\frac{\sigma^{2}}{2})$. 
\begin{cor}
\label{cor:The-random-variables}Let $1\neq w\in F_{r}$, and write
$w=u^{p(w)}$, where $p(w)\in\N$ and $u$ is not a proper power.
Let $X_{1},\ldots,X_{r}$ be independent Haar-random elements of $G_{n}$.
For each of the following families and every fixed $m\in\N$, the
sequence of random variables 
\[
\left\{ \left(\tr(w(X_{1},\ldots,X_{r})),\ldots,\tr(w(X_{1},\ldots,X_{r})^{m})\right)\right\} ^{\infty}_{n=1}
\]
 converges jointly in distribution, and in all mixed moments, to independent
random variables $\left(Z_{1},\ldots,Z_{m}\right)$, as $n\rightarrow\infty$,
where for every $1\leq j\leq m$:
\begin{enumerate}
\item If $G_{n}=\U_{n}$ or $\mathrm{SU}_{n}$, then $Z_{j}\sim N_{\C}(0,jp(w))$. 
\item If $G_{n}=\mathrm{SO}_{\widetilde{n}}$, then $Z_{j}\sim N(0,jp(w))$
if $jp(w)$ is odd, and $Z_{j}\sim N(1,jp(w))$ if $jp(w)$ is even. 
\item If $G_{n}=\mathrm{Sp}_{\widetilde{n}}$, then $Z_{j}\sim N(0,jp(w))$
if $jp(w)$ is odd, and $Z_{j}\sim N(-1,jp(w))$ if $jp(w)$ is even. 
\end{enumerate}
\end{cor}

\begin{proof}
This follows from \cite[Theorem 4.1]{Rud06}, \cite[Theorem 2]{MSS07},
\cite[Corollary 1.13]{MP19} and \cite[Corollaries 1.17-1.18 and Theorem 1.2]{MP22b},
which prove the above items for $\U_{n},\mathrm{O}_{\widetilde{n}}$
and $\mathrm{Sp}_{\widetilde{n}}$. The proofs are based on the moment
method, by observing that the mixed moments of $\tr(w),\ldots,\tr(w^{m})$
converge to those of the corresponding Gaussians. Every fixed joint
moment is a polynomial of bounded degree in the matrix entries and
their conjugates, and once $\widetilde{n}$ exceeds that degree, the
Haar integral over $\U_{n}$ agrees with the integral over $\SU_{n}$,
and similarly for $\mathrm{O}_{\widetilde{n}}$ and $\mathrm{SO}_{\widetilde{n}}$.
\end{proof}

\begin{proof}[Proof of Theorem \ref{thm:Main theorem word maps}(1)]
We also allow $G_{n}=\mathrm{Spin}_{2n}$ or $\mathrm{Spin}_{2n+1}$
in this proof; in these cases $\tr(g)$ denotes the trace of the image
of $g$ under the covering map $\pi:G_{n}\longrightarrow\mathrm{SO}_{\widetilde{n}}$,
where $\widetilde{n}=2n$ or $2n+1$, respectively. Fix $0<\delta<\frac{1}{2}$,
and let $c$ and $M(\delta)$ be chosen so that Theorem \ref{thm:Main theorem character estimates}
and Remark \ref{rem:small powers for spin} hold with these parameters,
decreasing $c$ and increasing $M(\delta)$ if necessary. Set 
\[
\mathcal{A}:=\{g\in G_{n}:\left|\tr(g^{j})\right|<\widetilde{n}^{c\delta}\text{ for every }1\leq j\leq M(\delta)\}.
\]
It follows from Corollary \ref{cor:The-random-variables} that for
every non-trivial word $w\in F_{r}$ and for every fixed even integer
$k\geq2$, we have $\E\left[\left|\tr(w(\sG_{1},\ldots,\sG_{r}))\right|^{k}\right]=O_{w,k}(1)$.
In the spin cases this follows by pushing the word measure forward
under $\pi$. In particular, we choose an even integer $k>\frac{2}{c\delta}$.
Corollary \ref{cor:The-random-variables}, Markov's inequality and
the union bound give, for $n\gg_{w,\delta}1$, 
\[
\tau_{w,G_{n}}(\mathcal{A}^{c})\leq\widetilde{n}^{-kc\delta}\sum^{M(\delta)}_{j=1}\E\left[\left|\tr(w(\sG_{1},\ldots,\sG_{r})^{j})\right|^{k}\right]\leq\frac{1}{n}.
\]
Apply this estimate to $w=w_{1},w_{2}$, and write $\nu_{i}:=\frac{1_{\mathcal{A}}\tau_{w_{i},G_{n}}}{\tau_{w_{i},G_{n}}(\mathcal{A})}$,
for $i=1,2$. For $n\gg_{w_{1},w_{2},\delta}1$, we have $\left\Vert \tau_{w_{i},G_{n}}-\nu_{i}\right\Vert _{1}=2\tau_{w_{i},G_{n}}(\mathcal{A}^{c})\leq\frac{2}{n}$.
By the triangle inequality, since convolution with a probability measure
contracts the $L^{1}$-norm, and by Jensen's inequality: 
\begin{align*}
\left\Vert \tau_{w_{1},G_{n}}*\tau_{w_{2},G_{n}}-\mu_{G_{n}}\right\Vert _{1} & \leq\left\Vert \tau_{w_{1},G_{n}}*\tau_{w_{2},G_{n}}-\nu_{1}*\tau_{w_{2},G_{n}}\right\Vert _{1}+\left\Vert \nu_{1}*\tau_{w_{2},G_{n}}-\nu_{1}*\nu_{2}\right\Vert _{1}+\left\Vert \nu_{1}*\nu_{2}-\mu_{G_{n}}\right\Vert _{1}\\
 & \leq\frac{4}{n}+\left\Vert \nu_{1}*\nu_{2}-\mu_{G_{n}}\right\Vert _{1}\leq\frac{4}{n}+\left\Vert \nu_{1}*\nu_{2}-\mu_{G_{n}}\right\Vert _{2}.
\end{align*}
The set $\mathcal{A}$ and the measures $\nu_{i}$ are conjugation
invariant. By Theorem \ref{thm:Main theorem character estimates}
(or Remark \ref{rem:small powers for spin} in the spin cases), 
\[
\left|\widehat{\nu_{i}}(\rho)\right|\leq\rho(1)^{\delta},\,\,\,\,\text{and \,\,\,\,}\left|\widehat{\nu_{1}*\nu_{2}}(\rho)\right|\leq\rho(1)^{2\delta-1}.
\]
Eq.~(\ref{eq:word representation growth}) therefore implies 
\[
\left\Vert \tau_{w_{1},G_{n}}*\tau_{w_{2},G_{n}}-\mu_{G_{n}}\right\Vert _{1}\leq\left(\sum_{\mathrm{triv}\neq\rho\in\Irr(G_{n})}\rho(1)^{4\delta-2}\right)^{\frac{1}{2}}+\frac{4}{n}=o(1).
\]
Every compact connected simple Lie group of sufficiently large rank
is a central quotient of one of the simply connected classical groups
considered above. Word measures and Haar measures push forward to
the corresponding measures on the quotient, and total variation (and
in particular $L^{1}$-distance) contracts under pushforward. This
proves the theorem.
\end{proof}

We now discuss optimality.
\begin{lem}
\label{lem:optimality}Let $\ell\in\N$, $\ell>1$, and $w_{\ell}=x^{\ell}$.
Then $\left\Vert \tau_{w_{\ell},G_{n}}-\mu_{G_{n}}\right\Vert _{1}\geq0.2$
for $n\gg_{\ell}1$.
\end{lem}

\begin{proof}
Consider the event
\[
\mathcal{A}:=\left\{ g\in G_{n}:\left|\tr(g)\right|^{2}>\frac{1}{2}\right\} .
\]
First, suppose that $G_{n}=\mathrm{SU}_{n}$. By Corollary \ref{cor:The-random-variables},
$\tr(g)$ converges under $\mu_{\mathrm{SU}_{n}}$ to $N_{\C}(0,1)$
while it converges under $\tau_{w_{\ell},\SU_{n}}$ to $N_{\C}(0,\ell)$.
Thus for $n\gg_{\ell}1$
\[
\left\Vert \tau_{w_{\ell},G_{n}}-\mu_{G_{n}}\right\Vert _{1}\geq2\left|\tau_{w_{\ell},\SU_{n}}(\mathcal{A})-\mu_{\SU_{n}}(\mathcal{A})\right|\underset{n\rightarrow\infty}{\longrightarrow}2\left(e^{-\frac{1}{2\ell}}-e^{-\frac{1}{2}}\right)\geq0.3.
\]
Similarly, if $G_{n}\in\left\{ \mathrm{Sp}_{\widetilde{n}},\mathrm{SO}_{\widetilde{n}}\right\} $,
by applying a similar comparison of the limiting distribution, for
$n\gg_{\ell}1$, we get: 
\[
\left\Vert \tau_{w_{\ell},G_{n}}-\mu_{G_{n}}\right\Vert _{1}\geq2\left|\tau_{w_{\ell},G_{n}}(\mathcal{A})-\mu_{G_{n}}(\mathcal{A})\right|\geq0.2.\qedhere
\]
\end{proof}

\begin{rem}
In fact, a more careful analysis shows that $\left\Vert \tau_{w_{\ell},G_{n}}-\mu_{G_{n}}\right\Vert _{1}\rightarrow2$,
as $n\rightarrow\infty$. 
\end{rem}

\subsection{\label{subsec:L^infty-mixing-time-of}$L^{\infty}$-mixing time of
word measures}

We first obtain small ball estimates for word measures, extending
\cite[Theorem 4.1]{AGL} to all the classical groups (Proposition
\ref{prop:word-values-are-spread} below). We then combine this with
our character estimates to prove Theorem \ref{thm:Main theorem word maps}(2). 

Fix $\mathbb{K}$ to be one of $\mathbb{R}$, $\mathbb{C}$, or $\mathbb{H}$.
For each $n\in\N$, consider $V=\mathbb{K}^{N}$, as a right $\mathbb{K}$-module
where $N=\widetilde{n}$ if $\mathbb{K}\in\left\{ \R,\C\right\} $
and $N=\frac{\widetilde{n}}{2}$ if $\mathbb{K}=\mathbb{H}$. For
$A\in\mathrm{End}_{\mathbb{K}}(\mathbb{K}^{N})$, let $A^{*}$ be
the transpose, conjugate transpose, or quaternionic conjugate transpose
of $A$, respectively. Denote 
\[
H_{N}:=\left\{ A\in\mathrm{SL}(N,\mathbb{K})\mid AA^{*}=I\right\} \simeq\begin{cases}
\mathrm{SO}_{\widetilde{n}} & \mathbb{K}=\mathbb{R}\\
\SU_{\widetilde{n}}=\SU_{n} & \mathbb{K}=\mathbb{C}\\
\mathrm{Sp}_{\widetilde{n}} & \mathbb{K}=\mathbb{H}
\end{cases}.
\]

\begin{lem}[{cf.~\cite[Lemma 4.5]{AGL}}]
\label{lem:projection to subspace}Let $\mathbb{V}\subseteq\mathbb{K}^{N}$
be a $\mathbb{K}$-submodule of codimension $d<N$, let $\mathsf{v}\in\mathbb{K}^{N}$
be a uniformly distributed random unit vector, and let $X_{N,d,\mathbb{K}}:=\mathrm{dist}_{\mathbb{K}^{N}}(\mathsf{v},\mathbb{V})$.
Set $k:=[\mathbb{K}:\mathbb{R}]$. Then: 
\end{lem}

\begin{enumerate}
\item For $0<\epsilon<1$, $2^{-Nk}\epsilon^{kd}\leq\Pr(X_{N,d,\mathbb{K}}<\epsilon)\leq2^{\frac{1}{2}kN}\epsilon^{kd}$. 
\item For every $0\leq s<kd$, we have $\mathbb{E}\left[X^{-s}_{N,d,\mathbb{K}}\right]\leq\left(1-\frac{s}{kd}\right)^{-\left\lceil \frac{k(N-d)}{2}\right\rceil }$.
\end{enumerate}
\begin{proof}
1) This follows from the case $\mathbb{K}=\mathbb{R}$, whose proof
is identical to \cite[Lemma 4.5(1)]{AGL}.

2) We may assume $d>0$. A random unit vector $\overrightarrow{v}$
on a unit sphere $\mathbb{S}^{kN-1}$ is distributed by $(v_{1},\dots,v_{kN})\sim\frac{(Z_{1},\dots,Z_{kN})}{\sqrt{Z^{2}_{1}+\dots+Z^{2}_{kN}}}$,
where $Z_{1},\dots,Z_{kN}\sim\mathcal{N}(0,1)$ are independent normal
variables. Indeed, this is a rotation-invariant probability measure
on $\mathbb{S}^{kN-1}$. Identifying $\mathbb{K}^{N}$ with $\mathbb{R}^{kN}$
and $\mathbb{V}$ with $\left\{ \overrightarrow{0}\right\} \times\mathbb{R}^{k(N-d)}$,
we have 
\[
X^{2}_{N,d,\mathbb{K}}=\frac{\sum^{dk}_{i=1}Z^{2}_{i}}{\sum^{Nk}_{i=1}Z^{2}_{i}}\sim\operatorname{Beta}(\frac{kd}{2},\frac{k(N-d)}{2}),
\]
where $\operatorname{Beta}(\alpha,\beta)=\frac{\Gamma(\alpha+\beta)}{\Gamma(\alpha)\Gamma(\beta)}x^{\alpha-1}(1-x)^{\beta-1}$
is the beta distribution. Note that the beta integral $\mathbb{E}\left[X^{-s}_{N,d,\mathbb{K}}\right]$
increases if $\frac{k(N-d)}{2}$ is replaced with $\left\lceil \frac{k(N-d)}{2}\right\rceil $.
Hence, for every $0\leq s<2\alpha=kd$,one has: 
\begin{align*}
\mathbb{E}\left[X^{-s}_{N,d,\mathbb{K}}\right] & =\frac{\Gamma(\alpha-\frac{s}{2})\Gamma(\alpha+\beta)}{\Gamma(\alpha)\Gamma(\alpha+\beta-\frac{s}{2})}=\frac{\Gamma(\frac{kd-s}{2})\Gamma(\frac{kN}{2})}{\Gamma(\frac{kd}{2})\Gamma(\frac{kN-s}{2})}\leq\frac{\Gamma(\frac{kd-s}{2})\Gamma(\frac{kd}{2}+\left\lceil \frac{k(N-d)}{2}\right\rceil )}{\Gamma(\frac{kd}{2})\Gamma(\frac{kd}{2}+\left\lceil \frac{k(N-d)}{2}\right\rceil -\frac{s}{2})}\\
 & =\prod^{\left\lceil \frac{k(N-d)}{2}\right\rceil -1}_{j=0}\left(\frac{\frac{kd}{2}+j}{\frac{kd-s}{2}+j}\right)\leq\prod^{\left\lceil \frac{k(N-d)}{2}\right\rceil -1}_{j=0}\left(\frac{kd}{kd-s}\right)\leq\left(1-\frac{s}{kd}\right)^{-\left\lceil \frac{k(N-d)}{2}\right\rceil }.\qedhere
\end{align*}
\end{proof}

Following Definition \ref{def:separated and spread}, we say that
$g\in G_{n}$ is \emph{$(\beta,\epsilon)$-spread} (resp.~\emph{$(\beta,\gamma,\epsilon)$-separated})
if it is conjugate to $i_{n}(\widetilde{g})$ for some $(\beta,\epsilon)$-spread
(resp.~$(\beta,\gamma,\epsilon)$-separated) element $\widetilde{g}\in\U_{n}$.
The following lemma is needed before the anti-concentration estimates.
\begin{lem}[{cf.~\cite[Lemma 4.7]{AGL}}]
\label{lem:describing non-spreadness}Let $0<\beta<\frac{1}{3}$
and $0<\epsilon<1$, and set $k=[\mathbb{K}:\mathbb{R}]$. For every
$N\gg1$, suppose that $g\in H_{N}$ is not $(\beta,\epsilon)$-spread.
Then there are a $\mathbb{K}$-subspace $W\subseteq\mathbb{K}^{N}$,
with $g(W)=W$, and a scalar $z$, with $z\in\mathrm{U}_{1}$ if $\mathbb{K}=\mathbb{C}$
and $z\in\{1,-1\}$ otherwise, such that 
\begin{equation}
k\operatorname{codim}_{\mathbb{K}}W\leq k\beta N+1-\beta,\,\,\,\,\left\Vert (g-zI)|_{W}\right\Vert _{\mathrm{op}}\leq2\epsilon.\label{eq:word-spread-subspace}
\end{equation}
\end{lem}

\begin{proof}
If $\mathbb{K}=\mathbb{C}$, let $W$ be the sum of the eigenspaces
of $g$ corresponding to the eigenvalues in an arc witnessing non-spreadness,
and choose any $z$ in that arc. Then $g(W)=W$, $\operatorname{codim}_{\mathbb{C}}W\leq\beta N$,
and $\left\Vert (g-zI)|_{W}\right\Vert _{\mathrm{op}}\leq2\epsilon$,
as required.

Suppose now that $\mathbb{K}\in\{\mathbb{R},\mathbb{H}\}$. Let $i_{n}:\mathrm{U}_{n}\hookrightarrow H_{N}$
be the standard embedding. We choose $\widetilde{g}\in\mathrm{U}_{n}$
with eigenvalues $e^{i\theta_{1}},\ldots,e^{i\theta_{n}}\in\U_{1}$
and $h\in H_{N}$ such that $g=hi_{n}(\widetilde{g})h^{-1}$. Since
the Weyl group of $H_{N}$ acts on the angles $(\theta_{1},\ldots,\theta_{n})$
by signed permutations, with an even number of sign changes if $H_{N}=\mathrm{SO}_{2n}$,
we may choose $\widetilde{g}$ to have at most $\frac{n}{2}+1$ eigenvalues
in either open semicircle $\{\lambda\in\mathrm{U}_{1}:\operatorname{Im}\lambda>0\}$
or $\{\lambda\in\mathrm{U}_{1}:\operatorname{Im}\lambda<0\}$. Since
$g$ is not spread, this $\widetilde{g}$ is not spread. Thus a closed
arc $I\subseteq\mathrm{U}_{1}$ of Euclidean diameter $2\epsilon$
contains more than $(1-\beta)n$ eigenvalues of $\widetilde{g}:\mathbb{C}^{n}\to\mathbb{C}^{n}$.
Since $\beta<\frac{1}{3}$ and $n\gg1$, this number exceeds $\frac{n}{2}+1$.
Hence $I$ contains $z=1$ or $z=-1$.

Choose an orthonormal eigenbasis $u_{1},\ldots,u_{n}$ of $\widetilde{g}$,
with $\widetilde{g}u_{j}=u_{j}\lambda_{j}$. If $\mathbb{K}=\mathbb{R}$,
the complex line $\mathbb{C}u_{j}$ corresponds to a real two-dimensional
plane in $\mathbb{R}^{2n}$, and if $\mathbb{K}=\mathbb{H}$, we consider
the right quaternionic line $u_{j}\mathbb{H}\subseteq\mathbb{H}^{n}$.
These subspaces are mutually orthogonal and $i_{n}(\widetilde{g})$-invariant,
so their images under $h$ are therefore mutually orthogonal and $g$-invariant.
Let $W$ be the direct sum of these images for the indices with $\lambda_{j}\in I$.
Then $g(W)=W$ and, since $z\in\{1,-1\}$, $\left\Vert (g-zI)|_{W}\right\Vert _{\mathrm{op}}\leq\max_{\lambda_{j}\in I}\left|\lambda_{j}-z\right|\leq2\epsilon.$
Finally, in the symplectic case and in the even orthogonal case, $\operatorname{codim}_{\mathbb{K}}W\leq\beta N$.
In the odd orthogonal case, $N=2n+1$ and $k=1$, so $\operatorname{codim}_{\mathbb{R}}W\leq\beta(N-1)+1=k\beta N+1-\beta$,
as required.
\end{proof}

\begin{prop}
\label{prop:word-values-are-spread}Let $1\ne w\in F_{r}$, $0<\beta<\frac{1}{3}$,
and $0<\epsilon<1$. For every $n\gg_{\beta,w}1$, if $\mathsf{G}_{1},\ldots,\mathsf{G}_{r}$
are independent Haar-random elements of $G_{n}$, then:
\[
\Pr\left[w(\sG_{1},\ldots,\sG_{r})\text{ is not }(\beta,\epsilon)\text{-spread}\right]\leq\min\left\{ e^{\frac{\widetilde{n}^{2}}{(\ell(w)+1)^{2}}}\epsilon^{\frac{\widetilde{n}^{2}}{500(\ell(w)+1)^{2}}},2^{4\widetilde{n}^{2}}\epsilon^{\frac{\widetilde{n}^{2}}{60(\ell(w)+1)}}\right\} .
\]
\end{prop}

\begin{proof}
We follow the proof of \cite[Proposition 4.6]{AGL}, using Lemma \ref{lem:projection to subspace}
in place of \cite[Lemma 4.5]{AGL}. Set $k=[\mathbb{K}:\mathbb{R}]$.
Write $\ell=\ell(w)$. We work with the group $H_{N}$, where $N=\widetilde{n}$
in the unitary and orthogonal cases, and $N=\frac{\widetilde{n}}{2}$
in the symplectic case, and in particular, $\widetilde{n}^{2}\leq kN^{2}\leq2\widetilde{n}^{2}$.

Let $1\leq m<\frac{N}{2(\ell+1)}$. Let $\mathsf{v}_{1},\ldots,\mathsf{v}_{m}\in\mathbb{K}^{N}$
be uniformly distributed random unit vectors, and $\mathsf{g}_{1},\ldots,\mathsf{g}_{r}$
be Haar-random elements of $H_{N}$, and the $\mathsf{v}_{i},\mathsf{g}_{j}$
are all independent. Set $g=w(\mathsf{g}_{1},\ldots,\mathsf{g}_{r})$,
and let $B$ be the event that $g$ is not $(\beta,\epsilon)$-spread.
Define 
\[
A:=\left\{ \forall\,1\leq i\leq m,\,\,\,\mathrm{dist}\bigl(g\mathsf{v}_{i},\mathsf{v}_{i}\mathbb{K}\bigr)<4\epsilon\right\} ,
\]
 where $\mathsf{v}_{i}\mathbb{K}$ denotes the right $\mathbb{K}$-line
generated by $\mathsf{v}_{i}$.

We first lower bound $\Pr\left[A\mid B\right]$. Let $W$ and $z\in\U_{1}$
be the subspace and scalar from Lemma \ref{lem:describing non-spreadness}.
For a unit vector $v\in\mathbb{K}^{N}$ with $\operatorname{dist}(v,W)<\epsilon$,
since $\left\Vert g-zI\right\Vert _{\mathrm{op}}\leq2$ (\ref{eq:word-spread-subspace})
gives 
\[
\left\Vert (g-zI)v\right\Vert \leq2\epsilon\left\Vert \operatorname{pr}_{W}v\right\Vert +2\left\Vert v-\operatorname{pr}_{W}v\right\Vert <4\epsilon.
\]
Therefore, by Lemma \ref{lem:projection to subspace}(1), we get:
\begin{equation}
\Pr\left[A\mid B\right]\geq2^{-kNm}\epsilon^{(k\beta N+1-\beta)m}.\label{eq:word-spread-conditional-lower}
\end{equation}
Next, we obtain an upper bound on $\Pr\left[A\right]$. On $A$, all
$m$ trajectories of $w$ have a $4\epsilon$-fault, in the terminology
of \cite[Proposition 4.6]{AGL} with spans taken over $\mathbb{K}$.
Repeating the proof of \cite[Proposition 4.6]{AGL}, which applies
to $\mathbb{K}$, using Lemma \ref{lem:projection to subspace} in
place of \cite[Lemma 4.5]{AGL}, with $0<s<k(N-m(\ell+1))$, one has:
\begin{equation}
\Pr(A)\leq(4\epsilon)^{sm}\left(\mathbb{E}\left[X^{-s}_{N,N-m(\ell+1),\mathbb{K}}\right]\right)^{(\ell+1)m}.\label{eq:word-spread-fault-upper}
\end{equation}
Taking $m\leq\frac{N}{4(\ell+1)}$ and $s=\frac{kN}{2}$, Lemma \ref{lem:projection to subspace}(2)
gives 
\[
\mathbb{E}\left[X^{-s}_{N,N-m(\ell+1),\mathbb{K}}\right]\leq\left(1-\frac{N}{2(N-m(\ell+1))}\right)^{-\left\lceil \frac{km(\ell+1)}{2}\right\rceil }\leq3^{km(\ell+1)}.
\]
Since $\beta<\frac{1}{3}$, for $n\gg_{\beta}1$, we have $s-k\beta N-1+\beta\geq\frac{kN}{7}$.
Combining (\ref{eq:word-spread-conditional-lower}) and (\ref{eq:word-spread-fault-upper}),
and using $\Pr(A)\geq\Pr(A\mid B)\Pr(B)$, we obtain 
\begin{equation}
\Pr(B)\leq4^{kNm}3^{km^{2}(\ell+1)^{2}}\epsilon^{\frac{kNm}{7}}\leq e^{2k\left(m^{2}(\ell+1)^{2}+Nm\right)}\epsilon^{\frac{kNm}{7}}.\label{eq:word-spread-master}
\end{equation}
For the first estimate, set $m=\left\lfloor \frac{N}{20(\ell+1)^{2}}\right\rfloor $.
For $n\gg_{w}1$, we have $\frac{kNm}{7}\geq\frac{kN^{2}}{280(\ell+1)^{2}}\geq\frac{\widetilde{n}^{2}}{500(\ell+1)^{2}},$
and thus 
\[
\Pr(B)\leq e^{2k\left(\frac{N^{2}}{400(\ell+1)^{2}}+\frac{N^{2}}{20(\ell+1)^{2}}\right)}\epsilon^{\frac{\widetilde{n}^{2}}{500(\ell+1)^{2}}}\leq e^{\frac{\widetilde{n}^{2}}{(\ell(w)+1)^{2}}}\epsilon^{\frac{\widetilde{n}^{2}}{500(\ell+1)^{2}}}.
\]
For the second estimate, set $m=\left\lfloor \frac{N}{4(\ell+1)}\right\rfloor \geq\frac{N}{8(\ell+1)}.$
Then 
\[
\Pr(B)\leq e^{\frac{kN^{2}}{8}+\frac{kN^{2}}{2(\ell+1)}}\epsilon^{\frac{kN^{2}}{56(\ell+1)}}\leq2^{4\widetilde{n}^{2}}\epsilon^{\frac{\widetilde{n}^{2}}{60(\ell+1)}}.
\]
This concludes the proof. 
\end{proof}

We now translate the $(\beta,\epsilon)$-spreadness condition into
almost-separation. 
\begin{lem}
\label{lem:spread implies almost separated}Let $0<\epsilon<1$, and
let $g\in G_{n}$ be $(\frac{1}{4},\epsilon)$-spread. Then $g$ is
$(\frac{3}{4},\frac{1}{16},\frac{\epsilon}{8})$-separated for $n\gg1$.
\end{lem}

\begin{proof}
It is enough to prove the lemma for $g\in\U_{n}$. We partition $\U_{1}$
into $M:=8\left\lceil \frac{\pi}{\epsilon}\right\rceil $ equal half-open
arcs of length $\frac{\epsilon}{6}\leq\ell\leq\frac{\epsilon}{4}$,
colored cyclically with eight colors. Discard a color containing at
most $\frac{n}{8}$ eigenvalues. Each remaining component consists
of seven consecutive arcs, so its diameter is at most $7\ell<2\epsilon$.
Distinct components are separated by a discarded arc, and hence their
Euclidean distance is at least $\frac{\epsilon}{8}$. 

By $(\frac{1}{4},\epsilon)$-spreadness of $g$, each component contains
at most $\frac{3n}{4}$ eigenvalues, while at least $\frac{7n}{8}$
eigenvalues remain in total. Accumulate components until their union
$S_{1}$ first contains at least $\frac{n}{16}$ eigenvalues. Then
$\left|S_{1}\right|<\frac{n}{16}+\frac{3n}{4}=\frac{13n}{16}$, so
the remaining eigenvalues form $S_{2}$ with $\left|S_{2}\right|\geq\frac{n}{16}$.
This proves the lemma. 
\end{proof}

We now prove Theorem \ref{thm:Main theorem word maps}(2). First,
we improve the Fourier estimates in \cite{AGL} to all compact classical
groups, and for representations of dimension $\geq2^{\Theta(n^{2})}$
instead of $n^{\Theta(n^{2})}$. 
\begin{lem}
\label{lem:large word Fourier coefficients}There exist absolute constants
$C,a>0$ such that, for every $1\neq w\in F_{r}$ and $n\gg_{w}1$,
\begin{equation}
\left|a_{w,G_{n},\rho}\right|\leq\rho(1)^{1-\frac{a}{\ell(w)^{2}}},\,\,\,\,\text{whenever }\rho(1)>e^{Cn^{2}}.\label{eq:large word Fourier bound}
\end{equation}
\end{lem}

\begin{proof}
We first claim that there are absolute constants $C_{0},b>0$ such
that, for $n\gg1$, if $0<\epsilon<\frac{1}{4}$ and $g\in G_{n}$
is $(\frac{1}{4},\epsilon)$-spread, then 
\begin{equation}
\left|\rho(g)\right|\leq\rho(1)^{1-b},\,\,\,\,\,\text{whenever }\rho(1)>(\frac{2}{\epsilon})^{C_{0}n^{2}}.\label{eq:estiates for spread elements}
\end{equation}
Indeed, Lemma \ref{lem:spread implies almost separated} implies that
$g$ is $(\frac{3}{4},\frac{1}{16},\frac{\epsilon}{8})$-separated.
For $G_{n}=\mathrm{SU}_{n}$ or $\mathrm{U}_{n}$, the claim follows
from Corollary \ref{cor:character bounds for almost separated} after
increasing $C_{0}$. For the non-unitary case, after conjugation we
write $g=i_{n}(\widetilde{g})$, where $\widetilde{g}\in\mathrm{U}_{n}$
is $(\frac{3}{4},\frac{1}{16},\frac{\epsilon}{8})$-separated. Write
$\rho|_{\mathrm{U}_{n}}=\sum_{\tau}m_{\tau,\rho}\tau$, where the
number of distinct constituents is $\rho(1)^{o(1)}$. Increasing $C_{0}$,
Corollary \ref{cor:character bounds for almost separated} gives $\left|\tau(\widetilde{g})\right|\leq\tau(1)^{1-b_{0}}$
for an absolute $b_{0}>0$ whenever $\tau(1)>\rho(1)^{1/3}$. By Lemma
\ref{lem:branching to U_n} we deduce: 
\[
\left|\rho(g)\right|\leq\sum_{\tau(1)>\rho(1)^{\frac{1}{3}}}m_{\tau,\rho}\tau(1)^{1-b_{0}}+\sum_{\tau(1)\leq\rho(1)^{\frac{1}{3}}}m_{\tau,\rho}\tau(1)\leq\rho(1)^{1-\frac{b_{0}}{3}}+\rho(1)^{\frac{5}{6}+o(1)}.
\]
This concludes (\ref{eq:estiates for spread elements}). 

Fix $0<\alpha<\frac{1}{2C_{0}}$ and set $\epsilon=\rho(1)^{-\frac{\alpha}{n^{2}}}$.
If $C\gg1$ and $\rho(1)>e^{Cn^{2}}$, then $\epsilon<\frac{1}{4}$
and $\rho(1)>(\frac{2}{\epsilon})^{C_{0}n^{2}}$. Applying Proposition
\ref{prop:word-values-are-spread} with $\beta=\frac{1}{4}$, and
possibly increasing $C$, 
\begin{equation}
\Pr\left[w(\sG_{1},\ldots,\sG_{r})\text{ is not }(\frac{1}{4},\epsilon)\text{-spread}\right]\leq e^{\frac{\widetilde{n}^{2}}{(\ell(w)+1)^{2}}}\rho(1)^{-\frac{\alpha}{7000(\ell(w)+1)^{2}}}\leq\rho(1)^{-\frac{a_{0}}{(\ell(w)+1)^{2}}},\label{eq:bad event}
\end{equation}
for an absolute $a_{0}>0$. Splitting the integral defining $a_{w,G_{n},\rho}$
according to this event and its complement, and using~(\ref{eq:estiates for spread elements})
and~(\ref{eq:bad event}), gives 
\[
\left|a_{w,G_{n},\rho}\right|\leq\rho(1)^{1-\frac{a_{0}}{(\ell(w)+1)^{2}}}+\rho(1)^{1-b}\leq\rho(1)^{1-\frac{a}{\ell(w)^{2}}}
\]
for an absolute $a>0$ and $n\gg_{w}1$.
\end{proof}

\begin{rem}
\label{rem:bounded density}The argument above also shows that for
every $1\neq w\in F_{r}$ and $n\gg_{w}1$, the measure $\tau^{*t}_{w,G_{n}}$
has bounded density for $t\gg\ell(w)$. Indeed, taking $\epsilon=\rho(1)^{-\frac{\alpha}{\widetilde{n}^{2}}}$,
with $\alpha>0$ as in the preceding proof, Proposition \ref{prop:word-values-are-spread}
implies that 
\[
\Pr\left[w(\sG_{1},\ldots,\sG_{r})\text{ is not }(\frac{1}{4},\epsilon)\text{-spread}\right]\leq2^{4\widetilde{n}^{2}}\rho(1)^{-\frac{\alpha}{60(\ell(w)+1)}}.
\]
Eq.~(\ref{eq:estiates for spread elements}) implies that on the
complementary event, $\left|\rho(w(\mathsf{G}_{1},\ldots,\mathsf{G}_{r}))\right|\leq\rho(1)^{1-b}$
for $\rho(1)>2^{C\ell(w)n^{2}}$, where $C>0$ is a sufficiently large
absolute constant. As in the proof of Lemma \ref{lem:large word Fourier coefficients},
this implies that $\left|a_{w,G_{n},\rho}\right|\leq\rho(1)^{1-\frac{a}{\ell(w)}}$
for $\rho(1)>2^{C\ell(w)n^{2}}$, for some absolute constant $a>0$.
Hence, by (\ref{eq:Fourier coefficients of words}), (\ref{eq:word uniform Fourier})
and (\ref{eq:word representation growth}), for $t\geq\frac{4\ell(w)}{a}$,
\[
\left\Vert \tau^{*t}_{w,G_{n}}\right\Vert _{\infty}\leq\sum_{\rho\in\Irr(G_{n})}\frac{\left|a_{w,G_{n},\rho}\right|^{t}}{\rho(1)^{t-2}}\leq\sum_{\rho\in\Irr(G_{n}):\rho(1)\leq2^{C\ell(w)n^{2}}}\rho(1)^{2}+\sum_{\rho\in\Irr(G_{n})}\rho(1)^{-2}<\infty.
\]
\end{rem}

Returning to the main argument, it is left to deal with $\rho\in\Irr(G_{n})$
with $\rho(1)\leq e^{Cn^{2}}$. This is done using the Bakry\textendash \'Emery
concentration inequality in $\mathsection$\ref{sec:Concentration-inequalities-for}. 
\begin{lem}
\label{lem:tr(w) is Lipschitz}Let $w\in F_{r}$. For every $n$,
the function $\ensuremath{\tr(w):G^{r}_{n}\rightarrow\C}$ is $L$-Lipschitz
for $L=\sqrt{\widetilde{n}}\ell(w)$. 
\end{lem}

\begin{proof}
Write $w=x^{\varepsilon_{1}}_{i_{1}}\cdots x^{\varepsilon_{\ell}}_{i_{\ell}}$,
where $\ell=\ell(w)$ and $\varepsilon_{j}\in\{\pm1\}$. For $\overrightarrow{X},\overrightarrow{Y}\in G^{r}_{n}$,
write $A_{j}=X^{\varepsilon_{j}}_{i_{j}}$ and $B_{j}=Y^{\varepsilon_{j}}_{i_{j}}$.
Then:
\[
w(\overrightarrow{X})-w(\overrightarrow{Y})=\sum^{\ell}_{j=1}A_{1}\cdots A_{j-1}(A_{j}-B_{j})B_{j+1}\cdots B_{\ell}.
\]
By the triangle inequality and unitary invariance of the Hilbert\textendash Schmidt
norm:
\[
\left\Vert w(\overrightarrow{X})-w(\overrightarrow{Y})\right\Vert _{\mathrm{HS}}\leq\sum^{\ell}_{j=1}\left\Vert A_{j}-B_{j}\right\Vert _{\mathrm{HS}}=\sum^{\ell}_{j=1}\left\Vert X^{\varepsilon_{j}}_{i_{j}}-Y^{\varepsilon_{j}}_{i_{j}}\right\Vert _{\mathrm{HS}}=\sum^{\ell}_{j=1}\left\Vert X_{i_{j}}-Y_{i_{j}}\right\Vert _{\mathrm{HS}}\leq\ell(w)d\left(\overrightarrow{X},\overrightarrow{Y}\right).
\]
Finally, since $\left|\tr(C)\right|\leq\sqrt{\widetilde{n}}\cdot\left\Vert C\right\Vert _{\mathrm{HS}}$,
we have: 
\[
\left|\tr w(\overrightarrow{X})-\tr w(\overrightarrow{Y})\right|\leq\sqrt{\widetilde{n}}\cdot\left\Vert w(\overrightarrow{X})-w(\overrightarrow{Y})\right\Vert _{\mathrm{HS}}\leq\sqrt{\widetilde{n}}\ell(w)d\left(\overrightarrow{X},\overrightarrow{Y}\right).\qedhere
\]
\end{proof}

We can now prove Theorem \ref{thm:Main theorem word maps}(2).
\begin{proof}[Proof of Theorem \ref{thm:Main theorem word maps}(2)]
We first prove the theorem for the classical compact groups $\left\{ \mathrm{Sp}_{\widetilde{n}},\mathrm{SO}_{\widetilde{n}},\SU_{n}\right\} $.
It is enough to find an absolute constant $a>0$ such that for $n\gg_{w}1$,
\begin{equation}
\left|a_{w,G_{n},\rho}\right|\leq\rho(1)^{1-\frac{a}{\ell(w)^{2}}}\,\,\,\text{for every }\rho\in\Irr(G_{n})\text{ with }\rho(1)\leq e^{Cn^{2}}.\label{eq:all word Fourier coefficients}
\end{equation}
Let $\rho\in\Irr(G_{n})$ with $1<\rho(1)\leq e^{Cn^{2}}$. Fix a
sufficiently small absolute $\epsilon>0$ in Proposition \ref{prop:character bounds for representations},
and let $c,d'>0$ be the resulting constants. Decreasing $c$ if necessary,
assume that $c\leq\frac{1}{8}$. Set $t_{0}:=\min\left\{ \frac{cn}{2},\sqrt{\log\rho(1)}\right\} $.
Note there is an absolute $c_{1}>0$ such that $c_{1}\log\rho(1)\leq t^{2}_{0}$
and $1\leq t_{0}\leq\frac{\widetilde{n}}{16}$ for $n\gg1$. 

If $\rho(1)<2^{d'n^{2}}$ and $\left|\tr(g)\right|\leq t_{0}$, by
possibly decreasing $d'>0$, Proposition \ref{prop:character bounds for representations}
yields $\left|\rho(g)\right|\leq\rho(1)^{1-\min\left\{ c,\frac{1}{1+\epsilon}\right\} }\leq\rho(1)^{1-b}$
for some absolute $b>0$. If $\rho(1)\geq2^{d'n^{2}}$ and $\left|\tr(g)\right|\leq t_{0}$,
Lemma \ref{lem:proof for low trace high dimension}, applied with
$\frac{d'}{2}$, gives the same estimate after decreasing $b>0$.
Thus $\left|\rho(g)\right|\leq\rho(1)^{1-b}$ whenever $\left|\tr(g)\right|\leq t_{0}$,
throughout the range $\rho(1)\leq e^{Cn^{2}}$.

Corollary \ref{cor:The-random-variables} gives $\E\left|\tr(w(\sG_{1},\ldots,\sG_{r}))\right|^{2}=O_{w}(1)$.
Hence, $t_{0}\geq2\E\left|\tr(w(\sG_{1},\ldots,\sG_{r}))\right|$,
for $n\gg_{w}1$. For $\mathrm{SU}_{n}$, we apply the concentration
inequality on $\U_{n}$ to the scalar-invariant function $\left|\tr(w)\right|$,
which has the same distribution on the two groups. By Lemma \ref{lem:tr(w) is Lipschitz}
and Theorem \ref{thm:Bakry-Emery}, we deduce: 
\[
\Pr\left[\left|\tr(w(\sG_{1},\ldots,\sG_{r}))\right|>t_{0}\right]\leq4e^{-\frac{t^{2}_{0}}{400\ell(w)^{2}}}\leq4\rho(1)^{-\frac{c_{1}}{400\ell(w)^{2}}}.
\]
Splitting the Fourier integral of $\left|a_{w,G_{n},\rho}\right|=\left|\int_{G_{n}}\rho(g)\,d\tau_{w,G_{n}}(g)\right|$
according to this event and its complement, yields, for $n\gg_{w}1$:
\[
\left|a_{w,G_{n},\rho}\right|\leq\rho(1)^{1-b}+4\rho(1)^{1-\frac{c_{1}}{400\ell(w)^{2}}}\leq\rho(1)^{1-\frac{a}{\ell(w)^{2}}}.
\]
Finally, for every integer $t\geq\frac{4\ell(w)^{2}}{a}$, equations
(\ref{eq:word uniform Fourier}), (\ref{eq:Fourier coefficients of words}),
and (\ref{eq:word representation growth}) give 
\[
\left\Vert \tau^{*t}_{w,G_{n}}-\mu_{G_{n}}\right\Vert _{\infty}\leq\sum_{\mathrm{triv}\neq\rho\in\Irr(G_{n})}\rho(1)^{2-\frac{at}{\ell(w)^{2}}}\leq\sum_{\mathrm{triv}\neq\rho\in\Irr(G_{n})}\rho(1)^{-2}=o(1).
\]
This concludes the proof for the classical groups. Every compact connected
simple Lie group of rank $>8$ is a central quotient of one of the
simply connected groups $\mathrm{Spin}_{\widetilde{n}}$, $\mathrm{Sp}_{\widetilde{n}}$
or $\mathrm{SU}_{n}$, and $L^{\infty}$-distance from Haar measure
does not increase under passage to a quotient. It remains to treat
$\mathrm{Spin}_{\widetilde{n}}$. Set $s_{0}:=\left\lceil \frac{4\ell(w)^{2}}{a}\right\rceil $.
Since $\mathrm{Spin}_{\widetilde{n}}\to\mathrm{SO}_{\widetilde{n}}$
is a double cover, and since $\tau^{*s_{0}}_{w,\mathrm{SO}_{\widetilde{n}}}(g)=\frac{\tau^{*s_{0}}_{w,\mathrm{Spin}_{\widetilde{n}}}(\widetilde{g}_{1})+\tau^{*s_{0}}_{w,\mathrm{Spin}_{\widetilde{n}}}(\widetilde{g}_{2})}{2}$
for the two lifts $\widetilde{g}_{1},\widetilde{g}_{2}\in\mathrm{Spin}_{\widetilde{n}}$
of $g$, the bound $\left\Vert \tau^{*s_{0}}_{w,\mathrm{SO}_{\widetilde{n}}}\right\Vert _{\infty}\leq2$
implies that $\left\Vert \tau^{*s}_{w,\mathrm{Spin}_{\widetilde{n}}}\right\Vert _{\infty}\leq4$
for $s\geq s_{0}$. Applying these bounds to the word $w_{0}=w*w^{-1}$,
and since all Fourier coefficients are non-negative real numbers,
it follows that $\left|a_{w^{*s}_{0},\mathrm{Spin}_{\widetilde{n}},\rho}\right|\leq\frac{4}{\rho(1)}$
for every $\rho\in\Irr(\mathrm{Spin}_{\widetilde{n}})$, and $s\geq4s_{0}$.
Taking $s\geq16s_{0}\geq\frac{64\ell(w)^{2}}{a}$ implies that 
\[
\left\Vert \tau^{*s}_{w,\mathrm{Spin}_{\widetilde{n}}}-\mu_{\mathrm{Spin}_{\widetilde{n}}}\right\Vert _{\infty}\leq\left\Vert \tau^{*8s_{0}}_{w_{0},\mathrm{Spin}_{\widetilde{n}}}-\mu_{\mathrm{Spin}_{\widetilde{n}}}\right\Vert _{\infty}\leq\sum_{\mathrm{triv}\neq\rho\in\Irr(\mathrm{Spin}_{\widetilde{n}})}\frac{16}{\rho(1)^{2}}=o(1),
\]
as required.
\end{proof}

\bibliographystyle{alpha}
\bibliography{bibfile}

\end{document}